\documentclass[11pt,a4paper,oneside]{amsart}
\usepackage[a4paper,textwidth=155mm,textheight=235mm,
 hcentering,vcentering,headheight=12pt,headsep=14pt,footskip=22pt]{geometry}
\usepackage[T1]{fontenc}
\usepackage{lmodern}
\usepackage{mathpazo,microtype}
\usepackage{amsmath,amssymb,amsthm,mathtools,mathrsfs}
\usepackage{enumitem,booktabs,tabularx,array,longtable,xurl,needspace}
\usepackage{tikz}
\definecolor{Ink}{HTML}{20384A}
\definecolor{Teal}{HTML}{147D85}
\definecolor{Amber}{HTML}{B47722}
\definecolor{Blue}{HTML}{285F91}
\usetikzlibrary{arrows.meta,positioning,calc,decorations.pathreplacing}
\usepackage[colorlinks=true,linkcolor=Blue,citecolor=Blue,urlcolor=Blue]{hyperref}
\hypersetup{pdftitle={White's conjecture, exchange defects and sharp Gr\"obner bounds for matroids},pdfauthor={Eren Ercan},pdfsubject={Indexed symmetric basis exchange}}
\setlist{itemsep=3pt,topsep=5pt,leftmargin=2.2em}
\theoremstyle{definition}
\newtheorem{theorem}{Theorem}[section]
\newtheorem{maintheorem}{Theorem}

\newtheorem{lemma}[theorem]{Lemma}
\newtheorem{proposition}[theorem]{Proposition}
\newtheorem{corollary}[theorem]{Corollary}

\newtheorem{example}[theorem]{Example}

\theoremstyle{remark}
\newtheorem{remark}[theorem]{Remark}
\DeclareMathOperator{\cl}{cl}

\DeclareMathOperator{\Tr}{Tr}

\DeclareMathOperator{\conv}{conv}
\newcommand{\ee}{\mathbf e}
\newcommand{\one}{\mathbf1}

\newcommand{\N}{\mathbb N}
\newcommand{\Z}{\mathbb Z}
\newcommand{\Q}{\mathbb Q}

\newcommand{\B}{\mathcal B}

\numberwithin{equation}{section}
\makeatletter
\def\section{\@startsection{section}{1}\z@{2.3ex\@plus1ex\@minus.2ex}%
 {1.2ex\@plus.2ex}{\normalfont\scshape\centering\color{Ink}}}
\def\subsection{\@startsection{subsection}{2}\z@{1.8ex\@plus.8ex\@minus.2ex}%
 {-.5em}{\normalfont\bfseries\color{Ink}}}
\def\@settitle{\begin{center}\normalfont\Large\bfseries\color{Ink}
 \@title\par\end{center}\vskip .8em}
\def\ps@headings{\def\@oddhead{\hfil\normalfont\scriptsize\scshape
 White's conjecture and Gr\"obner bounds\hfil}\let\@evenhead\@oddhead
 \def\@oddfoot{\hfil\normalfont\small\thepage\hfil}\let\@evenfoot\@oddfoot}
\makeatother
\title[White's conjecture and Gr\"obner bounds]{White's conjecture, exchange defects\\
 and sharp Gr\"obner bounds for matroids}
\author{Eren Ercan}
\date{}

\begin{document}
\begin{abstract}
We prove White's conjecture on indexed basis exchange for regular and split matroids, all spikes, binary matroids with no $P_9$ or $P_9^*$ minor, and every matroid of rank or corank at most five. This includes every binary Rayleigh matroid. An enlarged construction class has both basis exchange and independent-set exchange and transfer under admissible one-basis changes, direct sums, minors and truncated free completions. The component and complete defect identifications hold over every commutative coefficient ring.

For all $2^{64}$ circuit-hyperplane relaxations of Larson's matroid, we prove quadratic generation and identify the entire symmetric-exchange defect as one quadratic class annihilated by every variable. Every indexed fibre of length at least three is connected. The family contains at least $27\,799\,997\,699\,818$ isomorphism classes. Every proper nonempty relaxation is nonrepresentable over every field, and no member has a quadratic Gr\"obner basis. The construction disproves $3$-sum closure for indexed White.

For every graded reverse lexicographic variable order, we prove the sharp degree bound $\binom{d+1}{2}$, where $d=\min\{r(M),r(M^*)\}\ge2$, with class and component refinements. The sharp ordered-pair thresholds are rank or corank eight and polymatroid dimension sixteen. We obtain sharp retention under finite extensions and characterize regularity of a $3$-connected matroid by one prescribed Rayleigh difference. The independent-set conjecture of Boege--Petrovi\'c--Sturmfels is equivalent to quadratic White and holds for graphic matroids and the construction class. A cubic criterion controls the complete quadratic defect under one-basis changes. A first universal quadratic failure has degree four or an odd prime. Normal zero-one configurations exhibit exact quartic generation and unbounded nilpotence.
\end{abstract}
\maketitle

\section{Introduction}\label{sec:principal}

Two tuples of matroid bases are \emph{compatible} when they use every
element with the same total multiplicity:
\[
 \sum_{i=1}^k\one_{B_i}=\sum_{i=1}^k\one_{D_i}.
\]
A \emph{symmetric exchange} changes two positions by
\[
 (B_i,B_j)\longmapsto(B_i-e+f,B_j-f+e),\qquad
 e\in B_i-B_j,\quad f\in B_j-B_i,
\]
with both outputs bases. Write $S_k(M)$ when these moves connect every
compatible pair of indexed length-$k$ tuples, and $S(M)$ when this
holds for every $k$. An arbitrary replacement of two bases by a
compatible pair is a \emph{quadratic move}; its corresponding properties
are $Q_k(M)$ and $Q(M)$.

White's exchange programme~\cite{White} distinguishes three assertions:
indexed symmetric exchange, commutative symmetric-exchange generation,
and arbitrary quadratic generation. Over a commutative ring $A$, let
\[
 \begin{aligned}
 I_M&=\ker\bigl(A[z_B:B\in\mathcal B(M)]
          \longrightarrow A[t,x_e:e\in E],\ z_B\mapsto t x^B\bigr),\\
 J_M&=\langle\text{symmetric-exchange quadrics}\rangle,
 & K_M&=\langle(I_M)_2\rangle .
 \end{aligned}
\]
Here $x^B=\prod_{e\in B}x_e$. The three assertions and their relation are
\begin{equation}\label{eq:intro-three}
 S(M)\ \Longrightarrow\ I_M=J_M\ \Longrightarrow\ I_M=K_M,
 \qquad S(M)\Longleftrightarrow Q(M)\text{ and }S_2(M).
\end{equation}
Larson's rank-nine binary counterexample refutes the first two universal
assertions~\cite{Larson}. The third remains the quadratic-generation
problem. We prove the indexed assertion for the classes below and determine
Larson's entire exchange defect.

For independent sets we also allow a feasible transfer of one element
from one indexed row to another. Write $S^{\mathrm{ind}}(M)$ when
exchanges and transfers connect all compatible independent-set tuples,
including tuples with empty rows. Let $U_{q,q}$ denote the free matroid on
$q$ new elements, and let $\Tr_s$ denote truncation to rank $s$.

\Needspace{18\baselineskip}
\begin{maintheorem}[White's conjecture]\label{main:white}
Every matroid in each of the following classes satisfies $S(M)$:
\begin{enumerate}[label=\textup{(\roman*)}]
\item regular matroids;
\item matroids whose simplifications have elementary split connected
components, including split matroids and their parallel expansions;
\item all tipped and tipless spikes;
\item binary matroids with no $P_9$ or $P_9^*$ minor;
\item matroids of rank or corank at most five.
\end{enumerate}
The conclusion also holds for $T_{12}$. All lengths and occurrence
multiplicities are allowed. Symmetric exchanges present both the
commutative and free associative basis algebras over every commutative
coefficient ring.
\end{maintheorem}

Theorem~\ref{main:white} includes every paving or copaving matroid,
every binary Rayleigh matroid, every max-flow min-cut matroid and its
dual, and every matroid on at most eleven elements. Binary Rayleigh
matroids are precisely the binary matroids with no $S_8$ minor.
The basis property $S$ is preserved by minors, duality, direct and
$2$-sums, series and parallel extensions, and admissible one-basis
changes. It also passes to every positive integral dilation and
product of the stated basis polytopes
(Corollary~\ref{at:class-dilations}). Larson's construction from
graphic and spike pieces proves failure of $3$-sum closure
(Corollary~\ref{at:larson-fano}).

\begin{maintheorem}[Basis and independent-set exchange under constructions]\label{main:construction}
Let $\mathscr C$ be the class generated by matroids of rank at most
five, the split class of Theorem~\ref{main:white}\textup{(ii)}, strongly base-orderable
matroids, and all tipped or tipless spikes and their duals, under any
finite interleaving of
\[
 \begin{gathered}
 \text{direct sums, truncations, minors, parallel extensions,}\\
 \text{admissible additions or removals of one basis.}
 \end{gathered}
\]
For every $M\in\mathscr C$, every $q\ge0$, and
$0\le s\le r(M)+q$, the matroid
\[
                         N=\Tr_s(M\oplus U_{q,q})
\]
satisfies both $S(N)$ and $S^{\mathrm{ind}}(N)$. Its homogeneous
independent-set ideal is generated by exchange and transfer quadrics
over every commutative coefficient ring. The same indexed
independent-set conclusion holds for every prescribed positive list
of dilations of its independent-set polytope.
\end{maintheorem}

Theorem~\ref{at:unbounded} also treats pair connectivity, generating
degree and the full Higgs-lift range. The construction class contains
$\Tr_6(F_7\oplus F_7\oplus F_7)$, an internally $4$-connected matroid
of rank six and corank fifteen that lies outside the individual seed
classes and has no circuit-hyperplane or basis that can be tightened
(Example~\ref{new:construction-scope}).
Theorem~\ref{fg:independent} identifies the basis and homogeneous
independent-set problems in each fixed rank and at every generating
degree. The resulting Boege--Petrovi\'c--Sturmfels cases include all
spikes and arbitrary finite state spaces
(Corollary~\ref{fg:models}).

The structural link is preservation of components. If adding one
basis to $M^-$ gives $M$, then every nonempty old indexed fibre satisfies
\[
 \pi_0^S\mathcal F_k(M^-,u)\cong\pi_0^S\mathcal F_k(M,u),
 \qquad I_{M^-}/J_{M^-}\cong I_M/J_M
\]
over the old polynomial ring (Theorem~\ref{at:single-basis}).
Balanced completion gives the full independent-set counterpart
(Theorem~\ref{new:independent-one-basis}). The same invariant determines
all of Larson's relaxations.

\begin{maintheorem}[Larson's exact defect]\label{main:larson}
Let $L$ be Larson's matroid, and let $M$ be any matroid obtained by
relaxing a subfamily of its $64$ circuit-hyperplanes. A fixed quadratic
binomial $q_L$ satisfies, over every commutative ring $A$,
\[
 I_M=J_M+(q_L)=K_M,
 \qquad I_M/J_M\cong A(-2),
 \qquad \mathfrak m(I_M/J_M)=0.
\]
The generator has multidegree $(2,\one_E)$. Every indexed fibre of
length $k\ge3$ is connected, while $S_2(M)$ fails. The same defect
holds in the free associative presentation and is annihilated on both
sides. These $2^{64}$ labelled matroids represent at least $27\,799\,997\,699\,818$
isomorphism classes; each is minor-minimal for failure of $S_2$ and $S$.
None has a quadratic Gr\"obner basis over any field.
If the relaxed subfamily is nonempty and proper, $M$ is
nonrepresentable over every field.
\end{maintheorem}

The exact defect also determines the Buchsbaum structure, primary
decomposition and final Betti numbers of the exchange quotients
(Theorem~\ref{at:socle}). Series and parallel extensions and tagged
dilations are treated in Corollary~\ref{at:larson-extensions}; every
dilation by at least two has $S$.

\begin{maintheorem}[Sharp Gr\"obner degree bounds]\label{main:grevlex}
Let $M_i$ be the nontrivial connected components of a matroid $M$,
and put
\[
 d_i=\min\{r(M_i),r(M_i^*)\},\qquad
 d=\min\{r(M),r(M^*)\},\qquad T_s=\binom{s+1}{2}.
\]
For every graded reverse lexicographic variable order,
\begin{equation}\label{eq:intro-grevlex}
 \operatorname{gbdeg}I_M\le\sum_iT_{d_i}\le T_d.
\end{equation}
For every $d\ge2$, the universal bound $T_d$ is attained by a graphic
matroid and a variable order. In rank $r\ge2$, the universal polymatroid
maximum is $T_r$; the exact maxima for simplification girth at least
$g$ with $3\le g\le r+1$, simplifications with elementary split
components, and uniform simplifications are
respectively
\[
             T_r-\binom{g-2}{2},\qquad 3r-3,\qquad 2r-1.
\]
All these bounds have sharp dilation, product and tagged-product
forms. They hold over every field, and their monic binomial bases
work over every commutative coefficient ring.
\end{maintheorem}

Theorem~\ref{in:profile} proves the common insertion bound: adding a
source row lowers the maximum deficiency or enlarges its least
maximizing flat. Componentwise duality sharpens the displayed sum;
for split and uniform matroids the sharp bounds are $3d-3$
and $2d-1$. Corollary~\ref{at:torus} gives the corresponding equations
and reduced Gr\"obner bases for Grassmannian torus orbit closures.

\subsection{Thresholds, retention and regularity}
The sharp ordered-pair threshold is rank or corank eight, with first
failure on eighteen elements (Theorem~\ref{fr:pair-eight}). For an
integral generalized permutahedron $P$, the residual-matroid criterion gives
\begin{equation}\label{eq:intro-dimension}
 \dim P\le10\Longrightarrow S(P),\qquad
 \dim P\le16\Longrightarrow S_2(P),
\end{equation}
with pair failure first at dimension seventeen. Exact repair also gives
\begin{equation}\label{eq:intro-degree}
 \operatorname{gendeg}I_M\le\mu(d),\qquad
 \mu(d)=\begin{cases}2,&d\le5,\\d,&d\ge6.\end{cases}
\end{equation}
The fixed-rank path bounds are $O_r(k)$ under $Q$ or $S$, and
$O_r(k^2)$ for consecutive positions, with both orders optimal
(Theorem~\ref{fr:linear-diameter}).

For two feasible deletions in rank $r$, a common basis exists when
$3k\ge2r$, or when $k\ge5$ and $3k\ge2r-2$
(Theorem~\ref{fr:retention}). The multipoint theorem chooses common
bases in advance for every feasible extension. Under the split and
multiplicity hypotheses of Theorem~\ref{strength:multipoint-split},
it retains $k-s-\mu$ bases; the simple count $k-s-1$ is sharp.
The capacity criterion and the separate density branch give the exact
structural hypotheses. Theorem~\ref{rp:repair} gives weighted repair
from a prescribed partition, and its facet-slack form applies to all
integer decomposition polytopes. Connected binary counterexamples to
Laso\'n's two-base common-basis conjecture occur in every rank at
least four; rank three is the exact positive threshold
(Theorem~\ref{fr:deletion-failure}).

For $B_M=\sum_{B\in\B(M)}x^B$ write
$\Delta_{ef}B_M=(\partial_eB_M)(\partial_fB_M)-B_M\partial_{ef}B_M$.
For any prescribed distinct $e,f$ in a $3$-connected matroid,
\[
 M\text{ regular}\iff\Delta_{ef}B_M\text{ is a square over }\mathbb C
 \iff\Delta_{ef}B_M\text{ is a square over }\mathbb Z.
\]
For binary matroids this is also equivalent to nonnegativity at every
real assignment. Theorem~\ref{ry:thm-path} gives the exact canonical
$2$-sum-path criterion in general. In a connected matroid, testing
pairs along any connected graph on the ground set suffices; in
particular one fixed-element star characterizes regularity
(Corollary~\ref{ry:connected-pair-tests}).

\subsection{The quadratic problem}
\begin{maintheorem}[The first quadratic failure]\label{main:quadratic}
If quadratic generation fails for some matroid, the globally least
failed degree belongs to
\[
                       \{4\}\cup\{\text{odd primes}\}.
\]
If this degree is $p\ge5$, every matroid satisfies $Q_{p+1}$ and
$\mathfrak m(I_M/K_M)_p=0$. Universal quadratic generation is equivalent
to connectivity of every mixed occurrence fibre of types $(M,M,qM)$,
$q\ge1$.
\end{maintheorem}

Theorem~\ref{new:quadratic-defect-transfer} proves the exact cubic
criterion for a one-basis change to preserve the complete quadratic
component set and multigraded module $I/K$. The circuit-hyperplane-free
reduction requires universal $Q_3$ and a deletion-semigroup
witness on every marked edge
(Corollary~\ref{new:strict-target-without-circuit-hyperplanes}).
Section~\ref{sec:quartic} gives a normal zero-one configuration with
exact quartic generation, all cubics generated by quadrics, and a
nonradical quadratic ideal. Products give every nilpotence index at
least two. These supports fail matroid basis exchange.

\begin{table}[t]
\centering
\renewcommand{\arraystretch}{1.18}
\begin{tabularx}{\linewidth}{@{}>{\raggedright\arraybackslash}p{.23\linewidth}>{\raggedright\arraybackslash}X>{\raggedleft\arraybackslash}p{.15\linewidth}@{}}
\toprule
Result & Principal conclusion & Proof\\
\midrule
Indexed White & Regular, split, spike, binary excluded-minor and rank/corank-five classes & Theorem~\ref{main:white}\\
Constructions & Basis and independent-set exchange through every stated operation & \ref{new:construction-independent}\\
Complete defects & All one-basis components and multigraded symmetric defects are preserved & \ref{at:single-basis}, \ref{new:independent-one-basis}\\
Larson family & Exact $I/J$; $I=K$; at least $27\,799\,997\,699\,818$ classes; nonrepresentability and $3$-sum failure & \ref{at:larson}--\ref{at:larson-nonrepresentable}\\
Regular attachments & One seven-element factor detects every regular factor & \ref{st:regular-attachments}\\
Sharp degrees & Every-grevlex bound $\binom{d+1}{2}$; class, product and dilation refinements & \ref{in:profile}, \ref{in:sharp}\\
Retention & Sharp universal common bases; exact weighted prescribed repair & \ref{strength:multipoint-split}, \ref{rp:repair}\\
Marginal independence & Rankwise White equivalence and the graphic and construction cases of BPS & \ref{fg:independent}, \ref{fg:models}\\
Rayleigh regularity & One prescribed pair; exact decomposition-path and connected-family criteria & \ref{ry:thm-single-pair}, \ref{ry:thm-path}\\
Quadratic boundary & Cubic criterion for complete defect; first failure four or an odd prime; exact quartic examples & \ref{new:quadratic-defect-transfer}, \ref{at:normal-nonradical}\\
\bottomrule
\end{tabularx}
\caption{Principal results and their proof locations. The detailed statements
specify the coefficient rings, class hypotheses and sharpness quantifiers.}
\label{tab:principal-results}
\end{table}

\subsection{Earlier results and the present advances}
\label{sec:earlier-work}

The three assertions in \eqref{eq:intro-three} have different histories.
Farber--Richter--Shank proved ordered-pair connectivity for graphic and
cographic matroids \cite{FRS}, and Farber proved basis-pair connectivity
for transversal matroids \cite{Farber1989}. Blasiak established
symmetric-exchange generation for graphic matroids
\cite{Blasiak}; his ordered single-exchange graph theorem also gives
the indexed conclusion. Kashiwabara proved $I_M=J_M$ for rank at most
three \cite{ds:Kashiwabara2010}. The full indexed assertion was known
for sparse paving matroids by Bonin \cite{Bonin}, for strongly base
orderable matroids by Laso\'n--Micha\l ek \cite{LasonMichalek2014}, and
for paving matroids by Yu--Yuen \cite{prYuYuen}. McGuinness proved
symmetric-exchange generation for frame matroids satisfying his
linearity hypothesis \cite{McGuinness}. Schweig obtained quadratic
Gr\"obner bases for lattice path matroids and polymatroids
\cite{Schweig}.

For split matroids, B\'erczi--Schwarcz proved $S_2$ and gave a
polynomial independence-oracle algorithm for a shortest exchange path
\cite{ds:BercziSchwarcz}. For compatible ordered pairs
$(A_1,A_2),(B_1,B_2)$ in rank $r$, their distance is at most
$\min\{r,r-|A_1\cap B_1|+1\}$. The regular-pair question was also
posed separately by Andres--Hochst\"attler--Merkel
\cite[Conjecture~4]{AHM}. B\'erczi--M\'atrav\"olgyi--Schwarcz
proved it with at most $2r^2$ exchanges and a polynomial oracle
algorithm \cite[Theorem~1.1]{BMS}; their weighted-pair theorem also
covers spikes \cite{BMSWeighted}. Theorem~\ref{main:white} extends
the split, regular and spike conclusions to every length. Its
rank-and-corank-five conclusion extends the rank-three
symmetric-exchange theorem. The common-retention proof gives the
stronger split statement in Lemma~\ref{st:split-repair}.

For arbitrary matroids, Laso\'n--Micha\l ek proved
$J_M:\mathfrak m^\infty=I_M$ \cite[Theorem~3]{LasonMichalek2014}.
Han--Micha\l ek--Weigert proved that the equality $I_M=J_M$ is
preserved by changing one basis \cite[Theorem~1.2]{HMWInner}.
Theorem~\ref{at:single-basis} refines this to a correspondence of
individual indexed components and an isomorphism of the entire
multigraded defect module. Boege--Petrovi\'c--Sturmfels posed the
quadratic-generation conjecture for homogeneous independent-set
ideals and related it to White's problem \cite[Section~4]{prBPS}.
Theorem~\ref{fg:independent} proves the equivalence in each fixed
rank, for every generating-degree bound, and also for the full
indexed assertions.

Sturmfels's normal-semigroup bound gives
$\operatorname{gendeg}I_M\le |E|$
\cite[Theorem~13.14]{SturmfelsGBCP}.
Laso\'n proved the reverse lexicographic bound $(r+3)!$ for an
\emph{arbitrary ordering of the basis variables}; he also proved
eventual symmetric-exchange generation with a threshold depending
only on rank and finite decidability of the three White assertions
in each fixed rank \cite[Theorem~3.2, Corollary~3.3 and
Theorem~5.1]{ds:Lason2021}. Theorem~\ref{main:grevlex} improves the
degree bound to the sharp value $\binom{d+1}{2}$ and its
componentwise refinements. The generating-degree bound is
$\mu(d)$ in Theorem~\ref{thm:rank-degree}.
For disjoint basis sequences in a union of matroids,
Hanaka--Iwamasa--Kobayashi--Okada--Saito gave a polynomial oracle
algorithm when a move exchanges one row element with an unused
element \cite[Theorems~1 and~3]{ds:Hanaka2024}.
Theorem~\ref{fr:linear-diameter} concerns paths in a fixed
multiplicity fibre and gives the optimal $O_r(k)$ growth under
$Q$ or $S$.

Larson's rank-nine binary matroid disproves universal $S$ and
universal symmetric-exchange generation \cite[Theorem~1.5]{Larson}.
He checked the unordered-pair statement of his Conjecture~1.2 through
rank four and reported SAT outcomes for ranks five and six whose
correctness he had not verified \cite[pp.~2, 4 and footnote~1]{Larson}.
Section~\ref{fr:rank-section} proves the sharp ordered-pair threshold
eight. Theorem~\ref{at:larson} proves quadratic generation for Larson's
matroid and all its circuit-hyperplane relaxations, determines their
complete exchange defect, and establishes indexed connectivity in
every length at least three. Thus this family satisfies his
Conjecture~1.1(3) and violates Conjecture~1.1(2), explicitly separating
the two conditions discussed in \cite[Remark~1.3]{Larson}.
The Fano obstruction to quadratic Gr\"obner bases was proved
independently in \cite{BackmanEtAl2026,DeLoeraEtAl2026}.
Theorem~\ref{at:fano-order} identifies its exact minimum
Gr\"obner degree as three.

\subsection{A route through the proofs}
The exchange arguments use a common projection criterion
(Lemma~\ref{lem:projection}). A projection identifies components once
its fibres lie in ambient components and each projected edge lifts
to a path. Section~\ref{at:sec:transfers} develops the one-basis
invariant for bases and independent sets together. Triangle profiles
then give regular matroids, while a union-dual matroid gives the
common basis for split matroids. Exact repair and common sections
reduce the small-rank problem; the paired-independent-set argument
assembles the construction class from these seeds.

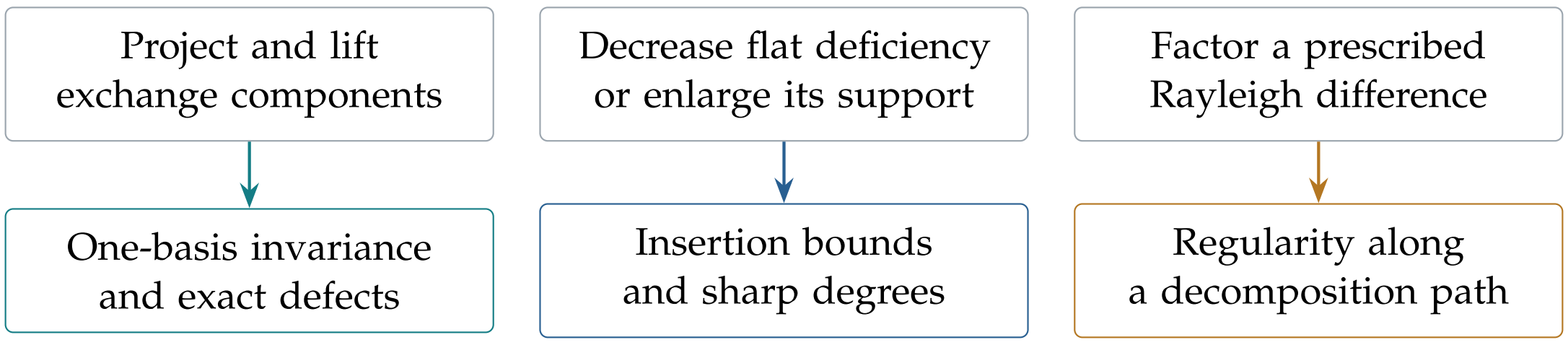
\begin{figure}[ht]
\centering
\begin{tikzpicture}[>=Stealth,font=\small,
 box/.style={draw=Ink!45,rounded corners=2pt,align=center,text width=4.05cm,inner sep=6pt},
 arr/.style={->,thick}]
\node[box] (c) at (0,0) {Project and lift\\exchange components};
\node[box] (d) at (4.9,0) {Decrease flat deficiency\\or enlarge its support};
\node[box] (r) at (9.8,0) {Factor a prescribed\\Rayleigh difference};
\node[box,draw=Teal] (C) at (0,-1.8) {One-basis invariance\\and exact defects};
\node[box,draw=Blue] (D) at (4.9,-1.8) {Insertion bounds\\and sharp degrees};
\node[box,draw=Amber] (R) at (9.8,-1.8) {Regularity along\\a decomposition path};
\draw[arr,Teal] (c)--(C);\draw[arr,Blue] (d)--(D);\draw[arr,Amber] (r)--(R);
\end{tikzpicture}
\caption{The proof mechanisms. Component lifting connects the exchange
results; flat deficiency controls the quantitative algebra; prescribed
Rayleigh differences follow the $2$-sum decomposition.}
\label{fig:proof-route}
\end{figure}

For the degree bounds, Theorem~\ref{in:profile} keeps the target and
row types fixed while the flat-deficiency quantity changes strictly.
The resulting small insertion support gives a small initial divisor,
and completion and product decompositions transfer the same bound.
The Rayleigh section has its own determinant and minor proof.
The certificate inputs, refutations, verification code and recorded replay
results are available in the companion data release. Its README identifies
the data for each finite result and gives the reproduction commands.\footnote{\url{https://github.com/grk-1/white-certificates/releases/tag/v1}.}

\par\medskip
\Needspace{28\baselineskip}
\noindent\begin{minipage}{\textwidth}
\small
\setlength{\parskip}{0pt}
\tableofcontents
\end{minipage}
\par\medskip

\Needspace{10\baselineskip}
\section{Exchange fibres and lifting paths}\label{sec:calculus}

Let $M$ be a finite matroid on $E$, with rank $r$ and set of bases
$\mathcal B(M)$. Write $P(M)=\conv\{\one_B:B\in\mathcal B(M)\}$
for its basis polytope and $C(x,B)$ for the fundamental circuit of
$x$ relative to a basis $B$. For $u\in\Z_{\ge0}^E$, its
\emph{indexed fibre} is
\[
 \mathcal F_k(M,u)=
 \left\{(B_1,\ldots,B_k)\in\mathcal B(M)^k:
                  \sum_{i=1}^k\one_{B_i}=u\right\}.
\]
Use the symmetric and quadratic moves, and the properties
$S_k,Q_k,S,Q$, defined in Section~\ref{sec:principal}.
Write $Q_{\le m}$ for all $Q_k$ with $2\le k\le m$.
Row indices remain part of the state. A flat $F$ is \emph{tight}
in the fibre when $u(F)=kr_M(F)$.

\subsection{The projection argument}
The proofs will use smaller graphs whose vertices record a boundary
profile, a distinguished basis, or a compressed partition. The
following elementary criterion explains exactly what must be checked.

\Needspace{9\baselineskip}
\begin{lemma}[Connectivity under projection]\label{lem:projection}
Let $\pi:V(G)\to V(H)$ be a surjection that sends each edge of $G$
to an edge or a vertex of $H$. Suppose that each fibre $\pi^{-1}(h)$ lies in one connected
component of $G$. Suppose also that every edge $hh'$ of $H$ has
representatives in $\pi^{-1}(h)$ and $\pi^{-1}(h')$ joined by a
path in $G$. Then $\pi$ induces a bijection
\[
                         \pi_0(G)\simeq\pi_0(H).
\]
In particular, $G$ is connected if and only if $H$ is connected.
\end{lemma}
\begin{proof}
For an edge $h h'$ of $H$, choose a path from $a$ to $a'$ with
$\pi(a)=h$, $\pi(a')=h'$. Any $x\in\pi^{-1}(h)$ and
$x'\in\pi^{-1}(h')$ are connected by
\[
 x\ \longleftrightarrow_G\ a
 \ \longleftrightarrow_G\ a'
 \ \longleftrightarrow_G\ x'.
\]
Concatenating these paths lifts connectivity in $H$. The graph-map
condition gives the converse.
\end{proof}

Each application requires two lifting arguments:
triangle sums require boundary changes preserving every multiplicity,
while compression requires a common inside section at the two ends
of a quotient edge.

\subsection{Relations and components}
Retain the ideals $I_M,J_M,K_M$ from the introduction and write
$P_M=A[z_B:B\in\mathcal B(M)]$. The multidegree of $z_B$ is $(1,\one_B)$. Commutative monomials
give fibres modulo row permutations, whereas words in the free
associative algebra retain the row indices.

\begin{lemma}[Components and relations]\label{lem:component-formula}
If a nonempty finite graph $G$ has $c$ components and $L$ is generated by
its edge differences in $A^{V(G)}$, then
\begin{equation}\label{eq:component-module}
 A^{V(G)}/L\simeq A^c,
 \qquad
 \ker\bigl(A^{V(G)}\xrightarrow{\sum}A\bigr)/L\simeq A^{c-1}.
\end{equation}
These identifications commute with change of coefficients.
\end{lemma}
\begin{proof}
Choose a root $v_C$ in each component. Telescoping along a path gives
$v-v_C\in L$. The component-sum maps show that the root classes are
independent. Taking the augmentation kernel proves the second formula.
\end{proof}

The quadratic-generation closure under $2$-sums and series and parallel
extensions is due to Shibata~\cite{Shibata}. We use the following
lengthwise indexed form and record the path lifting explicitly.

\begin{lemma}[Refinement and elementary operations]
\label{lem:lengthwise-elementary-closure}
\label{lem:pair-refinement-and-closure}
Each $Q_k$, and also $S_2$, is preserved by minors, duality,
direct sums, $2$-sums, and series and parallel extensions. Moreover,
\begin{equation}\label{eq:pair-refinement}
                         S(M)\iff Q(M)\text{ and }S_2(M).
\end{equation}
\end{lemma}
\begin{proof}
For an element that is neither a loop nor a coloop, deletion and
contraction are the faces $u_e=0$ and $u_e=k$. Loops never occur in
a row, and coloops occur in every row, so removing either leaves the
exchange graph unchanged.
Complementing each row sends $u$ to $k\one-u$ and proves duality.
Direct-sum factors can be moved independently. For parallel copies,
lift each projected move using the copies present in its two rows;
exchanges between copies then give the prescribed endpoint. Duality
gives series extensions.

For a $2$-sum, write a basis as
\begin{equation}\label{eq:two-sum-roles}
 B=(A\cup C)-p,\qquad
 A\in\mathcal B(M_1),\quad C\in\mathcal B(M_2),\quad
 \one_{p\in A}+\one_{p\in C}=1.
\end{equation}
In a length-$k$ fibre, the number of markers in factor $i$ is fixed:
\[
                 d_i=kr(M_i)-u(E(M_i)-p),\qquad d_1+d_2=k.
\]
Lift a quadratic path in the first factor. Whenever its two marker
owners switch, transpose the corresponding rows in the second factor.
Then lift the second-factor path in the same way. The remaining
permutation in the first factor preserves marker roles, so transpositions
within each role class finish the path.

For $S_2$, only $d_1=d_2=1$ needs synchronization. A marker exchange
exists in either factor by symmetric basis exchange, and
\[
 (p\leftrightarrow a)\text{ in }M_1,\qquad
 (p\leftrightarrow b)\text{ in }M_2
 \quad\Longrightarrow\quad(a\leftrightarrow b)\text{ in }M.
\]
Run a path in the first factor, with a marker exchange in the
second whenever needed. Then run a path in the second, toggling one
fixed marker edge in the first. The last number of toggles is even,
because its endpoint marker owners agree; hence both factors finish
at their targets. This is the scheduling argument of
\cite[Lemma~3.4]{BMS}.

Finally, $S$ implies both $Q$ and $S_2$. Conversely, $S_2$ replaces
each quadratic move, including a transposition of whole rows, by
symmetric exchanges on those same two positions.
\end{proof}

\begin{lemma}[Fixed roles and tight sets]\label{lem:single-marker}
\label{lem:tight-factorization}
\leavevmode
\begin{enumerate}[label=\textup{(\roman*)}]
\item If $P$ has $Q_k$, every fibre with prescribed indexed roles of
$k-d$ bases of $P\setminus p$ and $d$ bases of $P/p$ is quadratically
connected.
\item If $u(X)=kr_M(X)$, the indexed fibre is the Cartesian product
of its restriction and contraction fibres. Thus $Q_k$ or $S_k$ for
both minors gives the same property for this fibre.
\end{enumerate}
\end{lemma}
\begin{proof}
For (i), if $p$ is a loop or a coloop, deletion and contraction
coincide, so minor closure applies. Otherwise append $p$ to the
contraction rows and take a $Q_k(P)$ path. Track a permutation of its
row indices. At each move, order the two outputs so that the prescribed
marker roles stay fixed, and update the permutation used for all
subsequent moves. The endpoint is the target up to a permutation within
each role class. Transposing two rows in the same class is itself a
quadratic move and preserves the roles; these transpositions reach the
indexed target. Finally erase $p$.
For (ii),
\[
 |B_i\cap X|\le r_M(X),\qquad
 \sum_i|B_i\cap X|=kr_M(X)
 \quad\Longrightarrow\quad |B_i\cap X|=r_M(X)\quad(\forall i).
\]
Restriction and contraction bases combine freely, so either factor
path lifts while the other factor stays fixed.
\end{proof}

We may replace repeated occurrences by distinct parallel labels:
projected paths lift, and exchanges of equal-type labels connect each
fibre of the projection. We will also use the matroid union theorem
\cite{Edmonds} in the following form:
\begin{equation}\label{eq:matroid-union}
 U=\bigsqcup_i I_i,\quad I_i\in\mathcal I(M_i)
 \quad\Longleftrightarrow\quad
 |X|\le\sum_i r_{M_i}(X)\quad(X\subseteq U).
\end{equation}
If $|U|=\sum_i r(M_i)$, every part is a basis.

\section{Changing one basis preserves exchange components}
\label{at:sec:transfers}

Adding a basis preserves every old indexed component and the complete
exchange-defect module. The proof removes excursions through the new
basis while fixing the endpoints and row indices.
Han--Micha{\l}ek--Weigert \cite[Theorem~2.13]{HMWInner} prove
preservation of symmetric-exchange generation under a single-basis
modification. Yu--Yuen \cite[Theorem~1.7]{prYuYuen} extend their
reduction to stressed-hyperplane relaxation. We keep positions fixed
in the local detours and track every height sublevel.

\begin{theorem}[Components and defect under a one-basis change]
\label{at:single-basis}\label{st:ordered-tightening}
Suppose that $M^-$ and $M$ are matroids on $E$ with
$\B(M^-)=\B(M)\setminus\{b\}$.

\emph{Components.} Inclusion induces a bijection on the
components of every nonempty old indexed fibre. Every fibre containing
only new tuples is connected. Consequently
\[
 S_k(M^-)\Longleftrightarrow S_k(M)\qquad(k\ge1).
\]
Hence every admissible sequence of these modifications preserves the
first failing indexed length. The same component statement holds for
unordered tuples.

\emph{Complete defect.} For every commutative coefficient ring $A$, put
$R^-=A[z_C:C\in\B(M^-)]$. Then
\begin{equation}\label{at:eq:single-defect}
 J_M\cap R^-=J_{M^-},\qquad
 I_{M^-}/J_{M^-}\cong I_M/J_M
 \quad\text{as multigraded }R^-\text{-modules}.
\end{equation}
In particular, any specified old binomials that generate
$I_{M^-}$ modulo $J_{M^-}$ also generate $I_M$ modulo $J_M$.

\emph{Height and distance.} In a nonempty length-$k$ fibre of total $u$, put
\[
 \delta=u(E\setminus b),\qquad h=\#\{i:B_i=b\},\qquad
 h_0=\max\{0,k-\delta\}.
\]
The old fibre is nonempty exactly when $\delta\ge k$. Every height
sublevel $h\le j$, $j\ge h_0$, has the same components as the full
fibre. Descent to $h_0$ takes $h-h_0$ exchanges. A path of length $L$
and maximum height $m$ can be replaced inside $h\le j$ by a path
of length at most $8^{\max(0,m-j)}L$. A wholly new fibre has diameter
at most $5\delta-3$ for $\delta\ge1$, and is a singleton for $\delta=0$.
\end{theorem}

\begin{figure}[ht]
\centering
\begin{tikzpicture}[>=Stealth,font=\small,x=.82cm,y=.7cm]
\node[text=Ink] (u) at (0,-.55) {$U$};
\node[text=Ink] (v) at (3,1.65) {$(b,H,K)$};
\node[text=Ink] (w) at (6,-.55) {$W$};
\node[text=Ink] (p) at (1.8,-.55) {$U_1$};
\node[text=Ink] (q) at (4.2,-.55) {$U_2$};
\draw[->,dashed,Amber,thick] (u)--(v);
\draw[->,dashed,Amber,thick] (v)--(w);
\draw[->,Teal,thick] (u)--(p);
\draw[->,Teal,thick] (p)--(q);
\draw[->,Teal,thick] (q)--(w);
\node[right] at (7,1.65) {$h=m$};
\node[right] at (7,-.55) {$h=m-1$};
\end{tikzpicture}
\caption{A visit to the new basis can be bypassed on the same indexed
positions. Removing highest visits first proves the statement for
every height sublevel, and hence for the old fibre.}
\label{at:fig:height}
\end{figure}
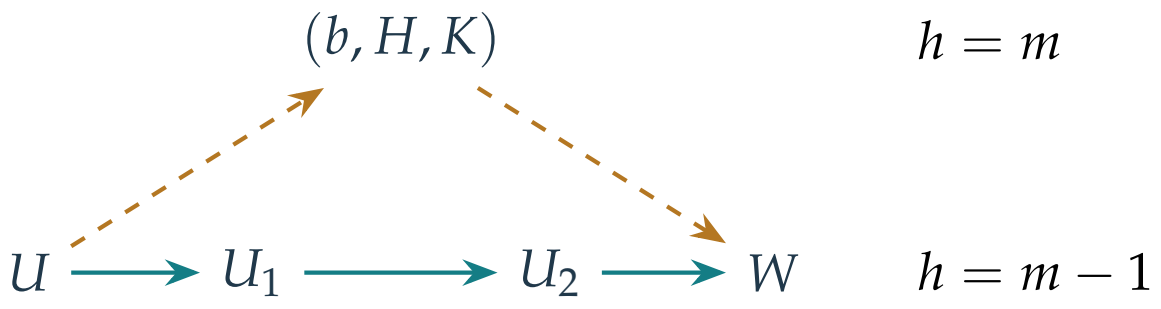

Each excursion is replaced below its successive height maxima, as
shown in Figure~\ref{at:fig:height}. Its local detours involve at most
three positions.

\begin{proof}
Remove common loops and contract common coloops. The one-basis
criterion \cite[Lemma 2.7]{HMWInner} says that $b$ is a
circuit-hyperplane of $M^-$. Indeed, if $C\subsetneq b$ were a circuit
of $M^-$, choose $y\in b-C$. Since $y$ is not a coloop of $M$, some
$x\notin b$ gives $b-y+x\in\B(M)\setminus\{b\}=\B(M^-)$,
contradicting $C\subseteq b-y+x$. An element of
$\cl_{M^-}(b)\setminus b$ would likewise contradict its fundamental
circuit in $M$. Thus
\begin{equation}\label{at:eq:neighbours}
 \mathcal N=\{b-y+x:y\in b,\ x\notin b\}\subseteq\B(M^-).
\end{equation}
Call bases of $M^-$ old and put $d(C)=|C\setminus b|$.
Retain $k,u,\delta,h,h_0$ from the statement. Every detour below
preserves the labelled total $u$ and all rows outside the displayed
positions. We first construct the local detours, then use them to
remove every excursion above a prescribed height $j\ge h_0$.

\smallskip
\noindent\emph{Two-position detours.}
Two old neighbours of $(b,c)$ can be joined using old bases only.
Contract $b\cap c$, discard unused elements, and let $s$ be the
remaining rank. An old neighbour forces $s\ge2$. Write the two neighbours as
\[
 (A,B)=(b-y+x,c-x+y),\qquad
 (D,F)=(b-w+z,c-z+w).
\]
A repeated $x=z$ or $y=w$ gives one exchange. For four distinct
labels and $s=2$, use
\[
 (A,B)\longrightarrow(b-y+z,c-z+y)\longrightarrow(D,F).
\]
For $s\ge3$, let $C_1,C_2$ be the fundamental circuits of $y$ in
$c+y,F+y$. They are old circuits, since each meets $b$ in at most
two elements. If $C_1\ne C_2$, elimination at $y$ gives a circuit
in $F+z$, so $z\in C_1$ and the displayed path again works.
If $C_1=C_2$, exchange $y\in D$ against $p\in F$ in $M^-$.
Then $p\in C_1-y\subseteq c$, $p\ne z$, and
\[
 (D,F)\longrightarrow(D-y+p,F+y-p)
 \longrightarrow(b-y+p,c+y-p)\longrightarrow(A,B).
\]
The last two exchanges are $z\leftrightarrow w$ and
$p\leftrightarrow x$. Omit any step with equal endpoints.

\smallskip
\noindent\emph{An old edge beside $b$.}
Suppose $(C,D)\to(C',D')=(C-x+y,D-y+x)$ is old and one of
$C,D$ has distance at least two from $b$. There is a path
\[
                    (b,C,D)\leadsto(b,C',D')
\]
whose interior contains only old bases. If $x\in b$, $y\notin b$, use
\[
 (b,C,D)\to(b-x+y,C,D')\to(b,C',D').
\]
If $x,y\notin b$, interchange the old rows so that $d(C)\ge2$,
choose $p\in b\setminus C$, and let $K,K'$ be its fundamental
circuits in $C+p,C'+p$. When $K\ne K'$, circuit elimination gives
$y\in K'$, and hence
\[
 (b,C,D)\to(b-p+x,C-x+p,D)
 \to(b-p+y,C-x+p,D')\to(b,C',D').
\]
When $K=K'$, exchange $p$ from $b$ against $q\in C\setminus b$.
Here $q\in K\cap K'$ and $q\ne x,y$, so use
\[
 (b,C,D)\to(b-p+q,C-q+p,D)
 \to(b-p+q,C'-q+p,D')\to(b,C',D').
\]
Interchanging the old rows covers $y\in b$, $x\notin b$;
complementation in the dual covers $x,y\in b$.

\smallskip
\noindent\emph{Three-position detours.}
Consider two lower neighbours of $(b,H,K)$ that use different
partners:
\[
 U=(A,H_1,K),\qquad W=(F,H,K_1),
 \quad
 \begin{array}{ll}
 A=b-y+x,&H_1=H-x+y,\\
 F=b-w+z,&K_1=K-z+w.
 \end{array}
\]
All displayed bases except $b$ are old. If $(y,x)=(w,z)$, exchange
$y,x$ between the last two rows. Otherwise complementation, which
interchanges $(y,w)$ and $(x,z)$, lets us assume $y\ne w$. Exchange
$w\in A\setminus K$ against $p\in K\setminus A$ in $M^-$.
Then $p\notin b$ or $p=y$. In the latter case, if $x\ne z$,
also exchange $x\in H\setminus F$ against $q\in F\setminus H$.
The required paths are
\begin{align*}
 p\notin b:\quad
 &U\to(A-w+p,H_1,K-p+w)\\[-2pt]
 &\hspace{9mm}\to(b-w+p,H,K-p+w)\to W;\\
 p=y, x=z:\quad
 &U\to(b-w+x,H_1,K-y+w)\to W;\\
 p=y, q=z:\quad
 &U\to(b-w+x,H_1,K-y+w)\\[-2pt]
 &\hspace{9mm}\to(b-w+x,H-x+z,K_1)\to W;\\
 p=y, q\in b:\quad
 &W\to(F-q+x,H-x+q,K_1)\\[-2pt]
 &\hspace{9mm}\to(b-q+x,H-x+q,K)\to U.
\end{align*}
Every intermediate basis follows either from the indicated old
exchange or from \eqref{at:eq:neighbours}. All positions remain indexed.

\smallskip
\noindent\emph{Removing height maxima.}
The numerical reason that descent is possible is
\[
 h>h_0\quad\Longrightarrow\quad
 \delta>k-h\quad\Longrightarrow\quad
 \exists H:\ d(H)\ge2.
\]
An exchange between $b$ and this $H$ lowers $h$ by one.
Now take a path whose endpoints have height at most $j\ge h_0$,
and let its maximum height be $m>j$. For an edge at height $m$,
the preceding old-edge detour applies if one changed old row has
distance at least two. Otherwise lower $b$ against a separate
distance-two row, perform the edge, and restore it. An edge that
transports $b$ past $C\in\mathcal N$ is replaced by
\[
 (b,C,H)\to(A,C,H')\leadsto(C,A,H')\to(C,b,H).
\]
The middle reversal uses at most two exchanges among members of
$\mathcal N$. Thus replacing height-$m$ edges increases length by
at most a factor four.

Every remaining height-$m$ vertex is isolated. The two incident
lowering moves can now be replaced below height $m$:
\[
\begin{array}{c|c|l}
 b\text{-position}&\text{partner}&\text{replacement}\\ \hline
 \text{same}&\text{same}&\text{two-position detour}\\
 \text{same}&\text{different}&\text{three-position detour}\\
 \text{different}&\text{different}&\text{commute the moves}\\
 \text{different}&\text{same}&\text{transport }b,
                  \text{ then a two-position detour}.
\end{array}
\]
Each isolated maximum is replaced by at most four exchanges in
place of two. Induction on $m$ removes the excursion, multiplies
length by at most $8^{m-j}$, and proves the sublevel assertion.

\smallskip
\noindent\emph{Minimum-height fibres and the defect.}
If $\delta\ge k$, the sublevel $h=0$ is exactly the old fibre.
If $\delta<k$, a minimum-height tuple consists of $k-\delta$ copies
of $b$ and $\delta$ members of $\mathcal N$. Its missing-label and
exterior-label multisets are fixed by $u$. Transpose positions and
then the exterior assignments using
\[
 (b-p+x,b-q+y)\to(b-p+y,b-q+x)\to(b-q+y,b-p+x).
\]
Hence these minima form one component. Descent takes at most
$\delta-1$ steps at either end; aligning missing labels takes at
most $2\delta$ steps, and aligning exterior labels takes at most
$\delta-1$. This gives $5\delta-3$ and the exact existence criterion
$\delta\ge k$. Quotienting by row permutations gives the unordered
statement. Finally, Lemma~\ref{lem:component-formula} identifies the
defect in each degree with the reduced free module on its components.
Inclusion commutes with multiplication by old variables, proving
\eqref{at:eq:single-defect} and the generator assertion.
\end{proof}

\begin{corollary}\label{at:single-adjacent}
Suppose every ordered pair of bases of one of $M^-,M$ connects to
its reversal. Then the same holds for the other matroid, and
Theorem~\ref{at:single-basis} also preserves components when exchanges
are restricted to adjacent positions. For the corresponding free
associative ideals,
\[
 J_M^{\rm nc}\cap R^-_{\rm nc}=J_{M^-}^{\rm nc},\qquad
 I_{M^-}^{\rm nc}/J_{M^-}^{\rm nc}
 \cong I_M^{\rm nc}/J_M^{\rm nc}
\]
as multigraded $R^-_{\rm nc}$-bimodules, where
$R^-_{\rm nc}=A\langle z_C:C\in\B(M^-)\rangle$.
\end{corollary}
\begin{proof}
The component bijection commutes with reversal; new pair fibres
are connected. Thus reversal fixes every pair component for one
matroid exactly when it does for the other. Adjacent reversals then
simulate an exchange at arbitrary positions:
\[
 (\ldots,B_i,\ldots,B_j,\ldots)
 \leadsto(\ldots,B_i,B_j,\ldots)
 \longrightarrow(\ldots,B'_i,B'_j,\ldots)
 \leadsto(\ldots,B'_i,\ldots,B'_j,\ldots).
\]
All other positions return to their initial values. Apply the
component presentation to words; inclusion commutes with old-word
multiplication on both sides.
\end{proof}


\subsection{Independent-set components and the complete defect}
Write $\mathcal F_k^{\mathrm{ind}}(M,u)$ for the indexed independent-set
fibre of total $u$, with feasible symmetric exchanges and one-element
transfers as edges. Let $S_k^{\mathrm{ind}}(M)$ mean that all these fibres
are connected, and let $S^{\mathrm{ind}}(M)$ mean this for every $k$.
Over a commutative coefficient ring $A$, put
\[
 I_M^{\mathrm{ind}}
 =\ker\!\left(A[y_I:I\in\mathcal I(M)]
       \longrightarrow A[t,x_e:e\in E(M)],\quad y_I\longmapsto tx^I\right),
\]
and let $J_M^{\mathrm{ind}}$ be generated by exchange and transfer
binomials. The homogeneous map includes the empty-set variable
$y_\varnothing$.

A free completion turns a transfer into an exchange with a dummy.
Balanced dummy multiplicities also allow every such transfer to lift
from an arbitrary completion, so the projection identifies entire
component sets.

\begin{lemma}[Components of a balanced completion]
\label{new:independent-completion-components}
Let $M$ have rank $r\ge1$, let $D=\{d_1,\ldots,d_r\}$ be free,
and put $N=\Tr_r(M\oplus U_{r,r})$.
For a nonempty fibre $\mathcal F_k^{\mathrm{ind}}(M,u)$, write
\[
 q=kr-|u|=ar+b,\qquad 0\le b<r,\qquad
 v(d_j)=a+\one_{j\le b}.
\]
Projection $B_i\mapsto B_i\cap E(M)$ induces a bijection
\[
 \pi_0^S\mathcal F_k(N,(u,v))
       \simeq \pi_0\mathcal F_k^{\mathrm{ind}}(M,u),
\]
equivariant under row permutations. Every trace edge lifts, from
any chosen preimage, in at most two symmetric exchanges.
\end{lemma}
\begin{proof}
For a trace tuple $(I_i)$, cut the first $q$ letters of
$(d_1\cdots d_r)^\infty$ into blocks of lengths $r-|I_i|$.
The blocks have distinct letters and total $v$, proving surjectivity.
Above a fixed trace tuple, the dummy incidence matrices have
prescribed row and column sums. They connect by $2\times2$ switches:
the difference of two fillings decomposes into alternating cycles;
a chord splits a cycle into two shorter cycles, with the order
chosen according to whether the chord is occupied. Induction
shortens each cycle to switches. Each switch exchanges two dummies
and fixes every trace.

An exchange of original elements lifts with the dummy sets fixed.
For a transfer $e:I_i\to I_j$, let $D_i,D_j$ be the current dummy
sets. If $b\in D_j-D_i$, exchange $e$ with $b$. Otherwise choose
\[
             a\in D_j\subseteq D_i,\qquad b\in D-D_i.
\]
These choices exist: $I_j+e$ is independent, so $D_j\ne\varnothing$;
and $e\in I_i$, so $D_i\ne D$. Let $n_{ab}$ count rows containing
$a$ but not $b$, and define $n_{ba}$ oppositely. Balanced columns give
\[
 n_{ab}\ge2,\qquad n_{ab}-n_{ba}=v(a)-v(b)\le1
             \quad\Longrightarrow\quad n_{ba}\ge1.
\]
Choose such a row $\ell$. Exchange $a,b$ between $j,\ell$, then
exchange $e,b$ between $i,j$. The first move fixes the traces and
the second performs the prescribed transfer. Every source exchange
projects to a trace edge or an identity. Lemma~\ref{lem:projection}
now gives the component bijection. The projection commutes with
permuting the rows.
\end{proof}

\begin{figure}[ht]
\centering
\begin{tikzpicture}[>=Stealth,font=\small,x=1cm,y=1cm]
\node (a) at (0,0)
 {$\begin{array}{c|ccc}
       &e&\textcolor{Teal}{a}&\textcolor{Amber}{b}\\ \hline
   i&1&1&0\\ j&0&1&0\\ \ell&\varepsilon&0&1
   \end{array}$};
\node (b) at (4.4,0)
 {$\begin{array}{c|ccc}
       &e&\textcolor{Teal}{a}&\textcolor{Amber}{b}\\ \hline
   i&1&1&0\\ j&0&0&1\\ \ell&\varepsilon&1&0
   \end{array}$};
\node (c) at (8.8,0)
 {$\begin{array}{c|ccc}
       &e&\textcolor{Teal}{a}&\textcolor{Amber}{b}\\ \hline
   i&0&1&1\\ j&1&0&0\\ \ell&\varepsilon&1&0
   \end{array}$};
\draw[->,Blue,thick] (a)--node[above] {$a\leftrightarrow b$}
 node[below] {dummy switch} (b);
\draw[->,Blue,thick] (b)--node[above] {$e\leftrightarrow b$}
 node[below] {trace transfer} (c);
\end{tikzpicture}
\caption{Only the indicated columns are shown; $\varepsilon\in\{0,1\}$.
Balanced dummy totals force the third row. The first exchange prepares
a dummy without changing any independent set, and the second transfers
the original element $e$.}
\label{new:fig:balanced-dummies}
\end{figure}

\begin{theorem}[Independent sets under a one-basis change]
\label{new:independent-one-basis}
Suppose $\mathcal B(M^-)=\mathcal B(M)\setminus\{H\}$.
Inclusion induces a bijection on the components of every nonempty
old indexed independent-set fibre, and every wholly new fibre is
connected. Thus
\[
                  S_k^{\mathrm{ind}}(M^-)\iff S_k^{\mathrm{ind}}(M)
                  \qquad(k\ge1).
\]
The same component assertion holds for unordered tuples.
For every commutative coefficient ring $A$, put
$R^-=A[y_I:I\in\mathcal I(M^-)]$. Inclusion induces
\[
 J_M^{\mathrm{ind}}\cap R^-=J_{M^-}^{\mathrm{ind}},\qquad
 I_{M^-}^{\mathrm{ind}}/J_{M^-}^{\mathrm{ind}}
   \cong I_M^{\mathrm{ind}}/J_M^{\mathrm{ind}}
 \quad\text{as multigraded }R^-\text{-modules}.
\]
\end{theorem}
\begin{proof}
First suppose $H$ is a circuit-hyperplane of $M^-$. Their
independent-set families then differ only by $H$, so
\[
 N^-=\Tr_r(M^-\oplus U_{r,r}),\qquad
 N=\Tr_r(M\oplus U_{r,r})
 \quad\Longrightarrow\quad
 \mathcal B(N^-)=\mathcal B(N)\setminus\{H\}.
\]
In every degree $(k,u)$ use the same balanced dummy vector $v$.
The source inclusion and both trace projections commute. Combining
Theorem~\ref{at:single-basis} with
Lemma~\ref{new:independent-completion-components} proves the asserted
old-component bijection and the connectivity of wholly new fibres.

For a general one-basis change, remove common loops and contract
the common coloop set $C$. The reduced change is a circuit-hyperplane
relaxation, as in Theorem~\ref{at:single-basis}. On restoring $C$,
independent sets have the form
\[
                 I\sqcup T,\qquad I\in\mathcal I(\overline M),
                 \quad T\subseteq C.
\]
For fixed totals on $C$, projection to the reduced fibre is
surjective. Assignments of each $c\in C$ to its prescribed number
of rows connect by transfers of $c$, and every reduced move lifts
with all coloop assignments fixed. The component bijections are
therefore induced by the commuting inclusions and projections
\[
\begin{array}{ccc}
 \mathcal F_k^{\mathrm{ind}}(M^-,u)&\lhook\joinrel\longrightarrow&
                          \mathcal F_k^{\mathrm{ind}}(M,u)\\
 \downarrow&&\downarrow\\
 \mathcal F_k^{\mathrm{ind}}(\overline M^-,u|_{E-C})&
 \lhook\joinrel\longrightarrow&
 \mathcal F_k^{\mathrm{ind}}(\overline M,u|_{E-C}).
\end{array}
\]
Common loops do not occur in any row. This proves the indexed
assertion before reduction, even when several independent sets
are added on restoring the coloops.

All maps commute with row permutations, giving the unordered
assertion. In each multidegree, Lemma~\ref{lem:component-formula}
identifies the quotient by $J^{\mathrm{ind}}$ with the free module on
unordered components and the defect with its augmentation kernel.
On every old degree, inclusion gives the displayed component
isomorphism; on a wholly new degree, the augmentation kernel is zero.
The ideal intersection and module isomorphism follow. These are the
maps induced by polynomial inclusion itself, so they commute with
multiplication by every old variable $y_I$.
\end{proof}

In particular, old generators of the complete exchange-and-transfer
defect remain generators after the change.

\begin{corollary}[Height in an independent-set fibre]
\label{new:independent-relaxation-height}
Suppose $M$ relaxes a circuit-hyperplane $H$ of a rank-$r$ matroid
$M^-$. In a nonempty fibre $\mathcal F_k^{\mathrm{ind}}(M,u)$, put
\[
 h=\#\{i:I_i=H\},\qquad
 \delta=kr-u(H),\qquad
 h_0=\max\{0,u(H)-k(r-1)\}.
\]
The old fibre is nonempty exactly when $u(H)\le k(r-1)$.
Every height sublevel $h\le j$, $j\ge h_0$, has the same components
as the full fibre. Descent from height $h$ to $h_0$ takes exactly
$h-h_0$ moves. A wholly new fibre has diameter at most $5\delta-3$
for $\delta\ge1$, and is a singleton for $\delta=0$.
\end{corollary}
\begin{proof}
In the balanced completion the total outside $H$ is
\[
                    u(E-H)+(kr-|u|)=kr-u(H)=\delta.
\]
A completed row equals $H$ precisely when its trace equals $H$.
The dummy switches fix height, and the edge lifts in
Lemma~\ref{new:independent-completion-components} stay in the same
height sublevel as the trace edge. Apply the corresponding
sublevel, descent and diameter conclusions of
Theorem~\ref{at:single-basis}, then project.
One trace move lowers $h$ by at most one: a pair $(H,H)$ admits
no nontrivial exchange or transfer. The descent length is therefore
minimal.
\end{proof}

\section{Regular matroids: gluing along a triangle}\label{st:section-regular}

Theorem~\ref{st:regular} proves full indexed White for every regular
matroid. Its main step is the attachment theorem below: a triangle sum
couples two basis partitions through a two-dimensional boundary, and
degree-three connectivity controls the changes of boundary data in
every length. Theorem~\ref{st:regular-attachments} then extends the
attachment from graphic to arbitrary regular factors. One fixed
seven-element factor tests all of them, with an exact formula for the
first failed degree.

\begin{theorem}[Quadratic connectivity under graphic attachment]
\label{st:graphic-transfer}
Let $C$ be binary, and let a triangle $T$ be coindependent in $C$
and in a graphic matroid $N$. For every $k\ge3$,
\[
 Q_3(C),\quad Q_k(C),\quad Q_k(\Delta_TC)
 \quad\Longrightarrow\quad Q_k(C\oplus_TN).
\]
Here $\Delta_TC$ is the triangle--triad exchange at $T$.
\end{theorem}

The two length-$k$ hypotheses correspond to the two orientations under
duality. After proving the cubic case, the argument has two lifting
steps:
\begin{center}
\renewcommand{\arraystretch}{1.15}
\begin{tabularx}{\linewidth}{@{}>{\raggedright\arraybackslash}p{.26\linewidth}>{\raggedright\arraybackslash}p{.31\linewidth}>{\raggedright\arraybackslash}X@{}}
\toprule
\textbf{Step} & \textbf{Data held fixed} & \textbf{Purpose}\\
\midrule
Fixed core, Lemma~\ref{st:fixed-core}
 & Indexed core exterior allocation
 & Connect its compatible leaf allocations.\\
Profile changes, Lemma~\ref{st:profile-bridge}
 & Total labelled occurrence multiset
 & Join the components belonging to different boundary profiles.\\
\bottomrule
\end{tabularx}
\end{center}

Let $T=\{t_1,t_2,t_3\}$ be the common triangle of binary matroids
$C,N$, and put $W=\langle T\rangle$ and $L_i=\langle t_i\rangle$.
Assume that the exterior of each factor spans that factor.
For an independent exterior set $A$ spanning the quotient by $W$, put
\[
                         \sigma(A)=\langle A\rangle\cap W.
\]
The size of $A$ and the ways of completing it to a basis are determined
by this subspace:
\begin{equation}\label{st:states}
\begin{array}{c|c|c|c}
\sigma(A)&|A|&\text{allowed completion}&\text{opposite state}\\\hline
0&r-2&\{t_i,t_j\},\ i\ne j&W\\
L_i&r-1&t_j,\ j\ne i&L_j,\ j\ne i\\
W&r&\varnothing&0
\end{array}
\end{equation}
In particular,
\[
 A\cup B\in\mathcal B(C\oplus_TN)
 \quad\Longleftrightarrow\quad \sigma(A)\oplus\sigma(B)=W.
\]
Write $Z,A_i,F$ for exterior sets of states $0,L_i,W$, respectively,
and put $L=A_1\cup A_2\cup A_3$ and $Q_i=L\setminus A_i$.
Thus a $Q_i$ part is a line part which can be completed by $t_i$.
We always write the matroid argument in $Q_k(M)$, so that connectivity
is distinguished from these three boundary roles. Occurrences remain
labelled throughout the proof.

\begin{figure}[ht]
\centering
\begin{tikzpicture}[font=\small,point/.style={circle,fill,inner sep=1.3pt}]
\foreach \j/\x/\name/\state in {1/0/Z/0,2/3.4/A_1/L_1,3/6.8/F/W}{
  \begin{scope}[xshift=\x cm]
  \node[point,label=above:$a$] (a\j) at (0,1) {};
  \node[point,label=below left:$b$] (b\j) at (-.7,0) {};
  \node[point,label=below right:$c$] (c\j) at (.7,0) {};
  \node at (0,-.8) {$\name:\quad\sigma=\state$};
  \end{scope}
}
\draw[Teal,thick] (b2)--(c2);
\draw[Blue,thick] (a3)--(b3) (a3)--(c3);
\end{tikzpicture}
\caption{The boundary states in a graphic factor, shown by terminal
connectivity. A zero part separates all three terminals; $A_1$ joins
$b,c$; a full part joins all three. Permuting the terminals gives the
other two line states. The rest of each forest is suppressed.}
\end{figure}
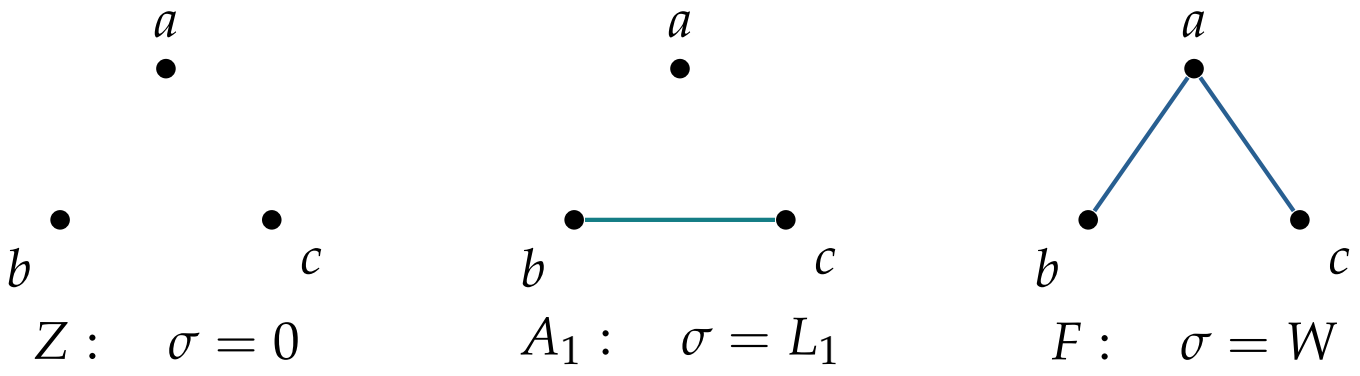

\subsection{Changing the boundary state}

The retention calculation below lets different marker profiles share
one exterior partition.

\begin{lemma}[Normalization, fusion and retention]\label{st:boundary-calculus}
\label{lem:canonical-trace}\label{lem:binary-projection-alternative}
\label{lem:distinct-line-fusion}\label{lem:q-fold-triangle-retention}
The following operations preserve the indicated labelled multiset.
\begin{enumerate}[label=\textup{(\roman*)}]
\item Two distinct line parts can be changed to $F,Z$ by moving one element. For a regular factor, every $F,Z$ pair can be changed to distinct line parts.
\item For a binary factor, an $F,Z$ pair either admits distinct lines, or admits two equal lines of each of the three possible states.
\item Let $T$ span a modular rank-two flat with precisely three parallel classes. Suppose an occurrence multiset of size $kr+q$ contains $q$ designated copies of each $t_i$, where $1\le q\le k$. If deleting the designated $t_1$ copies or the designated $t_2$ copies permits $k$ bases, deleting all $3q$ designated copies permits $k-q$ bases of $M$ and $q$ bases of $M/T$. In particular, two feasible triangle deletions retain $k-1$ whole bases, simultaneously for all three deletions. Every binary triangle satisfies the hypothesis.
\end{enumerate}
\end{lemma}
\begin{proof}
\emph{Fusion.} For $\sigma(A_i)=L_i\ne L_j=\sigma(A_j)$, express
$t_j$ in $A_j$. Since
$L_j\not\subseteq\langle A_i\rangle$, some used column $e$ lies
outside $\langle A_i\rangle$. Independence gives
\[
 A_i\sqcup A_j=(A_i+e)\sqcup(A_j-e),\qquad
 \sigma(A_i+e)=W,\quad\sigma(A_j-e)=0.
\]
Choose the least such $e$ in a fixed order, making fusion deterministic.

\emph{Normalization.} For a full part $F$ and a zero part $Z$, let
$p:V\to W$ project along $\langle Z\rangle$, and let $\lambda_e$
be the coordinate functions of $F$. Put $a_e=\lambda_e|_W$ and
$b_e=p(e)$. Restrict the coordinate identity to $W$:
\[
 I_W=\sum_{e\in F}b_ea_e,\qquad
 \sigma(F-e)=\ker a_e,\quad\sigma(Z+e)=\langle b_e\rangle.
\]
For a regular factor use a real representation. Then
\[
 \sum_{e\in F}a_e(b_e)=\operatorname{tr}I_W=2
 \quad\Longrightarrow\quad
 \ker a_e\ne\langle b_e\rangle\quad\text{for some }e.
\]
For a binary factor, either $a_e(b_e)=1$ for some $e$, giving the
same conclusion, or every nonzero summand is one of
\[
 N_1=\begin{pmatrix}0&1\\0&0\end{pmatrix},\quad
 N_2=\begin{pmatrix}0&0\\1&0\end{pmatrix},\quad
 N_3=\begin{pmatrix}1&1\\1&1\end{pmatrix}.
\]
Linear independence and $N_1+N_2+N_3=I_W$ force each matrix to occur.
Their three distinct kernels equal their respective images, giving
all three equal-line repartitions.

\emph{Retention.} Let $E_0$ remain after deleting the $3q$ marked copies. For $X\subseteq E_0$, modularity gives
\[
 s=r(X)+2-r(X\cup T)=r(\cl X\cap\cl T)\in\{0,1,2\}.
\]
At least one given packing retains respectively $0,q,2q$ designated elements spanned by $X$. Consequently
\[
 |X|\le kr(X)-qs=(k-q)r(X)+q\,r_{M/T}(X).
\]
Matroid union and $|E_0|=(k-q)r+q(r-2)$ give the bases. For $q=1$,
adjoin any two points of $T$ to the contraction basis. Finally every
subspace of a binary plane is spanned by its points of $T$, so
$\cl T$ is modular.

\end{proof}

\begin{lemma}[Feasible triangle-marker counts]\label{st:marker-counts}
Let $u$ be an exterior multiplicity on a binary core $C$ with a
coindependent triangle $T$, and put $d=kr(C)-|u|\le k$.
If a completion by $d$ triangle markers exists, its possible counts are
\begin{equation}\label{st:caps}
 \sum_i b_i=d,\qquad0\le b_i\le U_i,\qquad
 U_i=\min\left\{d,\min_{X\subseteq E(C)-T}
                         \bigl(kr_C(X+t_i)-u(X)\bigr)\right\}.
\end{equation}
Every completed tuple normalizes, preserving its marker counts, to
a tuple with $d$ line exteriors and $k-d$ full exteriors.
If $l_i$ counts its actual line state $i$, then
\begin{equation}\label{st:cap-deficits}
                 n_i:=d-U_i\le l_i,\qquad \sum_i n_i\le d.
\end{equation}
\end{lemma}
\begin{proof}
In matroid union, zero-marker inequalities follow from feasibility,
one-label inequalities give the caps, and any two distinct marker
labels span $T$ and have total multiplicity at most $d$.

If $N_j$ counts rows with $j$ markers, then $N_0-N_2=k-d\ge0$.
Pair every two-marker row with an unmarked row. The binary
normalization in Lemma~\ref{st:boundary-calculus} gives two line rows:
distinct states match the two markers, or equal states use the third
label. Thus marker counts are preserved. Completing every line of
state different from $i$ by $t_i$ gives
$d-l_i\le U_i$, hence \eqref{st:cap-deficits}.
\end{proof}

\begin{lemma}[A fixed boundary profile]\label{st:fixed-profile}
\label{thm:quadratic-interface-lift}\label{prop:fixed-balanced-template}\label{cor:longer-line-lift}
Fix a binary triangle gluing, exterior multiplicities $u,v$, and
$d=kr(C)-|u|\le k$. Choose a leaf allocation with $d$ line parts of state counts $b=(b_1,b_2,b_3)$ and $k-d$ zero parts. Suppose the completed core fibre $u+b$ has $Q_k$, and all global lifts of each fixed indexed core exterior allocation lie in one quadratic component. Then all $b$-completable core allocations lift into one global component. Each completed-core quadratic joins representatives by one global quadratic.
The same statement holds for any rank-two marker segment whenever the assembly rules \eqref{st:states} hold.
\end{lemma}
\begin{proof}
Treat the chosen leaf lines as labelled resources. A one-marker core row receives its corresponding line; a two-marker row receives the full output of the fusion of its two resources. If $n_a$ counts rows with $a$ markers, then
\begin{equation}\label{st:resource-count}
 n_0+n_1+n_2=k,\quad n_1+2n_2=d,
 \quad n_0=n_2+k-d.
\end{equation}
Thus the original zero resources and fusion outputs fill all unmarked rows.
For a source quadratic, reserve the same active resources at both ends:
\[
\begin{array}{c|c|l}
\text{markers}&\text{row counts}&\text{common choice at both endpoints}\\\hline
0&(0,0)&\text{two zero resources}\\
1&(0,1)&\text{one line and one zero}\\
2&(1,1),(0,2)&\text{two lines, or their full/zero fusion}\\
3&(1,2)&\text{one common singleton; fuse the other two}\\
4&(2,2)&\text{one common pairing into distinct labels}.
\end{array}
\]
For three distinct markers, each endpoint's one-marker hyperplane
forbids at most one label. Choose a common allowed $g$, use the same
$g$-resource, and fuse the other two. Its zero output goes into an
unchanged unmarked row given by \eqref{st:resource-count}. For
multiplicities $(2,1)$ the repeated label is the singleton. With four
markers both exteriors have state zero: retain the old pairing and
place its zero outputs in two unchanged unmarked rows. Therefore
\[
 \begin{aligned}
 \text{source edge}
 &\Longrightarrow\text{global endpoints sharing }k-2\text{ rows}\\
 &\Longrightarrow\text{one global quadratic}.
 \end{aligned}
\]
Fixed-core paths join consecutive selections. The segment extension
uses the same facts: a hyperplane forbids at most one point, and a zero
exterior accepts every distinct marker pair.
\end{proof}

\begin{figure}[ht]
\centering
\begin{tikzpicture}[font=\small,box/.style={draw,rounded corners,inner sep=4pt}]
\node[box] (a) at (0,1) {$A\cup A_g$};
\node[box] (b) at (0,0) {$D\cup F(A_i,A_j)$};
\node[box] (c) at (0,-1) {$H\cup Z(A_i,A_j)$};
\node[box] (aa) at (6,1) {$A'\cup A_g$};
\node[box] (bb) at (6,0) {$D'\cup F(A_i,A_j)$};
\node[box] (cc) at (6,-1) {$H\cup Z(A_i,A_j)$};
\draw[->,Blue,thick] (a)--(aa);\draw[->,Blue,thick] (b)--node[above]{two active rows}(bb);
\draw[Teal,thick] (c)--node[fill=white,text=Teal]{fixed}(cc);
\end{tikzpicture}
\caption{The three-marker case. The same singleton and the same fusion leave the auxiliary row fixed. Equation \eqref{st:resource-count} gives that row.}
\end{figure}
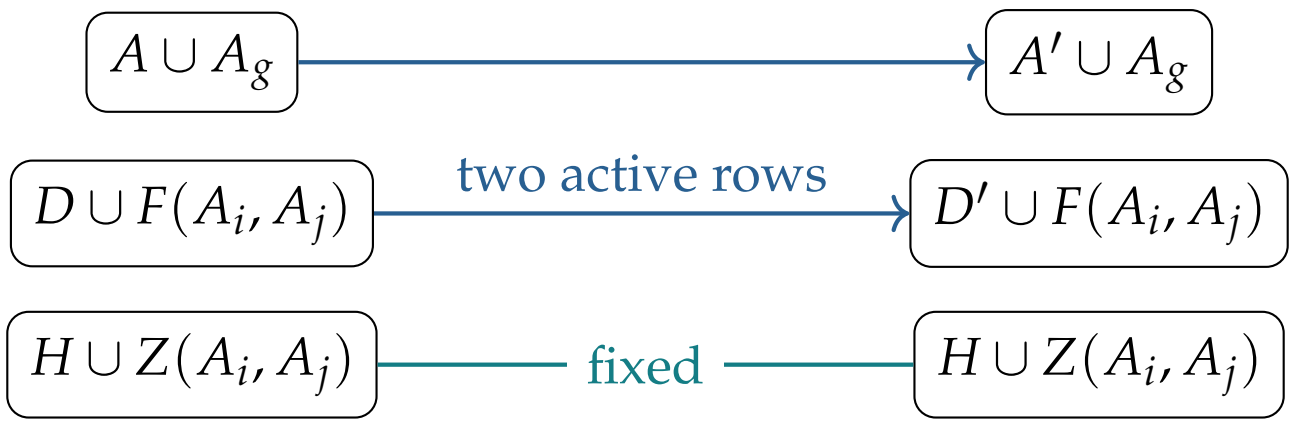

\begin{lemma}[One-unit interface]\label{st:one-unit}\label{lem:triangle-one-unit}
If both binary factors have $Q_k$, every global fibre of deficiency one on either factor has $Q_k$.
\end{lemma}
\begin{proof}
The two role lists are $F^{k-1}L$ and $Z^{k-1}L$. If their attainable state sets are $S_1,S_2$, compatibility is
\[
 \Gamma:\quad i\sim j\iff i\ne j,\qquad i\in S_1, j\in S_2.
\]
For fixed $j$, complete the full-side line by $t_j$. For fixed $i$, contract $t_i$ on the zero side and complete its $k-1$ zero rows by one remaining marker. The single-marker lemma connects each star of $\Gamma$. After deleting isolated vertices, $\Gamma$ is disconnected only if $S_1=S_2=\{i,j\}$. Complete both sides using the third label $h$; their paths contain steps $i\to j$ and $j\to i$. Pair the $k-2$ unchanged full/zero rows, and pair the exceptional lines at each endpoint. The two global tuples share $k-2$ bases, hence one quadratic joins the components.
\end{proof}

\subsection{A segment exchange used in degree three}

The cubic argument below changes a triangle to a triad. The following
lemma gives that step. Its proof also applies to a longer segment.
\begin{lemma}\label{st:segment}\label{fg:thm:sector}\label{fg:cor:cubic}
Let $A\cong U_{2,n}$, $n\ge3$, be coindependent in $M$, and let $Y$ be the new cosegment in $\Delta_A(M)$. If $M$ has $Q_k$, every target fibre satisfying
\[
 q:=\sum_{y\in Y}w_y-k(n-2)\le k
\]
is quadratically connected. Consequently generalized segment--cosegment exchange, and its dual inverse, preserve $Q_{\le3}$. Every remaining length-$k$ obstruction contracts to a segment of size $3\le s\le2k-q\le k-1$ with positive omissions. For $k=4$, its only possible omission vector is $(1,1,1)$ on a triangle, with $q=5$.
\end{lemma}
\begin{proof}
Write $r=r(M)$. A full exterior part $F$ is a basis of $M\setminus A$;
$C_i$ denotes an exterior set for which $C_i+t_i$ is a basis; and
$C_0$ denotes a basis of $M/A$. The basis formula
\cite[Lemma~2.9]{OSV} reads
\[
\begin{array}{c|ccc}
\text{omitted labels in }Y&2&1\ (i)&0\\
\text{exterior role}&F&C_i&C_0\\
\text{source completion}&F&C_i+t_i&C_0+\{t_i,t_j\},\ i\ne j.
\end{array}
\]
Put $b_i=k-w_{y_i}$ and $h=k-q\ge0$. For a source completion let $s_i,d_i$ count singleton and double-row marks, and let $u_i$ count zero-row omissions. Then
\[
 m_i=s_i+d_i,\quad b_i=s_i+u_i,\quad n_0-n_2=h,
 \qquad\delta=b-m=u-d.
\]
Pair every two-marker row with a zero-marker row, using that row's omitted pair as its marks. The remaining $h$ omitted pairs give
\begin{equation}\label{st:canonical-segment}
 0\le\delta_i\le h,\qquad\sum_i\delta_i=2h.
\end{equation}
Conversely, every vector satisfying \eqref{st:canonical-segment} is a degree sequence of $h$ loopless edges: remove a pair containing all coordinates equal to $h$, then induct. Fixed-degree edge lists connect by
\[
 ua,vb\leftrightarrow uv,ab;\qquad
 (ua,cd,va)\longleftrightarrow(uc,ad,va)\longleftrightarrow(uv,ad,ac).
\]
The second switch applies when all neighbours of $u,v$ coincide; the target $uv$ forces an edge $cd$ avoiding that neighbour. Fix target edges successively.
For fixed $m$, zero-row omission degrees are $u_i=d_i+\delta_i\le n_2+h=n_0$. These switches connect their assignments. Lift each source quadratic by the resource table in Lemma~\ref{st:fixed-profile}; in its three-marker case use a zero row to change the singleton to a common allowed label, perform the exterior move, and change it back. This proves connectivity at fixed $m$.

We next change marker counts. Given $|U|=2r-1$ and a feasible
segment extension $U+t_i$, put $s(X)=2r(X)-u(X)\ge0$.
An element is blocked exactly when it belongs to a tight flat.
For tight $F,G$, submodularity gives
\[
 0\le s(\cl(F\cup G))\le s(F\cup G)\le-s(F\cap G)\le0.
\]
Thus all tight flats lie in one tight flat avoiding $t_i$. It meets
the segment in at most one point, so at most one label is blocked.

Eliminate two-marker rows against zero-marker rows, preserving $m$.
If $m_i>0$ and $\delta_i<h$, choose a one-mark exterior $C_i$ and a
full row $F$. Every receiver $j\ne i$ with $\delta_j>0$, except
possibly the unique blocked label for $C_i+F$, gives
\begin{equation}\label{st:segment-transfer}
 m\longleftrightarrow m-e_i+e_j,\qquad
 \delta\longleftrightarrow\delta+e_i-e_j.
\end{equation}
To realize it, assign the full row an omitted pair $j\ell$ avoiding $i$; such a pair exists by the degree-sequence criterion and $\delta_i<h$. Repartition $C_i+F+t_j$, and change omissions $i,j\ell$ to $j,i\ell$.

Choose profiles $m,m'$ in distinct components minimizing
$\frac12\|m-m'\|_1$. For excess $i$ and deficient $j$,
\[
 m_i>m_i',\ m_j<m_j'
 \quad\Longrightarrow\quad
 \delta_i<h,\ \delta_j>0.
\]
Minimality blocks every $i\to j$, so there is only one deficient
label, and, reversing the endpoints, only one excess label.
Since $\sum\delta=2h$ and $\delta_i<h$, a third label $\ell$ has
$\delta_\ell=\delta'_\ell>0$. The unique blocked receivers are
$j$ and $i$, respectively; hence
\[
 m\longrightarrow m-e_i+e_\ell,\qquad
 m'\longrightarrow m'-e_j+e_\ell
\]
are allowed. The two new profiles are closer, contradicting the
choice of $m,m'$.

Finally $b_i=0$ means $y_i$ is common to every target row, and
\[
 \Delta_A(M)/y_i\cong\Delta_{A-t_i}(M\setminus t_i).
\]
This is the deletion identity in \cite[Lemma~2.13]{OSV}.
Contract all such elements; exchanges on at most two remaining labels are elementary series or parallel moves. An unhandled fibre would satisfy
\[
 q>k,\qquad3\le |A|\le\sum b_i=2k-q\le k-1,
\]
which is impossible for $k\le3$. Duality proves the inverse assertion.
\end{proof}

\subsection{Graphic boundary allocations}
For terminals $a,b,c$, the roles $F,Z,A_i$ are spanning forests with
one, three and two components, respectively; $Z$ separates the terminals
and $A_i$ joins the pair represented by $t_i$. We reduce at a small
vertex star, then determine the intervals that allow one-marker changes.
Throughout this subsection the leaf multiset and the indexed role list
are prescribed. A $Q_i$ row may use either line state other than $i$;
an $L$ row may use any line state. The star reduction retains a common
row when lifting from a smaller graph. The subsequent profile lemmas
determine which role assignments can be joined.

\begin{lemma}[Star reduction]\label{st:star}\label{lem:small-star-matchings}
The following common-part reduction applies to prescribed adjacent graphic roles and to global triples at a binary core.
\begin{enumerate}[label=\textup{(\roman*)}]
\item At a nonterminal star of size $\delta<2k$, balance all row degrees to one or two. Smoothing the paired edges removes that vertex. If $p=\delta-k$ pairs occur in $j$ reduced rows, their canonical pullbacks leave precisely $k-j$ singleton labels. Every common reduced row can be retained by the lifted endpoints.
\item For arbitrary $k$, these matching patterns connect by moves in at most three positions. For $k=3$ and $\delta\le5$, they connect by moves in two positions.
\end{enumerate}
\end{lemma}
\begin{proof}
Complete each $Q_i$ or free line by one terminal edge and $Z$ by two,
protecting these edges. For two rows, choose a shared protected edge
if either needs two. Contract their common protected edges; each
resulting tree has at most one remaining protected edge.

Suppose $d_T(v)\ge3$ and $d_S(v)=1$. Root $S-v$ at its attachment
to $v$. For every component $C_i$ of $T-v$ other than the root
component, choose the last edge $f_i$ entering $C_i$ on the root path
to its attachment. Then
\[
 vx_i\in T, f_i\in S,\qquad
 f_i\in C_S(vx_i)\cap\delta_T(vx_i),\qquad
 \#\{f_i\}\ge d_T(v)-1\ge2.
\]
At least one $f_i$ is unprotected. The symmetric exchange $(vx_i,f_i)$ balances the star and preserves roles. For a global triple, the only unbalanced profile is $(3,1,1)$; two-base equitability \cite{ALRV} changes it to $(2,2,1)$.

Smoothing each pair gives a virtual edge. For a reduced completed tree with $s>0$ virtual edges, delete them and choose one pre-edge into each of its $s+1$ components, canonically from that tree. The chosen pre-edges join those components through $v$. Across $j$ such rows the unused labels number
\[
 \delta-(p+j)=k-j.
\]
Give them one each to the remaining rows. A common reduced row with virtual edges has the same canonical lift; a common row without one receives the same isolated label $e_*$, which exists because $\delta-2p=2k-\delta>0$. Singleton assignments connect by swaps.

With outside parts fixed, a paired row accepts the crossing pairs of one bipartition; a singleton accepts every label. Thus, for an isolated $x$,
\[
 \begin{gathered}
 ab\leadsto ax\ \text{or }bx;\\
 \text{neither alternate pairing of }ab,cd\text{ is allowed}\\
 \Longrightarrow\text{ one pair allows both replacements at }x.
 \end{gathered}
\]
The second assertion follows by intersecting the two bipartitions: a repeated cell permits an alternate pairing; otherwise the four endpoints occupy all four cells, and the cell of $x$ identifies the required pair.
A pattern with $p$ pairs and $t>0$ isolated labels can isolate at least $p+t>(2p+t)/2$ labels. Two pattern classes therefore isolate a common $x$. If $t>1$, retain $x$ and induct. If $t=1$, their neighbour sets at $x$ each have size at least $p$; a pair allowing both replacements makes these sets intersect. Otherwise every pair of edges admits an alternate pairing. Superpose two matchings: a four-cycle has three pairings, each class reaches at least two; on a longer cycle use
\[
 \{12,34\}\leadsto\{14,23\}\quad\text{or }\{13,24\},
 \qquad
 \{23,45\}\leadsto\{25,34\}\quad\text{or }\{24,35\}.
\]
A common edge results in every case; fix it and induct. These moves use two paired rows and at most one singleton.

For $k=3$, first fix the row positions and split each paired row into its two bipartition slots. Assignment differences are alternating cycles. A cycle through a singleton rotates by swaps. A cycle avoiding it has two or four slots; in the four-slot case insert the singleton label into an allowed slot, rotate, and restore it in five valid swaps. Thus fixed-position assignments connect quadratically. Every matching class can isolate at least three labels. For two putative classes choose a common isolated label $x$ and apply
\[
\begin{array}{c|l}
|S|&\text{intersection of matching classes}\\\hline
3&\text{the unique empty matching}\\
4&\text{each contains at least two of the three edges on }S-x\\
5&\text{if one neighbour set of }x\text{ has size }3,\text{ they share an edge;}\\
 &\text{otherwise each contains two of the three matchings on }S-x .
\end{array}
\]
In the size-five first case fix the common edge and use the three-label case. In the second the two-bipartition observation gives the alternate matching. Thus the classes intersect, proving (ii).
\end{proof}

\begin{lemma}[Feasible boundary counts]\label{st:profile-minima}
\label{prof:thm:minima}
Let a loopless three-terminal multigraph $H$ admit an allocation into $f$ trees, $z$ terminal-separated three-forests, and $d$ terminal-rooted two-forests. Put $k=f+z+d$ and let $m(X)$ count induced edge occurrences. The exact minimum of the number of parts in state $a_i\mid a_ja_h$ is
\begin{equation}\label{st:profile-minimum}
 \ell_i=\max\left\{0,\max_{\{a_j,a_h\}\subseteq X\subseteq V-a_i}
           \bigl(m(X)-k(|X|-1)+z+d\bigr)\right\}.
\end{equation}
For $n_i\ge0$, $\sum n_i\le d$, an allocation with $n_i$ prescribed $Q_i$ positions and all remaining line positions free exists exactly when $n_i\le d-\ell_i$ for every $i$. Equivalently, for $0\le U_i\le d$ and $\sum_i(d-U_i)\le d$,
\[
 \exists b\text{ attainable with }b_i\le U_i\ (\forall i)
 \iff \ell_i\le U_i\ (\forall i).
\]

The rank form holds at every modular rank-two flat with exactly three nonloop classes, provided the exterior spans the matroid. With
$q(X)=r_M(X)+2-r_M(X+T)$, omit an empty inner maximum and replace
\eqref{st:profile-minimum} by
\[
 \ell_i=\max\left\{0,\max_{\substack{X\subseteq E(M)\setminus T:\ q(X)=1\\
                                    t_i\in\cl_M X}}
                   (|X|-kr_M(X)+z+d)\right\}.
\]
\end{lemma}
\begin{proof}
In the graphic case take $M=M(H+T)$ with a new terminal triangle. On the exterior let $G=M\setminus T$, $D=M/T$, and $N$ the first Higgs lift of $D$ toward $G$. The role matroids satisfy
\[
 r_D=r_G-q,\qquad r_N=r_G-(q-1)_+,\qquad
 r_{Q_i}=r_G-\mathbf1_{t_i\in\cl X}.
\]
Modularity gives $q(X)=r(\cl X\cap\cl T)$. Thus $r_N-r_{Q_i}$ is one exactly on the subsets of state $i$, and these three supports are disjoint. The given allocation gives
\[
 |X|\le kr_G(X)-zq(X)-d(q(X)-1)_+.
\]
Replacing $n_i$ middle factors by $Q_i$ therefore adds precisely
\[
 n_i\le kr_G(X)-z-|X|
 \quad(X\text{ of state }i).
\]
Matroid union proves sufficiency as well as necessity; total size fills every prescribed nominal rank. Taking $n_i$ maximal proves the rank-form minima. Hall assignment of a profile $b$ to the forbidden-state slots is exactly
$n_i\le d-b_i$, $\sum n_i\le d$, proving the cap assertion.

In the graph, $q(X)=3-c_T(X)$, where $c_T$ counts components meeting a terminal, including isolated terminals. For a state-$i$ edge set keep the component containing $a_j,a_h$: every other component contributes at most zero to $|X|-kr_G(X)$. Include all edges induced by its vertex set. Conversely, a vertex set in \eqref{st:profile-minimum} that does not connect $a_j,a_h$ satisfies
\[
 m(X)-k(|X|-1)+z+d\le-k+z+d=-f\le0.
\]
Discarding other components in the connected case proves \eqref{st:profile-minimum}.

\end{proof}

\begin{lemma}[Profiles using two line states]\label{st:profile-faces}
\label{prof:thm:zero-face}\label{prof:cor:small}
For either adjacent background $fz=0$, the profiles with $b_h=0$ are empty if $\ell_h>0$; otherwise they are exactly
\[
 \{x e_i+(d-x)e_j:\ell_i\le x\le d-\ell_j,\ x\in\mathbb Z\}.
\]
Consequently for $d\le2$ the entire profile set is
$\{b\in\mathbb Z_{\ge0}^3:b\ge\ell,\ |b|=d\}$.

\end{lemma}
\begin{proof}
Let $h$ isolate $c$, so $Q_h$ separates $a,b$. Lemma~\ref{st:profile-minima} gives an all-$Q_h$ allocation when $\ell_h=0$.
An integral orientation with outdegrees $o(v)$ exists exactly when
\[
 \sum_vo(v)=|E|,\qquad m(X)\le\sum_{v\in X}o(v)\quad(\forall X);
\]
this is the bipartite flow assigning each edge its tail. Prescribe $o(c)=0$, $o(v)=k$ at nonterminals, and
\[
\begin{array}{c|c|c|c}
 & (o(a),o(b)) & b,c\in X,\ a\notin X &a,c\in X,\ b\notin X\\\hline
z=0&(k-x,k-d+x)&m(X)\le k(|X|-1)-d+x&m(X)\le k(|X|-1)-x\\
f=0&(d-x,x)&m(X)\le k(|X|-2)+x&m(X)\le k(|X|-2)+d-x .
\end{array}
\]
These two critical inequalities are exactly $x\ge\ell_i$ and $x\le d-\ell_j$. Sets with all terminals use the given allocation's bound; sets with at most one terminal use the forest bound. In the second row, sets containing $a,b$ but not $c$ use $m(X)\le k(|X|-2)$ from the all-$Q_h/Z$ allocation. In the first row all sets avoiding $c$ are covered by $d\le k$.

For $z=0$, add $d$ marked $ab$ edges, orienting $x$ from $a$ to $b$. The completed graph is a union of $k$ trees and has nonroot outdegrees $k$. Hence
\[
 d^+(X)=k|X|-m(X)\ge k\quad(\varnothing\ne X\subseteq V-c),
\]
so it decomposes into $k$ in-arborescences rooted at $c$ \cite{EdmondsArb}. Removing the distinct marked arcs gives precisely $(x,d-x,0)$.

For $f=0$, identify $a,b$ to $u$, retain port labels, and add $z$ marked arcs $u\to c$. The known allocation completes to $k$ trees, and the prescribed orientation again has nonroot outdegrees $k$. After arborescence decomposition, remove markers and split $u$. Marked rows become $Z$ rows; an unmarked row has state $a\mid bc$ exactly when its outgoing edge at $u$ uses port $b$, of which there are $x$. This proves the exact face.

Every vector of sum at most two has a zero coordinate, giving the full small-$d$ profile set.
\end{proof}

\begin{lemma}[Adjacent roles and exact profiles]\label{st:graphic-roles}
\label{thm:mixed-adjacent-quotient-cubic}\label{cor:sharp-adjacent-graphic-roles}
\label{thm:one-line-exact-support}\label{thm:two-colour-interval}
\label{lem:free-line-local-profile}
The following statements hold for each of the two adjacent role
families
\[
       \{Z,Q_1,Q_2,Q_3,L\},\qquad \{F,Q_1,Q_2,Q_3,L\}.
\]
\begin{enumerate}[label=\textup{(\roman*)}]
\item Every indexed allocation fibre connects by replacements in at most three positions; three is sharp.
\item For a fixed multiset, the possible states in $F^sA_i$ or $Z^sA_i$ form the empty set, a singleton, or all three states.
\item The attainable $A_i$ count in $F^sA_i^bA_j^{d-b}$ or $Z^sA_i^bA_j^{d-b}$ is an integer interval.
\item On at most three positions with at least one free line role, profiles connect by unit transfers respecting the role bounds. A transfer with no retained third label has a third-label alternative on the same local multiset.
\end{enumerate}
All assertions transfer to a cographic vertex-bond triangle by exterior complementation, which interchanges $F,Z$ and fixes the actual line labels.
\end{lemma}
\begin{proof}
\emph{Cubic generation on the zero side.} First fix roles in $\{Z,Q_1,Q_2,Q_3\}$. For $k\ge4$, it suffices to connect the graph whose edges retain one entire indexed row; remove that row and induct on $k$. Let $m$ be the number of nonterminals and $c$ the number of zero rows. The total exterior size is $km+k-c$. Induct on $m$. If $m=0$, a zero row is common; otherwise assignments are the bipartite graph $K_{3,3}$ minus its diagonal, whose induced cycles have length four or six. If some star has degree $<2k$, apply Lemma~\ref{st:star}, induct on the smoothed graph, and lift retaining a common row. In the remaining case, let $E_j$ count occurrences with $2-j$ internal endpoints. Then
\[
 \begin{gathered}
 E_0\le k(m-1),\qquad2E_0+E_1\ge2km,\\
 E_0+E_1+E_2=km+k-c.
 \end{gathered}
\]
These inequalities force $c=E_2=0$ and $E_0=k(m-1)$.
Every internal row is therefore a spanning tree. Graphic White
connects these rows independently. Contract them; each $Q_i$ row
has one mandatory spoke of type $i$ and one optional spoke of another
type. The same six-cycle assignment argument connects the optional
choices, and same-type labels swap between slots.

\emph{The full side.} We use the following general slice argument. If a three-element set $Y$ meets every basis, the full basis ideal has degree bound $m_0\ge2$, and its two-element slice has bound $D\ge2$, then its upper slice has bound
\begin{equation}\label{st:slice}
 \operatorname{gendeg}I_{\mathcal B_2\cup\mathcal B_3}
 \le\max\{D,2m_0-1\}.
\end{equation}
Indeed, for lower/middle/upper counts $f,l,z$, the invariant is $z-f=u(Y)-2k=c\ge0$. Normalize each lower/upper pair to two middle rows. If $c>0$, the spare upper row connects all partner injections by moves on three rows. Along a source move on $m_0$ rows, with $k\ge2m_0$,
\[
 f\le\lfloor(k-1)/2\rfloor<k-m_0,
\]
so a shared middle or upper row can remain unpaired. Retain it and induct on $k$; $c=0$ uses the middle-slice bound. Apply \eqref{st:slice} to $M(H+T)^*$, with $m_0=2$ by graphic White and $D=3$ by the zero-side case. Complementation gives the full-side assertion. A free row can be assigned a $Q_i$ containing both endpoint forests. Sharpness is the two-point fibre
\[
 (e_2,e_3,e_1),\ (e_3,e_1,e_2)
 \quad\text{in roles }(Q_1,Q_2,Q_3),
\]
which has no quadratic edge.

\emph{Exact support.} Lemma~\ref{st:profile-faces} gives the one-line classification and the exact two-colour intervals, including their density endpoints.

\emph{Local interpolation.} If $F^sA_i^2$ and $F^{s+1}Z$ occur, add one marker of third state $h$ and apply Lemma~\ref{st:profile-faces}; removing it gives $F^sA_iA_j$ or $F^sA_j^2$, and Lemma~\ref{st:profile-faces} handles the latter. For $Z^sA_i^2$ and $FZ^{s+1}$, use $s$ markers of state $i$ and $s+1$ of state $h$ in the same argument. Thus any two two-line profiles interpolate coordinatewise by unit transfers. For three rows in the zero-side family with a free line, the same vertex induction is quadratic: low-degree stars use Lemma~\ref{st:star}(ii); at no internal vertex the assignment six-cycle has a chord through the free role. In the high-degree case the tight internal trees contract, and the missing spoke type gives that same assignment graph. The zero-side count exhausts the cases. In particular all-line triples with a free role connect quadratically. The remaining profile possibilities are
\[
\begin{array}{c|c|c}
\text{extreme rows}&\text{line rows}&\text{interpolation}\\\hline
0&\le3&\text{quadratic path, then two-line interpolation}\\
1&\le2&\text{two-line interpolation}\\
2&1&\text{one-line support}.
\end{array}
\]
A unit change without third label reduces to one line, where Lemma~\ref{st:profile-faces} gives it, or $2e_i\leftrightarrow e_i+e_j$. Fuse the mixed endpoint to $FZ$ and use the preceding interpolation to obtain $e_i+e_h$. All intermediate counts remain between the endpoint counts, so every role bound is preserved.

\emph{Cographic transfer.} If $N=M^*(G)$ and $T$ is the bond at a degree-three vertex, remove that vertex and add the triangle joining its neighbours. For the resulting graphic factor $\widehat N$,
\[
 (N\setminus T)^*=\widehat N/T,\quad (N/T)^*=\widehat N\setminus T,\quad
 ((N/t_i)\setminus(T-t_i))^*=(\widehat N/t_i)\setminus(T-t_i).
\]
Exterior complementation sends $w$ to $k\mathbf1-w$, preserves indexed moves, and interchanges $F,Z$. A cographic line of state $i$ complements to the forest separating the $i$th neighbour from the other two, so its actual line label is unchanged.
\end{proof}

\subsection{The cubic attachment theorem}
\begin{lemma}[Circuit generation in a union]\label{st:union-circuits}
\label{thm:union-circuit-generation}
If $D$ is a circuit of $M_1\vee\cdots\vee M_k$, the circuits of $M_i|D$ occurring in partitions into $k-1$ restriction bases and one spanning set of size $r_{M_i}(D)+1$ generate all its circuits under modular-pair closure. In a binary representation their vectors span its cycle space.
\end{lemma}
\begin{proof}
Put $R_j=r_{M_j}(D)$. Then $|D|=1+\sum R_j$ and $|X|\le\sum r_{M_j}(X)$ for $X\subsetneq D$. If the generated linear class $\mathcal L$ omits a circuit, its elementary lift \cite{BernsteinWalsh} has
\[
 r_N(X)=r_{M_i}(X)+\mathbf1\{M_i|X\text{ has a circuit outside }\mathcal L\},
 \qquad r(N)=R_i+1.
\]
Union partitions $D$ into an $N$-basis $B$ and the other restriction bases. Now
\[
 R_i+1=|B|=r_N(B)\le r_{M_i}(B)+1\le R_i+1.
\]
The unique $M_i$-circuit of $B$ is outside $\mathcal L$ by $N$-independence and inside it by this very partition. This contradiction proves the claim. Binary modular-pair closure stays in the span of the two input circuit vectors.
\end{proof}

\begin{lemma}[One internal deficiency]\label{st:internal-one}\label{thm:internal-one-unit}
Let $k\ge2$. Let a binary core $C$ be glued to a graphic factor along a coindependent
triangle, and let $I$ be the connected restriction on the internal
vertices. If the attachment of $K_5$ to $C$ along that triangle has
$Q_k$, then every fibre satisfying
\[
                           u(I)=kr(I)-1
\]
has $Q_k$. In particular, this holds for $k\le3$ when $C$ has
$Q_{\le3}$.
\end{lemma}

The deficient row is a two-forest. Its cut must meet a chord given
by the opposite part. We connect the choices of cut and chord, then
join their compatibility components.

\begin{proof}
Let $W_B$ be the binary difference space of the attachment vertices.
The internal allocation has $k-1$ trees and one two-forest of state
$H\le W_B$; the opposite allocation has $k-1$ zero parts and one line
$L$. Thus
\[
              \text{the two allocations combine}\iff L\not\subset H.
\]

\emph{Realizable chords.} Contract $W_B$ on the opposite side.
The result is a parallel extension $P$ of $\Delta_T(C)$, with some
star classes possibly deleted. Its spoke cocycle uses at most three
parallel classes. The opposite multiset $U$ satisfies
\[
                  |U|=kr(P)+1,\qquad r_{kP}(U)=kr(P).
\]
Consequently $(kP)|U$ has a unique circuit $D$, and matroid union gives
\[
\begin{aligned}
 |D|&=kr_P(D)+1,\
 |X|&\le kr_P(X) &&(X\subsetneq D),\
 |X|&\le kr_{P/D}(X) &&(X\subseteq U-D).
\end{aligned}
\]
The first two conditions make $P|D$ connected. The last condition
extends every realization on $D$ by $k$ quotient bases.

A circuit meeting the spoke cocycle contains exactly two spoke
occurrences: a repeated parallel class already gives a two-circuit,
and binary orthogonality excludes an odd intersection among the
remaining three classes. The cycle space of the connected matroid
$P|D$ therefore projects onto the even-sum space on its spokes.
By Lemma~\ref{st:union-circuits}, the realized exceptional circuits
span that cycle space. Their projected vectors are the edge vectors
of a connected graph on attachment labels. Before contraction, a
pair of distinct labels lifts to their nonzero difference in $W_B$;
its exceptional spanning set is therefore independent. These edges
are exactly the realizable chords.

\emph{A fixed cut or chord.} Form the bipartite graph
\[
 \Gamma:\qquad H\sim L\iff L\not\subset H
\]
on the realizable cuts and chords, discarding isolated vertices.
For fixed $L$, add its chord once. Graphic White connects this marked
fibre, and erasing the marker connects the compatible internal allocations.

For fixed $H$, add graphic difference columns forming a tree on each
side of its cut and contract them in the opposite factor. Retain a
new transverse marker $p_H$. The resulting matroid is a minor of a
parallel extension of the two-vertex $K_5$ attachment: its columns are
the core, spokes from either of the two contracted vertices to the
three terminals, and $p_H$. Completing the $k-1$ zero parts with
$p_H$ gives a fibre with marker multiplicity $k-1$. Its $Q_k$ path
connects all opposite allocations compatible with $H$.
These added trees are auxiliary columns, so this construction applies
to every nontrivial cut of the active attachment labels.

The single-marker lemma aligns the exceptional positions in both
constructions. Hence each component of $\Gamma$ lifts to one global
component.

\emph{Joining components.} In the connected graph of realizable chords,
choose successive nonisolated component labels of $\Gamma$ which
are different. Write the endpoint chords as $uv,wx$; a chain of
isolated chords may lie between them. For every realizable cut
functional $\alpha_H$,
\[
 \alpha_H(v)=\alpha_H(w),\qquad
 \alpha_H(ux)=\alpha_H(uv)+\alpha_H(wx).
\]
Thus the internal fibre marked by the auxiliary chord $ux$ crosses
between the two components at a quadratic step $H_1\to H_2$.
Put
\[
                         H_0=\ker(\alpha_{H_1}+\alpha_{H_2}).
\]
This is a nontrivial cut. On chords in the first component, avoidance
of $H_0$ agrees with avoidance of $H_1$; on chords in the second,
it agrees with avoidance of $H_2$. Chords in every other component
lie in $H_0$. The opposite marked fibre for $H_0$ therefore has a
quadratic crossing $L_1\to L_2$ between the same components.

Pair the $k-2$ unchanged internal trees with the unchanged opposite
zero parts, and pair $H_i$ with $L_i$ at endpoint $i$. The global
tuples share $k-2$ rows and the same multiplicities, so one quadratic
joins them. Repeat along the chord graph to connect $\Gamma$.

For the final assertion it remains to verify the $K_5$ premise.
With terminals $a,b,c$ and new vertices $u,v$, perform
\[
 \Delta Y(\{ua,va,uv\}),\qquad Y\Delta(u),\qquad Y\Delta(v).
\]
The result is a three-edge star, two doubled spokes, and two parallel
copies of $bc$, hence a parallel extension of a triangle exchange
of the core. The seven original columns are
\[
                  u,u+b,u+c,v,v+b,v+c,u+v.
\]
The first triangle is coindependent; after its exchange, each
subsequent three-edge star is an independent triad whose complement
spans the corresponding coordinate hyperplane. Lemma~\ref{st:segment}
and elementary closure therefore give $Q_{\le3}$ of the attachment.
\end{proof}

\begin{theorem}[Cubic graphic attachments]\label{st:graphic-cubic}\label{thm:binary-graphic-Q3}
If $C$ is binary, $T$ is coindependent, and $Q_3(C)$ holds, then gluing any graphic factor at $T$ preserves $Q_3$, provided every exterior graph component meets a terminal.
\end{theorem}
\begin{proof}
Induct on the number $m$ of internal vertices. An exterior with two or three components gives only direct sums and $2$-sums with core minors. At $m=0$ only loops and parallel boundary copies occur. Assume the exterior connected and label the cubic fibre. A star of size $\delta\le5$ has $3\le\delta\le5$; Lemma~\ref{st:star} balances, smooths, and lifts the inductive path with a whole row retained.
Otherwise, with graphic deficiency $d$ and counts $E_j$ as above,
\[
 E_0\le3(m-1),\quad2E_0+E_1\ge6m,\quad
 E_0+E_1+E_2=3m+6-d.
\]
Writing $\epsilon=3(m-1)-E_0$ gives $\epsilon+E_2\le3-d$. Hence
\[
\begin{array}{c|l}
d=0&\text{graphic fibre times a core-minor fibre}\\
d=1&\text{Lemma~\ref{st:one-unit}}\\
d\ge2,\ \epsilon=0&\text{tight internal trees; quotient a parallel minor of }\Delta_T(C')\\
d\ge2,\ \epsilon=1&d=2, E_2=0, |I|=3m-4=3r(I)-1.
\end{array}
\]
Here $C'$ adds terminal-to-terminal exterior edges as parallel boundary copies. The third row follows from Lemma~\ref{st:segment} and tight-set factorization. In the last row $r(I)=m-1$, so Lemma~\ref{st:internal-one} applies. These are all cases.
\end{proof}

\subsection{The global profile argument}
The preceding cubic theorem now gives the local paths needed for
every length. First hold the indexed core exterior allocation fixed
and connect all its leaf lifts. Then change its boundary profile while
preserving the total occurrence multiset.

\begin{lemma}[Fixed core allocations]\label{st:fixed-core}\label{prop:fixed-core-fibre}\label{thm:binary-fixed-core-fibre}
For a binary core and a graphic triangle factor, or a cographic vertex-bond factor, global $Q_3$ implies that all lifts of each fixed indexed core exterior allocation lie in one quadratic component. Every component can be normalized by two-row moves until one extreme core role is absent.
\end{lemma}
\begin{proof}
\emph{Normalize the core.} Pair full and zero core rows, independently
of the leaf. For distinct normalized states $i,j$, matroid union
gives opposite $Q_i,Q_j$ parts because, for $S=\langle X\rangle\cap W$,
\[
 r_F(X)+r_Z(X)\le r_{Q_i}(X)+r_{Q_j}(X)
 \iff \mathbf1_{L_i\subset S}+\mathbf1_{L_j\subset S}\le\dim S.
\]
In the equal-state alternative of Lemma~\ref{st:boundary-calculus}, retain the three possible core repartitions $(P_i,R_i)$ as a variable pair. Real trace normalization gives distinct opposite leaf states; their third label gives the common core state. Thus each normalization is a global quadratic. Fixed pairs give $Q_i$ slots; variable pairs give paired free line slots.

\emph{Move leaf parts between variable pairs.}
Two leaf parts in variable pairs can be transposed using at most three
rows. With core labels $a,b$ and transposed leaf states $x,y$, this
is immediate if $y\ne a$ or $x\ne b$. Otherwise $x=b,y=a$.
Changing a core label to the third label $h$ resolves the case unless
the leaf-state pairs are $(h,b)$ and $(h,a)$.
Write these leaf parts as $(H_1,X)$ and $(H_2,Y)$, and put their
common core label before the semicolon. The required change is
\[
\begin{aligned}
 (a;H_1,X),(b;H_2,Y)
 &\longrightarrow(a;H_1,H_2),(h;X,Y)\\
 &\longrightarrow(b;H_1,H_2),(h;X,Y)\\
 &\longrightarrow(b;H_1,Y),(a;X,H_2).
 \end{aligned}
\]
The successive supports have sizes $3,2,3$. Global $Q_3$ refines
each change into quadratic moves.

\emph{Lift the leaf path.} Use the cubic adjacent-role paths of
Lemma~\ref{st:graphic-roles}. A step with two free slots can, by these
transpositions, place them in one variable pair. A step with three
free slots refines quadratically by the free-role argument in that
lemma. A step with one free slot uses at most three global rows unless
its leaf roles are $(F,F,L)$ or $(F,Q_i,L)$.

Let $u$ be the fixed partner's state and $a,b$ the free row's endpoint
states. If some label avoids $u,a,b$, retain that core label. Otherwise
they are distinct. For $(F,F,L)$, one-line support gives intermediate
state $u$. For $(F,Q_i,L)$, if state $u$ is unavailable, then $i=u$:
otherwise an endpoint with equal lines plus the mixed endpoint fused
to $FZ$ gives state $u$ by two-line interpolation. With $i=u$, that
same interpolation gives $F_0,A_a,A_b$. The allocations
\[
 (F_0,Q_i=A_b,L=A_a),\qquad(F_0,Q_i=A_a,L=A_b)
\]
use core labels $b,a$, retain the full $F_0$ row, and differ in at most three global rows. Hence $Q_3$ bridges them. This lifts every cubic step. Reverse normalization; complementation gives the cographic case.
\end{proof}

Feasible source counts form an integer box. Triangle retention joins
neighbouring counts while preserving the core exterior.

\begin{lemma}[Connecting boundary profiles]\label{st:profile-bridge}\label{thm:regular-three-sum-component-bridge}
Let the leaf be graphic or a cographic vertex bond. Suppose that the
sum has $Q_3$, that the core has $Q_k$, and that its deficiency is
$d\le k$. Then the global fibre has $Q_k$.
\end{lemma}
\begin{proof}
The cases $d=0,1$ follow from Lemmas~\ref{st:fixed-profile}
and~\ref{st:one-unit}. Assume $d\ge2$.

Use the marker caps $U_i$ and deficits $n_i=d-U_i$ from
Lemma~\ref{st:marker-counts}.
Each feasible leaf profile belongs to a single global component by
Lemmas~\ref{st:fixed-core} and~\ref{st:fixed-profile}.

If $\sum_i n_i=d$, then $l_i=n_i$ and $b_i+l_i\le U_i+n_i=d$.
Every capped profile therefore matches one fixed core allocation,
whose lifts connect.
Assume henceforth that $\sum_i n_i<d$; in particular, every $U_i>0$.
The role list
\[
       Q_1^{n_1}Q_2^{n_2}Q_3^{n_3}L^{\,d-\sum_i n_i}Z^{k-d}
\]
encodes precisely the capped leaf profiles. After complementation
in the cographic case, Lemma~\ref{st:graphic-roles} connects its
allocations by changes in at most three positions.

\emph{Unit transfers.} Consider a profile change
$b'=b-e_i+e_j$. If $b_h>0$ for the third label $h$, triangle retention
produces the same $k-1$ core bases and a common contraction basis
$D$, completed respectively by
\[
                           D+\{t_i,t_h\},\qquad D+\{t_j,t_h\}.
\]
Erasing the markers gives the same core exterior allocation at both
ends. Thus the two profiles are in one global component.

Suppose $b_h=0$ and the local third-label alternative
$c=b-e_i+e_h$ is available. It respects the caps since $U_h>0$.
If $b_i\ge2$ and $b_j>0$, both edges $b\to c\to b'$ retain a
third marker. The remaining cases have a pure endpoint, say
$b=de_i$. Every marked core line then has actual state $j$ or $h$.
Changing one marker to the other label allowed by its line joins
$b$ directly to $b'$ or to $c$, without changing the exterior.
The profiles $b'$ and $c$ retain an $i$ marker and therefore connect.

It follows from Lemma~\ref{st:graphic-roles}(iv) that every cubic
block containing a free line joins its endpoint profiles. We check
that a block without a free line has the same property.

\emph{Blocks with prescribed line roles.} Let $m\le3$ be the number
of lines in the block, let $q_i$ be its number of $Q_i$ roles, and
let $t_i$ count the lines of state $i$ outside it. Then
\[
 \sum_i q_i=m,\qquad \sum_i t_i=d-m,
 \qquad t_i+m-q_i\le U_i.
\]
If the last inequality is strict for some $i$ with $q_i>0$, free
one $Q_i$ slot and apply the preceding case. Otherwise equality
holds for every label present among the prescribed roles.

Two or three prescribed labels contradict $\sum n_i<d$:
\[
\begin{array}{c|c|c}
\text{labels}&\text{tight caps}&\text{consequence}\\\hline
\{i,j\}&U_i+U_j=d-t_h&n_i+n_j=d+t_h\ge d\\
\{1,2,3\}&m=3,\ q_i=1,\ \sum U_i=d+3&\sum n_i=2d-3\ge d.
\end{array}
\]
If only label $i$ occurs, then
$U_i=t_i>0$. The two-colour interval from
Lemma~\ref{st:graphic-roles}(iii) connects the block using the other
two labels, while the outside $i$ marker remains fixed. The unit
transfer argument therefore applies to every step.

Every cubic step therefore joins its profile components, proving
connectivity of the whole fibre.
\end{proof}

\begin{proof}[Proof of Theorem~\ref{st:graphic-transfer}]
An exterior graphic component disjoint from the terminals is a
direct summand and has $Q$ by graphic White. Remove these components.
Theorem~\ref{st:graphic-cubic} now gives $Q_3(C\oplus_TN)$.
Triangle--triad duality \cite[Proposition~2.6]{BMS} gives
\[
 (C\oplus_TN)^*=\Delta_T(C)^*\oplus_T\Delta_T(N)^*,
 \qquad d\longleftrightarrow2k-d.
\]
Choose the orientation with core deficiency $d\le k$. Its leaf is
graphic or a cographic vertex bond, and its core has $Q_k$ by one
of the two hypotheses. Lemma~\ref{st:profile-bridge} applies.
\end{proof}

\begin{theorem}[Full indexed White for regular matroids]\label{st:regular}\label{thm:main-regular}
Every regular matroid has $S_k$ in every rank, length and multiplicity. Its symmetric-exchange relations present both the commutative and free associative basis algebras over every commutative ring.
\end{theorem}
\begin{proof}
We prove $Q(M)$ by induction on $|E(M)|$. Graphic matroids have $Q$
by \cite{Blasiak}, and duality gives the cographic case. The remaining
seed $R_{10}$ is the frame matroid of all-negative $K_5$
\cite[Lemma~6A]{Zaslavsky}. Its balanced even cycles form a linear
class, so \cite[Theorem~1.3]{McGuinness} gives $Q(R_{10})$.

Elementary closure reduces the induction step to a simple, cosimple,
$3$-connected regular matroid. After duality, the decomposition in
\cite[Proposition~5.7]{BMS} gives
\[
                         M=C\oplus_TN,
\]
where $N$ is graphic and $C$ is a smaller regular matroid. Triangle
exchange preserves regularity and the ground-set size. Hence both
$C$ and $\Delta_TC$ are covered by the induction hypothesis:
\[
 Q(C),\ Q(\Delta_TC)
 \quad\xRightarrow{\text{Theorem~\ref{st:graphic-transfer}}}\quad Q(M).
\]
Finally, the regular ordered-pair theorem
\cite[Theorem~1.1]{BMS} gives $S_2(M)$. Therefore
\[
                        Q(M)+S_2(M)\Longrightarrow S(M).
\]
Telescoping along the indexed paths gives the two algebra
presentations over every commutative coefficient ring.
\end{proof}

\subsection{Arbitrary regular attachments and a seven-element test}

The attachment theorem depends on two versions of the binary core:
$C$ and its triangle exchange $\Delta_TC$. These same two matroids
control attachment by every regular factor.

\begin{theorem}[Regular attachments and a fixed tester]
\label{st:regular-attachments}\label{reg:thm:pointwise-attachments}
\label{reg:thm:universal-tester}
Let $C$ be binary with coindependent triangle $T$. For every $k\ge3$,
\begin{equation}\label{st:regular-attachment-implication}
 Q_3(C),\ Q_k(C),\ Q_k(\Delta_TC)
 \quad\Longrightarrow\quad Q_k(C\oplus_TR)
\end{equation}
for every regular $R$ in which $T$ is coindependent.
Let $R_0$ be $M(K_4)$ with one additional edge parallel to an edge
of its boundary triangle, and write $A_T(C)=C\oplus_TR_0$.
For $3\le K\le\infty$, the following are equivalent:
\begin{enumerate}[label=\textup{(\roman*)}]
\item $Q_{\le K}(C)$ and $Q_{\le K}(\Delta_TC)$;
\item $Q_{\le K}(A_T(C))$;
\item $Q_{\le K}(C\oplus_TR)$ for every regular $R$ with
coindependent port $T$.
\end{enumerate}
The tester adds one element and one rank:
\[
 |E(A_T(C))|=|E(C)|+1,\qquad r(A_T(C))=r(C)+1.
\]
If $\nu(N)=\min\{k\ge3:Q_k(N)\text{ fails}\}$, with
$\min\varnothing=\infty$, then
\begin{equation}\label{st:regular-attachment-degree}
            \nu(A_T(C))=\min\{\nu(C),\nu(\Delta_TC)\}.
\end{equation}
\end{theorem}
\begin{proof}
\emph{Keeping the port during decomposition.}
First suppose $R$ has $3$-connected simplification. The rooted form
of the decomposition of Aprile--Fiorini
\cite[Theorem~6 and Lemmas~25--26]{AF} gives a tree of graphic and
cographic pieces while retaining $T$ in one piece. To obtain this
form, include $T$ among the disjoint triangles protected in their
Lemma~26 at every separation. The seed $R_{10}$ is triangle-free.

The cographic refinement in \cite[Proposition~27]{AF} makes each
port of a nonplanar cographic piece a vertex bond. This refinement
also permits the prescribed binary core at the root. Indeed, its
operations are reassociation of binary sums and interchange of
parallel interface columns. Its Lemma~30 applies locally to the
almost-$3$-connected cographic piece; the opposite factor enters
only the binary identities in Lemmas~31--32. If two such columns are $e,f$,
then $v_e=v_f$; replacing one by the other leaves the represented
sum unchanged, including every exterior column of $C$.
Thus the refinement fixes the binary core. Each final vertex bond
has three distinct neighbours, as its three edges are independent
in the underlying graph.

\emph{Induction on the size of the regular factor.}
Graphic leaves satisfy Theorem~\ref{st:graphic-transfer}; cographic
vertex-bond leaves satisfy its dual form, proved above.
Peel a leaf at a port $U$ distinct from $T$, and let $R'$ be the
remaining regular factor. Disjoint ports commute in the binary
representation:
\begin{equation}\label{st:disjoint-port-commutation}
 \Delta_U(C\oplus_TR')\cong C\oplus_T\Delta_UR'.
\end{equation}
Every proper decomposition leaf $N$ has at least seven elements, so
\[
 |E(R')|=|E(R)|-|E(N)|+6<|E(R)|,
 \qquad |E(\Delta_UR')|=|E(R')|.
\]
Induction on $|E(R)|$, applied also at degree three, gives
\[
 Q_3(C\oplus_TR'),\quad Q_k(C\oplus_TR'),\quad
 Q_k(C\oplus_T\Delta_UR').
\]
The cubic hypothesis needed for $\Delta_TC$ follows from
Lemma~\ref{st:segment}. Equation
\eqref{st:disjoint-port-commutation} and the leaf theorem now give
$Q_k(C\oplus_TR)$. Coindependence of the retained ports persists:
in the represented sum, the opposite exterior spans its interface,
so deleting a retained port still leaves a spanning set.

\emph{Components and $2$-separations.}
Components disjoint from $T$ factor by direct sum. For a connected
$R$ whose simplification is not $3$-connected, choose a $2$-separation
with both sides of rank at least two, using \cite[Lemma~28]{AF}.
Write $R=R_1\oplus_2R_2$ with marker $p$.
If $T\subseteq E(R_1)-p$, then
\[
 C\oplus_TR=(C\oplus_TR_1)\oplus_2R_2,
\]
and induction followed by elementary closure applies.
Otherwise, after interchanging the factors,
\[
 T=\{a,b,t\},\qquad
 \{a,b,p\}\text{ is a triangle of }R_1,
 \qquad\{t,p\}\text{ is parallel in }R_2.
\]
Add $q\parallel p$ to $R_1$ and put $T_1=\{a,b,p\}$. The same
binary column representation gives
\[
 C\oplus_TR\cong
   \bigl(C\oplus_{T_1}(R_1+q)\bigr)\oplus_2(R_2\setminus t).
\]
Put $E_1'=E(R_1)-\{a,b,p\}$. The parallel class containing $p,t$
is not a component of the connected $R_2$, so $R_2-\{p,t\}$ spans $R_2$.
Coindependence of $T$ in the sum therefore gives
\[
 \begin{aligned}
 r(R_1)+r(R_2)-1
 &=r(R-T)=r_{R_1}(E_1'+p)+r(R_2)-1,\\
 r\bigl((R_1+q)-T_1\bigr)&=r_{R_1}(E_1'+p)=r(R_1).
 \end{aligned}
\]
Thus $T_1$ is coindependent. Also $|E(R_1+q)|<|E(R)|$:
the connected factor $R_2$ has rank at least two and a parallel pair,
so it has at least four elements. Induction and
Theorem~\ref{st:regular} prove \eqref{st:regular-attachment-implication}.

\emph{The tester.}
Represent $T$ by $u,v,u+v$. The four exterior columns of $R_0$ are
\[
       x_a=z+u,\qquad x_b=z+v,\qquad x_c=z,\qquad p=u+v.
\]
Consequently, fixing every old exterior column,
\begin{equation}\label{st:tester-minors}
       A_T(C)\setminus p\cong\Delta_TC,
       \qquad A_T(C)/x_c\cong C.
\end{equation}
Minor closure gives (ii)$\Rightarrow$(i), the attachment implication
gives (i)$\Rightarrow$(iii), and (iii)$\Rightarrow$(ii) is immediate.
The column counts give the size and rank formulas. Applying the
equivalence at each finite $K$ proves
\eqref{st:regular-attachment-degree}.
\end{proof}

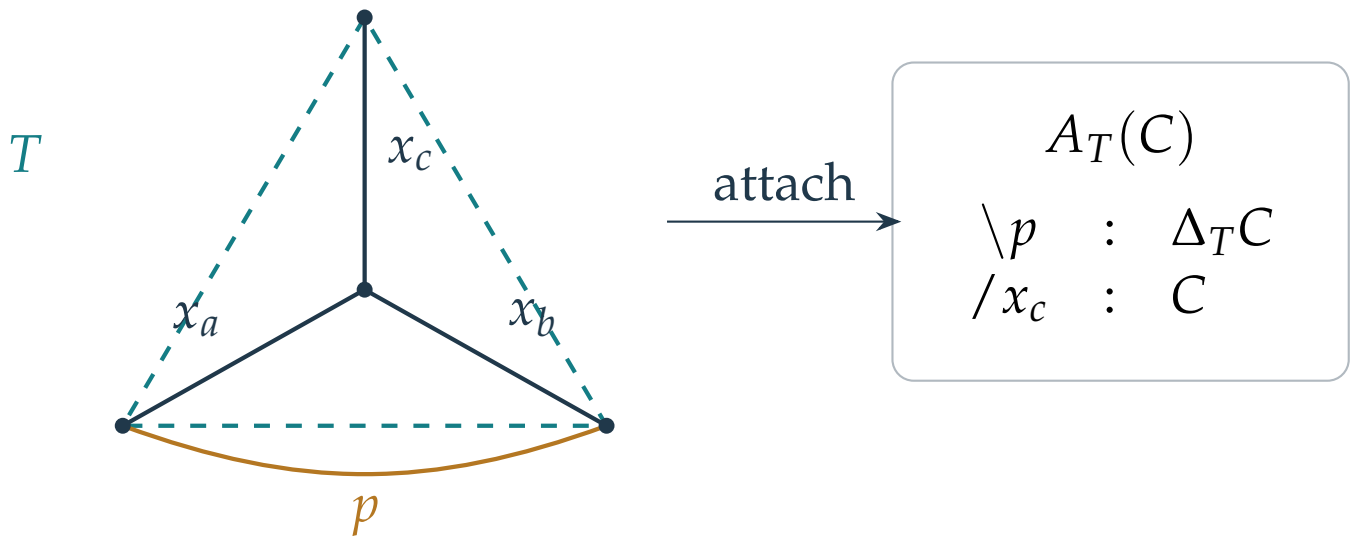
\begin{figure}[ht]
\centering
\begin{tikzpicture}[font=\small,>=Stealth]
 \coordinate (a) at (0,1.8);
 \coordinate (b) at (-1.6,-.9);
 \coordinate (c) at (1.6,-.9);
 \coordinate (o) at (0,0);
 \draw[Teal,dashed,thick] (a)--(b)--(c)--cycle;
 \draw[Ink,thick] (o)--(a) node[midway,right] {$x_c$};
 \draw[Ink,thick] (o)--(b) node[midway,above left] {$x_a$};
 \draw[Ink,thick] (o)--(c) node[midway,above right] {$x_b$};
 \draw[Amber,thick] (b) to[bend right=20] node[below] {$p$} (c);
 \foreach \v in {a,b,c,o}{\fill[Ink] (\v) circle (1.5pt);}
 \node[Teal] at (-2.25,.9) {$T$};
 \node[draw=Ink!35,rounded corners,inner sep=9pt,align=center]
    (test) at (5.0,.45) {$A_T(C)$\\[5pt]
    $\begin{array}{ccl}\setminus p&:&\Delta_TC\\/x_c&:&C\end{array}$};
 \draw[->,Ink] (2.0,.45)--(3.55,.45)
    node[midway,above] {attach};
\end{tikzpicture}
\caption{The seven-element regular tester. The dashed triangle is the
port removed in the sum. Its four exterior elements retain both
$C$ and $\Delta_TC$ as minors, so this single attachment tests every
regular attachment.}
\label{fig:regular-tester}
\end{figure}

\begin{corollary}[Simultaneous regular attachments]
\label{st:regular-multiport}
Let $T_1,\ldots,T_m$ be pairwise disjoint coindependent triangles
of a binary matroid $C$. Write $\Delta_XC$ for exchange at all
$T_i$ with $i\in X$, and let $A(C)$ attach the seven-element tester
at every $T_i$. For $3\le K\le\infty$,
\[
\begin{aligned}
 Q_{\le K}(A(C))
 &\iff Q_{\le K}(\Delta_XC)\quad\text{for every }X\subseteq[m]\\
 &\iff Q_{\le K}\text{ holds after every choice of regular
 attachments at the }T_i.
\end{aligned}
\]
Moreover,
\[
 |E(A(C))|=|E(C)|+m,\qquad r(A(C))=r(C)+m,
 \qquad\nu(A(C))=\min_{X\subseteq[m]}\nu(\Delta_XC).
\]
At a fixed degree $k\ge3$, the sufficient assumptions are
$Q_3(C)$ and $Q_k(\Delta_XC)$ for every $X\subseteq[m]$.
\end{corollary}
\begin{proof}
Disjoint triangle exchanges commute by
\eqref{st:disjoint-port-commutation}, and they preserve $Q_3$ by
Lemma~\ref{st:segment}. Apply
Theorem~\ref{st:regular-attachments} successively, retaining all
unprocessed ports. At each tester, the two minor operations in
\eqref{st:tester-minors} are supported on its four new exterior
elements. They therefore commute at different ports and give every
$\Delta_XC$ as a minor of $A(C)$. This proves both implications,
the fixed-degree assertion, and the formulas.
\end{proof}

\section{Split matroids: retaining a common basis}\label{st:section-split}

Project a tuple to its first basis. Its complement must pack $k-1$
bases, so the image consists of the common bases of
\[
                              M\quad\text{and}\quad((k-1)M)^*.
\]
The second matroid also has separated split inequalities, which connect
the first entries. Common retention lifts each edge to one symmetric
exchange, giving induction on the number of positions.

An elementary split presentation of rank $r$ has
\begin{equation}\label{st:split-presentation}
 \mathcal I=\{I:|I|\le r,\ |I\cap F_i|\le r_i\},\qquad
 |F_i\cap F_j|\le r_i+r_j-r\quad(i\ne j),
\end{equation}
and rank $r(X)=\min\{r,|X|,\min_i(r_i+|X-F_i|)\}$.
Let $\mathcal P$ consist of matroids whose simplifications have elementary
split components. This class contains every split matroid and is closed
under minors and parallel expansion \cite{ds:BercziSplit}.

\begin{lemma}[Cardinality layers and separated quotas]\label{st:basis-layers}
\label{st:cardinality-layer}\label{ds:basis-layers}\label{st:separated-quotas}\label{ds:split-sc-separated-quotas}
For connected $M$, every nonempty ordinary basis-graph layer
$\mathcal B_p(M,S)=\{B:|B\cap S|=p\}$ is connected. For arbitrary $M$, its components are exactly the prescribed vectors $(|B\cap S\cap E_i|)_i$ on the components $E_i$ of $M$.
If $M$ has rank $r$ and $|X_i\cap X_j|\le c_i+c_j-r$, its quota-restricted basis graph is connected whenever each nonempty boundary layer $\mathcal B_{c_i}(M,X_i)$ is connected. In particular this holds for connected $M$.
\end{lemma}
\begin{proof}
Induct simultaneously on $|E|$. Disconnected layers are products. For connected $M$, put
\[
 \ell=r-r(E-S),\quad u=r(S),\qquad \ell\le p\le u.
\]
Endpoint layers are products of restriction and contraction basis graphs. For $\ell<p<u$, choose $e\in S$ and use duality so that $M\setminus e$ is connected \cite[Proposition~2]{ds:BercziSplit}. Its avoiding layer is nonempty since $r(S-e)\ge u-1\ge p$.

Let $G_i$ be the components of $M/e$, with ranks $r_i$, $A_i=S\cap G_i$, and a containing class
\[
 B=e\cup\bigsqcup B_i,\qquad |B_i\cap A_i|=p_i,\qquad\sum p_i=p-1.
\]
If there is more than one component, $M_i=M|(G_i+e)$ is connected,
$r(M|G_i)=r_i+1$, and $e\in\cl G_i$; otherwise $G_i$ would give a rank separation of $M$. The feasible count intervals for $M_i/e$ and $M_i\setminus e$ satisfy
\[
 L_i\le\ell_i+1\le p_i+1,\qquad p_i\le u_i\le U_i,
\]
where
\[
 \begin{aligned}
 \ell_i&=r_i+1-r((G_i-A_i)+e),&u_i&=r(A_i+e)-1,\\
 L_i&=r_i+1-r(G_i-A_i),&U_i&=r(A_i).
 \end{aligned}
\]
If every $p_i+1$ were infeasible on $G_i$, then $p_i=U_i=u_i$ for all $i$, giving
$p=1+r_{M/e}(S-e)=r_M(S)=u$. Choose an index where it is feasible. Induction in the smaller $M_i$ connects $e+B_i$ to a basis on $G_i$ of count $p_i+1$. Stop when $e$ first leaves and keep the other $B_j$ fixed; the new basis on $G_i$ spans $e$, so the resulting union is an $M$-basis in the same layer.
If $M/e$ is connected, its containing layer is connected. The graph on all bases using exchanges of $e$ is connected \cite[Theorem~2]{ds:FigueroaRiveraCampo}. Along a path between the containing and avoiding layers, the first crossing of $|B\cap(S-e)|$ from $p-1$ to $p$ exchanges $e$ for an $S-e$ element. It joins the two layers.

For the quota assertion, a basis cannot violate two quotas, and adjacent bad bases cannot violate different ones: either gives $|X_i\cap X_j|\ge c_i+c_j+1-r$. A bad component therefore violates one quota $i$, and its good neighbours lie in the boundary layer. Every basis of that layer satisfies all other quotas since
\[
 |B\cap X_j|\le r-c_i+|X_i\cap X_j|\le c_j.
\]
Replace each bad segment of an ordinary basis path by a path in this connected layer.
\end{proof}

\begin{lemma}[Split repair]\label{st:split-repair}
For $M\in\mathcal P$, two feasible one-element deletions on $kr+1$ labelled elements admit partitions sharing $k-1$ entire bases. A prescribed feasible partition can be repaired after the one-point support change by modifying at most three original rows.
\end{lemma}
\begin{proof}
For a simple elementary split parent, \eqref{st:split-presentation} gives
\[
 C\text{ circuit},\ |C|\le r
 \Longrightarrow C\subseteq F_i,\ |C|=r_i+1,\ \cl C=F_i;
 \qquad M|F_i,\ M/F_i\text{ uniform}.
\]
Indeed all other rank terms exceed $|C|$, because $|F_i\cap F_j|\le r_i+r_j-r$. Also every $r$-set tight on $F_i$ is a basis:
$|B\cap F_j|\le r-r_i+|F_i\cap F_j|\le r_j$.
In a parallel expansion, a proper flat $H\supseteq\widehat F_i$ has exactly $r(H)-r_i$ exterior parallel classes.

Suppose $M-a=B_0\sqcup\cdots\sqcup B_{k-1}$, with $b\in B_0$ and $B_0$ avoiding the class of $a$. If $B_0-b+a$ fails, its fundamental support gives
\[
 a\in F,\ b\notin F,\ r(F)=d,\ |B_0\cap F|=d,\qquad |F|\le kd.
\]
Some $j\ne0$ has $|B_j\cap F|\le d-1$. If $(B_0\cup B_j)-b+a$ were not two-base packable, a violating flat $H$ would satisfy
\[
 a\in H,\ b\notin H,\quad |B_0\cap H|=|B_j\cap H|=r(H),\quad F\subseteq H.
\]
But the exterior-class bound gives
$|B_j\cap H|\le(d-1)+(r(H)-d)=r(H)-1$, a contradiction.
Thus one or two rows suffice after avoiding the class of $a$.

It remains to prove the two-deletion statement at $k=2$. The holes lie in one component; other components retain fixed pair partitions. A doubled class $\{c,d\}$ avoiding both holes reduces to $(M/c)\setminus d$; lift its common basis with $c$ and its two remaining bases with $d$. Induct on rank until only the hole classes $\alpha,\beta$ may be doubled.

Write $S$ for the simplification after this reduction, and let
$\alpha,\beta$ denote its points underlying the hole classes.
The complementary-pair graph of an elementary split matroid $N$
is connected, also with a prescribed element $b$ kept in the first
part: after deleting $b$ from that part, its vertices are the common
bases of
\[
                              N/b,\qquad(N\setminus b)^*.
\]
For connected $N$, both are elementary split and at least one is
connected. Lemma~\ref{st:separated-quotas} applies; direct sums give
the componentwise assertion.

Whenever a replacement fails, it spans a presentation flat $F$ of
rank $f$. The following cases use a pair path until the indicated
count first drops from $f$ to $f-1$. Inserting the missing point
then gives an $F$-tight basis.

\emph{Neither hole class is doubled.} Start with a pair $(A,B)$ in
$M-a$, where $b\in A$. The failure conditions are
\[
 a\in F,\quad b\notin F,\qquad
 |A\cap F|=f,\quad |B\cap F|\le f-1.
\]
Exchange $b$ with the other part and reverse the pair. This gives
another pair with $b$ first and with first-part count at most $f-1$.
Use the fixed-$b$ path to its first count drop. The two partitions
then share the other part $\widehat B$.

\emph{Only the class of $a$ is doubled.} Feasibility after deleting
$b$ gives a complementary pair $(R,D)$ in $(S/\alpha)\setminus\beta$.
The corresponding conditions in $S$ are
\[
 \beta\in F,\quad\alpha\notin F,\qquad
 |R\cap F|=f,\quad|D\cap F|\le f-1.
\]
Follow $(R,D)$ to $(D,R)$. At the first count drop, and with
$\bar a$ denoting the retained copy of $\alpha$, the required
partitions are
\[
 (\widehat D+\bar a,\widehat R+b),\qquad
 (\widehat D+\bar a,\widehat R+a).
\]

\emph{Both hole classes are doubled.} Start with a pair $(U,R)$
in $S/\beta$, with $\alpha\in U$. Here
\[
 \alpha\in F,\quad\beta\notin F,\qquad
 |R\cap F|=f,\quad|U\cap F|\le f-1.
\]
The last inequality follows from feasibility after deleting $b$,
which gives $|F|+1\le2f$. Exchange $\alpha$ and reverse the pair,
then use the fixed-$\alpha$ path. With retained copies $\bar a,\bar b$,
the two resulting partitions are
\[
 \begin{aligned}
 &((\widehat U-\alpha)+\bar a+\bar b,\widehat R+b),\\
 &((\widehat U-\alpha)+\bar a+\bar b,\widehat R+a).
 \end{aligned}
\]
Their common part lifts a basis of the indicated contraction.
Parallel holes themselves allow direct replacement. This proves the
two-row claim in every case.

For arbitrary $k$, if $B_0$ contains a parallel copy of $a$, exchange it with a row $B_h$ avoiding that class; such a row exists because feasibility bounds the class by $k$. The local one/two-row repair then applies. In the two-row case use the proved $k=2$ deletion result on $B_0\cup B_j+a$, retaining one basis there and the other $k-2$ rows. For prescribed repair the only touched rows are $0,h,j$, so at most three.
\end{proof}

\begin{theorem}[Full indexed White for split matroids]\label{st:split}\label{ds:split-white}
Every $M\in\mathcal P$ has $S$, including all paving and copaving matroids. For an occurrence expansion $M$ of an elementary split matroid with $|E|=kr$ admitting $k$ bases and every parallel class of size at most $k-1$, the matroid $((k-1)M)^*$ is elementary split of rank $r$.
\end{theorem}
\begin{proof}
Put $q=k-1$. With expanded split flats $\widehat F_i$, the rank formula and the multiplicity bound give
\[
 E-B\text{ is }q\text{-base packable}
 \iff |(E-B)\cap\widehat F_i|\le qr_i\quad(\forall i).
\]
For sufficiency, if $A\subseteq E-B$ has parent support $U$, use
\[
 |A|\le qr,\quad |A|\le q|U|,\quad |A|\le q(r_i+|U-F_i|),
\]
then matroid union. Put $n_i=|\widehat F_i|$, $t_i=n_i-qr_i>0$, $X_i=E-\widehat F_i$, $c_i=r-t_i$. The bases of $(qM)^*$ are exactly $r$-sets with $|B\cap X_i|\le c_i$, and
\[
 |X_i\cap X_j|
 =kr-n_i-n_j+|\widehat F_i\cap\widehat F_j|
 \le kr-n_i-n_j+q(r_i+r_j-r)=c_i+c_j-r.
\]
These are elementary split quotas, with their feasibility given by the given packing. Lemma~\ref{st:separated-quotas} connects complementary bases when $M$ is connected. A saturated parallel class of size $k$ factors its complementary-basis graph as
$K_k\square G(M/C)$; induct on rank. Direct sums give products.

We now prove $S_k$ by induction on $k$. The case $k=1$ is immediate.
Over a fixed feasible first basis, the remaining $k-1$ positions
connect by induction in the corresponding restriction of $M$.
For adjacent first bases $I+a$ and $I+b$, apply
Lemma~\ref{st:split-repair} to $M|(E-I)$. Their completions can be
chosen to retain $k-2$ whole bases. The two remaining bases necessarily
have the form $D+b$ and $D+a$, since their multiset difference is
$b-a$. Hence the first-basis edge lifts to
\[
 (I+a,D+b,B_3,\ldots,B_k)
 \xrightarrow{\ a\leftrightarrow b\ }
 (I+b,D+a,B_3,\ldots,B_k).
\]
The fibres over first bases are connected, and every edge of the
connected first-basis graph has this symmetric lift. This proves $S_k$.

Polarizing repeated occurrences stays in $\mathcal P$, and projection
gives arbitrary multiplicities. A paving matroid of rank at least
three has a split presentation by its nontrivial hyperplanes: each
has rank $r-1$, and two distinct ones intersect in at most $r-2$
elements. Rank two reduces by parallel simplification, and duality
gives the copaving assertion.
\end{proof}

\begin{figure}[ht]
\centering
\begin{tikzpicture}[font=\small,>=Stealth]
\node (a) at (0,1.2) {$I+a$};
\node (b) at (4.5,1.2) {$I+b$};
\node (c) at (0,.2) {$D+b$};
\node (d) at (4.5,.2) {$D+a$};
\node (e) at (0,-.9) {$B_3,\ldots,B_k$};
\node (f) at (4.5,-.9) {$B_3,\ldots,B_k$};
\draw[->,Blue,thick] (a)--node[above]{first-basis edge}(b);
\draw[->,Blue,thick] (c)--node[above]{the reverse exchange}(d);
\draw[Teal,thick] (e)--node[above,text=Teal]{retained bases}(f);
\end{tikzpicture}
\caption{A first-basis edge lifts to one symmetric exchange.
The retention lemma gives the same remaining $k-2$ bases at both
endpoints; induction connects all choices of those completions.}
\end{figure}
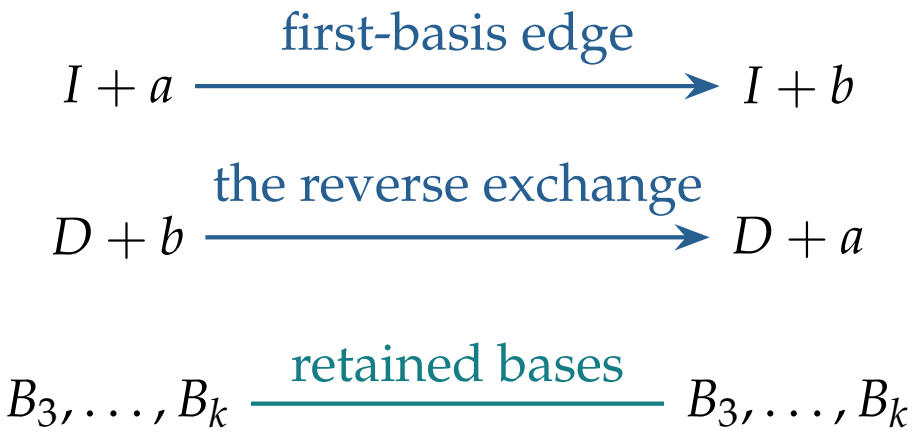

\section{Spikes and binary Rayleigh matroids}\label{st:section-binary}

\begin{theorem}[Full indexed White for every spike]\label{st:spikes}\label{st:all-spikes}
Every tipped or tipless spike has $S$, as do its minors, duals, and arbitrary direct and $2$-sums with such matroids and regular matroids.
\end{theorem}
\begin{proof}
Let $G_r=K_{2,r}+ab$, with
$t=ab$, $x_i=av_i$, $y_i=bv_i$, $L_i=\{x_i,y_i\}$. The transversal presentation
\[
 E(G_r),L_1,\ldots,L_r
\]
has precisely the spanning-tree bases
\[
 t+\{z_1,\ldots,z_r\},\qquad
 L_i+\{z_j:j\ne i\},\qquad z_j\in L_j.
\]
Hence $M(G_r)$ is transversal, and
\begin{equation}\label{st:free-spike}
 F_r=\operatorname{Tr}_r M(G_r)
\end{equation}
is strongly base-orderable, since transversal matroids and their truncations have that property \cite{BercziSchwarczSBO}. Its small circuits are $t+L_i$ and $L_i+L_j$, and every leg transversal is a basis; thus it is the free tipped spike \cite[Section~1.5]{ry:Oxley}. Strong base orderability gives $I=J$ \cite{LasonMichalek2014} and reverses every ordered pair by successive matched exchanges, so $S(F_r)$.
Every tipped spike reaches $F_r$ by relaxing its transversal circuit-hyperplanes \cite{ry:Oxley}; apply Theorem~\ref{at:single-basis} at each step. Delete the tip for tipless spikes, and use elementary closure for the other operations.
\end{proof}

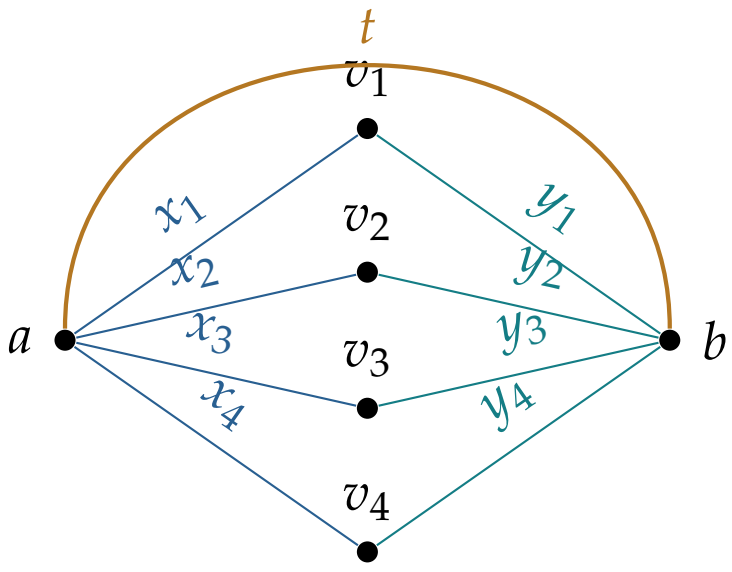
\begin{figure}[ht]
\centering
\begin{tikzpicture}[font=\small,point/.style={circle,fill,inner sep=1.4pt}]
\node[point,label=left:$a$] (a) at (-2,0) {};
\node[point,label=right:$b$] (b) at (2,0) {};
\foreach \i/\yy in {1/1.4,2/.45,3/-.45,4/-1.4}{
 \node[point,label=above:$v_{\i}$] (v\i) at (0,\yy) {};
 \draw[Blue] (a)--node[pos=.45,above,sloped]{$x_{\i}$}(v\i);
 \draw[Teal] (v\i)--node[pos=.55,above,sloped]{$y_{\i}$}(b);
}
\draw[Amber,thick] (a) .. controls (-2,2.4) and (2,2.4) .. node[above]{$t$}(b);
\end{tikzpicture}
\caption{The free rank-$r$ tipped spike is the rank-$r$ truncation of this graphic matroid. Its transversal presentation has one slot for each leg and one unrestricted slot. The picture shows $r=4$.}
\end{figure}

\begin{theorem}[Binary excluded minors and Rayleigh matroids]\label{st:binary}\label{thm:main-excluded-indexed}
Every binary matroid with no $P_9$ or $P_9^*$ minor has full indexed White. In particular this holds for every binary Rayleigh matroid, equivalently every binary matroid with no $S_8$ minor, and for every binary matroid with no $M(W_4)$ minor. Every max-flow min-cut matroid and its dual also have $S$.
Every binary counterexample to $S$ or $Q$ has both an $S_8$ minor and an $M(W_4)$ minor, and a minor with a pair of element indicators of covariance $1/144$ under the uniform basis measure.
\end{theorem}
\begin{proof}
The nonregular $3$-connected members of $\operatorname{EX}(P_9,P_9^*)$ are \cite{OxleyNoWheel,KinganNoWheel}
\[
 F_7,F_7^*,Z_r,Z_r^*,Z_r\setminus y_r,Z_r\setminus t
 \quad(r\ge4).
\]
Here $Z_r$ has $t=\mathbf1,x_i=e_i,y_i=e_i+\mathbf1$, and $Z_3=F_7$. Theorems~\ref{st:regular} and~\ref{st:spikes}, followed by $1$- and $2$-sum decomposition, give $S$.

In binary coordinate notation,
\[
 P_9=[1,2,4,8,14,13,11,15,3],\qquad S_8=P_9\setminus3.
\]
The matrix $S_8=[I_4\mid A]$ has $A=A^{\mathsf T}$, so $S_8$ is self-dual. Thus both forbidden nine-element minors contain $S_8$. Choe--Wagner's characterization \cite[Theorem~3.8]{ChoeWagner}
\[
 M\text{ binary Rayleigh}\iff M\text{ has no }S_8\text{ minor}
\]
proves the claim, strictly: $S_8$ itself belongs to $\operatorname{EX}(P_9,P_9^*)$.
Deleting column $1$ from $P_9$ leaves spokes $11,15,13,3$ and consecutive sums $4,2,14,8$, so $P_9\setminus1\cong M(W_4)$. The wheel is self-dual. Seymour's max-flow min-cut decomposition uses only $1$- and $2$-sums of regular matroids and $F_7$ \cite{SeymourMFMC}.

Finally, the $S_8$ calculation in Lemma~\ref{ry:lem-obstructions}
gives the asserted covariance $1/144$ for the pair represented here
by $e=15,f=8$.
\end{proof}

\section{Binary quads and regular--spike trees}\label{st:section-quads}

\begin{theorem}[Trees of regular matroids and binary spikes]\label{st:regular-spike-tree}
Place regular matroids and binary spikes at the vertices of a finite tree, with coindependent triangle interfaces pairwise element-disjoint within each piece. The triangle sum has $Q$. This conclusion survives minors, duality, direct and $2$-sums, and series and parallel extensions. It also passes from $M\setminus p$ and $M/p$ to a binary matroid $M$ whenever $p$ belongs to a quad and both minors have $Q$.
\end{theorem}

The same fixed-profile lift applies to a Fano leaf. Its four exterior
points make the remaining profile problem explicit: all-line profiles
have parity constraints, while a singleton part gives the missing
unit intermediates. The resulting deletion--contraction theorem will
prove quadratic generation for Larson's matroid.

Identify the Fano exterior with $V=\{0,1,2,3\}$. Then
\begin{equation}\label{st:fano-roles}
\begin{gathered}
 F=\binom V3,\qquad Z=\binom V1,\qquad L=\binom V2,\qquad Q_i=L-A_i,\\
 A_1=\{01,23\},\qquad A_2=\{02,13\},\qquad A_3=\{03,12\}.
 \end{gathered}
\end{equation}
Strings denote subsets, and a repeated point in a multiset means distinct parallel occurrences.

\begin{lemma}[Fano allocations]\label{st:fano-allocations}
\label{cor:fano-fixed-core-all-length}\label{prop:fano-all-line-profiles}
The following hold in every length.
\begin{enumerate}[label=\textup{(\roman*)}]
\item Prescribed roles in $\{F,Z,Q_1,Q_2,Q_3\}$ connect cubically. In at most three rows, one free line role with the other roles in $\{Z,Q_i\}$, or in $\{F,Q_i\}$, connects quadratically. Every $(F,Q_i,Z)$ fibre connects quadratically.
\item In a binary Fano attachment, all global lifts of a fixed indexed core exterior allocation connect quadratically, without a hypothesis on the core.
\item For an all-line multiset $\sum w_i=2d$, its exact profiles are
\[
 \sum b_i=d,\qquad b_i\ge|\delta_i|,\quad b_i\equiv\delta_i\pmod2,
 \qquad \delta_i=w_0+w_i-d.
\]
Adding coordinate caps leaves a set connected by double transfers.
\item A full/zero core pair admits a global normalization to lines on both sides. A source completion of $d\le k$ markers admits marker-preserving normalization to $d$ line rows and $k-d$ full rows.
\end{enumerate}
\end{lemma}
\begin{proof}
\emph{Slot cycles.} Split each $Q_i$ into its two bipartition slots; their six neighbourhoods are the edges of $K_4$. A zero row is an unrestricted positive slot, and a full row is its unrestricted missing-point negative slot. Subtracting $f\mathbf1$ encodes point multiplicities as fixed divergences in
\[
 \{\text{positive slots}\}\longrightarrow V\longrightarrow
 \{\text{negative slots}\}.
\]
Differences decompose into signed simple cycles. Chorded cycles split by
\[
 M_1M_2\longleftrightarrow xM_1N_2\longleftrightarrow N_1N_2
 \quad\text{for relations }xM_1-N_1,\ M_2-xN_2.
\]
An induced cycle through an unrestricted slot has length four. The others have length four, six or eight. An eight-cycle uses complementary neighbourhood pairs of two $Q_i$ roles; same-role slot swaps place the active slots in two rows, where its rotation is quadratic. Thus only six-cycles can need three rows.

With the first row free, a six-cycle has endpoints
\[
 (\{a,\ell\},\{b,u\},\{c,v\})
 \longleftrightarrow(\{b,\ell\},\{c,u\},\{a,v\}),
 \quad \ell\in\{c,d\},\ u\in\{a,d\},\ v\in\{b,d\}.
\]
If $\ell=d$, exchange $a,c$ between rows $1,3$, then $c,b$ between rows $1,2$. If $\ell=c$, first reach $(ab,cu,cv)$, then replace rows $1,3$ by $bc,av$. The constrained bipartitions remain valid. Complementation gives the full-side case.

For $(F,Q_i,Z)$ write the allocation as missing point $f$, pair $q$, singleton $z$, with multiplicity $\mathbf1-e_f+\mathbf1_q+e_z$. A multiplicity zero fixes $f$; a multiplicity three fixes $z$. Otherwise $w=(2,2,1,1)$, with doubled points $a,b$. If $ab\in Q_i$, the states $q=ab,f=z$ connect and every other state shares one of their full rows. If $ab\notin Q_i$, the bipartition is $ab|cd$, and the four states are
\[
 f\in\{c,d\},\quad z\in\{a,b\},\quad q=\{f\}\cup(\{a,b\}-z).
\]
Equal $f$ or equal $z$ gives a connected four-cycle.

\emph{Fixed core.} Six-cycles involving three line rows have three distinct core states. At either endpoint at most one row-pair has equal leaf edges; choose a pair whose edges are distinct at both ends. Fuse its distinct core states deterministically to full/zero. Any two distinct affine edges repartition into a triple and singleton. Both endpoints now lift the same $(F,Q_i,Z)$ core allocation, which connects by the preceding paragraph. Reverse the fusions. This handles every slot cycle and proves (ii). The cubic role bound itself is sharp: for roles $(Q_1,Q_2,Q_3)$ and total $(2,2,1,1)$ the states
\[
 (02,01,13),\ (13,01,02);\qquad
 (03,12,01),\ (12,03,01)
\]
form two quadratic edges.

\emph{Profiles.} Let $p_i,q_i$ count the edge $0i$ and its complementary edge. Then
\[
 p_i-q_i=\delta_i,\quad p_i+q_i=b_i,\qquad
 p_i=(b_i+\delta_i)/2,\quad q_i=(b_i-\delta_i)/2.
\]
Nonnegative integrality gives (iii); writing $b_i=|\delta_i|+2z_i$ reduces capped connectivity to unit transfers in a fixed-sum integer box.

\emph{Normalization.} A Fano full/zero multiset is either $2a+b+c$,
admitting distinct states, or $a+b+c+d$, admitting every equal-state
pair. In Lemma~\ref{st:boundary-calculus}'s binary alternative, distinct
pairs match across unequal labels; an arbitrary equal pair uses the
third label. This gives the global quadratic. Source normalization is
Lemma~\ref{st:marker-counts}.
\end{proof}

\begin{figure}[ht]
\centering
\begin{tikzpicture}[font=\small,point/.style={circle,fill,inner sep=1.2pt}]
\foreach \j/\x/\profile in {1/0/{(2,0,0)},2/3.7/{(1,1,0)},3/7.4/{(0,2,0)}}{
 \begin{scope}[xshift=\x cm]
 \node[point,label=above left:$0$] (a\j) at (0,1) {};
 \node[point,label=above right:$1$] (b\j) at (1.2,1) {};
 \node[point,label=below left:$2$] (c\j) at (0,0) {};
 \node[point,label=below right:$3$] (d\j) at (1.2,0) {};
 \node at (.6,-.65) {$b=\profile$};
 \end{scope}
}
\draw (a1)--(b1) (c1)--(d1);
\draw (a2)--(b2) (a2)--(c2);
\draw (a3)--(c3) (b3)--(d3);
\draw[Amber,thick] (a1) circle (3.4pt) (d2) circle (3.4pt) (a3) circle (3.4pt);
\draw[->,Blue,thick] (1.8,.5)--(3,.5);
\draw[->,Blue,thick] (5.5,.5)--(6.7,.5);
\end{tikzpicture}
\caption{A singleton part, marked by a circle, gives the unit
intermediate between two all-line profiles. The leaf allocations are
$(01,23;0)$, $(01,02;3)$ and $(13,02;0)$, all with multiplicity
$(2,1,1,1)$. The proof synchronizes their core completions.}
\label{fig:fano-zero-bridge}
\end{figure}
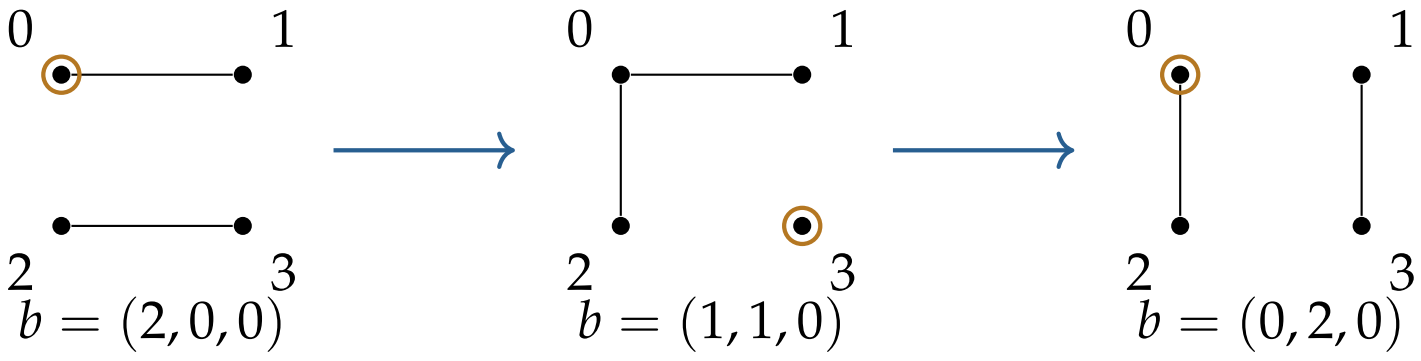

\begin{lemma}[Connecting Fano profiles]\label{st:fano-profiles}
Fix a length-$k$ fibre of $C\oplus_TF_7$ with core deficiency $d\le k$.
Assume that every feasible completed-core fibre is quadratically
connected. All balanced profiles lie in one global quadratic component
in each of the following cases:
\[
 d<k;\qquad d=k\ge5;\qquad
 d=k=4\text{ and }Q_3(C\oplus_TF_7).
\]
\end{lemma}
\begin{proof}
Fixed profiles connect by Lemmas~\ref{st:fixed-profile} and~\ref{st:fano-allocations}. A transfer of $q$ marks $i\to j$ retaining $q$ marks of third type $h$ connects their components by Lemma~\ref{st:boundary-calculus}: the common contraction rows accept $\{i,h\}$ or $\{j,h\}$.

\emph{A zero affine row is present.} The case $d=0$ is fixed-profile
connectivity. For $d=1$, the proof of Lemma~\ref{st:one-unit} uses
exactly the assumed completed-core paths; $F_7$ has $Q$ by
Theorem~\ref{st:spikes}. For $d\ge2$, marker-preserving normalization
gives \eqref{st:cap-deficits}. Rigid caps $\sum n_i=d$ match every
profile to one fixed core. Otherwise use the role list
$Q_1^{n_1}Q_2^{n_2}Q_3^{n_3}L^{d-\sum n_i}Z^{k-d}$.
Its cubic paths come from Lemma~\ref{st:fano-allocations}. One-line support is a singleton or all states: on a zero background any two positive types form a pair, and a support of at least three types meets every matching. For two lines and one zero, the complete nontrivial profile table is
\[
\begin{array}{c|c}
w&\text{profiles, up to relabelling}\\\hline
(3,2,0,0)&2e_i\\
(3,1,1,0)&e_i+e_j\\
(2,2,1,0)&2e_i,\ e_i+e_j,\ e_i+e_h\\
(2,1,1,1)&\text{all six profiles}.
\end{array}
\]
These have coordinatewise unit intermediates and third-label alternatives. The unit-transfer argument in Lemma~\ref{st:profile-bridge} applies since every $U_i>0$. A two/three-line block changes by a double transfer, replacing two complementary edges; borrow a zero row, whose resulting multiset $(2,1,1,1)$ gives the unit intermediates in Figure~\ref{fig:fano-zero-bridge}. Thus every cubic step joins components.

\emph{All affine rows are lines.} Profiles connect by double transfers
$b'=b-2e_i+2e_j$. If $b_h\ge2$, use two-fold retention. Otherwise put $c=b-2e_i+2e_h$. Whenever $b_i\ge3$, in a marker-balanced core two $i$-marked rows share actual state $j$ or $h$. Assign the two complementary $i$ edges there and replace their matching by $j$ or $h$. This joins $b$ to $b'$ or $c$ with the same core, so the latter profile is source-feasible whenever used. Reverse the observation at $b'$ when $b_j\ge1$. For $k\ge5$ the possibilities exhaust as follows:
\[
\begin{array}{c|l}
b_i\ge3,\ b_j\ge1&\text{direct bridge or both meet at }c\\
b_i=2&b_j\ge2:\ \text{reverse observation; retain }b_j\text{ on }b\leftrightarrow c\\
b_j=0&b_i\ge4:\ \text{forward observation; retain }b_i-2\text{ on }c\leftrightarrow b'.
\end{array}
\]
The retained counts are at least two.

For $k=4$, the only transfers left by the same argument are, up to relabelling,
\[
 (2,1,1)\longleftrightarrow(0,3,1),\qquad
 (2,1,1)\longleftrightarrow(0,1,3).
\]
Use $w=(3,1,2,2)$ and intermediate source marker profile $a=(1,2,1)$, which lies in the cap box. Every source row can retain this affine part:
\[
\begin{array}{c|c|c|c}
\text{core state}&\text{part}&\text{residual multiplicity}&\text{only infeasible residual roles}\\\hline
W&0&(2,1,2,2)&\text{none among }FQQ,FFZ\\
0&013&(2,0,2,1)&ZQ_2Q_2\\
L_1,L_2&03&(2,1,2,1)&Q_2^3\\
L_3&02&(2,1,1,2)&Q_3^3.
\end{array}
\]
The residual profiles are obtained from the formula in Lemma~\ref{st:fano-allocations}; mixed extreme roles are filled by $023$ and the residual singletons. The marker profile excludes each listed failure: removing a zero, $L_1$, or $L_2$ core row leaves a marker $2$; an $L_3$ row leaves marker $3$. Hence adjacent $Q_4(C)$ states have lifts retaining one whole global basis. Global $Q_3$ connects the remaining rows. Ordinary triangle retention with the third marker attaches both exceptional endpoint profiles to these intermediate lifts. Interchange labels $2,3$ for the second edge.
\end{proof}

\begin{lemma}[Cubic Fano attachment]\label{st:fano-cubic}\label{thm:binary-fano-cubic}
For binary $C$ with coindependent $T$, $Q_3(C)$ implies $Q_3(C\oplus_TF_7)$.
\end{lemma}
\begin{proof}
Contracting one exterior point gives $C$, and deleting it gives $\Delta_TC$. A multiplicity zero or three therefore reduces to a minor fibre, using Lemma~\ref{st:segment}. Otherwise all four point multiplicities are one or two. The identity
\[
 (C\oplus_TF_7)^*=\Delta_T(C)^*\oplus_TF_7
\]
complements them to three; assume their total is at most six.

Totals four and five have core deficiency $d=1,2<3$.
Normalize by Lemma~\ref{st:fano-allocations}(iv), then apply
the zero-row case of Lemma~\ref{st:fano-profiles}.

At total six, write the multiplicities on $a,b,c,d$ as $(2,2,1,1)$, with states $ab,cd:i$, $ac,bd:j$, $ad,bc:h$. Normalize to three lines. Their only profiles are
\[
 3e_i,\qquad e_i+2e_j,\qquad e_i+2e_h.
\]
Each feasible profile gives one component by
Lemma~\ref{st:fixed-profile} and fixed-core connectivity.
For the source marker profile $e_i+e_j+e_h$, every source triple lifts and any chosen common row can retain the following affine part:
\[
\begin{array}{c|c}
\text{core row}&\text{retained affine part}\\\hline
\text{unmarked, state }W&a\\
\text{two markers, state }0&abc\\
\text{state }L_\ell,\ \ell\ne i&ab\\
\text{marker }s,\ \text{state }L_i&
ac\ (t=j)\text{ or }ad\ (t=h).
\end{array}
\]
In the last row $\{i,s,t\}=\{i,j,h\}$.
For unmarked/two-marked rows the remaining multiset admits every required line state. After $ab$, four distinct points admit a matching avoiding the other two core states or a full/zero split. In the last row the remaining line states are $i,t$, and their marks are $i,t$, so Hall matching holds; a zero/two-marker remainder instead uses the feasible full/zero split. Hence a core quadratic lifts with a common whole basis.

If actual core line states are not all equal, distinct markers match them by Hall. Otherwise all states are one $\ell\ne i$; let $t$ be the third label and use profile $e_i+2e_t$. The source box \eqref{st:caps} has $U_i=U_t=3$. If $U_\ell>0$, triangle retention between this profile and $e_i+e_j+e_h$ gives a common exterior allocation of types full/line/zero; its affine lifts connect by the $(F,Q_s,Z)$ case. If $U_\ell=0$, no core allocation has a zero row; all three rows must be lines of state $\ell$. Complete them by three parallel $i$ markers. The source path keeps one marker per row, and the pure affine profile $3e_i$ assigns freely. This connects the final case.
\end{proof}

Write
\[
 \nu(M)=\min\{k\ge3:Q_k(M)\text{ fails}\},
 \qquad\min\varnothing=\infty.
\]
A \emph{quad} is a four-element set that is both a circuit and a cocircuit.
\begin{theorem}[Fano attachment and the quad recurrence]\label{st:quad-recurrence}
\label{thm:binary-fano-all-length}\label{thm:quad-deletion-contraction-white}
For binary $C$ and coindependent $T$, put $M=C\oplus_TF_7$. Then
\[
 Q_3(M)\Longleftrightarrow Q_3(C)\Longleftrightarrow Q_3(\Delta_TC),
\]
and for every fixed $k\ge5$,
\[
 Q_k(M)\Longleftrightarrow Q_k(C)\ \text{and}\ Q_k(\Delta_TC).
\]
At $k=4$ the latter equivalence holds under $Q_3(M)$. Hence it holds for $Q_{\le K}$ for every $K\ge3$, including $K=\infty$.

If $p$ belongs to a binary quad of $M$, replace $C,\Delta_TC$ by $M/p,M\setminus p$ in every assertion. In particular
\[
 \nu(M)=\min\{\nu(M/p),\nu(M\setminus p)\}.
\]
The value is three exactly when both minor values are three. Every finite first obstruction of a binary matroid survives in a $3$-connected quad-free minor.
\end{theorem}
\begin{proof}
The Fano exterior columns $p,p+u,p+v,p+u+v$ show that contraction gives $C$ and deletion gives $\Delta_TC$, proving necessity. The cubic assertion follows from Lemmas~\ref{st:segment} and~\ref{st:fano-cubic}. For each remaining $k$, duality replaces $C$ by $\Delta_TC^*$ and $d$ by $2k-d$; assume $d\le k$. Lemma~\ref{st:fano-allocations} normalizes, Lemma~\ref{st:fixed-profile} connects each profile, and Lemma~\ref{st:fano-profiles} joins them. Its four-row exception is the only use of a lower-length hypothesis.

For a quad $D$ and $p\in D$, the complement spans a hyperplane $H$ and the four columns are
\[
 p,\ p+u,\ p+v,\ p+u+v,\qquad u,v\in H\text{ independent}.
\]
Contraction leaves the coindependent triangle $u,v,u+v$; the same representation is precisely the Fano attachment. The recurrence follows degree by degree. A minor minimal for first failure at degree $d$ still first fails there; the recurrence excludes quads, and elementary $1$-/2-sum closure forces $3$-connectivity.
\end{proof}

\begin{proof}[Proof of Theorem~\ref{st:regular-spike-tree}]
A one-piece tree is covered by Theorems~\ref{st:regular}
and~\ref{st:spikes}. Otherwise each nonregular spike piece is a leaf,
since any two spike triangles meet. Write
\[
 t=\sum e_i,\quad x_i=e_i,\quad y_i=e_i+t,\qquad
 T=\{t,x_r,y_r\}.
\]
Retain one or both members of each exterior leg and allow extra tip copies. If $q\ge2$ exterior legs are full, choose two, $i,j$. Their four columns form a quad: each triple is independent, their sum is zero, and the complement spans
$\langle t,e_h:h\notin\{i,j\}\rangle$, a hyperplane avoiding them. At $p=x_i$,
\[
 \begin{array}{c|c|c}
 &\text{change}&\text{full exterior legs}\\\hline
 \setminus p&\text{retain only }y_i&q-1\\
 /p&\text{delete coordinate }i,\ y_i\mapsto t'&q-1.
 \end{array}
\]
A remaining full leg spans the tip, so both children retain a coindependent port. At $q=1$, delete extra tip copies; only two legs are full, so the dual has rank at most three. Its rank-three simplification cannot be $F_7$: a parallel expansion of $F_7$ has no three-element cocircuit, while the original piece has its tip-leg triangle. Thus the dual is a parallel expansion of a restriction of $F_7\setminus e\cong M(K_4)$. This graph is planar, so the terminal piece is graphic. Restoring the extra tip copies preserves graphicness.

The reductions commute with the whole tree. In the pushout at
$W=\langle T\rangle$, factor spaces embed, and the quad complement has
\[
 \dim(H+V_C)=(r(N)-1)+r(C)-2=r(C\oplus_TN)-1.
\]
It avoids the four quad columns. Deletion removes the same column;
contraction takes the same quotient. Each replacement exterior spans
$W$, so deleting any disjoint unused port still leaves a spanning
exterior. Terminal trees of regular pieces are regular. Apply
Theorem~\ref{st:regular} there, then Theorem~\ref{st:quad-recurrence}
up every branch and elementary closure.
\end{proof}

\begin{corollary}[Exact spike attachment]\label{st:spike-attachment}
\label{cor:spike-attachment-criterion}
Let $C$ be binary with coindependent triangle $T$, let $r\ge3$, and
put $M=C\oplus_TZ_r$. For every $K\ge3$, including $K=\infty$,
\[
 Q_{\le K}(M)\iff Q_{\le K}(C)\text{ and }Q_{\le K}(\Delta_TC),
 \qquad
 \nu(M)=\min\{\nu(C),\nu(\Delta_TC)\}.
\]
In particular, $Q_3(M)\iff Q_3(C)$. More precisely, if $Q_3(C)$
holds, then for every fixed $k\ge3$,
\[
 Q_k(M)\iff Q_k(C)\text{ and }Q_k(\Delta_TC).
\]
For spike attachments at disjoint coindependent triangles
$T_1,\ldots,T_s$ of a binary core, write $\Delta_XC$ for exchanging
exactly the ports indexed by $X$. Then
\[
 \begin{aligned}
 Q_{\le K}(M)
 &\iff Q_{\le K}(\Delta_XC)\quad\text{for every }X\subseteq[s],\\
 \nu(M)&=\min_{X\subseteq[s]}\nu(\Delta_XC).
 \end{aligned}
\]
The same equivalence holds at a single length $k\ge3$ under $Q_3(C)$.
\end{corollary}
\begin{proof}
The port-preserving recursion above ends at graphic attachments.
Theorem~\ref{st:graphic-transfer} gives $Q_k$ at those leaves from
the two length-$k$ core hypotheses and $Q_3(C)$.
Theorem~\ref{st:quad-recurrence} propagates the conclusion upwards;
at length four the same recursion first gives $Q_3$.
Conversely, contract exterior legs and delete extra tip copies to
obtain the port-preserving minor $Z_3=F_7$.
Its attachment has minors $C$ and $\Delta_TC$.
Minor closure proves necessity, and taking each finite $K$ gives
the first-failure formula. Lemma~\ref{st:segment} gives the cubic
equivalence.

For several ports, the represented pushouts give
\[
 \Delta_{T_s}\bigl(C\oplus_{T_1}N_1\cdots\oplus_{T_{s-1}}N_{s-1}\bigr)
 \cong(\Delta_{T_s}C)\oplus_{T_1}N_1\cdots\oplus_{T_{s-1}}N_{s-1}.
\]
The spanning-exterior calculation above preserves unused ports.
Induct on $s$, applying the one-port equivalence to the two core
orientations. For the single-length assertion, every $\Delta_XC$
inherits $Q_3(C)$ by Lemma~\ref{st:segment}.
\end{proof}

\begin{corollary}[Mixed regular and spike attachments]
\label{new:mixed-attachments}
Let $C$ be binary, and let $T_1,\ldots,T_m$ be pairwise disjoint
coindependent triangles. At each $T_i$, attach either an arbitrary
regular matroid with coindependent port or a binary spike $Z_{r_i}$,
$r_i\ge3$. If
\[
                    Q(\Delta_XC)\qquad(X\subseteq[m]),
\]
then the resulting matroid has $Q$. More precisely, at a fixed
length $k\ge3$ it suffices that $Q_3(C)$ and every
$Q_k(\Delta_XC)$ hold.

The all-length hypothesis holds in particular if
\[
 |E(C)|\le11,\qquad\text{or}\qquad r(C^*)\le5,
 \qquad\text{or}\qquad r(C)+m\le5.
\]
These are assertions of arbitrary quadratic generation.
\end{corollary}
\begin{proof}
At a regular attachment use Theorem~\ref{st:regular-attachments};
at a spike attachment use Corollary~\ref{st:spike-attachment}.
Disjoint port exchanges commute, the unprocessed ports remain
coindependent, and Lemma~\ref{st:segment} propagates $Q_3$ to all
orientations. Induction on the ports therefore uses exactly the
displayed hypotheses.

Triangle--triad exchange preserves ground-set size and adds one rank,
so
\[
 |E(\Delta_XC)|=|E(C)|,\qquad
 r(\Delta_XC)=r(C)+|X|,\qquad
 r((\Delta_XC)^*)=r(C^*)-|X|.
\]
Each of the three numerical assumptions places every orientation
within rank or corank five. Apply Theorem~\ref{fr:rank-five}.
\end{proof}

\section{Larson's complete exchange defect}
\label{at:sec:larson}

For Larson's matroid \cite[Example~1.4]{Larson}, we prove quadratic
generation and determine exactly why symmetric-exchange generation
fails. The entire defect is one quadratic class annihilated by every
basis variable. Consequently every indexed fibre of length at least
three connects. All $2^{64}$ relaxations have the same behaviour.

In independent binary coordinates $a,b,c,u,v,w,z,h,\ell$, let $L$
have these eighteen columns, numbered consecutively by row:
\begin{equation}\label{at:eq:larson}
\begin{array}{c|llllll}
A&u&u+b&a+u+v&a+b+u+v&v&v+b\\
B&c+w+z&a+c+w+z&w&a+w&z&a+z\\
C&b+h+\ell&b+c+h+\ell&h&c+h&\ell&c+\ell.
\end{array}
\end{equation}
Set
\[
 B_0=\{1,2,3,7,8,9,13,14,15\},\qquad
 D_0=\{1,2,3,5,7,9,11,13,15\},
\]
and let $q_L=z_{B_0}z_{B_0^c}-z_{D_0}z_{D_0^c}$.

\begin{theorem}[Larson's defect and all circuit-hyperplane relaxations]
\label{at:larson}
For every commutative coefficient ring $A$,
\begin{equation}\label{at:eq:larson-defect}
 I_L=J_L+(q_L),\qquad I_L/J_L\cong A(-2),\qquad
 \mathfrak m(I_L/J_L)=0.
\end{equation}
The generator has multidegree $(2,\one_E)$.

\emph{The original matroid.} The ordered complementary-pair
fibre has exactly two components, of sizes $1728$ and $3840$, each
closed under reversal. The free associative
presentation has the same defect, annihilated on both sides. Thus
\[
 S_2(L)\text{ fails},\qquad S_k(L)\quad(k\ge3),
 \qquad J_L:z_B=J_L:\mathfrak m=I_L.
\]
\emph{All relaxations.} The matroid has exactly $64$ circuit-hyperplanes. Relaxing any
subfamily gives $2^{64}$ labelled matroids, representing at least
$27\,799\,997\,699\,818$ isomorphism classes, with the same complete defect and the
same indexed conclusions. Every member has a quadratically generated
toric ideal. Every member is a minor-minimal counterexample
to $S_2$ and to $S$. For a relaxed subfamily $\mathcal F$, the two
ordered complementary-pair components have sizes
$1728$ and $3840+2|\mathcal F|$.
\end{theorem}

\begin{proof}
We first establish quadratic generation, then identify and annihilate
the exceptional quadratic class.

\smallskip
\noindent\emph{Quadratic generation.}
The six-column block
\[
 u,u+d,v,v+d,s+u+v,s+d+u+v
\]
extended by $\{s,d,s+d\}$ is $Z_4$: the independent vectors
$u,v,s+u+v,s+d$ sum to $d$. Start with the graphic matroid of
$K_4$ in which the three edges at one vertex are doubled. Its
disjoint coindependent triangle ports are
\[
 \{a_A,b_A,a+b\},\quad
 \{c_B,a_B,c+a\},\quad
 \{b_C,c_C,b+c\}.
\]
Attach three copies of $Z_4$, taking
$(s,d)=(a,b),(c,a),(b,c)$. The resulting representation is
\eqref{at:eq:larson}, with
\[
 |E|=9+3(9-6)=18,\qquad r(L)=3+3(4-2)=9.
\]
Theorem~\ref{st:regular-spike-tree} gives $Q(L)$.

\smallskip
\noindent\emph{The exceptional pair fibre.}
For a nine-set $X$, let
$s(X)=\#\{i:|X\cap\{2i-1,2i\}|=1\}$.
Binary elimination in \eqref{at:eq:larson}, followed by the complete
single-exchange graph, gives
\[
\begin{array}{c|r}
\text{bases of }L&14848\\
\text{ordered complementary pairs}&5568\\
\text{component }s(X)=3&1728\\
\text{component }s(X)\in\{7,9\}&3840.
\end{array}
\]
Both components are closed under reversal, and $B_0,D_0$ belong to
different components. These finite data are reproduced by the
given exact certificate, which enumerates all nine-subsets and
all permissible exchanges. Every other pair fibre contracts a
common element or deletes an unused element, so
Theorem~\ref{fr:pair-eight} connects it. Therefore
\[
 (I_L/J_L)_2=A[q_L],\qquad Q(L)\Longrightarrow I_L=J_L+(q_L).
\]

\smallskip
\noindent\emph{Annihilation by every basis.}
Permuting the three legs in a six-point block, flipping an even
number of mates, and cycling the three blocks are automorphisms.
Their ten basis orbits exhaust all bases:
\[
 14848=5\cdot1728+5184+576+64+2\cdot192.
\] For each orbit representative $T$, the
certificate gives a path of three or four exchanges from
$z_Tz_Xz_{X^c}$ to $z_Tz_Yz_{Y^c}$, where the two complementary
pairs lie in opposite components. If $R_j$ is the unchanged basis
at step $j$, telescoping gives the explicit algebraic identity
\[
 z_T(z_Xz_{X^c}-z_Yz_{Y^c})
 =\sum_j z_{R_j}
       (z_{A_j}z_{B_j}-z_{A'_j}z_{B'_j})\in J_L.
\]
There are eight paths of length three and two of length four.
For example, put $T=D_0$, $X=B_0$, $Y=X^c$, and $T'=T-1+6$.
The first certificate is the indexed path
\[
\begin{aligned}
 (T,X,Y)&\xrightarrow[\text{rows }1,3]{1\leftrightarrow6}
             (T',X,Y-6+1)\\
 &\xrightarrow[\text{rows }2,3]{14\leftrightarrow11}
             (T',X-14+11,Y-6-11+1+14)\\
 &\xrightarrow[\text{rows }2,3]{8\leftrightarrow5}
             (T',T,(T')^c).
\end{aligned}
\]
The unchanged row at each step gives the coefficient in the
telescoping identity.

The automorphisms preserve both components because their sizes
differ. Hence the ten identities give $z_T[q_L]=0$ for every basis.
Pair-reversal closure puts every commutator in $J_L^{\rm nc}$, so
$R_L^{\rm nc}/J_L^{\rm nc}\cong R_L/J_L$. Thus the defect calculation
also proves the indexed and two-sided assertions. Multiplication by a basis monomial
is injective in the semigroup ring $A[L]$, proving the colon identities.

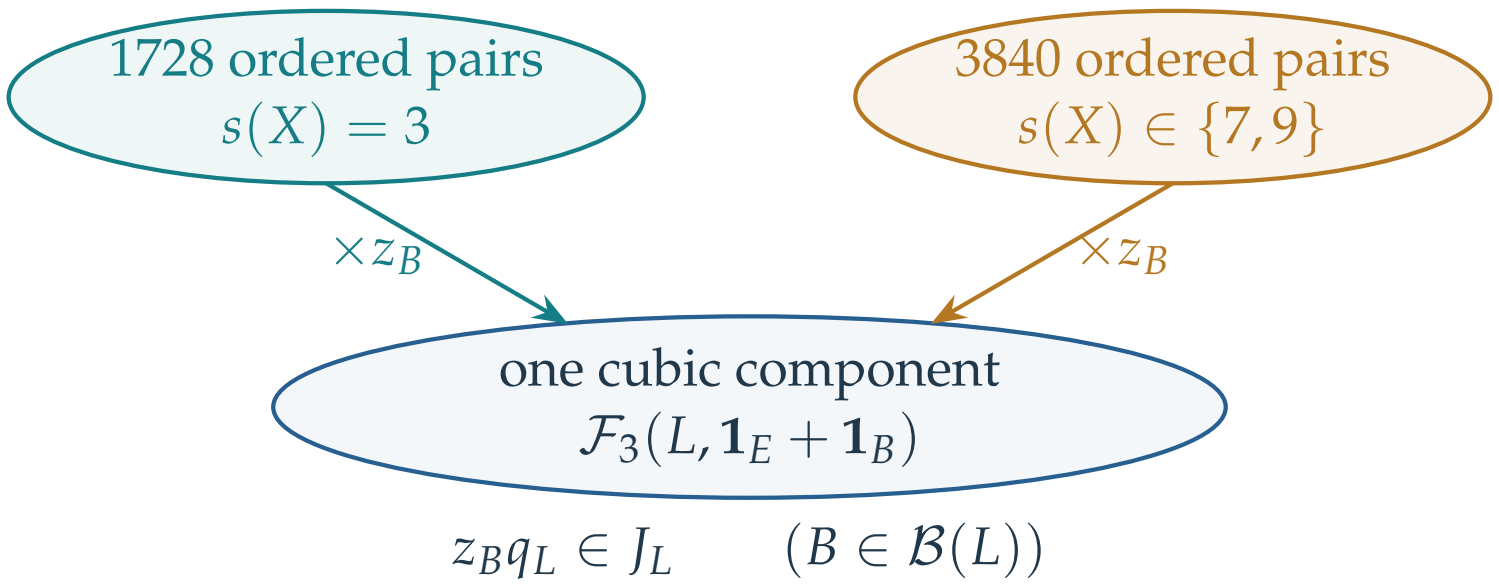
\begin{figure}[t]
\centering
\begin{tikzpicture}[>=Stealth,font=\small,x=1cm,y=1cm]
\draw[Teal,thick,fill=Teal!7] (-2.8,0) ellipse (2.1 and .57);
\draw[Amber,thick,fill=Amber!8] (2.8,0) ellipse (2.1 and .57);
\node[text=Teal,align=center] (left) at (-2.8,0)
 {$1728$ ordered pairs\\$s(X)=3$};
\node[text=Amber,align=center] (right) at (2.8,0)
 {$3840$ ordered pairs\\$s(X)\in\{7,9\}$};
\draw[Blue,thick,fill=Blue!5] (0,-2.05) ellipse (3.15 and .6);
\node[text=Ink,align=center] (cubic) at (0,-2.05)
 {one cubic component\\$\mathcal F_3(L,\one_E+\one_B)$};
\draw[->,Teal,thick] (-2.8,-.57)--(-1.2,-1.5)
 node[midway,left] {$\times z_B$};
\draw[->,Amber,thick] (2.8,-.57)--(1.2,-1.5)
 node[midway,right] {$\times z_B$};
\node[text=Ink] at (0,-3) {$z_Bq_L\in J_L\qquad(B\in\mathcal B(L))$};
\end{tikzpicture}
\caption{Multiplication by any basis variable joins the two pair
components in a cubic fibre. The ten basis-orbit representatives
require $32$ exchanges in total, giving the annihilator identities.}
\label{at:fig:larson-socle}
\end{figure}

\smallskip
\noindent\emph{All relaxations.}
Choose one column from each consecutive pair, with an odd number
of second choices in each six-point block. The block sums are
$a+b,a+c,b+c$. Internal coordinates force a dependence to use whole
selected blocks, and these three sums have exactly one dependence.
Thus the nine-set is a circuit. Its annihilating functional has
$f(a)=f(b)=f(c)=1$ and excludes every unchosen mate, so it is a
hyperplane. There are $4^3=64$ such sets.

Conversely, let $t$ count the blocks on whose mate-difference a
circuit-hyperplane functional is one. Those blocks contribute three
points and the others contribute an even number, so $t$ is odd.
If $t=1$, each other block contributes at most two points: two full
pairs would contain a four-circuit. This would give
\[
                         |H|\le3+2+2<9.
\]
Hence $t=3$, and the block dependence forces precisely the odd
choices already counted.

Distinct circuit-hyperplanes meet in at most $r-2$ elements, so
relaxing one such set preserves all the others. Apply
Theorem~\ref{at:single-basis} successively. It preserves the complete
defect, whose zero degree-three part forces every new variable to
annihilate it. Corollary~\ref{at:single-adjacent} preserves the free
associative defect as well.

For each relaxed $H$, the complementary even choices have block
sums $a,c,b$, so $H^c$ is an old basis. The new ordered pair vertices
are exactly $(H,H^c)$ and its reverse. Any exchange from either pair
has both outputs old: $H-e+f$ cannot be another circuit-hyperplane,
while $H^c-f+e$ either ceases to be a transversal or retains even
parity in two blocks. The resulting pair has $s=7$ or $9$.
Symmetric exchange therefore attaches each new vertex to the old
component of size $3840$, giving the stated sizes.

Every proper minor has $Q$ and at most seventeen
elements; its rank or corank is at most eight, so it has $S_2$ and
therefore $S$.

\smallskip
\noindent\emph{Counting isomorphism classes.}
Put $P_i=\{2i-1,2i\}$ for the nine legs. The private two coordinates
of each block force its three leg-selection parities to agree.
In a four-element dependence none can be odd, so its support
consists of two full legs. Legs in different blocks sum to two
distinct elements of $\{b,a,c\}$, which is nonzero. Thus the
four-circuit hypergraph is exactly
\[
 \mathcal C_4=
 \bigcup_{t=0}^{2}
 \{P_{3t+i}\cup P_{3t+j}:1\le i<j\le3\}.
\]
Relaxations preserve independence of every subset of cardinality
at most eight, so all members have this same hypergraph. Its
connected components recover the three blocks; intersections of
two distinct edges in a block recover its three legs. Every
isomorphism between family members therefore belongs to
$\operatorname{Aut}(\mathcal C_4)$, whose order is
\[
 |\operatorname{Aut}(\mathcal C_4)|
 =3!\,(3!\,2^3)^3=663552.
\]
Each isomorphism class meets the labelled family in at most this
many members. Hence the family represents at least
\[
 \left\lceil\frac{2^{64}}{3!\,(3!\,2^3)^3}\right\rceil
 =27\,799\,997\,699\,818
\]
isomorphism classes.
\end{proof}

\begin{corollary}\label{at:larson-fano}
Every relaxation $L_{\mathcal F}$ above has the fixed minor
\[
 L_{\mathcal F}/\{2,4,13,15,16,17\}
       \setminus\{1,3,6,14,18\}\cong F_7.
\]
Its toric ideal is quadratically generated and admits no quadratic
Gr\"obner basis for any monomial order, over every field. It is not
representable over a field of characteristic different from two.
Full indexed White is not preserved by $3$-sums.
\end{corollary}
\begin{proof}
Contracting the six indicated independent columns gives
\[
 h=\ell=b=c=u=0,\qquad v=a.
\]
The surviving columns $5,7,8,9,10,11,12$ are
\[
 a, w+z, a+w+z, w, a+w, z, a+z,
\]
the seven nonzero vectors of a binary three-space. No relaxed
circuit-hyperplane contains the contracted set, since that set
contains both mates $15,16$. The minor therefore persists.
A matroid-minor basis configuration is a face, and a Gr\"obner basis
restricts to each face. The no-quadratic-order theorem for $F_7$
\cite{BackmanEtAl2026,DeLoeraEtAl2026} gives the Gr\"obner assertion.
The characteristic restriction follows from the Fano minor.
Finally, the graphic and spike pieces used to construct $L$ all
have $S$, whereas $S_2(L)$ fails.
\end{proof}

\begin{corollary}[Nonrepresentable relaxations]\label{at:larson-nonrepresentable}
Let $\mathcal H$ be the set of $64$ circuit-hyperplanes of $L$.
For every $\mathcal F\subseteq\mathcal H$ with $0<|\mathcal F|<64$, the
relaxation $L_{\mathcal F}$ has both $F_7$ and $F_7^-$ as minors.
These $2^{64}-2$ labelled matroids represent at least
$27\,799\,997\,699\,818$
isomorphism classes and are nonrepresentable over every field.
\end{corollary}
\begin{proof}
The four odd mate choices in each block identify $\mathcal H$
with a product of three four-element sets. Leg permutations and
even mate flips act as $S_4$ on each set, and cycling the blocks
permutes the three coordinates. Hence the automorphisms used in
Theorem~\ref{at:larson} are transitive on the edges of
$K_4\mathbin{\square}K_4\mathbin{\square}K_4$.

Consider the adjacent pair
\[
\begin{aligned}
 H&=\{1,3,6,7,9,12,13,15,18\},\\
 H'&=\{1,3,6,7,9,12,13,16,17\}.
\end{aligned}
\]
Contract $C=\{1,3,6,7,9,13\}$ and delete $D=\{4,5,8,10,14\}$.
The contraction equations give
\[
 u=w=0,\qquad v=b=a,\qquad z=c,\qquad \ell=a+h.
\]
On the surviving labels $2,11,12,15,16,17,18$, the columns are
\[
 a,\ c,\ a+c,\ h,\ c+h,\ a+h,\ a+c+h.
\]
Thus $L/C\setminus D=F_7$. The only circuit-hyperplanes containing
$C$ are $H,H'$: the first two block choices are forced, and the
last block has the two odd choices containing $13$. Their surviving
lines are
\[
 H-C=\{12,15,18\},\qquad H'-C=\{12,16,17\}.
\]
Relaxing exactly one therefore gives $F_7^-$, independently of all
other relaxations.

Every proper nonempty vertex set of the connected graph
$K_4\mathbin{\square}K_4\mathbin{\square}K_4$ has an edge leaving it. Apply the
preceding minor at such an edge of $\mathcal F$. Corollary~\ref{at:larson-fano}
gives the fixed $F_7$ minor. Their characteristic restrictions
are incompatible \cite[Proposition~6.4.8]{ry:Oxley}.
The same four-circuit bound gives
\[
 \left\lceil\frac{2^{64}-2}{3!\,(3!\,2^3)^3}\right\rceil
 =27\,799\,997\,699\,818
\]
isomorphism classes.
\end{proof}

\begin{corollary}\label{at:larson-extensions}
Let $M$ be obtained from any Larson relaxation by a sequence of
series and parallel extensions, and put $D_M=I_M/J_M$. Then $D_M$
is concentrated in degree two and every variable annihilates it.
For a pure parallel expansion with $m_e\ge1$ copies of element $e$,
\[
                         D_M\cong A(-2)^{\prod_e m_e}.
\]
Every dilation $cP(M)$ with $c\ge2$ has full indexed symmetric exchange.

For the tagged configuration
$\mathcal A=(c_1P(M),\ldots,c_tP(M))$, let $J_{\rm unit}$ be generated
by feasible unit exchanges and put $U=\{a:c_a=1\}$. In ground and tag
multidegrees, the complete defect is
\begin{equation}\label{at:eq:tagged-defect}
 (I_{\mathcal A}/J_{\rm unit})_{(u,\nu)}\cong
 \begin{cases}
 (D_M)_{(2,u)},&\nu=\ee_a+\ee_b,\ a\le b,\ a,b\in U,\\
 0,&\text{otherwise},
 \end{cases}
 \qquad \mathfrak m(I_{\mathcal A}/J_{\rm unit})=0.
\end{equation}
For a Larson relaxation itself, this is
$A(-2)^{\binom{|U|+1}{2}}$, with ground degree $\one_E$ in each summand.
Every indexed tagged fibre of total dilation weight at least three
connects by feasible unit exchanges. All fibres of the tagged
configuration connect exactly when $U=\varnothing$.
\end{corollary}
\begin{proof}
Parallel projection lifts exchanges; swaps within parallel classes
correct the clone labels. Thus it preserves connectivity in every
length at least three and connectivity of each pair to its reversal.
Each exceptional pair degree chooses one copy of every original
element, giving $\prod_e m_e$ defect classes. Complementation gives
the series assertion. Applying these operations successively proves
the first assertion, while a pair fibre remains disconnected.

Integer decomposition refines a length-$k$ fibre of $cP(M)$ to
length $ck$. For $c,k\ge2$, use $S_{ck}(M)$ and
Lemma~\ref{at:two-step}. A tagged fibre with tag degree
$\nu=(k_1,\ldots,k_t)$ refines to length
\[
                         n=\sum_a k_ac_a.
\]
It therefore connects whenever $n\ge3$. If $n=2$, a nontrivial
fibre consists of two unit rows. Distinct tags give the ordered pair
graph; equal tags give its quotient by reversal. Reversal fixes each
component, so both graphs have defect $(D_M)_{(2,u)}$.
Every variable raises $n$ above two, which proves
\eqref{at:eq:tagged-defect} and annihilation. A unit tag repeated
twice exhibits a disconnected original pair fibre whenever
$U\ne\varnothing$.
\end{proof}

\subsection{Local cohomology and syzygies of the exchange quotient}
Larson's degree-two socle determines the local cohomology, primary
decomposition and final Betti numbers of the exchange quotient.
The following statement gives the calculation for any finite graded
socle defect.

\begin{theorem}\label{at:socle}
Let $P=K[z_1,\ldots,z_N]$ over a field, with
$\mathfrak m=(z_1,\ldots,z_N)$. Let $J\subseteq I$ be
homogeneous ideals, and suppose $R=P/I$ is Cohen--Macaulay of
dimension $d\ge1$. Assume $L=I/J\ne0$ and $\mathfrak mL=0$.
Put $T=P/J$, $t_a=\dim_K L_a$ and $a_0=\max\{a:t_a\ne0\}$.
Then $T$ is Buchsbaum, and
\[
 \begin{aligned}
 H^0_{\mathfrak m}(T)&=\bigoplus_aK(-a)^{t_a},&
 H^i_{\mathfrak m}(T)&\cong H^i_{\mathfrak m}(R)\quad(i>0),\\
 H_T(z)&=H_R(z)+\sum_at_az^a,&
 \operatorname{reg}T&=\max\{\operatorname{reg}R,a_0\}.
 \end{aligned}
\]
Moreover,
\[
 \beta^P_{i,j}(T)=\binom Ni\,t_{j-i}\quad(i>N-d),\qquad
 \operatorname{pd}_P T=N,\qquad
 J=I\cap(J+\mathfrak m^{a_0+1}).
\]
If $I$ is prime, the last equality is an irredundant primary
decomposition.

For Larson's matroid these parameters are
\[
 (N,d,a_0,t_2)=(14848,18,2,1),\qquad
 \beta_{i,j}(P/J_L)=
       \one_{\{j=i+2\}}\binom{14848}{i}
                     \quad(i>14830).
\]
For its relaxation $L_{\mathcal F}$, replace $N$ by
$14848+|\mathcal F|$; the other three parameters are unchanged.
\end{theorem}
\begin{proof}
The sequence $0\to L\to T\to R\to0$ gives the local cohomology,
Hilbert series and regularity formulas. For Buchsbaumness, work at
$\mathfrak m$. Take any system of parameters $x_1,\ldots,x_d$
and put $Q_s=(x_1,\ldots,x_s)T$. Their images are regular in $R$.
If $\sum_jx_jv_j\in L$, its image is a Koszul relation:
\[
 \bar v_j=\sum_hx_ha_{jh},\qquad
 a_{jh}=-a_{hj},\quad a_{jj}=0.
\]
Lift the coefficients antisymmetrically. The remaining coefficients
lie in $L$, which is killed by every $x_j$. Hence
\[
 Q_s\cap L=0,\qquad
 (Q_s:x_{s+1})/Q_s=L=(Q_s:\mathfrak m)/Q_s.
\]
Every system of parameters is therefore weak, so $T$ is Buchsbaum.

Since $\operatorname{pd}_P R=N-d$, the Tor sequence gives, for $i>N-d$,
\[
 \operatorname{Tor}_i^P(T,K)
 \cong\operatorname{Tor}_i^P(L,K)
 =\bigoplus_aK(-a-i)^{\,t_a\binom Ni}.
\]
The degree-$N$ group is nonzero. Finally,
\[
 L_{>a_0}=0,\qquad
 ((J+\mathfrak m^{a_0+1})/J)_{\le a_0}=0
 \quad\Longrightarrow\quad
 I\cap(J+\mathfrak m^{a_0+1})=J.
\]
The second ideal is $\mathfrak m$-primary. If $I$ is prime,
$L\ne0$ and $\dim R>0$ make both components necessary.
For Larson and all its relaxations, the matroid semigroup ring
is normal, hence Cohen--Macaulay by \cite{prHochster}.
Since $L$ is connected, $\dim P(L)=17$. Adding bases preserves
this dimension, so all these rings have $d=18$.
Each relaxed circuit-hyperplane adds one basis variable, while
Theorem~\ref{at:larson} fixes the socle in degree two.
\end{proof}

\section{Regularity from one prescribed Rayleigh difference}
\label{ry:sec-prescribed-pair}

Recall that $B_M(x)=\sum_{B\in\mathcal B(M)}x^B$ and
\[
 \Delta_{ef}B_M=(\partial_eB_M)(\partial_fB_M)
                         -B_M\partial_{ef}B_M.
\]
This polynomial is independent of $x_e,x_f$. A polynomial square
includes zero. In this section the coefficient fields are
$\mathbb R$ and $\mathbb C$; no weights are placed on the bases.
For a $3$-connected matroid, any one prescribed pair detects regularity.
For an arbitrary connected matroid, the exact $2$-sum criterion below
shows that the pairs in any connected graph on $E(M)$ suffice; one may
therefore fix $e$ and use all pairs $\{e,f\}$
(Corollary~\ref{ry:connected-pair-tests}).

\begin{theorem}[A prescribed pair detects regularity]
\label{ry:thm-single-pair}\label{st:rayleigh-pair}
Let $M$ be a $3$-connected matroid and let $e,f$ be distinct
elements. The following conditions are equivalent:
\begin{enumerate}[label=\textup{(\roman*)},leftmargin=*]
\item $M$ is regular;
\item $\Delta_{ef}B_M$ is a square in $\mathbb C[x]$;
\item $\Delta_{ef}B_M$ is a square in $\mathbb Z[x]$.
\end{enumerate}
If $M$ is binary, these are also equivalent to
$\Delta_{ef}B_M(x)\ge0$ for every $x\in\mathbb R^{E(M)}$.
\end{theorem}

\begin{lemma}\label{ry:lem-minor-descent}
Squareness of a specified Rayleigh difference is inherited by
minors retaining its two elements. Nonnegativity and nonpositivity
on all real assignments are inherited in the same way. For every
matroid, a Rayleigh difference is a square over $\mathbb C$ if and
only if it is a square over $\mathbb R$.
\end{lemma}
\begin{proof}
For $h\notin\{e,f\}$ write $B_M=B_0+x_hB_1$. Then
\[
 \Delta_{ef}B_M=x_h^2\Delta_{ef}B_1+x_hR+\Delta_{ef}B_0,
\]
where $R$ is independent of $x_h$. A square root has degree at
most one in $x_h$, so its constant and leading coefficients are
square roots of the displayed constant and quadratic coefficients.
These give deletion and contraction. If $h$ is a loop or coloop,
the nonzero coefficient represents both relevant minors. For a
real sign condition, set $x_h=0$, or divide by $x_h^2$ and let
$|x_h|$ tend to infinity.

A real polynomial that is a complex square is either a real
square or the negative of one: if its root is $u+iv$ with $u,v$
real, then $uv=0$. If $e,f$ lie in different components, their
Rayleigh difference is zero. Otherwise a circuit through them
gives a $U_{1,2}$ minor retaining the pair. Its Rayleigh difference
is $1$, so descent of nonpositivity excludes the negative-square
alternative.
\end{proof}

\begin{lemma}\label{ry:lem-obstructions}
For every prescribed pair in each of $U_{2,4},F_7,F_7^*,S_8$,
the Rayleigh difference is not a polynomial square. In the three
binary matroids it is negative at some real assignment.
\end{lemma}
\begin{proof}
For $U_{2,4}$, writing $g,h$ for the other two elements gives
\[
                  \Delta_{ef}B_{U_{2,4}}=x_g^2+x_gx_h+x_h^2,
\]
which is not a square. In $F_7$, complete the prescribed pair to
its triangle $\{e,f,g\}$ and set the four exterior variables to
one. The resulting basis polynomial is
\[
       4+4(x_e+x_f+x_g)+4(x_ex_f+x_ex_g+x_fx_g).
\]
Its $ef$ difference is $16x_g(x_g+1)$, negative for
$-1<x_g<0$. The identity
\begin{equation}\label{ry:eq-duality}
 \Delta_{ef}B_{M^*}(x)
  =\left(\prod_{h\ne e,f}x_h\right)^2
                           \Delta_{ef}B_M(x^{-1})
\end{equation}
at nonzero coordinates gives the same conclusion for $F_7^*$.
Lemma~\ref{ry:lem-minor-descent} rules out complex squares as well.

Represent $S_8$ over $\mathbb F_2$ by the columns $1,\ldots,8$ of
\[
 \left[I_4\,\middle|\,
 \begin{matrix}
 0&1&1&1\\1&0&1&1\\1&1&0&1\\1&1&1&1
 \end{matrix}\right].
\]
Deleting $8$ gives $F_7^*$: the dual matrix has exactly the seven
nonzero columns of $\mathbb F_2^3$. Contracting $4$ gives $F_7$
directly. Every pair except $\{4,8\}$ survives in one of these
minors, so the preceding argument applies.

For the exceptional pair, contracting $8$ gives $U_{3,4}$ with
three doubled parallel classes $\{1,5\},\{2,6\},\{3,7\}$ and
the singleton class $\{4\}$. It has $2^3+3\cdot2^2=20$ bases,
of which $12$ contain $4$. Since $F_7$ and $F_7^*$ each have
$28$ bases, the deletion--contraction counts give
\[
 B_{S_8}(1)=48,\qquad
 \partial_8B_{S_8}(1)=20,\qquad
 \partial_4B_{S_8}(1)=28,\qquad
 \partial_{48}B_{S_8}(1)=12.
\]
Consequently
\[
 \Delta_{48}B_{S_8}(1)=20\cdot28-48\cdot12=-16,\qquad
 \operatorname{Cov}(\mathbf1_4,\mathbf1_8)
   =\frac{12}{48}-\frac{28\cdot20}{48^2}=\frac1{144}
\]
under the uniform basis measure.
\end{proof}

\begin{proof}[Proof of Theorem~\ref{ry:thm-single-pair}]
\emph{The integral square.} For a regular matroid choose a
full-row-rank totally unimodular
representation $A$, with columns $a_e$. Cauchy--Binet gives
\[
              B_M(x)=\det H(x),\qquad
              H(x)=A\operatorname{diag}(x)A^{\mathsf T}.
\]
The determinant identity for two rank-one perturbations gives
\[
                \Delta_{ef}B_M
                   =\bigl(a_e^{\mathsf T}\operatorname{adj}(H)a_f\bigr)^2.
\]
Its square root has integer coefficients, proving the forward
implications and real nonnegativity.

\emph{The obstruction retaining the prescribed pair.}
If $M$ is nonregular, Tutte's excluded-minor theorem gives a minor
in $\{U_{2,4},F_7,F_7^*\}$. Seymour's $2$-roundedness theorem
states that the family
\[
                         \{U_{2,4},F_7,F_7^*,S_8\}
\]
has the following property: every $3$-connected matroid with a
minor in this family has such a minor retaining any prescribed
pair of elements~\cite{ry:SeymourRounded,ry:Oxley}.
Apply it to $e,f$. Lemmas~\ref{ry:lem-minor-descent} and
\ref{ry:lem-obstructions} exclude squareness. If $M$ is binary,
the retained minor cannot be $U_{2,4}$, and the same argument
excludes nonnegativity on all real assignments. Matroids with
fewer than four elements are regular and cause no exception.
\end{proof}

\begin{corollary}\label{ry:cor-indexed-white}
A matroid satisfying the equivalent conditions of
Theorem~\ref{ry:thm-single-pair} has full indexed White.
\end{corollary}
\begin{proof}
Apply Theorem~\ref{thm:main-regular}.
\end{proof}

\subsection{The exact criterion through $2$-sums}

The Cunningham--Edmonds decomposition \cite{CunninghamEdmondsDecomposition}
expresses a connected matroid as a tree of $3$-connected matroids,
circuits, and cocircuits, joined by $2$-sums
\cite[Theorem~8.3.10]{ry:Oxley}. Each original element belongs
to one vertex matroid, while every tree edge represents the
virtual element removed by that $2$-sum. We use such a
decomposition in the next statement; a path includes its two
endpoint vertices and may consist of one vertex.

\begin{theorem}[Exact prescribed-pair criterion]
\label{ry:thm-path}
Let $M$ be any finite matroid and let $e,f$ be distinct elements.
The following conditions are equivalent:
\begin{enumerate}[label=\textup{(\roman*)},leftmargin=*]
\item $\Delta_{ef}B_M$ is a square in $\mathbb C[x]$;
\item $\Delta_{ef}B_M$ is a square in $\mathbb R[x]$;
\item $\Delta_{ef}B_M$ is a square in $\mathbb Z[x]$;
\item either $e,f$ lie in different connected components, or
      every vertex matroid on their path in a $2$-sum tree of
      their common component is regular.
\end{enumerate}
If $M$ is binary, these conditions are also equivalent to
$\Delta_{ef}B_M(x)\ge0$ for every real assignment $x$.
The vertex matroids outside the indicated path are unrestricted.
For binary matroids, the sign condition uses every real assignment,
including negative coordinates.
\end{theorem}

\begin{figure}[ht]
\centering
\begin{tikzpicture}[font=\small,vertex/.style={circle,draw=Teal,thick,minimum size=8mm,inner sep=1pt},branch/.style={circle,draw=Amber,thick,minimum size=7mm,inner sep=1pt}]
\node[vertex] (A) at (0,0) {$A$};
\node[vertex] (B) at (2.3,0) {$B$};
\node[vertex] (C) at (4.6,0) {$C$};
\node[vertex] (D) at (6.9,0) {$D$};
\node[branch] (X) at (2.3,1.5) {$X$};
\node[branch] (Y) at (4.6,-1.5) {$Y$};
\draw[Teal,very thick] (A)--node[above]{$p_1$}(B)--node[above]{$p_2$}(C)--node[above]{$p_3$}(D);
\draw[Amber,thick] (B)--(X);
\draw[Amber,thick] (C)--(Y);
\node[left=4mm of A] {$e\in A$};
\node[right=4mm of D] {$f\in D$};
\node[right=4mm of X,text=Amber] {arbitrary branch};
\node[right=4mm of Y,text=Amber] {arbitrary branch};
\node[below=4mm of B,text=Teal] {regular};
\end{tikzpicture}
\caption{The prescribed-pair criterion follows the unique path from $e$
to $f$. Its vertex matroids $A,B,C,D$ must be regular. Attaching the
arbitrary off-path pieces $X,Y$ preserves the square by the substitution
$q_0+x_pq_1\mapsto b_1q_0+b_0q_1$.}
\label{ry:fig-path}
\end{figure}
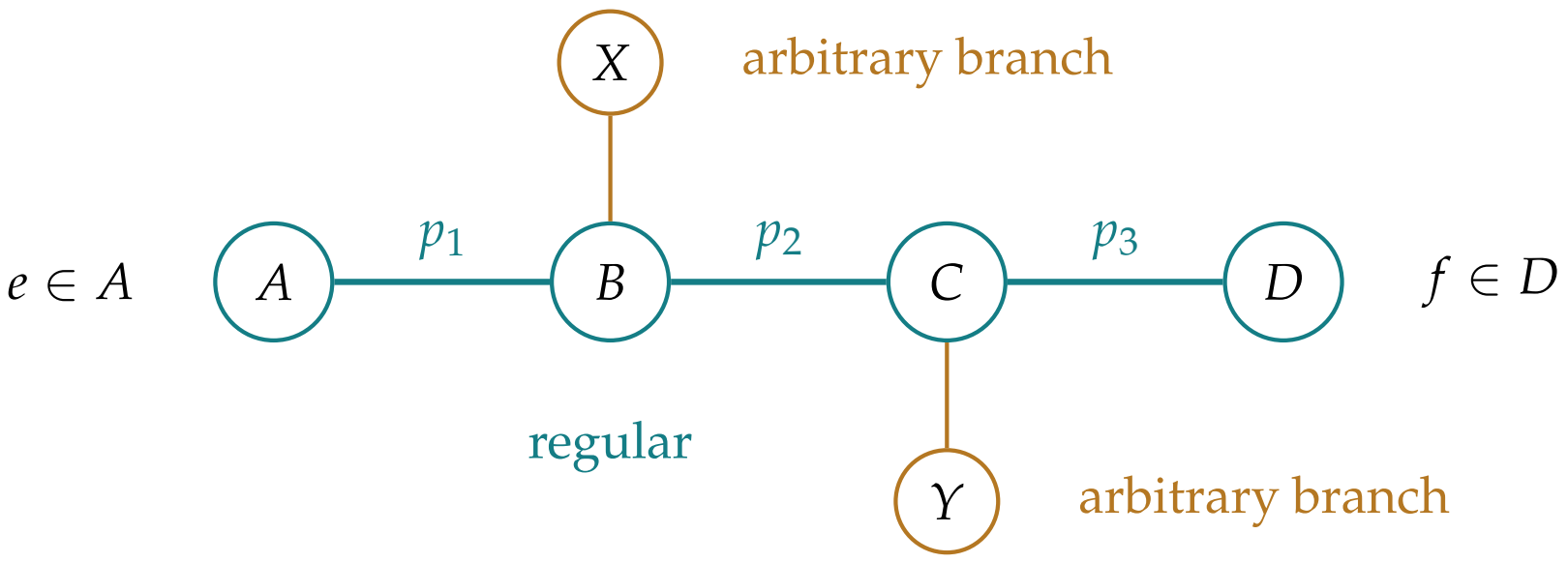

\begin{proof}
\emph{The two $2$-sum identities.}
First suppose $M$ is connected. For a $2$-sum at $p$, write
$B_A=a_0+x_pa_1$ and $B_B=b_0+x_pb_1$. The basis formula gives
\[
                         B_{A\oplus_2B}=a_0b_1+a_1b_0.
\]
For $e\in E(A)-p$ and $f\in E(B)-p$, differentiation gives
\begin{equation}\label{ry:eq-cross-sum}
 \Delta_{ef}B_{A\oplus_2B}
                       =\Delta_{ep}B_A\,\Delta_{fp}B_B.
\end{equation}
If both specified elements lie in $E(A)-p$, the corresponding identity is
\begin{equation}\label{ry:eq-off-path}
 \Delta_{ef}B_{A\oplus_2B}
       =b_1^2\left.\Delta_{ef}B_A\right|_{x_p=b_0/b_1}.
\end{equation}
Here $b_1\ne0$, since a $2$-sum port is not a loop. If
$\Delta_{ef}B_A=(q_0+x_pq_1)^2$ with integral $q_0,q_1$,
the right side of~\eqref{ry:eq-off-path} is
$(b_1q_0+b_0q_1)^2$. Every square root has degree at most
one in $x_p$.

\emph{Sufficiency.} Assume every path vertex is regular. Their relevant Rayleigh
differences have integer roots by Theorem~\ref{ry:thm-single-pair}
and its determinant proof, which applies also to circuits and
cocircuits. Attach all off-path branches using
\eqref{ry:eq-off-path}; their basis polynomials have integer
coefficients, so the roots remain integral. Join the path using
\eqref{ry:eq-cross-sum}. This proves \textup{(iv)} implies
\textup{(iii)}, hence \textup{(ii)} and \textup{(i)}.

\emph{Necessity.} Every path vertex occurs as a minor retaining $e,f$,
with virtual elements replaced by original representatives when
necessary. To see this, view each incident branch as a connected
matroid with port $p$. A circuit through $p$ and any prescribed
original element $g$ of that branch can be restricted and contracted
to a $U_{1,2}$ minor on $\{p,g\}$. Perform these reductions in the
disjoint branches. Taking a $2$-sum with each resulting parallel
pair simply replaces its central port by $g$. Choosing $e$ or $f$
in the appropriate branches proves the assertion.
If a path vertex were nonregular,
it would be a $3$-connected vertex rather than a circuit or cocircuit.
Theorem~\ref{ry:thm-single-pair} and
Lemma~\ref{ry:lem-minor-descent} would contradict \textup{(i)}.
The same necessity holds under real nonnegativity when $M$ is
binary, and an integer square proves its sufficiency.

\emph{Disconnected matroids.}
For general $M$, elements in different components have difference
zero. If they lie in a common component $C$, then
\[
 \Delta_{ef}B_M
  =\left(\prod_{D\ne C}B_D\right)^2\Delta_{ef}B_C,
\]
where the product runs over the other components. The component
is a minor retaining the roots, so necessity descends to it;
the displayed identity proves sufficiency, including the integral
root and nonnegativity conclusions.
\end{proof}

\begin{corollary}[Connected families of prescribed pairs]\label{ry:connected-pair-tests}
Let $M$ be connected, and let $G$ be any connected graph on $E(M)$.
Then $M$ is regular if and only if $\Delta_{ef}B_M$ is a polynomial
square for every $ef\in E(G)$. In particular, for any fixed element $e$,
it suffices to test all $\Delta_{ef}B_M$ with $f\ne e$.
For binary $M$, squareness can be replaced by nonnegativity on all real
assignments. Each of these conditions implies full indexed White.
\end{corollary}
\begin{proof}
If $M$ is regular, the determinant identity proves every condition.
Conversely, every tree edge of the canonical decomposition displays a
partition of $E(M)$ into two nonempty sets. Since $G$ is connected,
some tested edge crosses that partition, and its decomposition path
uses the tree edge. Thus the tested paths cover every vertex matroid;
when the tree has one vertex, any tested pair covers it directly.
Theorem~\ref{ry:thm-path} makes every vertex regular, and $2$-sums
preserve regularity. A singleton $M$ is regular as well.
The same argument uses the binary sign equivalence; then
Theorem~\ref{st:regular} gives full indexed White.
\end{proof}

\section{Repairing a partition and bounding the degree}\label{sec:repair}

Fundamental circuits determine exactly which rows must change when
one element of a partition is replaced. This local repair criterion
then bounds the number of rows needed to generate an entire fibre.

\begin{theorem}[Exact repair]\label{ds:repair}\label{rp:repair}
Let \(B_0,\ldots,B_q\) be disjoint rank-\(r\) bases, \(x\in B_0\),
and \(y\) an additional element. Choose bijections
\(\phi_j:B_0\to B_j\) such that
\(a\in C(\phi_j(a),B_0)-\phi_j(a)\).
On \(B_0\), give colour \(j\) to the arcs
\[
 a\longrightarrow b
 \quad\Longleftrightarrow\quad
 b\in C(\phi_j(a),B_0)-\phi_j(a).
\]
Put \(D=C(y,B_0)-y\), with \(D=\varnothing\) for a loop.
For \(J\subseteq[q]\),
\begin{equation}
 \left(B_0\sqcup\bigsqcup_{j\in J}B_j\right)-x+y
 \text{ packs into }|J|+1\text{ bases}
 \iff D\leadsto x\text{ using colours in }J.
 \label{rp:criterion}
\end{equation}
Consequently the minimum changed-row count is
\begin{equation}
 1+\min_{P:D\leadsto x}|\operatorname{col}(P)|
 \le r-|D|+1\le r
 \label{rp:cost}
\end{equation}
whenever repair is feasible. For nonnegative row weights $w_0,\ldots,w_q$, the minimum cost is
$w_0+\min_{P:D\leadsto x}\sum_{j\in\operatorname{col}(P)}w_j$.
\end{theorem}
\begin{proof}
\emph{Constructing the directed graph.} The neighbours of \(X\subseteq B_j\) span \(X\), so
\(|N(X)|\ge r_M(X)=|X|\). Hall's theorem gives \(\phi_j\). For
\(S\subseteq B_0\),
\begin{equation}
\begin{aligned}
 \phi_j(a)\in\cl(S)
 &\iff C(\phi_j(a),B_0)-\phi_j(a)\subseteq S,\\
 |S|-|B_j\cap\cl(S)|
 &=|\{a\in S:\text{a colour-}j\text{ arc leaves }S\}|.
\end{aligned}
\label{ds:degree-tg-deficiency}
\end{equation}

\emph{Why reachability is exact.} Write \(t=|J|+1\) and \(U\) for the union in
\eqref{rp:criterion}. The old union is \(t\)-packable. By
\eqref{eq:matroid-union},
\begin{equation}
\begin{aligned}
 U\text{ is not }t\text{-packable}
 &\iff \exists F\text{ flat}:\quad
 y\in F,\ x\notin F,\ 
 |B_j\cap F|=r(F)\quad(j\in\{0\}\cup J)\\
 &\iff \exists S\subseteq B_0:\quad
 D\subseteq S,\ x\notin S,\ 
 \text{no selected arc leaves }S\\
 &\iff x\notin\operatorname{Reach}_J(D).
\end{aligned}
\label{rp:obstruction}
\end{equation}
For the forward direction take \(S=B_0\cap F\); for the reverse take
\(F=\cl(S)\). Formula \eqref{rp:cost} follows by minimizing \(J\).
A shortest path has no repeated vertex and no internal vertex in
\(D\), hence at most \(r-|D|\) arcs. Matroid partition on its selected
rows constructs the repaired partition.
\end{proof}

\begin{corollary}\label{rp:oracle}
Given the displayed bases and an independence oracle for $M$, the
selected-row feasibility test \eqref{rp:criterion} and a repaired
partition on those rows are computable in polynomial time. Whenever
repair is feasible, a partition changing at most $r-|D|+1$ rows is
constructible in polynomial original-independence-oracle time, with
$r$ and the number of displayed rows variable.
\end{corollary}
\begin{proof}
The tests
\[
 b\in C(e,B_0)-e\iff B_0-b+e\in\mathcal B(M)
\]
construct all fundamental supports in $O(qr^2+r)$ queries. Bipartite
matching gives the bijections; reachability tests a selected set of
colours. A shortest path uses at most $r-|D|$ arcs, and matroid partition
repairs its selected rows. All steps have polynomial original-oracle cost.
\end{proof}

\begin{remark}\label{rp:optimization-complexity}
Deciding whether a repair changes at most a prescribed number of rows
is NP-complete already for graphic matroids. Given a Set Cover instance
$S_1,\ldots,S_q$ covering $[m]$, use the anchor star
$\{*v_0,\ldots,*v_m\}$. The colour-$j$ tree uses $v_{i-1}v_i$ for
$i\in S_j$, the spoke $*v_{i-1}$ otherwise, and the last spoke $*v_m$.
Replace the anchor's $*v_m$ by a new copy of $*v_0$. The repair graph
is a chain whose $i$th gap has colours $\{j:i\in S_j\}$, so
\[
 \min\{\text{changed rows}\}
 =1+\min\{|J|:\textstyle\bigcup_{j\in J}S_j=[m]\}.
\]
The construction is polynomial~\cite{Karp1972}, and a repaired tree
partition certifies feasibility. For fixed rank, the weighted
optimum is computable in $2^{O(r\log r)}\operatorname{poly}(q,r,L)$
time, where $L$ is the input bit length of the nonnegative rational
weights: enumerate simple anchor paths and solve weighted Set Cover
on their at most $r-1$ arc positions by subset dynamic programming.
Thus bounded-support repair has a polynomial construction, with the
stated parameterized bound for exact weighted optimization.
\end{remark}

\begin{theorem}[Universal generating degree]\label{thm:rank-degree}
\label{ds:rank-generation}\label{rp:degree}
Put \(d=\min\{r(M),r(M^*)\}\). Over every commutative ring,
\begin{equation}
                 \operatorname{gendeg}I_M\le\max\{2,d\}.
 \label{rp:degree-bound}
\end{equation}
Equivalently, compatible indexed fibres are connected by replacements
of at most \(\max\{2,d\}\) rows.
\end{theorem}
\begin{proof}
The proof has two parts. A spare freely added point gives moves on
at most $r+1$ rows. When such a move cannot immediately be shortened,
its fundamental circuits determine a saturated flag; this flag lets
us bypass the exceptional repair.

\emph{1. Moving a spare point.}
Polarize to \(|E|=kr\), and freely add \(z\). Every \(kr\)-subset of
\(E+z\) is \(k\)-packable; the union matroid is \(U_{kr,kr+1}\).
The basis-sequence reconfiguration theorem
\cite[Theorems 1 and 3]{ds:Hanaka2024} gives
\[
 H_0=P,\ldots,H_m=Q,\qquad m=O((kr)^2),
\]
with one element changed in one indexed row at each step. Project to
partitions \(P_t\) of \(E\) with the invariant
\begin{equation}
 P_t(i)=H_t(i)\quad(i\notin S_t),\qquad |S_t|\le r.
 \label{rp:projection}
\end{equation}
If the next changed index is \(j\), only \(T=S_t\cup\{j\}\) is affected.
For a hole \(h\ne z\), its new rows partition \(W-h+z\), where
\(W=\bigcup_{i\in T}P_t(i)\). Exact repair changes at most \(r\) of
these rows and produces \(P_{t+1}\). Thus
\begin{equation}
 |P_t\triangle_{\rm rows}P_{t+1}|\le|T|\le r+1.
 \label{rp:preliminary}
\end{equation}
At hole \(z\), take \(P_{t+1}=H_{t+1}\).
It remains to connect fibres of length \(r+1\) by \(r\)-row moves.

\emph{2. What forces a repair to use all rows.}
Suppose \(W\) is partitionable into \(r\) bases and
\[
 W-h+z=B_0\sqcup D_1\sqcup\cdots\sqcup D_{r-1},\qquad z\in B_0.
\]
If repair requires every row, \eqref{rp:cost} forces
\begin{equation}
 B_0=\{a_1,\ldots,a_r=z\},\quad h\parallel a_1,\quad
 a_1\xrightarrow{D_1}a_2\xrightarrow{D_2}\cdots
       \xrightarrow{D_{r-1}}a_r.
 \label{rp:extremal}
\end{equation}
Every forward arc must join consecutive vertices of this path:
a forward skip would omit an old colour. Moreover, a colour cannot
cross two prefix cuts, since using it at both places would give a
path with fewer distinct colours. Hence, for \(F_i=\cl\{a_1,\ldots,a_i\}\),
\begin{equation}
 |D_j\cap F_i|=i-\mathbf1_{i=j},\qquad
 |W\cap F_i|=ri\quad(1\le i<r).
 \label{rp:flag}
\end{equation}
Every partition of \(W\) therefore has one point of each layer
\(F_i-F_{i-1}\) in every row. Conversely,
\begin{equation}
 x_i\in F_i-F_{i-1}
 \ \Longrightarrow\
 r(\{x_1,\ldots,x_i\})=i
 \ \Longrightarrow\
 \{x_1,\ldots,x_r\}\in\mathcal B(M).
 \label{rp:transversals}
\end{equation}
Layerwise transpositions connect all such partitions.

\emph{3. Strict density removes the extremal obstruction.}
Assume now \(|E|=r(r+1)\) and
\begin{equation}
 |F|<(r+1)r(F)\qquad(0<r(F)<r).
 \label{rp:strict}
\end{equation}
A repair of an \((r+1)\)-row packing which required \(r\) rows would
again give \eqref{rp:extremal}. Let \(c_i\) count the colours crossing
prefix cut \(i\). Each of the \(r\) colours crosses at most one cut.
By \eqref{ds:degree-tg-deficiency} and \eqref{rp:strict},
\begin{equation}
 |E\cap F_i|=(r+1)i+1-c_i<(r+1)i
 \ \Longrightarrow\ c_i\ge2
 \ \Longrightarrow\
 r\ge\sum_{i=1}^{r-1}c_i\ge2(r-1)>r
 \label{rp:global-repair}
\end{equation}
for \(r\ge3\). Thus every global repair changes at most \(r-1\) rows.

For a local extremal repair on \(W\), let \(E=W\sqcup C\).
Whenever $E-B$ is partitionable, all partitions retaining the basis
$B$ lie in one $r$-row component: their other $r$ rows can be replaced
in one move. Denote this component by $\gamma(B)$. Strictness gives
\[
 |C\cap F_i|\le i-1
 \ \xRightarrow{\eqref{ds:degree-tg-deficiency}}\
 C\text{-arcs cross every prefix cut}.
\]
Consider consecutive cuts $i,i+1$. If no $C$-arc crosses both,
then an arc crossing the first ends at $a_{i+1}$ and an arc crossing
the second starts there. Thus one or two $C$-arcs replace the two
old path edges. Applying this replacement in
\eqref{rp:extremal} yields a repair retaining both $D_i,D_{i+1}$.
Thus
\begin{equation}
 \gamma(D_1)=\cdots=\gamma(D_{r-1}).
 \label{rp:bridge}
\end{equation}
Choose \(w\in W-F_{r-1}\). By \eqref{rp:transversals}, some partition
contains both \(C\) and \(A=\{h,a_2,\ldots,a_{r-1},w\}\).
Exchange \(h\in A\) with \(x\in C\), fixing \(C'=C-x+h\).
For \(W'=W-h+x\),
\[
\begin{array}{c|c}
x\notin F_{r-1}&B_0-z+x,D_1,\ldots,D_{r-1}\text{ partition }W'\\
x\in F_{r-1}&
C\cap F_1=\varnothing\Rightarrow
a_p\in C(x,B_0),\ p\ge2
\Rightarrow
a_p\leadsto z\text{ avoids colour }D_1 .
\end{array}
\]
Exact repair in the second case also retains \(D_1\). Replacing the
other \(r\) rows with \(C'\) fixed proves
\(\gamma(C)=\gamma(D_1)\).

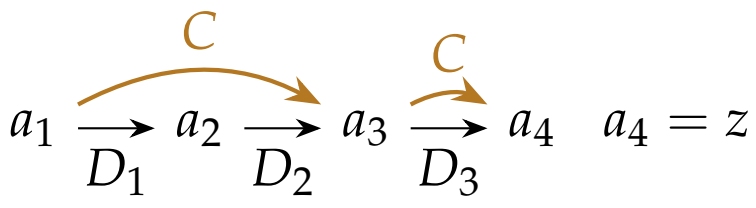
\begin{figure}[t]
\centering
\begin{tikzpicture}[x=1.1cm,y=.7cm,>=Stealth,font=\small]
\foreach \i in {1,2,3,4}{\node (a\i) at (\i,0) {$a_{\i}$};}
\draw[->] (a1)--node[below]{$D_1$}(a2);
\draw[->] (a2)--node[below]{$D_2$}(a3);
\draw[->] (a3)--node[below]{$D_3$}(a4);
\draw[->,Amber,thick] (a1) to[bend left=28]node[above,text=Amber]{$C$}(a3);
\draw[->,Amber,thick] (a3) to[bend left=28]node[above,text=Amber]{$C$}(a4);
\node[right] at (4.3,0) {$a_4=z$};

\end{tikzpicture}
\caption{An extremal repair has a saturated flag. Strict density forces
the outside basis to provide the missing crossings; the resulting
repair retains two consecutive old rows.}
\label{fig:rp:flag}
\end{figure}

\emph{4. Lifting the spare-point path with smaller moves.}
Strengthen \eqref{rp:projection} to
\[
 P_t\in[P_0]_{\text{\(r\)-row moves}},\qquad |S_t|\le r-1.
\]
Then \(|T|\le r\). Ordinary repairs preserve the invariant. In the
exceptional case \(|T|=r\), Step 2 applies to \(W\), with one outside
basis \(C\); Step 3 places every displayed original basis in
\(\gamma(C)\). The global repair \eqref{rp:global-repair} changes at most $r-1$
rows and necessarily changes $B_0$, which contains $z$. It therefore
retains at least two bases among $C,D_1,\ldots,D_{r-1}$.
It lies in \(\gamma(C)\) and gives \(P_{t+1}\).

\emph{5. Splitting along a tight flat.}
If \eqref{rp:strict} fails, a proper tight flat splits the fibre into
ranks \(f,r-f\). Their preliminary move sizes satisfy
\[
 f+1\le r,\qquad r-f+1\le r.
\]
Lift both paths by Lemma~\ref{lem:tight-factorization}.
Ranks at most two are quadratic by \cite{ds:Kashiwabara2010}, after
adjoining fixed coloops when needed. Complementation gives the
corank bound. Lemma~\ref{lem:component-formula} gives the ideal
statement over every coefficient ring.
\end{proof}

\begin{corollary}[Girth and generating degree]\label{rp:girth-degree}
Suppose the simplification of a rank-$r$ matroid has girth at least
$g$, where $3\le g\le r+1$. Every feasible prescribed one-point
repair changes at most $r-g+3$ rows, and
\[
 \operatorname{gendeg}I_M\le\min\{\mu(r),r-g+4\},
 \qquad
 \mu(s)=\begin{cases}2,&s\le5,\\s,&s\ge6.\end{cases}
\]
The corresponding bound for the dual may be minimized independently.
In particular, for $c\ge0$, simplification girth at least $r-c$ gives
generating degree at most $c+4$, independently of rank.
At girth at least $r$, the sharper conclusion is $S(M)$ and
quadratic generation.
\end{corollary}
\begin{proof}
Write the replacement as $U-b+a$ in a prescribed $q$-row partition.
If $a\parallel b$, one row suffices. Otherwise the parallel class $C$
of $a$ has at most $q-1$ old occurrences, since the target contains
one more. If the anchor contains $e\in C$, exchange $e$ symmetrically
with a row avoiding $C$. The prepared anchor $B'_0$ retains $b$ and
avoids $C$, so
\[
 |C(a,B'_0)-a|\ge g-1
 \quad\Longrightarrow\quad
 \#\{\text{changed rows}\}\le1+(r-g+2)=r-g+3.
\]
The first summand counts the other preparation row. Parallel expansion
preserves simplification girth, and every circuit through a freely
added point has size $r+1$. Thus the projection
\eqref{rp:projection}, with at most $r-g+3$ exceptional rows, gives
moves on at most $r-g+4$ rows. Combine with
Theorems~\ref{rp:degree} and~\ref{fr:rank-five}, and apply the same
argument after dualizing. If $g\ge r$, the simplification is paving;
Theorem~\ref{st:split} gives the final assertion.
\end{proof}

\subsection{Facet slack and integer decomposition}\label{rp:polytope-section}

For any lattice polytope with integer decomposition, the same repair
question is an exact system of slack inequalities. A lattice polytope
$P$ has the \emph{integer decomposition property}
if every lattice point of $kP$ is a sum of $k$ lattice points of $P$.
Write a complete integral presentation
\[
 P=\{x:a_\ell x\le c_\ell\},\qquad
 s_{\ell i}=c_\ell-a_\ell x_i,
 \qquad x_1,\ldots,x_k\in P\cap\Z^n.
\]
Affine equations are included in both directions. The number $s_{\ell i}$
is the available slack of row $i$ at constraint $\ell$.

\begin{theorem}[Exact repair by facet slack]\label{rp:polytope}
Suppose $P$ has integer decomposition. A total change $\Delta\in\Z^n$
can be supported on a nonempty set $S$ of row positions if and only if
\begin{equation}\label{rp:slack-repair}
       \sum_{i\in S}s_{\ell i}\ge a_\ell\Delta
                         \qquad\text{for every }\ell.
\end{equation}
The empty support is allowed when $\Delta=0$. Consequently, minimum
support and minimum nonnegative weighted support are exactly the
integral covering optima defined by these inequalities.
A target $d\in P\cap\Z^n$ can be inserted among $|S|\ge2$ selected rows
if and only if
\begin{equation}\label{rp:slack-insertion}
       \sum_{i\in S}s_{\ell i}\ge c_\ell-a_\ell d
                         \qquad\text{for every }\ell.
\end{equation}
One selected row suffices exactly when it already equals $d$.

For a nonpoint $P$, use primitive facet inequalities in its affine
lattice and set $L_P(d)=\sum_\ell(c_\ell-a_\ell d)$. Every eligible
target $d$ inserts using at most $L_P(d)$ rows. Hence every graded
reverse lexicographic variable order satisfies
\begin{equation}\label{rp:slack-grevlex}
 \operatorname{gbdeg}_{\mathrm{grevlex}} I_P
       \le\max_{d\in P\cap\Z^n}L_P(d).
\end{equation}
Here $I_P$ is the kernel of $z_x\mapsto tX^x$ in the Laurent
polynomial ring, and $\operatorname{gbdeg}$ is the largest degree in
its reduced monic Gr\"obner basis.
\end{theorem}
\begin{proof}
Integer decomposition turns the two existence questions into
\[
\begin{aligned}
 \sum_{i\in S}x_i+\Delta\in |S|P
 &\iff a_\ell\Delta\le\sum_{i\in S}s_{\ell i}\quad(\forall\ell),\\
 \sum_{i\in S}x_i-d\in (|S|-1)P
 &\iff c_\ell-a_\ell d\le\sum_{i\in S}s_{\ell i}\quad(\forall\ell).
\end{aligned}
\]
This proves the exact criteria and their weighted versions.

For the row bound, start with $S=\varnothing$ and define the integer
potential
\[
 \Phi(S)=\sum_\ell
 \max\left\{0,c_\ell-a_\ell d-\sum_{i\in S}s_{\ell i}\right\}.
\]
Eligibility means $\sum_i x_i-d\in(k-1)P$. If a facet requirement
is unmet, some unselected row has positive slack there. Adjoining
that row gives
\[
 \Phi(S\cup\{i\})\le\Phi(S)-1,\qquad
 \Phi(\varnothing)=L_P(d).
\]
Thus at most $L_P(d)$ rows suffice. If a single row $x$ meets all
requirements, then $a_\ell(x-d)\le0$ for every facet; boundedness
forces $x=d$.

Finally, let $m$ be a minimal generator of an initial ideal and choose
its reduced binomial $m-n$. Let $z_d$ be the last variable occurring
in $mn$; after cancellation, grevlex implies $z_d\mid n$.
Insert $d$ into a subproduct $p\mid m$ of degree at most $L_P(d)$.
Its alternative product $p'$ contains $z_d$. If $p'$ contains a
still later variable, use that variable instead in the comparison;
in either case $p>p'$ in grevlex. Therefore
\[
                     p\in\operatorname{in}(I_P),\quad p\mid m
                     \quad\Longrightarrow\quad p=m,
\]
which proves \eqref{rp:slack-grevlex}.
\end{proof}

\begin{lemma}[Generation under dilation]\label{at:idp-dilation}
\label{ds:degree-flag-dilation-degree}
For an integer decomposition polytope $P$, over every commutative
coefficient ring,
\[
 \operatorname{gendeg}I_P\le D
 \quad\Longrightarrow\quad
 \operatorname{gendeg}I_{cP}\le
             \max\{2,\lceil D/c\rceil\}\qquad(c\ge1).
\]
In particular, $2c\ge D$ gives quadratic generation.
\end{lemma}
\begin{proof}
Refine each row in $cP$ into $c$ lattice points of $P$.
Transposing constituents between two blocks changes only two block
sums. These transpositions gather any fine move of degree $\delta\le D$
into $\lceil\delta/c\rceil$ blocks. Perform the move and regroup;
a move within one block leaves its sum unchanged. After the fine path,
constituent transpositions recover the prescribed target blocks.
This gives the integer-decomposition realization of the Veronese
generation bound in \cite[Proposition~5]{ERT}.
\end{proof}

\section{Common bases under finite extensions}\label{sec:multipoint-retention}
A basis retained across several extensions must leave enough capacity
for every possible placement of the new points. We first construct
paths between bases satisfying separated hyperplane quotas. The
extension-capacity criterion then identifies the quotas needed for
universal retention.

\subsection{Eligible bases and quota paths}\label{sec:quota-lifting}
The following paths lie in the original basis graph; the feasible
family need not itself be the bases of a matroid. They also provide the
eligible-basis paths used in the finite-rank proof.

\begin{lemma}[Exact distance for separated quotas]\label{ue:quota-distance}
Let $P$ be a rank-$r$ matroid on $W$, let $X_i\subseteq W$,
let $c_i$ be integers, and suppose
\[
 |X_i\cap X_j|\le c_i+c_j-r\quad(i\ne j),\qquad
 0\le c_i\le r,\qquad r_P(W-X_i)\ge r-c_i.
\]
The bases $\mathcal G=\{B:|B\cap X_i|\le c_i\ (\forall i)\}$ are nonempty, each basis violates at most one quota, and
\[
 d(B,\mathcal G)=\max\bigl(\{0\}\cup\{|B\cap X_i|-c_i:i\}\bigr).
\]
Here distance is in the ordinary basis graph. A shortest entry path increases $|B\cap(W-X_i)|$ at each step for the unique violated quota.
\end{lemma}
\begin{proof}
Two violations imply $|X_i\cap X_j|\ge c_i+c_j+2-r$, a contradiction. Put $H=W-X_i$. While $|B\cap H|<r-c_i$, choose
\[
 x\in H-\cl(B\cap H),\qquad y\in C(x,B)-H,\qquad
 B\longmapsto B-y+x.
\]
The rank hypothesis gives $x$, and its fundamental circuit gives $y$. After exactly $|B\cap X_i|-c_i$ steps, equality holds in quota $i$. Every other quota then holds because
\[
 |B\cap X_j|\le r-c_i+|X_i\cap X_j|\le c_j.
\]
Each exchange removes at most one unit of the original excess, proving minimality.
\end{proof}

\begin{theorem}[Hyperplane layers]\label{ue:hyperplane-layers}
For a hyperplane $H$ of any rank-$r$ matroid, each nonempty layer
$\{B:|B\cap H|=p\}$ is connected. Its diameter is at most $r$ for $p=0$, and for $p\ge1$ at most
\[
 L(r,p)=\max\{r-p,\ p((r-p+1)^2-1)\}.
\]
The paths have polynomial constructions in the original independence oracle.
\end{theorem}
\begin{proof}
Delete loops. \emph{One point in $H$.} Let $p=1$ and $G=E-H$. A fixed inside point $h$ has completion graph $\mathcal B((M/h)|G)$ of diameter $r-1$. If $r(G)=r-1$, all eligible points share every $G$-basis, giving distance at most $r$.

If $r(G)=r$, write $G_i$ for the components of $M|G$ and choose their bases $B_i$. For $h\in H$, let $S_h$ be the component support of its fundamental circuit on $\bigcup B_i$. Then
\[
 h\in\cl\bigl(\bigcup_{i\in I}G_i\bigr)\iff S_h\subseteq I,\qquad
 h,h'\text{ share a completion}\iff S_h\cap S_{h'}\ne\varnothing.
\]
For the second equivalence, matroid intersection fails precisely at a partition $G=A\sqcup A'$ with
\[
 r(A)+r(A')=r,\qquad h\in\cl A,\quad h'\in\cl A';
\]
such $A$ is a union of components. The first equivalence also makes $S_h$ independent of the chosen bases.

If the incidence graph on $H$ and the components $G_i$ has $a$ components, let their vertex sets be $H_j,G'_j$. Since $H$ is a flat disjoint from $G$,
\[
 H_j\subseteq\cl G'_j,\quad r(H_j)\le r(G'_j)-1,\qquad
 r-1=r(H)\le\sum_jr(H_j)\le r-a.
\]
Thus it is connected. An induced path between inside points uses at most $r-1$ edges: there are at most $r$ components; if exactly $r$, each has rank one and every $S_h$ has size at least two, giving an endpoint shortcut to a path using all of them. Moving to a shared completion, exchanging the inside point, and finally matching the outside parts costs at most
\[
 (r-1)r+(r-1)=r^2-1.
\]

\emph{$p$ points in $H$.} The feasible inside sets are the bases of the rank-$p$ Higgs lift \cite[Section~2.2]{prBCN} between $Q=(M/G)|H$ and $P=M|H$, with rank
\[
 r_L(A)=\min\{r_P(A),r_Q(A)+p-r(Q)\}.
\]
A basis path has at most $p$ edges. For $I=K+a$, $I'=K+b$, contract $K$ and apply the one-point case at rank $r-p+1$. Fixed $I$ needs at most $r-p$ outside changes, proving the bound. Components, circuit supports and Higgs-lift ranks use original rank queries; each shared completion is ordinary matroid intersection. These give the polynomial construction.
\end{proof}

\begin{theorem}[Separated hyperplane quotas]\label{ue:quota-graph}
Let $H$ range over hyperplanes of a rank-$r$ matroid, with integer
quotas $1\le p_H\le r-1$, and suppose
\[
 |(E-H)\cap(E-K)|\le(r-p_H)+(r-p_K)-r\qquad(H\ne K).
\]
The bases satisfying $|B\cap H|\ge p_H$ form a nonempty connected graph of diameter at most $r^4$. Its paths are polynomially constructible when the quotas are explicit, or when a failed feasibility test returns the violated hyperplane.
\end{theorem}
\begin{proof}
Nonemptiness follows from Lemma~\ref{ue:quota-distance}. By the separation argument in Lemma~\ref{st:separated-quotas}, adjacent bad bases violate the same quota; every good neighbour lies in its exact boundary layer, whose every basis is good. Replace each bad run of a basis path by the layer path of Theorem~\ref{ue:hyperplane-layers}. An ordinary path has at most $r$ edges and $r-1$ bad vertices, so its new length is at most
\[
 r+(r-1)r^3\le r^4.
\]
The constructive layer proof gives the algorithm. A failed partition test identifies the hyperplane whose quota is violated.
\end{proof}

\subsection{Universal retention and extension capacity}

Let $P$ be a rank-$r$ matroid on $W$, where $|W|=kr-s$ and
$s\ge1$. A \emph{feasible $s$-point extension} is a rank-$r$ matroid
$M$ on $W\sqcup Z$, with $M|W=P$, $|Z|=s$, whose ground set partitions
into $k$ bases. Throughout, at least one such extension is assumed to
exist, equivalently $P$ partitions into $k$ independent sets by the
next lemma. The extensions need not have a common amalgam. A disjoint family
of $P$-bases is \emph{universally retainable} when it occurs together
in a partition of every feasible extension.

\begin{lemma}\label{strength:extension-slack}
Put
\[
 \lambda(A)=k r_P(A)-|A|,\qquad
 h(A)=\min_{A\subseteq B\subseteq W}\lambda(B).
\]
Then $h$ is a normalized, nondecreasing integral submodular function,
$h(W)=s$, and
\[
 \mathcal X=\{x\in\mathbb Z_{\ge0}^{W}:x(W)=s,\quad
               |A|+x(A)\le k r_P(A)\quad(A\subseteq W)\}
            =B(h)\cap\mathbb Z^W.
\]
Here $B(h)=\{x\ge0:x(W)=h(W),\ x(A)\le h(A)\ (A\subseteq W)\}$
is the polymatroid base polytope.
The vectors in $\mathcal X$ are exactly the feasible extensions obtained
by adding parallel copies of old points. Moreover,
\[
 \max_{M\text{ feasible}}|Z\cap\operatorname{cl}_M A|=h(A)
                       \qquad(A\subseteq W),
\]
and the maximum is attained by a parallel extension.
\end{lemma}
\begin{proof}
Feasibility gives $\lambda\ge0$. Hence $h(\varnothing)=0$;
monotonicity and integrality are immediate. If $B\supseteq A$ and
$D\supseteq C$ attain the two minima, submodularity of $\lambda$ gives
\[
 h(A)+h(C)\ge\lambda(B\cup D)+\lambda(B\cap D)
            \ge h(A\cup C)+h(A\cap C).
\]
For $x\ge0$, the inequalities $x(A)\le\lambda(A)$ are equivalent
to $x(A)\le h(A)$: use $x(A)\le x(B)$ for $A\subseteq B$.
Matroid union gives the parallel-extension interpretation. For every
$B\supseteq A$,
\[
 r_P(B\cup\cl_P A)=r_P(B),\qquad
 \lambda(B\cup\cl_P A)\le\lambda(B).
\]
Together with monotonicity, this proves $h(\cl_P A)=h(A)$.
The integral polymatroid greedy algorithm, with the points of $A$
first, gives a base $x$ with $x(A)=h(A)$ \cite{prEdmondsPolymatroids}.
In particular $\mathcal X\ne\varnothing$. This also proves the
claimed equivalence between feasibility and $k$-fold independent packing.

For any feasible extension and every $B\supseteq A$, all new points
in $\operatorname{cl}_M A$ also lie in $\operatorname{cl}_M B$.
The packing inequality therefore gives
\[
 |B|+|Z\cap\operatorname{cl}_M A|\le k r_P(B).
\]
Minimizing in $B$ proves the upper bound. In the greedy parallel
completion the number of new points in $\cl_M A$ is
\[
 x(\cl_P A)=x(A)=h(A),
\]
so the upper bound is attained.
\end{proof}

\begin{theorem}[Exact universal packing criterion]\label{strength:multipoint-parallel-test}
Let $q\ge s$ and $I\subseteq W$. The following are equivalent:
\begin{enumerate}[label=\textup{(\roman*)}]
\item $I\sqcup Z$ partitions into $q$ independent sets in every
      feasible $s$-point extension of $P$;
\item this holds for every feasible parallel $s$-point extension;
\item for every $A\subseteq W$,
\begin{equation}\label{strength:universal-criterion}
                    |I\cap A|+h(A)\le q r_P(A).
\end{equation}
\end{enumerate}
When $|I|=qr-s$, every part is a basis. Consequently a union $C$
of $k-q$ disjoint $P$-bases is universally retainable exactly when
\[
              |C\cap A|\ge |A|+h(A)-q r_P(A)
                                \qquad(A\subseteq W).
\]
\end{theorem}
\begin{proof}
For a parallel completion with multiplicity vector $x\in\mathcal X$,
matroid union gives
\[
 I\sqcup Z\text{ is $q$-packable}
 \iff |I\cap A|+x(A)\le q r_P(A)\quad(A\subseteq W).
\]
One may first test flats: every subset and all its parallel labels
project into its closure, which has the same rank. Since $h$ is
constant on closures, maximizing over $x$ and using
$\max_{x\in\mathcal X}x(A)=h(A)$ proves \textup{(ii)}\,$\iff$\,\textup{(iii)}.
The implication \textup{(i)}\,$\Rightarrow$\,\textup{(ii)} is immediate.

Assume \textup{(iii)}, fix a feasible $M$, and take $A\subseteq I$,
$Y\subseteq Z$. If $r_M(A\cup Y)>r_P(A)$, then
\[
 |A|+|Y|\le q r_P(A)+s\le q r_M(A\cup Y).
\]
Otherwise $Y\subseteq\cl_M A$, and Lemma~\ref{strength:extension-slack}
gives
\[
 |A|+|Y|\le |A|+h(A)\le q r_P(A)=q r_M(A\cup Y).
\]
These are all matroid-union inequalities. The cardinality $qr$ in the
full-size case forces each independent part to have size $r$.
\end{proof}

\begin{remark}\label{strength:q-s-obstruction}
The condition $q\ge s$ cannot simply be omitted. Take $P=U_{2,2}$,
$k=s=2$, $q=1$, and $R=\varnothing$. A feasible parallel completion
must add one copy of each old point, so every such completion leaves
a basis on the two new points. An extension by two mutually parallel
points, parallel to neither old point, is also feasible: pair each
old point with a different new point. Its two new points are dependent.
\end{remark}

\subsection{A lower-flat density criterion}

\begin{theorem}[Universal retention from lower-flat density]\label{strength:multipoint-density}\label{ue:density-universal}
Let $r\ge3$, $s\ge1$, $b\ge s+1$, and $k\ge b+1$.
Suppose every flat $F$ with $1\le r_P(F)\le r-2$ satisfies
\begin{equation}
                         |F|\le b r_P(F)-s.
                         \label{strength:density}
\end{equation}
Then $P$ has $k-b$ pairwise disjoint universally retainable bases.
In particular, $b=s+1$ gives $k-s-1$ such bases. Every paving $P$
satisfies the latter density condition.

At a single stage with $q=k-1\ge b$, the universally retainable
bases are precisely the bases satisfying
\begin{equation}
 |B\cap H|\ge t_H,\qquad
 t_H=\min\{r-1,\ |H|-q(r-1)+s\}
                 \quad(H\text{ a hyperplane}).
                 \label{strength:hyperplane-quota}
\end{equation}
If a basis violates one of these quotas, it can be repaired to a
universal basis by exactly $t_H-|B\cap H|$ ordinary exchanges,
each adding a point of $H$. This is its minimum distance to the set
of universal bases. Their induced ordinary basis graph is connected,
with diameter at most $r^4$.
\end{theorem}
\begin{proof}
For a hyperplane,
\[
 h(H)=\min\{s,\ k(r-1)-|H|\}=: \nu_H.
\]
Indeed, every proper superset of $H$ has full rank, and its least
$\lambda$-value is $\lambda(W)=s$. For $R=W\setminus B$,
the inequalities \eqref{strength:universal-criterion} below hyperplanes
follow from $|F|+s\le q r_P(F)$. The spanning inequality is an equality.
The remaining inequalities are exactly
$|B\cap H|\ge |H|-q(r-1)+\nu_H=t_H$.

Discard nonpositive quotas and put $X_H=W\setminus H$,
$c_H=r-t_H$. We have $1\le t_H\le r-1$, so $r_P(H)\ge t_H$.
For distinct hyperplanes, \eqref{strength:density} gives
\[
 |H\cap G|\le q(r-2)-s
             \le q(r-2)+s-\nu_H-\nu_G.
\]
If the intersection has rank zero, the same bound follows from
looplessness and $q\ge s+1$, $r\ge3$. Rearranging yields
\[
                       |X_H\cap X_G|\le c_H+c_G-r.
\]
Lemma~\ref{ue:quota-distance} now gives a universal basis and the
exact minimum repair distance: each step adds a point of $H$ until
$|B\cap H|=t_H$. The same separated quotas satisfy every hypothesis
of Theorem~\ref{ue:quota-graph}; their induced basis graph is therefore
connected and has diameter at most $r^4$.

Remove this basis and repeat until $b$ parts remain. The density
condition is inherited by restriction. The remaining common
restriction has rank $r$: its feasible residual extension has at
least $b\ge s+1$ bases, while only $s$ new points are present, so
one residual basis lies entirely in the common restriction. Each
new universal choice applies to every residual extension from every
original extension. The choices are therefore simultaneously valid.
For paving matroids, a flat of rank $f\le r-2$ has $f$ points, and
$f\le(s+1)f-s$ for $f\ge1$.
\end{proof}

\subsection{Split restrictions and bounded parallel classes}

Let $P$ have an elementary split simplification. Write its parallel
classes as $C_e$, and let $\pi(A)$ be the set of classes meeting $A$.
Lift a nonredundant elementary split presentation to unions $F_i$ of
parallel classes. Then
\begin{equation}
 r_P(A)=\min\{r,\ |\pi(A)|,\ \min_i(|\pi(A\setminus F_i)|+r_i)\},
 \qquad
 |\pi(F_i)\cap\pi(F_j)|\le r_i+r_j-r.
 \label{strength:split-presentation}
\end{equation}
The nontrivial flats have $2\le r_i<r$. Their restrictions and
contractions have uniform simplifications. A complementary-rank pair
of presentation flats is disjoint and its union is a direct-sum
restriction. For example, on a set $A\subseteq F_i$, every other term is at least
$|\pi(A)|+r-r_i$, so $P|F_i$ has uniform simplification. Applying the
same formula to $F_i\cup A$ proves the contraction assertion.
For $r_i+r_j=r$, the separation inequality makes $F_i,F_j$ disjoint,
and their union has rank $r_i+r_j$, proving the direct-sum assertion
\cite{ds:BercziSplit}.

\begin{lemma}[The universal residual packing matroid]\label{strength:split-capacity-matroid}
Suppose every parallel class has size at most $\mu$, and let
$q\ge s+\mu$, $k=q+1$. Put
\[
 t=qr-s,\qquad
 \nu_i=\min\{s,\ kr_i-|F_i|\},\qquad
 d_i=qr_i-\nu_i.
\]
The subsets $I\subseteq W$ satisfying
\begin{equation}
                   |I|\le t,\qquad |I\cap F_i|\le d_i\quad(\forall i)
                   \label{strength:split-capacities}
\end{equation}
are the independent sets of a matroid $D$, whose rank is
\[
\begin{split}
 r_D(A)=\min\bigl\{&|A|,t,\min_i(|A\setminus F_i|+d_i),\\
 &\min_{i<j:\ r_i+r_j=r}
           (|A\setminus(F_i\cup F_j)|+d_i+d_j)\bigr\}.
\end{split}
\]
An absent minimum is omitted. They are also exactly the sets of size
at most $t$ that can accompany the new points in a $q$-fold independent
packing of every feasible $s$-point extension.
\end{lemma}
\begin{proof}
Call $F_i$ saturated when $|I\cap F_i|=d_i$. If $|I|<t$ and
two distinct flats are saturated, put $\delta=r_i+r_j-r\ge0$.
By \eqref{strength:split-presentation},
\[
 |I|\ge d_i+d_j-|F_i\cap F_j|
       \ge qr+(q-\mu)\delta-2s.
\]
Since $q-\mu\ge s$, a positive $\delta$ would give $|I|\ge t$.
Thus $\delta=0$ and the saturated flats are disjoint.
Three saturated flats would all have rank $r/2\ge2$ and be disjoint;
then
\[
 |I|\ge 3(qr/2-s)>qr-s,
\]
because $qr/2-2s\ge2q-2s\ge2\mu>0$.
There are therefore at most two saturated flats below size $t$,
and they are disjoint. Write them as $F_i$ for $i\in J$, with
$|J|\le2$. An element outside $I$ fails to augment $I$ exactly when
it belongs to $\bigcup_{i\in J}F_i$. If a larger independent set $K$
had no augmenting element, then
\[
 |K|\le\left|I-\bigcup_{i\in J}F_i\right|
          +\sum_{i\in J}d_i=|I|,
\]
a contradiction. This proves augmentation.

For the rank formula, let $I$ be a maximal independent subset of $A$.
If $|I|=t$, its cardinality attains the total-capacity term. Otherwise
$A-I\subseteq\bigcup_{i\in J}F_i$, and hence
\[
 |I|=\left|A-\bigcup_{i\in J}F_i\right|+\sum_{i\in J}d_i.
\]
This is the displayed term with zero, one or two saturated flats.
Every displayed term is an upper bound, so equality follows.

We have $h(F_i)=\nu_i$. To see this, a superset of $F_i$ of nonfull
rank $r_i+a$ uses $a$ additional parallel classes and has at most
$|F_i|+\mu a$ points. Its $\lambda$-value is at least
$kr_i-|F_i|+(k-\mu)a$. Full-rank supersets have minimum value $s$.

Let $I$ satisfy \eqref{strength:split-capacities}. We show
$|I\cap A|+h(A)\le q r_P(A)$ for every $A$ using a term attaining
\eqref{strength:split-presentation}. The full-rank term follows from
$|I|+s\le qr$. For the term $|\pi(A)|$ and $A\ne\varnothing$,
\[
 |I\cap A|+h(A)\le\mu|\pi(A)|+s\le q|\pi(A)|.
\]
For a split term, put $a=|\pi(A\setminus F_i)|$.
If $a\ge1$, then
\[
 |I\cap A|+h(A)\le d_i+\mu a+s\le q(r_i+a).
\]
If $a=0$, use $h(A)\le h(F_i)=\nu_i$ and $|I\cap A|\le d_i$.
Theorem~\ref{strength:multipoint-parallel-test} now gives the packing
property for every $|I|\le t$. Conversely, feasible parallel
completions attain $\nu_i$ on $F_i$, so the packing property forces
each capacity in \eqref{strength:split-capacities}.
\end{proof}

\begin{theorem}[Sharp universal retention for split restrictions]\label{strength:multipoint-split}\label{ue:sharp-universal}
Let $r\ge2$, $s\ge1$, and $\mu\ge1$. Suppose the simplification
of $P$ has elementary split components, and its parallel classes have
size at most $\mu$. If $k\ge s+\mu+1$, then $P$ has
\[
                               k-s-\mu
\]
pairwise disjoint universally retainable bases.

In particular, a simple split common restriction has $k-s-1$ such
bases whenever $k\ge s+2$. This number is best possible for every
$r\ge2$, $s\ge1$, and $k\ge s+2$, already for uniform $P$.
\end{theorem}
\begin{proof}
First suppose the simplification is elementary split. At one stage
put $q=k-1\ge s+\mu$ and use the preceding matroid $D$.
We claim $|A|\le r_P(A)+r_D(A)$ for every $A\subseteq W$.
Check the displayed rank terms of $D$. The term $|A|$ is immediate.
For $t$, use $r_P(A)\ge r-|W\setminus A|$ and $r+t=|W|$.
For one presentation flat, monotonicity of matroid nullity gives
\[
 |A\cap F_i|-r_P(A)
 \le |F_i|-r_i\le qr_i-\nu_i=d_i.
\]
For a complementary-rank pair, put $F=F_i\cup F_j$. Its direct-sum
restriction gives the remaining inequality:
\[
 |A\cap F|-r_P(A)\le |F|-r_P(F)
     =(|F_i|-r_i)+(|F_j|-r_j)\le d_i+d_j.
\] Matroid union therefore partitions
$W=B\sqcup R$ with $B$ independent in $P$ and $R$ independent in $D$.
Their maximum sizes sum to $|W|$, so $B$ is a basis and $|R|=qr-s$.
The lemma makes $B$ universally retainable.

Remove such bases until $s+\mu$ rows remain. The simplification
class and parallel-class bound survive restriction. The common
restriction retains rank $r$, because at every stage more than $s$
residual bases coexist with only $s$ new points. Thus the iteration
gives $k-s-\mu$ simultaneous universal bases.

For several components $P_j$ on $W_j$, put
$s_j=kr(P_j)-|W_j|\ge0$. Then $\sum_j s_j=s$ and
$h(A)=\sum_j h_j(A\cap W_j)$, where
\[
 h_j(X)=\min_{X\subseteq Y\subseteq W_j}
                          (kr_{P_j}(Y)-|Y|).
\]
The component inequalities $kr_{P_j}(X)-|X|\ge0$ give an integral
polymatroid base of total $s_j$, hence a feasible parallel
$s_j$-point extension of $P_j$. This does not require the original
new points to split among the old components.
If $s_j>0$, the elementary case gives at least $k-s_j-\mu$
universal bases, from which choose $k-s-\mu$. If $s_j=0$, choose
that many bases from a $k$-base partition of $P_j$; here $h_j=0$.
Rank-one components cannot occur: their size is at most $\mu$,
so they would have deficit at least $k-\mu>s$.
Combine the chosen component bases row by row. The componentwise
inequalities \eqref{strength:universal-criterion} add, and
Theorem~\ref{strength:multipoint-parallel-test} proves universality.

For sharpness in the simple case, let $P=U_{r,kr-s}$. Any proposed
$k-s$ disjoint bases leave $R$ of size $s(r-1)>0$. Choose $w\in R$
and add $s$ parallel copies of $w$. The full extension is $k$-packable:
place its $s+1$ parallel points in different rows, and fill the rows
with the remaining distinct uniform points. The residual set contains
$s+1$ parallel points and cannot partition into its $s$ remaining bases.
\end{proof}

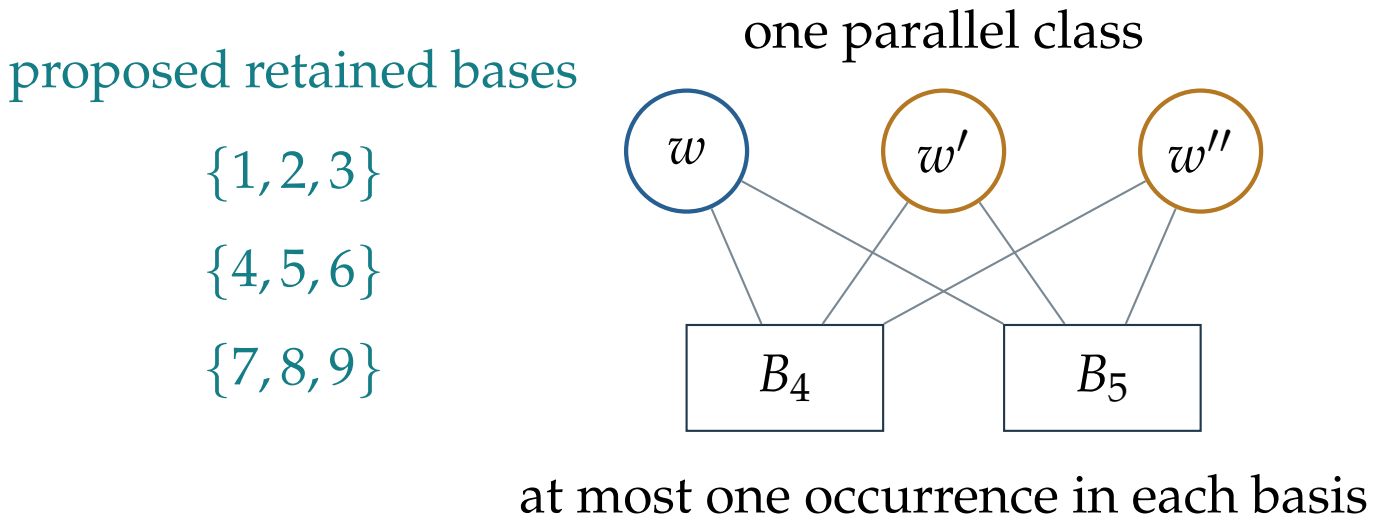
\begin{figure}[ht]
\centering
\begin{tikzpicture}[font=\small,old/.style={circle,draw=Blue,thick,minimum size=8mm,inner sep=1pt},new/.style={circle,draw=Amber,thick,minimum size=8mm,inner sep=1pt},slot/.style={rectangle,draw=Ink,minimum width=13mm,minimum height=7mm}]
\node[text=Teal] at (-2.6,1.7) {proposed retained bases};
\node[text=Teal] at (-2.6,1.05) {$\{1,2,3\}$};
\node[text=Teal] at (-2.6,.4) {$\{4,5,6\}$};
\node[text=Teal] at (-2.6,-.25) {$\{7,8,9\}$};
\node[old] (a) at (0,1.2) {$w$};
\node[new] (b) at (1.7,1.2) {$w'$};
\node[new] (c) at (3.4,1.2) {$w''$};
\node[slot] (X) at (.65,-.3) {$B_4$};
\node[slot] (Y) at (2.75,-.3) {$B_5$};
\foreach \v in {a,b,c}{\draw[Ink!60] (\v)--(X);\draw[Ink!60] (\v)--(Y);}
\node[above] at (1.7,1.65) {one parallel class};
\node[below] at (1.7,-.8) {at most one occurrence in each basis};
\end{tikzpicture}
\caption{Sharpness for $P=U_{3,13}$, $k=5$, $s=2$.
Three proposed retained bases leave $\{w,a,b,c\}$. Add two copies
$w',w''$ parallel to $w$. The full extension has a five-base partition,
but its residual parallel class has three labels and only two available
bases. In general the obstruction is $s+1$ parallel labels in $s$ rows.}
\label{strength:fig-retention-sharpness}
\end{figure}

\begin{proposition}\label{strength:parallel-threshold-obstruction}
The parallel-class parameter cannot be removed. For $r\ge2$, $s\ge1$,
put $\mu=s(r-1)$ and $k=sr=s+\mu$. Let $P$ be the parallel expansion
of $U_{r,r+1}$ with $\mu$ copies of every point. Then
$|W|=kr-s$, feasible $s$-point extensions exist, and no $P$-basis
is universally retainable.
\end{proposition}
\begin{proof}
A $P$-basis misses one of the $r+1$ parallel classes. Add $s$ points
parallel to that class. Its enlarged size is $\mu+s=k$; all other
classes have size $\mu$. Every proper-rank flat is a union of fewer
than $r$ classes and has at most $k$ times its rank points. The full
set has $kr$ points. Matroid union makes the extension feasible.
After removing the proposed basis, the missed class still has $k$
points and cannot fit into $k-1$ bases.
\end{proof}

\begin{corollary}\label{strength:several-deletions}
Let any family of rank-$r$ matroids restrict to the same $P$ on
$kr-s$ labels, each add $s$ labels, and each admit a $k$-base partition.
Under Theorem~\ref{strength:multipoint-split}, their partitions can
be chosen to share $k-s-\mu$ whole bases simultaneously.
Under Theorem~\ref{strength:multipoint-density}, they can share
$k-b$ whole bases simultaneously. No common amalgam or bound on the
number of extensions is required.
\end{corollary}

\begin{proposition}[Construction and minimum-weight selection]\label{strength:multipoint-algorithm}
For fixed $s$, the universal bases and the density-theorem paths can
be constructed in $|W|^{s+O(1)}\operatorname{poly}(k,r)$ time using
only the independence oracle of $P$. For split restrictions, a given
split presentation makes the construction polynomial in the presentation
size, $|W|,k,r,s$, with $s$ variable. In the same models, a universal
single basis of minimum prescribed additive rational weight can be
found with the same complexity bounds, including the bit length of the
weights. For the density case, a nonempty explicitly given family
of feasible extensions also admits polynomial construction of a
minimum-weight basis retainable in a partition of every member, and paths between
such bases. Here $s$ may vary, and the algorithm uses the given
extension oracles and is polynomial in their number and ground-set size.
\end{proposition}
\begin{proof}
Put $q=k-1$. Enumerate the multisets of $s$ labels of $W$. Each gives a parallel
extension whose independence oracle replaces new labels by their
original representatives, rejecting repetitions within a parallel
class. Matroid union tests its feasibility. There are at most
$|W|^{s+O(1)}$ such tests.

For a split restriction, test $|I|\le qr-s$ and test the $q$-fold
independent packing of $I\sqcup Z$ in every feasible parallel completion.
Theorem~\ref{strength:multipoint-parallel-test} and
Lemma~\ref{strength:split-capacity-matroid} make this an independence
oracle for $D$, including sets $I$ of size less than $qr-s$.
Matroid union on $P,D$ gives the required basis. A given split
presentation evaluates the capacities directly, removing the multiset
enumeration. Restrictions inherit a presentation; redundant flats may
be discarded. For several components, apply these constructions
componentwise as in the theorem.

For the density theorem, a failed residual union test returns a
violating set. Its projection has a hyperplane closure $H$: lower-rank
flats satisfy $|F|+s\le q r_P(F)$, while the full-rank inequality
holds by cardinality. Thus the test identifies a violated quota.
Lemma~\ref{ue:quota-distance} constructs a shortest entry path, and
Theorem~\ref{ue:quota-graph} constructs paths between universal bases.

In the elementary split case, the constructed residual matroid has
rank $qr-s=|W|-r$. Therefore
\[
 B\text{ is a universal basis}\iff B\in\mathcal B(P)\cap\mathcal B(D^*).
\]
Weighted matroid intersection gives the minimum additive-weight basis
\cite{EdmondsIntersection1979,FrankWeightedIntersection}. For several components,
take the direct sum of their residual matroids, using the $q$-fold union
$qP_j$ when $s_j=0$.

For the density case, let $\mathcal M$ be the enumerated feasible
parallel completions. The complement quotas define a matroid $N$:
if an independent set of size less than $r$ saturated two quotas,
then its size would be at least
$c_H+c_G-|X_H\cap X_G|\ge r$. Thus at most one quota is saturated,
and the augmentation argument of
Lemma~\ref{strength:split-capacity-matroid} applies. A universal basis
already constructed above shows $r(N)=r$. Writing
$N_M=(qM)^*|W$ and $\eta_{M,H}=|Z\cap\cl_M H|$, the union-rank formula
reduces to
\[
 r_{N_M}(Y)=\min\left\{r,|Y|,
   \min_H\bigl(|Y\cap H|+r-|H|+q(r-1)-\eta_{M,H}\bigr)\right\}.
\]
Indeed lower-rank sets contribute at least $r$, by
$|F|+s\le q r_P(F)$; full-rank sets contribute at least $|Y|$.
The remaining sets lie in hyperplanes with old rank $r-1$ and give
the displayed terms. Taking the minimum over $M\in\mathcal M$ replaces
$\eta_{M,H}$ by $h(H)$, so
\[
 r_N(Y)=\min_{M\in\mathcal M}r_{N_M}(Y),\qquad
 \mathcal U(P)=\mathcal B(P)\cap\mathcal B(N).
\]
The first formula implements the rank oracle of $N$ through matroid
union, and the second permits weighted matroid intersection.

For an explicitly given nonempty family, use its members as
$\mathcal M$ and replace $h(H)$ by
$\nu_H=\max_{M\in\mathcal M}|Z\cap\cl_M H|$. The bounds
$0\le\nu_H\le s$ give the same separated quotas, distance and diameter
proofs. The displayed minimum of union-dual ranks gives the rank
oracle using one union computation per extension, proving the final
algorithmic assertion.
\end{proof}

At $s=1$, the simple split and density statements recover the sharp
$k-2$ universal retention theorem and its polynomial oracle construction.
The exact prescribed-partition repair theorem, Theorem~\ref{ds:repair},
continues to control the number of rows changed from a specified
partition. Here the partitions are selected after the common bases.
Under polarization the multiplicity $\mu$ can grow with the fibre
length, so the universal retention count keeps that parameter explicitly.

\section{Common bases in two deletions}\label{fr:retention-section}
Throughout this section $k\ge2$. For a rank-$r$ matroid on $kr+1$
labelled elements, call $a$ a
\emph{feasible deletion} if $M\setminus a$ partitions into $k$ bases.
The two endpoint partitions may be chosen independently. The same
support calculation also gives separate bounds for a prescribed
source partition.

\begin{theorem}\label{fr:retention}\label{ret:main}
Two feasible deletions share a whole basis if
\begin{equation}\label{fr:retention-range}
 3k\ge2r\quad(k\ge2),\qquad\text{or}\qquad
 3k\ge2r-2\quad(k\ge5).
\end{equation}
For $r\ge2$, set
\[
 \tau(r)=\min\left\{\left\lceil\frac{2r}{3}\right\rceil,
 \max\left(5,\left\lceil\frac{2r-2}{3}\right\rceil\right)\right\}.
\]
If $k\ge\tau(r)$, the partitions may share $k-\tau(r)+1$ bases.
If the simplification of the specified deletion $M\setminus b$ has girth
at least $g$, $3\le g\le r+1$, they may share at least
\begin{equation}\label{fr:girth-count}
                         \max\{0,k-r+g-2\}
\end{equation}
bases. Both bounds hold simultaneously. All these constructions use
polynomially many queries to the original independence oracle and
polynomial additional computation, with $r,k$ variable.
\end{theorem}
Laso\'n proved the sufficient range $k\ge2^{r-1}+1$
\cite[Proposition~2.7]{ds:Lason2021}. The threshold $\tau(r)$ is linear
in the rank.

\subsection{The support calculation}
Fix $E-a=B_0\sqcup\cdots\sqcup B_{k-1}$, with $b\in B_0$, and put
$D=C(a,B_0)-a$. In the exact-repair graph of Theorem~\ref{ds:repair},
choose fundamental-circuit matchings $\sigma_j:B_0\to B_j$ and use the arcs
\[
 x\xrightarrow{j}y\quad\Longleftrightarrow\quad
 y\in C(\sigma_j(x),B_0)-\{\sigma_j(x),x\}.
\]
A row $B_j$ is retainable precisely when a $D$--$b$ path avoids colour $j$.
For $D\subseteq X\subseteq B_0-b$, write $F=\cl_M X$ and count outgoing
\emph{tail--colour pairs}. The matching gives
\begin{equation}\label{fr:cut}
 \delta_j(X)=|X|-|B_j\cap F|,\qquad
 \delta(X)=\sum_{j=1}^{k-1}\delta_j(X)=k|X|+1-|F|.
\end{equation}
Thus a hypothetical failure makes every colour mandatory on every path.
The next lemma counts how many vertices mandatory colours require.
Its extremal profiles identify the support flats handled by the
auxiliary matroid in \eqref{fr:compression}.

\begin{lemma}\label{fr:paths}
Let $D$ have $d\ge1$ vertices in a digraph on $n$ vertices with at most
$m$ colours and target $z\notin D$. Suppose every $D$--$z$ tail--colour cut
has size at least two. A path using $t$ colours can be found in polynomial
time with
\begin{equation}\label{fr:quantitative-path}
 4t\le
 \begin{cases}2(n-1)+m,&d=1,\\2(n-d)+m+1,&d\ge2.\end{cases}
\end{equation}
If the two flow paths below have the same start, $4t\le2(n-d)+m$.
Both bounds in \eqref{fr:quantitative-path} are sharp.
If every path uses all $m$ colours, then
\[
 n\ge
 \begin{cases}1+\lceil3m/2\rceil,&d=1,\\
 d+\lceil(3m-1)/2\rceil,&d\ge2.
 \end{cases}
\]
The same lower bound holds with $m$ replaced by the number of mandatory
colours when additional colours occur.
When all $m$ colours are mandatory and $d\ge2$, write $\Gamma_D$ for the
colours on arcs leaving $D$. The boundary
cases have the following additional consequences:
\begin{equation}\label{fr:profiles}
\begin{array}{c|c|l}
 m&n-d&\text{consequence}\\\hline
 \text{odd}&(3m-1)/2&|\Gamma_D|=1;\ \text{all outgoing arcs have one head},\\
 \text{even}&3m/2&|\Gamma_D|\le2,\\
 \text{odd},\ m\ge3&(3m+1)/2&|\Gamma_D|\ge3\Rightarrow
   \text{one head receives two colours from }D.
\end{array}
\end{equation}
In the first row all selected starting vertices have an outgoing arc.
\end{lemma}

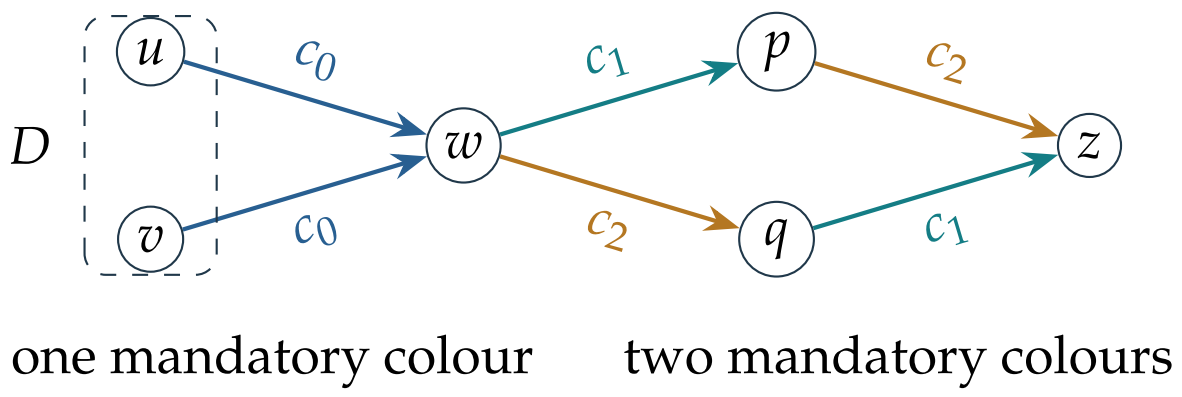
\begin{figure}[t]
\centering
\begin{tikzpicture}[x=1.15cm,y=.62cm,>=Stealth,
 every node/.style={font=\small},
 v/.style={circle,draw=Ink,fill=white,inner sep=1.8pt}]
\node[v](u)at(0,1){$u$}; \node[v](v)at(0,-1){$v$};
\node[v](w)at(1.8,0){$w$};
\node[v](p)at(3.6,1){$p$}; \node[v](q)at(3.6,-1){$q$};
\node[v](z)at(5.4,0){$z$};
\draw[->,Blue,thick](u)--node[above,sloped]{$c_0$}(w);
\draw[->,Blue,thick](v)--node[below,sloped]{$c_0$}(w);
\draw[->,Teal,thick](w)--node[above,sloped]{$c_1$}(p);
\draw[->,Amber,thick](p)--node[above,sloped]{$c_2$}(z);
\draw[->,Amber,thick](w)--node[below,sloped]{$c_2$}(q);
\draw[->,Teal,thick](q)--node[below,sloped]{$c_1$}(z);
\draw[dashed,Ink,rounded corners](-.38,-1.38)rectangle(.38,1.38);
\node[left]at(-.45,0){$D$};
\node[below]at(.7,-1.8){one mandatory colour};
\node[below]at(4.3,-1.8){two mandatory colours};
\end{tikzpicture}
\caption{The extremal support count. The two source branches force
$c_0$ using one vertex outside $D$. Either route through the diamond
uses $c_1,c_2$, costing three more vertices. If a new arc from $D$
enters a later vertex, its colour must provide every colour missing
from an available suffix. This is the restriction in
\eqref{fr:suffix}.}
\label{fig:retention-support}
\end{figure}

\begin{proof}
\emph{1. Two paths.} Replace all colour-$c$ arcs out of $v$ by
$v\xrightarrow{1}v_c\xrightarrow{2}w$, where superscripts are capacities,
and add capacity-two arcs from a source to $D$. Every source--$z$ cut
has capacity at least two. An integral two-unit flow, with cycles
removed and paths trimmed to their last visits to $D$, gives paths
$P_1,P_2$ sharing no tail--colour pair. Their common vertices have the
same order. Between consecutive common vertices their branches are
internally disjoint and can be selected independently.

\emph{2. The quantitative bound.} Let $b$ count the branch pairs and $L$
their total length. Put $\epsilon=0$ for a common start and $1$ otherwise.
Then $L-b\le n-d$. Choose either branch of each pair independently with
probability $1/2$. A colour is forced if some pair contains it on both
branches. Write $f$ for their number, $m_0\le m$ for all colours present,
and $N_c$ for the number of occurrences of colour $c$. A forced colour
contributes $1\le(N_c+2)/4$ to the expectation. An unforced colour
occurring in $b_c$ pairs contributes
\[
 1-2^{-b_c}\le(N_c+1)/4,\qquad b_c\le N_c.
\]
Each noninitial pair has distinct first colours, so it forces at most
$\ell_1+\ell_2-2$ colours. The initial pair costs at most one more. Thus
\[
 f\le L-2b+\epsilon,\qquad
 4\mathbb E[t]\le L+m_0+f
 \le2(L-b)+m+\epsilon\le2(n-d)+m+\epsilon.
\]
Conditional expectation chooses the branches in polynomial time:
the remaining appearance probabilities are explicit products of halves.
Taking $t=m$ gives the mandatory-colour bounds.
Sharpness follows by concatenating $p$ diamonds with colour words
$ab,ba$ and $q$ pairs of one-edge branches of distinct colours:
\[
 (n,m,t)=(1+3p+q,2p+2q,2p+q).
\]
For distinct starts, prepend two same-coloured edges from two sources
to a common head; then $(n,d,m,t)=(3+3p+q,2,1+2p+2q,1+2p+q)$.

\emph{3. Count the extremal branch pairs.} Assign each mandatory colour to one branch
pair on both branches of which it occurs. Such a pair exists, since
otherwise choosing an avoiding branch in every pair avoids that colour.
This count uses only the mandatory colours; additional colours can be ignored.
A later pair receiving $q$ colours and having lengths $\ell_1,\ell_2$
adds $\ell_1+\ell_2-1$ vertices, with
\[
\begin{array}{c|c|c}
q&\text{minimum added vertices}&\text{excess over }3q/2\\\hline
0&1&1\\
1&2&1/2\\
2&3&0\\
3&5&1/2\\
q\ge4&2q-1&q/2-1.
\end{array}
\]
For a common start, counting unused seeds gives $n\ge d+3m/2$.
For distinct starts, if the initial pair receives $q$ colours, then
\[
 n-d\ge\max\{1,2q-1\}+\frac{3(m-q)}2
 \ge\frac{3m-1}2.
\]
Equality requires $q=1$, two initial edges of the same colour, followed
by two-colour diamonds with reversed colour orders.

\emph{4. Test extra arcs by suffixes.} For a vertex $v$ outside $D$ set
\[
 R(v)=\{c:\text{a selected }v\text{--}z\text{ suffix avoids }c\}.
\]
Mandatory colours impose the exact restriction
\begin{equation}\label{fr:suffix}
                    u\xrightarrow{c}v,\ u\in D
                    \quad\Longrightarrow\quad R(v)\subseteq\{c\}.
\end{equation}
In the equality chain, every suffix avoids the initial colour $c_0$;
a suffix starting after the first head also misses a diamond colour.
Thus all $D$-arcs have colour $c_0$ and that first head.

The two larger boundaries have excess at most one. The preceding
integer count leaves exactly the rows below. A two-colour diamond has
zero excess; an odd pair is either a $(1,2)$ triangle or a $(3,3)$ pair.
\[
\begin{array}{c|c|l}
\text{initial pair}&\text{excess}&
 \text{targets permitted by \eqref{fr:suffix}}\\\hline
\text{common start}&0&\text{first diamond's two internal vertices}\\
q=2&(0\text{ or }1/2)&\text{the two initial first vertices}\\
q=3&0&\text{the two initial first vertices}\\
q=1&1/2&\text{one ordinary colour; at most one alternative colour}\\
q=1&1&\begin{tabular}[t]{@{}l@{}}one ordinary colour and one unrestricted target,\\or at most two colours\end{tabular}.
\end{array}
\]
Here the $q=1$ half-excess row has one odd pair. Its only alternative
is the internal vertex of a triangle with order $(c_1,c_0)$; its
incoming arc must have colour $c_1$. For excess one the complete list is
\[
 \begin{gathered}
 \text{one unused vertex};\quad \text{one extra initial edge};\\
 \text{one unassigned pair};\quad\text{one extra diamond edge};\\
 \text{one four-colour pair};\quad\text{two odd pairs}.
 \end{gathered}
\]
The first two give one unrestricted target. An unassigned pair can be
traversed avoiding $c_0$; a four-colour pair uses its assigned colours.
An extra diamond edge gives one alternative colour. With two odd pairs,
a second exceptional triangle suffix misses both $c_0$ and the first
triangle's assigned colour, so \eqref{fr:suffix} excludes its entrance.
A common start with half-excess similarly allows an unrestricted target
only at the internal vertex of its first triangle. These cases prove
\eqref{fr:profiles}: three incoming colours require two at the single
unrestricted target.
\end{proof}

\begin{corollary}\label{fr:strict-repair}
For the prescribed partition $E-a=B_0\sqcup\cdots\sqcup B_{k-1}$,
put $D=C(a,B_0)-a$, $d=|D|$, and suppose $b\notin D$ and
\[
 |(E-b)\cap\cl X|\le k|X|-1
 \qquad(D\subseteq X\subseteq B_0-b).
\]
Then a partition of $E-b$ can be constructed in polynomial
independence-oracle time while changing at most
\[
 \min\left\{k,r-d+1,1+\left\lfloor\frac{2r+k-3}{4}\right\rfloor\right\}
\]
rows, and, for $d\ge2$, at most
$1+\lfloor(2r-2d+k)/4\rfloor$ rows. Global strict $k$-density of
$M|(E-b)$ implies the displayed hypothesis.
\end{corollary}
\begin{proof}
Equation~\eqref{fr:cut} gives every cut size at least two. Substitute
$(n,m)=(r,k-1)$ in \eqref{fr:quantitative-path} and apply exact repair.
For $d\ge2$, its bound improves the $d=1$ expression by $2d-3$ in the
numerator. Matroid partition constructs the selected rows. Each
$(E-b)\cap\cl X$ is a proper flat of rank $|X|$ in the target restriction.
\end{proof}

\begin{remark}\label{fr:graphic-repair-sharp}
The two quantitative bounds are sharp already for graphic matroids
whose target support is globally strictly $k$-dense.
Indeed, any acyclic coloured digraph with at most one arc per
tail--colour pair has a graphic realization: take a star as the anchor,
and in colour $c$ replace spoke $v*$ by $vw$ for each arc
$v\xrightarrow{c}w$. Every colour class is a spanning tree, and its
fundamental supports give exactly the prescribed arcs.
A repeated spoke or an edge between two source vertices realizes a
source of size one or two. Applying this construction to the extremal
paths in Lemma~\ref{fr:paths} gives, respectively,
\[
\begin{array}{c|c|c|c}
r&k&d&\text{minimum changed rows}\\\hline
1+3p+q&1+2p+2q&1&1+2p+q\\
3+3p+q&2+2p+2q&2&2+2p+q .
\end{array}
\]
Here $p,q\ge0$, with $p+q>0$ in the first row. The selected-colour
criterion gives exactly the displayed optima, so both floor bounds
are attained. The edge joining the two source vertices in the
second construction has fundamental circuit consisting of that edge
and the two source spokes, hence $d=2$.

Global strictness follows from the same realization. Every digraph
vertex is reachable from $D$ and reaches $x$. For a nonempty proper
$S\subset V$, the target edges induced by $\{*\}\cup S$ satisfy
\[
 k|S|-|E_{U'}[\{*\}\cup S]|
 =c(S)+\mathbf1_{x\in S}-\mathbf1_{D\subseteq S}>0.
\]
If $D\subseteq S$ and $x\notin S$, use $c(S)\ge2$; if
$x\notin S$ and $D\nsubseteq S$, use reachability to $x$;
if $x\in S$ and $D\subseteq S$, use reachability from $D$.
The fourth case has the positive indicator term.
For $X$ avoiding the root, the anchor contributes no edge, whence
\[
 |E_{U'}[X]|\le(k-1)(|X|-1)+1<k(|X|-1)\qquad(|X|\ge3).
\]
Two-vertex sets are strict as well: the new edge is root-incident
when $d=1$, and when $d=2$ its endpoint pair had no previous edge.
Summing over the nontrivial vertex blocks of any proper positive-rank
flat gives $|F|<kr(F)$.
\end{remark}

\Needspace{20\baselineskip}
\begin{corollary}\label{fr:individual-retention}
Fix $E-a=B_0\sqcup\cdots\sqcup B_{k-1}$ with $b\in B_0$ and suppose
\[
 |F|\le kr(F)-1\qquad
 (0<r(F)<r,\ a\in F,\ b\notin F).
\]
At most
\[
 \min\{k-1,\lfloor2(r-1)/3\rfloor\}
\]
of the displayed nonanchor bases fail to occur in any partition of
$E-b$. If $D=C(a,B_0)-a$ avoids $b$ and $d=|D|\ge2$, the bound improves to
\[
 \min\{k-1,\lfloor(2(r-d)+1)/3\rfloor\}.
\]
If $b\in D$, all nonanchor bases are retainable. In particular
$3k>2r+1$ guarantees at least one retainable displayed nonanchor basis.
Each such basis can be identified and retained in polynomial
original-independence-oracle time.
\end{corollary}
\begin{proof}
The directional hypothesis makes every cut in \eqref{fr:cut} at least
two. A row is individually unretainable exactly when its colour is
mandatory. For $m$ such colours, Lemma~\ref{fr:paths} gives
\[
 3m\le2(r-1),\qquad
 d\ge2\Longrightarrow3m\le2(r-d)+1.
\]
Delete each colour and test reachability; exact repair and matroid
partition construct every successful target. If $b\in D$, change only
the anchor.
\end{proof}

\subsection{Lifting through an actual auxiliary matroid}
A flat with $kf-1$ points leaves one row short of an inside basis.
The outside of that row carries one extra point. The auxiliary
matroid below records precisely these two kinds of row. For a flat
$F$ of rank $1\le f<r$, put $G=E-F$, $P=M|F$,
$N=(M/F)|G$, and $q=r-f$. Principal truncation $f-1$ times on $F$,
followed by restriction to $G$ and one nonloop $p$ in the resulting
rank-one flat, gives a matroid $T$ with, for $Z\subseteq G$,
\begin{equation}\label{fr:compression}
 r_T(Z)=\min\{r_M(Z),r_N(Z)+1\},\qquad
 r_T(Z+p)=r_N(Z)+1.
\end{equation}
Indeed the first rank is
$\min\{r_M(Z),r_M(Z\cup F)-(f-1)\}$, and adjoining $p$ forces
the second value. Hence $T/p=N$. Its unmarked bases are the independent
$(q+1)$-sets spanning $N$; its marked bases are $p$ adjoined to $N$-bases.
For an unmarked $X=J+x$, $J\in\mathcal B(N)$, set
\begin{equation}\label{fr:actual-quotient}
 Q_X=(M/X)|F,\qquad P_X=(M/J)|(F+x);\qquad
 P_X\setminus x=P,\quad P_X/x=Q_X.
\end{equation}
Indeed $J$ is independent over $F$, so contraction by $J$ preserves
$P$; independence of $J+x$ gives $r(Q_X)=f-1$. Each outside part
therefore specifies its own elementary quotient of the same $P$.
The common-section lemmas below apply to these separate realizations.

We will use the same union test for every filling. For a loopless
rank-$f$ matroid $P$ on $F$, an elementary rank-$(f-1)$ quotient $Q$,
and $U\subseteq F$, matroid union gives
\begin{equation}\label{fr:strict-union}
\begin{gathered}
 |U|=kf-1,\qquad
 |U\cap H|\le kr_P(H)-1\quad(0<r_P(H)<f)\\
 \Longrightarrow\quad U\in\mathcal B((k-1)P\vee Q).
\end{gathered}
\end{equation}
Indeed $r_Q\ge r_P-1$ handles nonspanning sets, and the total capacity
$(k-1)f+(f-1)=|U|$ handles spanning sets.

\begin{lemma}\label{fr:mixed-flat}
Let $M$ have rank $r$ on $kr+1$ elements, and suppose that both
$M\setminus a$ and $M\setminus b$ partition into $k$ bases.
Let $F$ be a rank-$f$ flat with $a\in F$, $b\notin F$, $|F|=kf$
and $2\le f<r$. Put $P=M|F$, and assume
\[
 |H-a|\le kr_P(H)-1\qquad(H\subseteq F,\ 0<r_P(H)<f).
\]
If common deletion for $k$ parts holds in ranks $f$ and $r-f+1$,
it holds for the two given deletions of $M$.
\end{lemma}
\begin{proof}
By \eqref{fr:strict-union}, $F-a$ partitions into $k-1$ $P$-bases
and a basis of every elementary quotient of $P$.
Replace $p$ in \eqref{fr:compression} by $k$ parallel markers.
The two outside allocations are
\[
\begin{array}{c|cc|c}
 &\text{marked normal parts}&\text{unmarked parts}&\text{auxiliary deletion}\\\hline
M-a&k-1&1&U-p_k\\
M-b&k&0&U-b.
\end{array}
\]
Their common basis is $Y+p_i$, with $Y\in\mathcal B(N)$. Write the
source exceptional part as $X=J+x$. In $P_X$, both deletions at $a,x$
are feasible. A common inside basis
$C\subseteq F-a$ can therefore be assigned to $Y$ at both ends.
Assign the $x$-part to $J$, and all other inside bases to the normal
outside parts. Both resulting partitions contain $C\cup Y$.
\end{proof}

\begin{lemma}\label{fr:uniform-allocation}
Let $h\ge2$, $k\ge3$, and let $P$ be a parallel extension of a uniform
rank-$h$ matroid on $kh-1$ labels, with each class of size at most $k-2$.
Fix $a\in E(P)$. For any elementary rank-$(h-1)$ quotients
$Q_1,Q_2,Q_3$, some $P$-basis $C$ avoiding $a$ satisfies
\[
\begin{array}{rcl}
 E(P)-a-C&\in&\mathcal B((k-3)P\vee Q_1\vee Q_2),\\
 E(P)-C&\in&\mathcal B((k-2)P\vee Q_3).
\end{array}
\]
For elementary quotients $Q,Q'$, a $Q$-basis $J$ avoiding $a$ also satisfies
\[
 E(P)-a-J\in\mathcal B((k-2)P\vee Q'),\qquad
 E(P)-J\in\mathcal B((k-1)P).
\]
Here a basis of a union matroid has the indicated partition into bases.
\end{lemma}
\begin{proof}
A proper rank-$t$ set lies in $t$ parallel classes, so
\[
 |X|\le(k-2)t\le(k-1)t-2\quad(t\ge2).
\]
Only a rank-one inequality for the first union can fail: both $Q_1,Q_2$
loop a class $H$ with $|H-a|=k-2$. Each elementary quotient loops at
most one class, so there is at most one such $H$. Choose $C$ to meet it
when present. There are at least $h+1$ classes, so $C$ extends to a basis
avoiding $a$. For every other union the proper-set capacity is at least
$(k-1)t-1\ge(k-2)t$. The full capacities and remaining cardinalities are
\[
                  kh-h-2,\quad kh-h-1,\quad kh-h-1,\quad kh-h.
\]
Matroid union proves all four allocations. Since $E(P)-a$ spans $P$, it
contains a $Q$-basis $J$. The argument uses only $k-3\ge0$.
\end{proof}

For later use, consider a support flat $F$ with $|F|=kh-1$ and the
hypotheses of Lemma~\ref{fr:uniform-allocation}. Equitable repartition
on $F$~\cite{ALRV} gives two exceptional source parts and one exceptional
target part. Replace the marker in \eqref{fr:compression} by $k-1$
parallel labels. A common auxiliary basis lifts as follows:
\begin{equation}\label{fr:two-one-lift}
\begin{array}{c|c|c}
\text{common auxiliary basis}&\text{common inside part}&\text{allocation used}\\\hline
Y+p_i&C\in\mathcal B(P)&(Q_1,Q_2;Q_3)\\
X\text{ unmarked}&J\in\mathcal B(Q_X)&(Q_X;Q').
\end{array}
\end{equation}
The auxiliary rank is $r-h+1$ and its two deletions have $k$ bases.
Every assigned union is a basis by \eqref{fr:actual-quotient}; this
construction uses the separately specified quotients themselves.

\subsection{Proof of the retention threshold}
\begin{proof}[Proof of Theorem~\ref{fr:retention}]
\emph{1. Normalize and remove one-cuts.} Fix $k$ and induct on $r$; rank one is immediate.
Parallel holes permit replacement. A tight flat avoiding both holes
contracts to a smaller-rank instance and lifts with a fixed inside basis.
Hence suppose neither occurs. Normalize the $b$-containing anchor to
avoid the parallel class $A$ of $a$: $|A|\le k$, so an $A$-avoiding
row exists; symmetric exchange moves any anchor $A$-point into it.
Then $d=|D|\ge2$. If $b\in D$, replace it directly. Otherwise
\[
 D\subseteq B_0-b,\qquad
 \delta(X)=k|X|+1-|\cl X|\ge1.
\]
Equality gives a separating tight flat $F$ of rank $2\le f<r$.
Its proper subflats satisfy the hypothesis of Lemma~\ref{fr:mixed-flat}:
remove $a$ when present; otherwise use the absence of a hole-free tight
flat. Both auxiliary ranks are smaller. Thus every remaining cut is
at least two, with all $m=k-1$ colours mandatory.

\emph{2. The inclusive range.} Lemma~\ref{fr:paths} gives
\[
                 3(k-1)-1\le2(r-d)\le2r-4.
\]
Together with $3k\ge2r$, this forces $3k=2r$, $d=2$, and the first
profile of \eqref{fr:profiles}. On $F=\cl D$, one nonanchor basis has
zero points and all others have two. For $k\ge4$, one equitable transfer
from a saturated row to the empty row changes the deficiencies
\[
                 (2,0,\ldots)\longmapsto(1,1,0,\ldots),
\]
while preserving $B_0,D$. The equality profile again permits only one
deficient row, a contradiction. If $k=2$, then $r=3$; write
$B_0=\{u,v,b\}$, $D=\{u,v\}$, $B_1\cap F=\varnothing$.
A symmetric exchange $u\leftrightarrow e\in B_1$ gives the common basis
$B_1-e+u$, since both $\{v,b,e\}$ and $\{v,a,e\}$ are bases.

\emph{3. The two remaining boundary values.} Assume $k\ge5$ and
$3k=2r-1$ or $2r-2$. Smaller ranks lie in Step~2. The support count and
\eqref{fr:profiles} give
\[
\begin{array}{c|c|c}
 k&d&\text{possible support profile}\\\hline
\text{odd}&2&|\Gamma_D|\le2\\
\text{even}&3&|\Gamma_D|=1\\
\text{even}&2&|\Gamma_D|\le2\text{ or a two-colour incoming head}.
\end{array}
\]
The $d=3$ row is excluded by the same one-unit transfer. In the last
row, suppose $v$ receives two colours from $D$. Every colour is mandatory
from $D'=D+v$: prepend an incoming colour different from a proposed
omitted colour. Its profile allows only one outgoing colour $c_0$.
If $|\Gamma_D|\ge3$, protect two incoming colours $p,q\ne c_0$ and their
matchings. On $\cl D'$, transfer one unit to the unique deficient
$c_0$-row from a saturated row outside $\{c_0,p,q\}$; such a row exists
since $m\ge5$. The protected arcs keep every colour mandatory from $D'$
but there are now two deficient rows. Hence $|\Gamma_D|\le2$.
Equitability distributes a total deficiency of at least three over
three nonanchor rows, contradicting this bound. Therefore every
normalized anchor, in either orientation of the holes, has
\begin{equation}\label{fr:support-line}
                       d=2,\qquad |\cl D|=2k-1.
\end{equation}

\emph{4. Eliminate \eqref{fr:support-line}.} First every proper positive-rank
flat is strictly $k$-dense. To see this, the union matroid $kM$ has
corank one and a unique circuit $\Lambda$ containing both holes, with
$|\Lambda|=kr_M(\Lambda)+1$. It is an $M$-flat; an extra point in its
closure would give union nullity two. If $\Lambda\ne E$, lift the
smaller-rank common basis through $M/\Lambda$. Thus $\Lambda=E$ and
$|H|\le kr(H)$ on proper flats.

A parallel class $A$ of size $k$ contains exactly one hole, say $a$.
Its support line has $|F-A|=k-1$. Choose $u\in D$ in a smaller
parallel class of $F-A$; at least two other points are nonparallel to
$u$. In $N=M/A$, both $N-u,N-b$ are feasible: $B_0-u+a$ is a basis,
and every other source row contains one point of $A-a$. Their common basis $C$
avoids one of the two available partner rows. Add $u$ to that row,
append the labels of $A-a$ elsewhere at the source and all labels of
$A$ at the target, using the same label on $C$. This contradicts failure.
For a minimal tight flat $H$ of rank $f\ge2$, its proper subflats are
strict; the following lifts exclude all hole positions:
\[
\begin{array}{c|l}
\{a,b\}\cap H&\text{smaller-rank instance and lift}\\\hline
\varnothing&M/H;\ \text{append fixed inside bases}\\
\{a\}\text{ or }\{b\}&\text{Lemma~\ref{fr:mixed-flat}}\\
\{a,b\}&(M/J)|(H+x),\ X=J+x\text{ a fixed exceptional outside part}.
\end{array}
\]
For the last row, strict density gives
$H-h\in\mathcal B((k-1)(M|H)\vee(M/X)|H)$ for $h=a,b$.
A common basis containing $x$ receives $J$; otherwise it receives the
same normal outside basis. Consequently
\begin{equation}\label{fr:strict-density}
                         |H|\le kr(H)-1\quad(0<r(H)<r).
\end{equation}

If all classes of the support line have size at most $k-2$,
\eqref{fr:two-one-lift} with $h=2$ gives a common whole basis.
Otherwise choose a class $H\subset F$ of size $k-1$, set $R=F-H$, and
contract it to $N=M/H$. Every two-element deletion of $N$ is feasible:
\[
 |X|\le k(t+1)-1-(k-1)=kt\quad(r_N(X)=t<r-1).
\]
The set $R$ is a parallel class in $N$ of size $k$. The following
lower-rank constructions leave only $F=H\sqcup K\sqcup\{a\}$ with
$|H|=|K|=k-1$ and $a$ a singleton class.
\[
\begin{array}{c|c|l}
\text{case}&\text{deletions}&\text{append outside the common row}\\\hline
 a\notin H,\ |[c]_R|\le k-3, c\ne a
 &N-\{a,c\},N-\{b,c\}&
 c\text{ beside a nonparallel }R\text{-point}\\
 a\in H,\ R\ne(k-1,1)
 &N-\{c,d\},N-\{c,b\}&
 c,d\text{ at source; }c\text{ at target}\\
 a\in H,\ R=(k-1,1)
 &\text{contract its }(k-1)\text{-class}&\text{apply the first row}.
\end{array}
\]
In the first row at least two partner points remain at either endpoint.
In the second, if the largest $R$-class has size $k-2$, choose $c,d$
outside it; otherwise choose any two. After deleting $c,d$ and the
at-most-one $R$-point in the common row, Hall's inequalities are
\[
 |N(c)|\ge1,\qquad |N(d)|\ge1,\qquad |N(c)\cup N(d)|\ge2.
\]
If $c,d$ are parallel, at least three points lie outside their class;
otherwise each class has at most $k-3$ points. These inequalities give
the two distinct partner rows. Append the $H$-labels elsewhere, with
the same surviving label on the common row. In the first row, absence
of $c$ forces $R=(k-1,1)$ with singleton $a$, proving the assertion.

Now $D=\{u,v\}$ with $u\in H,v\in K$. Balance the nonanchor rows on
$F$; their two singleton intersections lie in $H,K$, respectively.
Exchange $v$ with the row having its sole $F$-point in $H$. The point
entering the anchor lies outside $F$, so the new normalized anchor has
a different support line $F'$ through $a$. By \eqref{fr:support-line},
\[
 F\cap F'=\{a\},\quad r(F\cup F')=3<r,\quad
 |F\cup F'|=4k-3>3k-1,
\]
contradicting \eqref{fr:strict-density}. This proves \eqref{fr:retention-range}.

\emph{5. Retain repeatedly, or use girth.} Remove common bases while at
least $\tau(r)$ parts remain. Each restriction still has rank $r$,
giving $k-\tau(r)+1$. For girth, normalize as in Step~1. The circuit
$a+D$ lies in $M-b$ and uses distinct parallel classes, so $|D|\ge g-1$.
A shortest $D$--$b$ path has no internal point in $D$ and at most
$r-|D|$ edges. Exact repair changes at most $1+r-|D|\le r-g+2$ rows,
which proves \eqref{fr:girth-count}.
\end{proof}

\begin{theorem}\label{fr:bounded-girth}
Let $a,b$ be feasible deletions and $3\le g\le r+1$.
Suppose the simplification of $M-b$ has girth at least $g$, and its
parallel classes have size at most $k-2$. For $k\ge4$, a common basis
exists if
\[
 3k\ge\begin{cases}2r-2g+5,&k=4,\\2r-2g+4,&k\ge5.\end{cases}
\]
If the class bound is instead $\mu$, then for
$k\ge T=\max\{5,\mu+2,\lceil(2r-2g+4)/3\rceil\}$,
at least $k-T+1$ whole bases can be retained.
When $\mu\le2$ and $r\le g+3$, one may take $T=4$.
\end{theorem}
\begin{proof}
Put $h=g-1$. For a flat $F$ of rank $0<t<h$, the set $F-b$ lies in at
most $t$ parallel classes, so
\[
 |F|\le(k-2)t+\mathbf1_{b\in F}<kt.
\]
Thus hole-free
tight flats have rank at least $h$ and contract into the inclusive
range. A normalized support has $d\ge h$. A value-one cut yields a
separating flat of rank $f\ge h$; its outside compression has rank
$\le r-h+1$ in the inclusive range, and its inside specified deletion
is a restriction of $M-b$. Induction on $r$ and Lemma~\ref{fr:mixed-flat}
remove all such cuts.

The only surviving profiles are
\[
\begin{array}{c|c}
 k& (d,n-d)\\\hline
 \text{odd}&(h,3m/2)\\
 4&(h,(3m-1)/2)\\
 \text{even},\ k\ge6&(h,(3m-1)/2),\ (h,(3m+1)/2),\ (h+1,(3m-1)/2).
\end{array}
\]
The one-colour rows contradict a one-unit transfer. The protected-two-colour
argument in Step~3 above applies to the surplus row, since $m\ge5$.
Equitability then gives total deficiency two, hence a support flat
$F$ with $r(F)=h$, $|F|=kh-1$. Its simplification is uniform because
it has no circuit of size at most $h$. Apply
Lemma~\ref{fr:uniform-allocation} and \eqref{fr:two-one-lift}; the
outside rank $r-h+1$ is in the inclusive range. Finally remove common
bases down to $T$; restriction preserves the girth and class bounds.
For $\mu\le2$ and $r\le g+3$, the four-part inequality holds, so this
iteration continues down to four parts.
\end{proof}

\begin{proposition}\label{fr:retention-oracle}
Theorems~\ref{fr:retention} and~\ref{fr:bounded-girth}, including their
repeated-retention conclusions, have polynomial constructions in the
original independence oracle, with rank and number of parts variable.
\end{proposition}
\begin{proof}
Matroid partition constructs the endpoint partitions and each selected
lift. Fundamental circuits, matchings, reachability, integral two-unit
flow and equitable transfers are polynomial. To find a tight flat,
minimize $kr(A)-|A|$ with one forced label and the required excluded
labels; repeat inside a minimizer for inclusion minimality
\cite{Schrijver2000,IFF2001}. A nonempty zero set is closed, since an
additional closure point would violate the feasible deletion's union
inequality. The unique circuit of the corank-one union is computed by
\[
 \Lambda=\{a\}\cup\{x\in E-a:E-x\in\mathcal B(kM)\}.
\]
The only branching inclusive lift has child ranks $f,r-f+1\ge2$, and
\[
 (f-1)+(r-f+1-1)=r-1.
\]
Its recursion therefore has $O(r)$ nodes. The improved boundary uses
polynomially many transfers and partner tests followed by inclusive
calls. In the girth proof, the additional inside branch is a minor of
strictly smaller rank; its outside calls are inclusive. Repeated
retention makes at most $k$ calls.

We implement every derived oracle in the original one. Write $N+_Fp$
for the principal extension placing $p$ freely in $\cl_N F$.
A principal truncation is a principal extension followed by contraction. Postpone
all contractions into a set $C$ and all deletions by restricting the
live labels. A principal extension into a set $F$ after contraction
lifts to a principal extension into $F\cup C$ before contraction:
\[
 ((N+_{F\cup C}p)/C)=(N/C)+_F p.
\]
Represent the original labels by isolated terminal vertices. Each
principal extension adds a new vertex $p$ and arcs $p\to f$ for all
$f$ in its support. Inductively, a set $X$ is independent in the
uncontracted extension exactly when vertex-disjoint paths link $X$
to an independent set of original labels. Indeed,
\[
 X+p\text{ is independent}
 \iff \exists f\in F-X:\ X+f\text{ is independent},
\]
and the new path starts with $p\to f$.

For a specified source set $X$, let $L_X$ be the gammoid on the
original labels whose independent sets are linkable from subsets
of $X$. Its oracle is a maximum-flow test. Hence the rank of $X$
in the uncontracted extension is
\[
 \rho(X)=\max\{|T|:T\in\mathcal I(M)\cap\mathcal I(L_X)\},
 \qquad r_{
m derived}(A)=\rho(A\cup C)-\rho(C).
\]
Matroid intersection~\cite{EdmondsIntersection1979} computes these ranks with polynomially many
original independence queries. The network has polynomial size,
since each recursive step uses only polynomially many principal
extensions and parallel markers. Thus all oracle calls made by the
construction have polynomial cost in the original input size.
\end{proof}

\section{White's conjecture through rank five}\label{fr:rank-section}
The generating-degree bound reduces rank five to lengths $3,4,5$.
Tight and almost-tight flats give smaller auxiliary matroids; the
remaining flat bounds give eligible-basis paths lifted by common bases.
The final proof of Theorem~\ref{fr:rank-five} lists these reductions
in their order of use.
\begin{theorem}\label{fr:rank-five}\label{fa:rank-five}
Every matroid of rank or corank at most five has full indexed White:
\[
 \min\{r(M),r(M^*)\}\le5\quad\Longrightarrow\quad S_k(M)
 \quad(k\ge1).
\]
This includes every matroid on at most eleven elements. Over every
commutative ring its commutative and free-associative basis ideals are
generated by single symmetric exchanges. In these ranks each length-$k$
fibre has diameter at most $Ck$, for an absolute constant $C$.
If exchanges are restricted to consecutive positions, the diameter is
at most $C'k^2$ for an absolute constant $C'$. Both orders in $k$ are optimal.
\end{theorem}

\begin{theorem}\label{fr:pair-eight}\label{fa:pair-eight}
Every ordered-pair fibre of effective rank at most eight is connected.
Consequently $S_2(M)$ holds if rank or corank is at most eight, or if
$|E(M)|\le17$. The thresholds $9$ in rank, $9$ in corank, and $18$
in ground-set size are attained by Larson's binary matroid.
\end{theorem}
\begin{proof}
For a fixed pair fibre, let $C$ be the common intersection and let
$X$ be its singly occurring elements. Its graph is exactly the
complementary-pair graph of $(M/C)|X$, of rank $s=|X|/2$.
Choose bases $A,B$ in different components at minimum distance
$d=|A-B|$. Then
\begin{equation}\label{fr:pair-distance}
                         2\le d\le\lfloor(s+1)/2\rfloor.
\end{equation}
Indeed $d=1$ is an edge. If $2d\ge s+2$, choose $Y\subseteq A-B$
with $|Y|=d-1$. Multiple symmetric exchange~\cite{Greene1973} gives
$Z\subseteq E-A$, $|Z|=d-1$, and a complementary basis $W=A-Y+Z$.
Then
\[
 |W-A|=d-1,\quad |Z\cap(B-A)|\ge2d-s-1,\quad
 |W-B|\le s-d+1<d,
\]
placing $W$ in both components.

The six refutations in \eqref{fr:pair-table} exclude all remaining
distances in rank seven and then rank eight. The rank-eight distance-two
reduction uses the following necessary caps for nonempty proper sets $F$:
\[
 |F|<2r(F),\qquad
 |F|=2h-1\Rightarrow\max\{r_M(F),r_{M^*}(F)\}>h\quad(h=2,3,4).
\]
A tight set splits into smaller restriction and contraction fibres.
Failure of the second cap gives a $2$-sum with factor ranks at most
seven: $r(F)=h$, $r(E-F)=9-h$. Lemma~\ref{lem:pair-refinement-and-closure}
lifts pair connectivity through this $2$-sum.

For $s<7$, append $7-s$ copies of $U_{1,2}$ and project a rank-seven
path. Restore $C$ and use duality. Larson's rank-nine binary example
has disconnected unordered complementary pairs~\cite[Theorem~1.5]{Larson},
so its ordered graph is disconnected as well.
\end{proof}

\begin{corollary}\label{fr:quadratic-indexed}
If $d=\min\{r(M),r(M^*)\}\le8$, then
\[
                         Q(M)\iff S(M).
\]
In particular this equivalence holds on at most seventeen elements.
A matroid with $Q(M)$ and without $S(M)$ has rank and corank at least
nine and at least eighteen elements. Larson's matroid attains all
three bounds.
\end{corollary}
\begin{proof}
Combine $S_2(M)$ from Theorem~\ref{fr:pair-eight} with
$S\iff Q\wedge S_2$ from Lemma~\ref{lem:pair-refinement-and-closure}.
Theorem~\ref{at:larson} gives sharpness.
\end{proof}

\begin{corollary}\label{fr:binary-obstruction}
Every binary matroid failing $Q$ has rank and corank at least six,
at least twelve elements, and a proper $P_9$ or $P_9^*$ minor.
A minor-minimal binary failure of $Q$ is $3$-connected. Each of its
proper minors whose rank or corank is at most eight has full indexed
White.
\end{corollary}
\begin{proof}
The rank bounds follow from Theorem~\ref{fr:rank-five};
Theorem~\ref{st:binary} gives one of the two specified minors.
It is proper because it has nine elements. If a minor-minimal failure
had a $1$- or $2$-separation, its smaller factors would have $Q$ and
Lemma~\ref{lem:pair-refinement-and-closure} would give $Q$ for the
whole matroid. Its proper minors have $Q$ by minimality, so the last
claim follows from Corollary~\ref{fr:quadratic-indexed}.
\end{proof}

For a nonempty length-$k$ fibre of multidegree $u$, define
\[
 \mathcal V_u=\{B\in\mathcal B(M):u-\mathbf1_B\in(k-1)P(M)\},
 \qquad
 B\sim C\iff u-\mathbf1_B-\mathbf1_C\in(k-2)P(M),
\]
with $B\ne C$, and let $\Gamma_u$ be this graph.
\begin{lemma}\label{fr:cooccurrence}
Let $k\ge3$. If every residual fibre $u-\mathbf1_B$ for
$B\in\mathcal V_u$ is quadratically connected, the quadratic components
of the length-$k$ fibre are naturally in bijection with the components
of $\Gamma_u$. Only the residual fibres occurring at this $u$ are needed.
\end{lemma}
\begin{proof}
Tuples containing $B$ connect by moving $B$ to the first position and
using its residual path. A tuple's occurring bases form a clique, and
every quadratic move retains a basis since $k\ge3$. Conversely, an
edge of $\Gamma_u$ is realized by a tuple, by integer decomposition.
Consecutive edges along a graph path give realizing tuples with a
common basis, hence a quadratic path. These two maps identify components.
\end{proof}

\subsection{The finite input and its mathematical meaning}
The certificate supplement contains the literal formulas and retained
RUP traces. We describe their mathematical inputs and reductions below;
SAT certificates have also been used for the Boolean Pythagorean triples
theorem and Schur number five \cite{HeuleKullmannMarek2016,Heule2018}.
Write $b_B=\mathbf1_{B\in\mathcal B(M)}$ and let $c_B\in\{0,1\}$
record an exchange component.

\begin{lemma}[Finite certificates]\label{fr:certificates}
There are $54$ finite refutations by reverse unit propagation (RUP).
The six pair inputs are
\begin{equation}\label{fr:pair-table}
 (r,d)\in\{(7,2),(7,3),(7,4),(8,2),(8,3),(8,4)\}.
\end{equation}
The other inputs are rank-four cubics ($6$ cases), rank-four quartics
after cubic and tight-flat reduction ($26$), rank-five cubics after
tight and almost-tight reduction ($10$), rank-four common sections for
two elementary quotients ($4$), and strict and mixed three-point-class
rank-five sixteen-point common deletion ($1$ each). The supplement
contains their semantic reconstruction and the retained independent
checks of all $4\,182\,181$ additions, ending in the empty clause.
\end{lemma}
\begin{proof}
A counterexample gives its actual basis and independence flags and
its component colors. These satisfy the matroid clauses in the supplement.

\emph{Pairs.} Normalize $A=[r]$ and
$B=[r-d]\cup\{r+1,\ldots,r+d\}$, with $c_A=0,c_B=1$.
Put $v_U=b_Ub_{E-U}$. Minimum distance and multiple exchange give
\[
\begin{aligned}
 v_Uv_V=1,\ |U-V|<d&\Longrightarrow c_U=c_V,\\
 v_U=1&\Longrightarrow\bigvee_{|Y|=|X|}v_{U-X+Y}\quad(X\subseteq U).
\end{aligned}
\]
The $(8,2)$ input also uses exactly the two caps in the pair proof.

\emph{Cubic and quartic fibres.} Lemma~\ref{fr:cooccurrence} applies
with automatic quadratic connectivity at $k=3$, and with the cubic
result at rank four, $k=4$. Hence
\begin{equation}\label{fr:monochromatic}
 E=B_1\sqcup\cdots\sqcup B_k,\quad\prod_i b_{B_i}=1
 \quad\Longrightarrow\quad c_{B_1}=\cdots=c_{B_k},
\end{equation}
while two prescribed partitions have opposite colors. Their overlap
matrices have margins $r$ and respectively $6,29,10$ orbits for
$(r,k)=(4,3),(4,4),(5,3)$. An entry $r$ gives a common row;
three quartic orbits have two disjoint $2\times2$ blocks and connect
by two pair replacements, leaving $26$ inputs.

Tight-flat reduction requires a set meeting every prescribed row in
$h$ points to have rank at least $h+1$, for $1\le h\le3$ in rank-four
quartics and $1\le h\le4$ in rank-five cubics. Almost-tight reduction
adds the latter inequality for counts $(h-1,h,h)$, $h=2,3$.
These are the asserted reduced inputs; the alternative packing flags
and ordinary dual and symmetric-exchange clauses are recorded in the
supplement.

\emph{Common sections.} For $f=4,k=3$ in
Lemma~\ref{fr:common-section}, use separate extensions
$P^{(i)}\setminus p_i=P$, $P^{(i)}/p_i=Q_i$.
Matroid intersection gives a common quotient basis $A$; normalize
$A=\{0,1,2\}$ and $A+3\in\mathcal B(P)$.
If $F-A$ cannot pack, union gives a rank-two five-set or rank-three
seven-set. Its rank and membership of $3$ leave four cases modulo
permutations of $\{4,\ldots,10\}$. The inputs share only the original
$P$-basis flags and forbid a common quotient basis whose complement
packs into two $P$-bases. Thus every counterexample realizes one input.

\emph{Sixteen-point deletions.} The proper-flat caps are $(2,5,8,11)$
in the strict case and $(3,6,9,12)$ in the mixed case. Normalize holes
$a=15,b=14$ and the partition into consecutive five-sets, declaring
$\{4,9,14\}$ parallel in the mixed case. The input forbids a basis
$D\subseteq W=\{0,\ldots,13\}$ for which both $W-D+14$ and $W-D+15$
pack into two bases. This is exactly the common-basis obstruction.

Cell permutations, endpoint interchange, reversal, duality and quotient
interchange preserve the constraints, with color complementation at
endpoint interchange. A least representative therefore satisfies the
symmetry clauses. Each retained RUP trace derives the empty clause,
contradicting the assignment given by a counterexample.
\end{proof}

\subsection{Common sections and small-rank retention}
Theorem~\ref{fr:retention} gives a common basis for two feasible
deletions throughout the ranges
\begin{equation}\label{fr:small-input}
 r\le3,\ k\ge2;\qquad r\le4,\ k\ge3;\qquad r\le5,\ k\ge4,
\end{equation}
since each satisfies $3k\ge2r$. The remaining small-rank lifts use
common sections of the elementary quotients specified by their
outside parts.

\begin{lemma}\label{fr:common-section}
Let $k\ge2$ and let $P$ be loopless of rank $f$ on $F$, where
$|F|=kf-1$ and $|H|\le kr_P(H)-1$ on every proper nonempty flat.
If $Q_1,Q_2$ are rank-$(f-1)$ matroids on $F$ satisfying
$r_{Q_i}(X)\ge r_P(X)-1$ for every $X\subseteq F$, they have a common
basis. If they are elementary quotients of $P$, a common basis $A$
can moreover be chosen with
\[
                  F-A\in\mathcal B((k-1)P)
\]
when $f\in\{2,3\}$ and when $f=4$, $k=3$.
The quotients may be realized in separate one-point extensions.
\end{lemma}
\begin{proof}
If $Q_1,Q_2$ have no common basis, matroid intersection gives
$F=X\sqcup Y$ with $r_{Q_1}(X)+r_{Q_2}(Y)\le f-2$.
Neither part spans $P$, and strict density gives
\[
 kf-1=|X|+|Y|
 \le k(r_P(X)+r_P(Y))-2\le kf-2,
\]
a contradiction.
For $f=2$, choose a point outside the two quotient loop classes;
their union has at most $2k-2<|F|$. Its complement has $2(k-1)$
points and class sizes at most $k-1$, hence partitions as required.

For $f=3$, call a line of size $2k-1$ heavy. There are at most two:
two have intersection $k-1$ and union $F$, while three would have
three disjoint $k$-point complements. A pair $A$ has a packable
complement exactly when it meets every heavy line. For a $P$-line $H$,
\[
\begin{aligned}
 r_Q(H)=2&\Longrightarrow\mathcal B(P|H)\subseteq\mathcal B(Q),\\
 r_Q(H)=1&\Longrightarrow\{x,y\}\in\mathcal B(Q)
       \quad(x\in H,\ y\notin H),
\end{aligned}
\]
where $x$ is a $Q$-nonloop. These follow from closure containment
and $r_Q(H+y)\ge r_P(H+y)-1=2$. Write $L_i$ for the loop class of $Q_i$.
\begin{center}
\renewcommand{\arraystretch}{1.18}
\begin{tabularx}{\linewidth}{@{}>{\raggedright\arraybackslash}p{.29\linewidth}X@{}}
\toprule
Ranks on heavy lines & Common pair meeting every heavy line\\
\midrule
No heavy line & Use matroid intersection as above.\\
$(2,2)$ & Take $A\in\mathcal B(P|H)$ meeting $K$ if present.\\
$(1,1)$ & Take $x\in H-(L_1\cup L_2)$ and $y\notin H$.\\
$(1,2)$, one line & Choose a $Q_2$-basis $\{x_1,x_2\}\subset H-L_1$
and $y\notin H\cup L_2$; use an independent pair $\{x_i,y\}$.\\
$(1,2),(1,2)$ & Take a $Q_2$-basis $\{x,y\}$ with
$x\in H-K$, $y\in K-H$.\\
$(1,2),(2,1)$ & Take $x\in(H-K)-L_1$ and $y\in(K-H)-L_2$.\\
\bottomrule
\end{tabularx}
\end{center}
The third row uses $|L_1\cup L_2|\le2k-2<|H|$.
In the fourth, $H-L_1$ contains two $P$-nonparallel points.
In the fifth, $H\cap K=L_1$; if every cross-pair were $Q_2$-dependent,
the $2k$ outside points would lie in one $Q_2$-parallel flat of
$P$-rank at most two, contradicting the $2k-1$ cap.
The rank-four case is Lemma~\ref{fr:certificates}.
\end{proof}

\begin{corollary}\label{fr:small-retention}
Two feasible $k$-base deletions may share $k-1$ bases if $r\le3$, $k\ge2$,
or if $r\le4$, $k\ge3$; in rank five they may share $k-2$ bases for
$k\ge3$. More generally, two separately specified feasible rank-$f$
one-point extensions of a common $(3f-1)$-point restriction share two
bases whenever $f\le4$.
\end{corollary}
\begin{proof}
For $f\le4$, first take two feasible extensions $P+z_1,P+z_2$
of a common $(3f-1)$-point restriction. If that restriction is strict,
Lemma~\ref{fr:common-section} gives a common quotient basis $A$ with
$F-A=H_1\sqcup H_2$; the bases $H_1,H_2$ are retained in both
extensions. If $H$ is a proper tight flat, neither extension point
is spanned by $H$. Contract $H$, use induction, and append the same
two bases of a fixed three-base partition of $H$.
For two three-base deletions, the common restriction has rank $r$,
since $3r-1>3(r-1)$. This proves the rank-four assertion at $k=3$.
The ranges~\eqref{fr:small-input} then permit repeated removal of common
bases. In rank at most three, remove common bases down to $k=2$.

It remains to find one common basis in rank five at $k=3$.
The union matroid $3M$ has corank one and hence a unique circuit
$\Lambda$, containing both holes. Matroid union gives
$|\Lambda|=3r_M(\Lambda)+1$. It is an $M$-flat, since an additional
point in its $M$-closure would give union nullity at least two.
If $\Lambda\ne E$, its rank is at most four; solve inside
$\Lambda$ and append a fixed basis of $M/\Lambda$.
Otherwise every proper flat has $|H|\le3r(H)$.
If all positive proper flats are strict, use the strict sixteen-point
certificate in Lemma~\ref{fr:certificates}.

Choose a minimal positive tight flat $H$. When $2\le r(H)\le4$,
all its proper positive subflats are strict, and the three possible
hole positions have the following lifts.
\begin{itemize}
\item If $H$ avoids both holes, contract $H$ and append a fixed inside
basis.
\item If $H$ contains exactly one hole, apply
Lemma~\ref{fr:mixed-flat}; both auxiliary ranks are at most four.
\item If $H$ contains both holes, fix an outside allocation with one
exceptional part $X=J+x$ and two normal parts. The inside extension
$R=(M/J)|(H+x)$ has feasible deletions at both holes by
\eqref{fr:strict-union}. A common basis of $R$ lifts
by adjoining $J$ when it contains $x$, and by adjoining the same
normal outside part otherwise.
\end{itemize}
If $r(H)=1$, it is a triple parallel class. Two holes in it can be
interchanged; two holes outside it reduce by contraction; one hole
in it is the mixed sixteen-point certificate. This proves $k=3$.
For $k\ge4$, repeatedly apply~\eqref{fr:small-input} to remove common
bases until three parts remain.
\end{proof}

\subsection{Almost-tight flats}
Rank at most three has quadratic generation by
Kashiwabara's theorem~\cite{ds:Kashiwabara2010}. The rank-four cubic
and quartic certificates, followed by Theorem~\ref{thm:rank-degree},
therefore give $Q$ in rank at most four. The pair theorem refines every
quadric to indexed symmetric exchanges.

\begin{proposition}\label{fr:almost-tight}
Suppose $E$ partitions into $k$ bases and $F$ is a flat of rank $f$
with $|F|=kf-1$. If $f\in\{2,3\}$, $k\ge2$, or $f=4$, $k=3$,
its fibre is connected by moves on at most $\max\{2,d\}$ rows,
where $d$ is any universal generating-degree bound in rank $r-f+1$.
If $F$ has no proper $k$-tight subflat, it suffices that its single
auxiliary fibre in \eqref{fr:compression} connects by $d$-row moves.
\end{proposition}
\begin{proof}
First assume every proper nonempty subflat of $P=M|F$ is strict.
Use \eqref{fr:compression} with $k-1$ parallel markers. Its rank is
$r-f+1$, and every partition has the form
\[
\begin{array}{c|c|c}
\text{rows}&\text{inside }F&\text{outside }F\\\hline
k-1& P\text{-basis}&N\text{-basis with marker}\\
1&Q_X\text{-basis}&X=J+x\text{ unmarked}.
\end{array}
\]
Lemma~\ref{fr:common-section} with $Q_X$ twice gives every lift.
At fixed outside allocation, the inside pieces are a partition of
$P_X$ in \eqref{fr:actual-quotient}. Its rank is at most four, so
Lemma~\ref{lem:single-marker} gives quadratic paths between fillings
with the prescribed exceptional position.

For an auxiliary move on positions $I$, keep all inside pieces if the
exceptional position is outside $I$. Otherwise its old and new quotients
$Q_X,Q_Y$ have a common section
\[
 A\in\mathcal B(Q_X)\cap\mathcal B(Q_Y),\qquad
 F-A=H_1\sqcup\cdots\sqcup H_{k-1}.
\]
Place the same $H_j$ outside $I$, and $A$ in the exceptional position
at both ends. One $I$-row replacement joins these prepared lifts.
Fixed-outside quadratic paths prepare and finish the step.

If a proper $H\subset F$ is $k$-tight, split at $H$. Its rank is
at most three. The contraction contains $F-H$ of rank $f-r(H)$ and
size $k(f-r(H))-1$, with the same auxiliary rank $r-f+1$. Induct on $f$;
if $f-r(H)=1$, the entire contraction has rank $r-f+1$. Restriction
and contraction paths lift separately, with two-row swaps aligning
factor assignments.
\end{proof}

\begin{figure}[tb]
\centering
\begin{tikzpicture}[x=1cm,y=.72cm,>=Stealth,font=\small]
\node at (-2.5,2.45) {old lift};
\node at (2.5,2.45) {new lift};
\node at (-2.5,1.9) {$\text{inside }F\;\mid\;\text{outside }F$};
\node at (2.5,1.9) {$\text{inside }F\;\mid\;\text{outside }F$};
\node[text=Teal] (fixedL) at (-2.5,1.15) {$H_j\mid U$};
\node[text=Teal] (fixedR) at (2.5,1.15) {$H_j\mid U$};
\node (exceptL) at (-2.5,.25) {$A\mid X$};
\node (exceptR) at (2.5,.25) {$A\mid Y$};
\node (normalL) at (-2.5,-.65) {$H_i\mid V$};
\node (normalR) at (2.5,-.65) {$H_i\mid V'$};
\draw[<->,Teal,thick] (fixedL)--node[above,text=Teal]{fixed basis}(fixedR);
\draw[->,Blue,thick] (exceptL)--node[above,text=Ink]{same section $A$}(exceptR);
\draw[->,Blue,thick] (normalL)--(normalR);
\node at (0,-1.45) {$A\in\mathcal B(Q_X)\cap\mathcal B(Q_Y),
 \qquad F-A=\bigsqcup_{\ell}H_\ell$};
\end{tikzpicture}
\caption{Lifting a move across an almost-tight flat. The two changed
outside parts satisfy $X\sqcup V=Y\sqcup V'$. A common section $A$
fits both exceptional parts. The displayed normal row $j$ lies
outside the move, so the complete basis $H_j\cup U$ is retained.
The other normal rows are omitted.}
\label{fig:fr:common-section}
\end{figure}
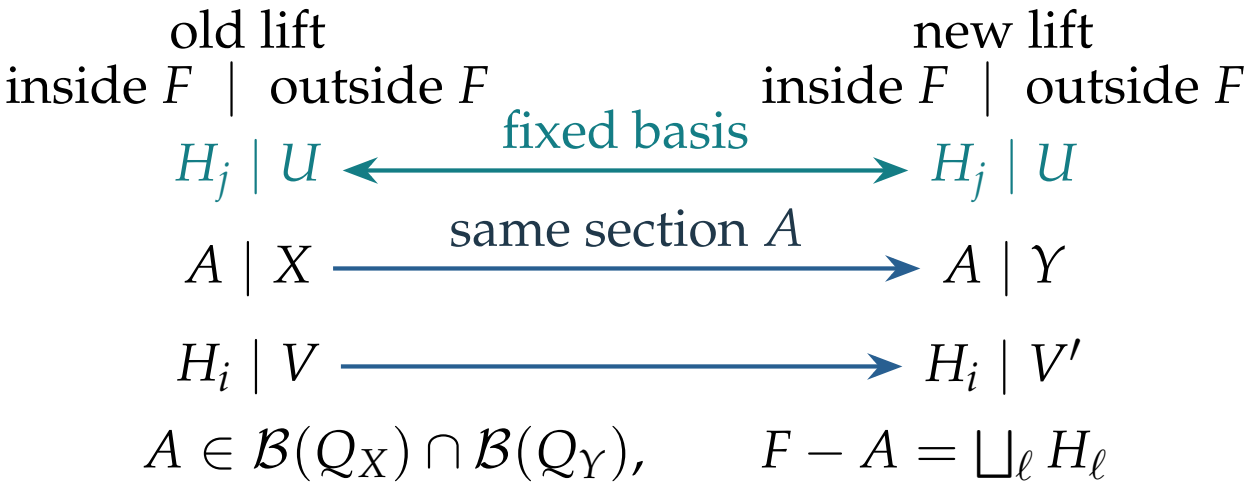

\begin{lemma}\label{fr:rank-five-cubic}
Every rank-five cubic fibre has full indexed symmetric exchange.
\end{lemma}
\begin{proof}
A tight proper flat splits into ranks at most four. A rank-two five-flat
or rank-three eight-flat is covered by Proposition~\ref{fr:almost-tight},
whose auxiliary rank is at most four. The remaining fibre satisfies
exactly the rank exclusions used by the ten rank-five cubic certificates.
Lemma~\ref{fr:certificates} gives $Q_3$, and pair-eight gives $S_3$.
\end{proof}

\begin{lemma}\label{fr:rank-five-hyperplane}
A rank-five $k$-base fibre with a hyperplane of size $4k-1$ has $S_k$.
\end{lemma}
\begin{proof}
Induct on $k$, starting with $k\le2$. Tight proper subflats split into
ranks at most four. Otherwise the rank-two auxiliary matroid in
\eqref{fr:compression} has one unmarked pair $X$ and $k-1$ marked
singletons. Every outside allocation lifts by \eqref{fr:strict-union}.
At fixed $X=\{a,b\}$, fillings are partitions of $(M/a)|(F+b)$ and
connect by rank-four $Q$. An auxiliary exchange changing the pair has
$X=\{a,b\}$ and $Y=\{a,c\}$. The two fillings are feasible deletions of
\[
 R=(M/a)|(F+b+c),\qquad r(R)=4,\qquad |E(R)|=4k+1.
\]
Since $k\ge3$, the ranges~\eqref{fr:small-input} give a common basis
$D\subset F$. Assign it to an unchanged normal outside row, whose
singleton is $z$. Removing the common whole basis gives
\begin{equation}\label{fr:hyperplane-induction}
 (D+z,B_2,\ldots,B_k)\ ,\ (D+z,C_2,\ldots,C_k),\qquad
 |F-D|=4(k-1)-1.
\end{equation}
Induction joins the remaining rows. Fixed-outside preparation lifts
the auxiliary path, and pair-eight refines its quadrics.
\end{proof}

\subsection{The parallel-class boundary}
A large parallel class leaves exactly one row without a point of
that class. After contraction, that row is indicated by a hole in
a packing of a rank-four matroid. Some such packings have no lift.
To pass them, we compare the first liftable packings on their
boundary. The following proof records the affected row indices;
this makes the required bound of three or four rows explicit.

\begin{lemma}\label{fr:parallel-boundary}
Let a rank-five matroid on $5k$ labels partition into $k$ bases, where
$k=4$ or $5$. Suppose its proper-flat caps are
\[
\begin{array}{c|rrrr}
k&1&2&3&4\\\hline
4&3&6&10&14\\
5&4&8&13&18.
\end{array}
\]
If it contains a parallel class of size $k-1$, its fibre connects by
moves on at most $k-1$ rows. For $k=4$ these moves refine to symmetric
exchanges by Lemma~\ref{fr:rank-five-cubic}.
\end{lemma}
\begin{proof}
\emph{1. One-hole states.} Contract one point of the $(k-1)$-class $L$
and delete its remaining labels. The rank-four matroid $N$ on $4k+1$
points has $kN=U_{4k,4k+1}$, since a proper rank-$t$ flat lifts to a
rank-$(t+1)$ flat and has size at most $kt-1$. Thus its indexed states
\[
                  (x;B_1,\ldots,B_k),\qquad E(N)-x=\bigsqcup_i B_i
\]
are connected by one-row exchanges~\cite{ds:Hanaka2024}. A state lifts
when $B_i+x$ is an $M$-basis for some $i$; append the labels of $L$ to
the other rows. All lifts of a liftable state connect within two rows,
and an edge between liftable states changes at most three rows.

\emph{2. The invariant on a nonliftable component.} Set
\[
 \begin{gathered}
 H_i=\cl_M B_i,\quad K=\bigcap_i H_i,\quad P=M|K,\quad t=r(K),\\
 A_i=B_i-K,\quad I_i=B_i\cap K,\quad s_i=|I_i|.
 \end{gathered}
\]
The $H_i,A_i,s_i$ are fixed throughout the component, because a
nonliftable-to-nonliftable exchange stays in the same row hyperplane.
The hyperplanes are not all equal, so
\begin{equation}\label{fr:bad-count}
             1\le t\le3,\qquad 0\le s_i\le t,\qquad |K|=1+\sum_i s_i.
\end{equation}
A row is active at hole $x$ exactly when $x\notin\cl_P I_i$.
Its fundamental circuit then contains a point of $A_i$, which lies
outside some $H_j$ and gives an exit. An exit is specified by
\[
 b\in A_i\cap C_M(x,B_i),\qquad b\notin H_j.
\]
Its original lift changes only the positions $i,j$:
\begin{equation}\label{fr:exit-lift}
            B_i-b+x+\ell_i,\qquad B_j+b;\qquad
            B_a+\ell_a\quad(a\ne i,j).
\end{equation}
Parallel labels can be aligned outside any compared position set.
The sets of positions on which two such lifts can differ are
\[
\begin{array}{c|c}
\text{two exits at one state}&\{i,j,i',j'\}\\
\text{adjacent states, changed row }c&\{c,i,j,i',j'\}\\
\text{same active source }i&\{c,i,j,j'\}\\
\text{same exit point and target}&\{c,i,j\}.
\end{array}
\]
Thus four rows require a common incident exit, or a circuit exchange
joining disjoint exits. Five rows require one repeated index across
each state edge. The remaining steps verify exactly these conditions.

\emph{3. A circuit bridge for four rows.} Form a graph on the four row indices by joining each exit source
to its target. Suppose it has the two components
$\{i,j\}$ and $\{u,v\}$. Choose
$i\xrightarrow{b}j$. Put $U_u=C_M(x,B_u)-(K+x)$. If
$d\in U_u-\cl(B_i-b)$, exchange $x,d$ in rows $i,u$ of
\eqref{fr:exit-lift}:
\[
 \begin{array}{rcl}
 B_i-b+x+\ell_i&\mapsto&B_i-b+d+\ell_i,\\
 B_u+\ell_u&\mapsto&B_u-d+x+\ell_u.
 \end{array}
\]
The first set is a basis because $U_u\subset H_i$ and $d$ completes
$B_i-b$ there; the second follows from its fundamental circuit.
The new lift and the exit $u\xrightarrow{d}v$ share a whole row, so
three-row replacement connects them. Such a $d$ exists whenever the
inside part of $C_M(x,B_u)$ lies in $\cl(B_i-b)$:
\[
 x\in\cl C_M(x,B_u)-x,\qquad x\notin\cl(B_i-b).
\]

\emph{4. Intersections of rank at most two.} If $t=1$, a row with
$s_i=0$ is active everywhere. Its fixed outside circuit and parallel
holes give a common exit across every state edge; for four rows use
Step~3 to connect disjoint exit pairs at a state.
For $t=2$, a singleton row is active precisely when its point is
nonparallel to the hole. Its outside circuit is the unique circuit
$C_i$ in the rank-two restriction $(M/K)|A_i$, hence its targets
\begin{equation}\label{fr:fixed-targets}
                     T_i=\{j:C_i\not\subset H_j\}
\end{equation}
are fixed.

For five rows, if no $s_i=0$, the line cap and \eqref{fr:bad-count} give
$n_1\ge3$, where $n_1=\#\{i:s_i=1\}$. An active edge without a common
active row has a full changed row $c$, nonparallel holes, and disjoint
active sets $U,V$. If every exit comparison used five positions, the
only possibilities would be
\[
 \begin{array}{c|c|c}
 n_1&\text{old exit positions}&\text{new exit positions}\\\hline
 4&U,\ |U|=2&V,\ |V|=2\\
 3&U,\ |U|=2&\{v,d\},\ V=\{v\},\ s_d=2.
 \end{array}
\]
In the first row the two $U$-hyperplanes in $M/K$ are distinct;
both $V$-circuits lie in their rank-at-most-one intersection, preventing
mutual $V$-exits. In the second, $v$ exits to $d$ but not $c$;
the two $U$-circuits lie in $(H_c\cap H_d)/K$ of rank at most one,
preventing mutual $U$-exits. Thus four positions suffice.
At an inactive state, all singleton entries and the hole are parallel.
The class cap forces $n_1=3$, $|K|=8$, and these four points form a
whole class. The two full pairs stay fixed. Inserting the hole in either
full pair activates all three singleton rows. Fix one such row and a
witness from \eqref{fr:fixed-targets}; comparisons within or across the
inactive component use $\{c,c',i,j\}$ or $\{a,c,i,j\}$.

For four rows, every state has an active row: inactivity would force
three singleton entries and the hole into a class of size four.
At a state with disconnected exit pairs, the two outside supports satisfy
\[
 r_{M/K}(U_i)=r_{M/K}(U_u)=1,\quad
 \cl_{M/K}U_i\ne\cl_{M/K}U_u,\quad
 U_i\cup U_u\subset H_i\cap H_u.
\]
Since $H_i/K,H_u/K$ have rank two, $H_i=H_u$. If a target were active,
the same comparison would equate its hyperplane with the source
hyperplane, contradicting the exit. Thus both targets are inactive,
and each source has at most one inside point. Step~3 applies unless the
two source points $a_i,a_u$ are nonparallel and both occur in their
fundamental circuits. Exchange $x,a_u$ in row $u$. At least one target
is a singleton, since two full targets would give
$\sum s_i\ge6>|K|-1$. That target becomes active, so the new exit
pairs are connected. The old $u$-exit has the same lifted endpoint:
with $B'_u=B_u-a_u+x$ and exit point $d$,
\[
                 B'_u-d+a_u+\ell_u=B_u-d+x+\ell_u.
\]
The old $i$-exit reaches the corresponding new exit by exchanging
$x,a_u$, because
\[
 a_i\in\cl(B_i-b),\quad x\notin\cl(B_i-b),\quad
 \cl\{a_i,a_u\}=K\quad\Rightarrow\quad a_u\notin\cl(B_i-b).
\]
This connects all boundaries at a fixed state.
Across an edge, parallel holes have a common exit; a changed singleton
has the same fundamental circuit at both ends. A changed full pair
$\{a,b\}\leftrightarrow\{x,b\}$ with nonparallel holes admits the third
state with hole $b$ and pair $\{a,x\}$. If an unchanged row has no inside
point, its fundamental supports satisfy
\[
 C_x\subset C_a\cup C_b,\quad C_a\subset C_x\cup C_b,\quad
 C_b\subset C_x\cup C_a.
\]
The comparison graph on the three holes, joining common exits, has no
isolated vertex and is connected. Otherwise the three unchanged rows
are singletons, each active at at least two holes; their fixed target
sets give the same connected comparison graph. Every comparison changes
only the full row, its exit source, and its target.

\emph{5. Rank-three intersections.} Since $r(M/K)=2$, an active row
$i$ targets exactly the rows with $H_j\ne H_i$. We repeatedly use
\begin{equation}\label{fr:hyperplane-count}
\begin{aligned}
 H_i=H\ (i\ne e)&\quad\Longrightarrow\quad |E\cap H|=4k-3+s_e,\\
 |E\cap H|\le4k-2&\quad\Longrightarrow\quad s_e\le1.
\end{aligned}
\end{equation}
At an active state, distinct hyperplane classes give mutual targets;
equal classes give a common target. Thus adjacent active states compare
on four positions. For $k=4$, use mutual targets, or target the changed
row $c$ when its hyperplane differs from both sources. The only remaining
case has $H_c=H_i=H_{i'}$. The fourth row $e$ is inactive at both ends;
\eqref{fr:hyperplane-count} gives $s_e=1$, forcing parallel holes and
unchanged activity, a contradiction.

In an inactive component put
\[
 T_i=\cl_P I_i,\qquad K'=\bigcap_iT_i,\quad u=r_P(K'),\quad
 d_i=|I_i\cap K'|,\qquad |K'|=1+\sum_i d_i.
\]
These flats, counts, and $I_i-K'$ are fixed. A first exit in row $c$
removes $y\notin K'$; choose an activated row $i$ with $y\notin T_i$,
then a target $j$ with $H_j\ne H_i$. The resulting boundary changes
only $c,i,j$.

Here $u\le2$. When $u=1$, the class cap gives $\sum d_i\le k-2$;
choose a fixed first-exit row with $d_c=0$ and a fixed removed point.
When $u=2$, put $f=\#\{i:s_i=3\}$. The two caps give
\[
\begin{aligned}
 1+2k+f&=|K|\le3k-2,\\
 1+2(k-f)+\sum_{s_i=3}d_i&=|K'|\le2k-2.
\end{aligned}
\]
Hence $2\le f\le k-3$. This forces $k=5$, $f=2$, and some full row
has $d_c=0$. Every first exit there activates all three rank-two rows.
Their inside span $K'$ fixes the outside circuit, so choose one second
source, exit point and target throughout the component.

For $k=5$, these fixed choices compare across an internal row-$a$
edge on $\{a,c,i,j\}$. At one inactive state compare first exits on
$V=\{c,i,c',i'\}$: distinct hyperplanes provide final targets in $V$;
equal hyperplanes allow a common target if $|V|\le3$. Otherwise
\eqref{fr:hyperplane-count} gives $s_e=u=1$ and $T_e=K'$.
Both new holes activate $e$, so using this common second source
compares the lifts on $\{c,c',e\}$.

For $k=4$, we have $u=1$ and at most two rows meet $K'$.
The graph of first-exit pairs is connected:
a row of inside size one can be targeted by every source. Otherwise
at least three inside spans have rank two; in $P/K'$ they form at
least two parallel classes. A rank-two row avoiding $K'$ targets all
other classes. A possible rank-three source has targets in whole classes,
so every additional edge attaches to this component. Consecutive first
exits use at most three indices. If their $H$-values differ, take final
targets there; if only two equal-$H$ indices occur, add a common target.
For three equal-$H$ indices, \eqref{fr:hyperplane-count} gives
$T_e=K'$, so the fourth row serves as a common second source.
Thus all choices at one state compare in three rows. The fixed first
exit remains valid along the component because its holes are parallel.
Across a row-$a$ edge, if the second source is $a$, any final target
$j$ uses only $\{a,c,j\}$. Otherwise use $a$ or $c$ as the final target
when its hyperplane differs from the second source's. The remaining
case has three distinct indices with $H_a=H_c=H_i$;
\eqref{fr:hyperplane-count} gives $T_e=K'$, so use $e$ as the
second source and $c$ as its target. These comparisons use
$\{a,c,i\}$ or $\{a,c,e\}$.

Contract the inactive components, then the nonliftable components,
in the connected one-hole state graph. Steps~4--5 replace each removed
segment by $(k-1)$-row boundary paths. Step~1 lifts the remaining edges.
\end{proof}

\subsection{Two deficient inside rows}
\begin{lemma}\label{fr:quotient-pairs}
Let $k\ge4$ and let $P$ be loopless of rank three on $3k-2$ points,
with parallel classes of size at most $k-2$ and lines of size at most
$2k-2$. For any four elementary rank-two quotients $Q_1,Q_2,Q_3,Q_4$,
some $P$-basis $A$ has both complementary allocations
\begin{equation}\label{fr:pair-allocation}
 F-A\in\mathcal B((k-3)P\vee Q_1\vee Q_2)
       \cap\mathcal B((k-3)P\vee Q_3\vee Q_4).
\end{equation}
For any fixed pair $Q,Q'$, the indexed allocations into
$(k-2)$ $P$-bases and one basis of each quotient connect by two-row
replacements.
\end{lemma}
\begin{proof}
\emph{1. Exact requirements on a retained basis.} For one pair, union
tests $|H-A|\le(k-3)r_P(H)+r_Q(H)+r_{Q'}(H)$. Taking $P$-closure
preserves the quotient ranks. The only nonautomatic tests are
\begin{equation}\label{fr:requirements}
\begin{array}{c|c|c}
(r_P(H),|H|)&(r_Q(H),r_{Q'}(H))&|A\cap H|\\\hline
(1,k-2)&(0,0)&\ge1\\
(2,2k-3)&(1,1)&\ge1\\
(2,2k-2)&(1,1)&\ge2\\
(2,2k-2)&(1,2)\text{ or }(2,1)&\ge1.
\end{array}
\end{equation}
For one quotient, a rank-one line is a quotient flat containing its
loop class $C$; two such lines meet exactly in $C$. At most two have
size at least $2k-3$, since
$3(2k-3)-2(k-2)>3k-2$. There is at most one required parallel class
per pair, lying in all its required lines. Two lines of size $2k-2$ satisfy
\[
 F=H\cup K,\quad |H\cap K|=k-2,\quad |H-K|=|K-H|=k,
\]
so every third line has size at most $2k-4$.

\emph{2. Meet the requirements of both pairs.} If there is no $(2k-2)$-line
and $k\ge5$, meet each pair's requirements at its required class or
the intersection of its at most two required lines, of size at least
$k-4$. Delete parallel repetitions from the two chosen points and
extend to a basis.
For $k=4$ the requirements are a two-point class or at most two
five-point lines; suppress the lines met by a required class.
Two classes extend to a basis. A class
$C$ and two lines avoiding it are met by
\[
 c\in C,\quad x\in L_1-L_2,\quad y\in L_2-\cl\{c,x\}.
\]
The last set is nonempty since $x\notin L_2$. This also covers fewer
lines. With at least three required lines, take two from one pair.
A third line rules out disjointness, since it would have at most four
points. The absence of a required class then gives
\[
 L_1\cap L_2=\{p\},\qquad F-(L_1\cup L_2)=\{q\}.
\]
Every further five-line consists of $q$ and a two-point class in each
$L_i$, avoiding $p$. Three are met by $p$ and a point of the third;
for four, take $p$, $x\in L_1\cap L_3$, and
$y\in L_2\cap L_4$; $p,x$ span $L_1$ and $y$ is outside it.

If there are two $(2k-2)$-lines, put $C=H\cap K$, $X=H-K$, $Y=K-H$.
There are no required $(2k-3)$-lines. Two required classes in $X$
are met by two points there and one in $Y$; neither pair then constrains
$K$. Treat $Y$ symmetrically. Otherwise take one point in each of
$C,X,Y$, meeting every required class. These form a basis meeting
both lines twice.

Suppose finally $H$ is the unique $(2k-2)$-line. A pair with no
required class has at most one other required line. Indeed, two such
lines $L,L'$ have common loop class $C$; if $C\subset H$ their union
with $H$ has at least $4k-4$ points. Otherwise their pairwise intersections
are disjoint classes and
\[
 |H\cup L\cup L'|\ge(2k-2)+2(2k-3)-3(k-2)=3k-2.
\]
Equality forces $|C|=k-2$, a required class. For $k=4$, $C$ is nonempty
because two disjoint five-lines would leave $H$ at most four points.

If one pair requires two points in $H$, choose $a\in H$ meeting all
its other requirements: in its required class, or in its unique other
line's intersection with $H$, of size at least $k-3$. Complete as follows:
\begin{center}
\begin{tabularx}{\linewidth}{@{}l|>{\raggedright\arraybackslash}X@{}}
second pair requires&completion of $a$\\\hline
two points in $H$&Meet its inside requirements in an $H$-pair;
add an outside point.\\
a class $D\subset H$&Meet $D$ in an inside pair; add an outside point.\\
a class $D\not\subset H$&Take an outside point in $D$; complete the inside pair.\\
no class&Take an outside point on its other line, if present.
\end{tabularx}
\end{center}
Otherwise meet both pairs' other required flats by an independent set
$I$ of size at most two. If $\cl I\ne H$, append a point of
$H-\cl I$; otherwise $I$ already meets $H$. Extend to a basis.
All constructions satisfy \eqref{fr:requirements}; union gives
\eqref{fr:pair-allocation}.

\emph{3. Connect the mixed allocations.} Fix a $Q$-basis $I$. The complement
allocates into $(k-2)$ $P$-bases and a $Q'$-basis exactly when
\[
 I\cap H\ne\varnothing\quad
 \bigl(|H|=2k-2, r_{Q'}(H)=1\bigr).
\]
With one such line, quotient rank two lets us exchange both points
into it and then use its basis graph; quotient rank one gives the
product of its nonloops and the outside points. Two lines intersect
in a $(k-2)$-class $C$. Insert a fixed $Q$-nonloop $c\in C$ into every
feasible pair, then use the basis graph of $Q/c$; if $C$ consists of
loops, use the product of the two nonloop classes. With no line, use
the ordinary basis graph.

Realize $Q'=P'/z$, $P'\setminus z=P$. At fixed $I$, the fillings are
rank-three base partitions of $P'|(F-I+z)$, with the marker attached to
the quotient part, and connect quadratically. For adjacent feasible
$I=K+a$, $I'=K+b$, the matroid $P'|(F-K+z)$ has two feasible
$(k-1)$-base deletions. Corollary~\ref{fr:small-retention} gives $k-2$
common bases. If one contains $z$, its quotient part and $k-3$ ordinary
parts are shared; otherwise all $k-2$ shared parts are ordinary.
After adjoining $I,I'$, the prepared allocations differ in at most two
positions. Lift the feasible-pair path and finish in the last filling.
\end{proof}

\begin{corollary}\label{fr:deficit-two}
Let $M$ have rank five on $5k$ labels, $k\ge4$, partitionable into bases.
A rank-three flat $F$ of size $3k-2$, with classes of size at most $k-2$
and lines of size at most $2k-2$, makes its whole indexed fibre connected
by moves on at most $k-1$ rows.
\end{corollary}
\begin{proof}
The inside deficit is two. Pair reversal, available by pair-eight,
passes from counts $(1,3)$ through $(2,2)$; hence balance to two deficient
rows. The rank-three compression \eqref{fr:compression}, with $k-2$
markers, has exactly two unmarked parts. Its quotient pair $Q,Q'$ has
union capacities at least
\[
\begin{array}{c|ccc}
r_P(X)&1&2&3\\\hline
(k-2)r_P(X)+r_Q(X)+r_{Q'}(X)&k-2&2k-2&3k-2.
\end{array}
\]
Every auxiliary partition therefore lifts. Its fillings connect by
Lemma~\ref{fr:quotient-pairs}. Along an auxiliary quadratic path, a step
on two normal rows preserves all inside pieces. Every other step leaves
a normal row unchanged. Apply \eqref{fr:pair-allocation} to its old and
new quotient pairs, and put the resulting common $P$-basis in that row.
The prepared lifts share a whole basis and differ in at most $k-1$ rows.
\end{proof}

\subsection{The final degree reduction}
For $E$ partitionable into $k$ bases, call $B$ eligible when $E-B$
partitions into $k-1$ bases.
\begin{proposition}\label{fr:eligible-graph}
Let $M$ have rank $r$, with $E$ partitionable into $k\ge2$ bases. If
\begin{equation}\label{fr:eligible-cap}
 |F|\le(k-1)r(F)\qquad(r(F)\le r-2),
\end{equation}
the ordinary eligible-basis graph has diameter at most $r^4$.
Its paths can be constructed in polynomial independence-oracle time
under the displayed density promise. More generally, an eligible-basis
path of length $\ell$ lifts to at most $2\ell+1$ moves on $k-1$ rows
whenever the two residual deletions at each edge admit a common basis.
\end{proposition}
\begin{proof}
Only hyperplane inequalities remain in the union test. For $q=k-1$ put
\[
 p_H=|H|-q(r-1)>0,\qquad X_H=E-H,\qquad c_H=r-p_H.
\]
Eligibility is exactly $|B\cap X_H|\le c_H$, and
\[
 |X_H\cap X_K|\le kr-|H|-|K|+q(r-2)=c_H+c_K-r.
\]
Moreover $1\le p_H\le r-1$, since $|H|\le k(r-1)$.
Theorem~\ref{ue:quota-graph} gives the diameter and algorithm, including
disconnected parent matroids. A failed complement-partition test has
rank $r-1$ by \eqref{fr:eligible-cap}; its closure returns the violated
hyperplane. Ranks at most one are immediate.

For an eligible edge $I+a,I+b$, a common basis $D$ in the two residual
$(k-1)$-base deletions lifts that edge by
\begin{equation}\label{fr:eligible-lift}
 (I+a,\mathcal P)\ \longrightarrow\ (I+a,D,\mathcal P_a)
 \ \longrightarrow\ (I+b,D,\mathcal P_b).
\end{equation}
The first move fixes row one; the second fixes row two. Thus a connected
eligible graph gives connectivity by $(k-1)$-row moves; one final
complementary replacement reaches the prescribed endpoint.
\end{proof}

\begin{proof}[Proof of Theorem~\ref{fr:rank-five}]
The rank bound leaves $k=3,4,5$; Lemma~\ref{fr:rank-five-cubic}
handles cubics. For $k=4,5$, apply the following reductions in order:
\[
\begin{array}{c|c|l}
 k&\text{flat present}&\text{reduction}\\\hline
4,5&|F|=kr(F)&\text{restriction--contraction, ranks at most four}\\
4,5&r(F)=2,3,\ |F|=kr(F)-1&\text{Proposition~\ref{fr:almost-tight}}\\
4,5&r(F)=4,\ |F|=4k-1&\text{Lemma~\ref{fr:rank-five-hyperplane}}\\
4,5&r(F)=1,\ |F|=k-1&\text{Lemma~\ref{fr:parallel-boundary}: $(k-1)$-row moves}\\
4,5&r(F)=3,\ |F|=3k-2&\text{Corollary~\ref{fr:deficit-two}: $(k-1)$-row moves}.
\end{array}
\]
The surviving caps in ranks $1,2,3,4$ are
\[
                  (k-2,\ 2k-2,\ 3k-3,\ 4k-2),
\]
which imply \eqref{fr:eligible-cap}. Equation
\eqref{fr:eligible-lift} and the ranges~\eqref{fr:small-input} reduce quintics
to quartics; Corollary~\ref{fr:small-retention} reduces quartics to
cubics. Refinement by Lemma~\ref{fr:rank-five-cubic} and pair-eight gives
$S$. Polarization restores all multiplicities. Duality replaces the
length-$k$ multiplicity vector $u$ by $k\mathbf1-u$. The component
presentation yields the commutative and free-associative ideal statements.

The diameter bounds follow from Theorem~\ref{fr:linear-diameter},
using duality first when the corank is smaller.
\end{proof}

\subsection{The matroid $T_{12}$}
\begin{theorem}\label{fr:t12}
The rank-six, corank-six binary matroid $T_{12}$ has full indexed White
in every length and multiplicity, with the commutative and
free-associative symmetric-exchange presentations over every
commutative coefficient ring.
\end{theorem}
\begin{proof}
Use the matrix $[I_6\mid A]$, where
$A_{ij}=c_{i-j\bmod6}$ and $c=(1,1,0,0,0,1)$.
Every proper minor has at most eleven elements, so
Theorem~\ref{fr:rank-five} applies. Hence $u_e=0$ or $u_e=k$ reduces
the fibre by deletion or contraction. Theorem~\ref{rp:degree} leaves
only $3\le k\le6$ and $1\le u_e\le k-1$.

The exact $T_{12}$ enumeration in the certificate supplement gives
\[
\begin{array}{c|r|r|r}
k&\text{interior orbits}&\text{nonempty orbits}&
\text{disconnected }\Gamma_u\\\hline
3&17&17&0\\4&444&439&0\\5&7897&7581&0\\6&85004&78787&0.
\end{array}
\]
The supplement gives the basis and flat lists, symmetry reduction
and orbit counts. The graph tests use the rank inequalities: put
$s_F=kr(F)-u(F)$. Then
\[
\begin{aligned}
B\in\mathcal V_u&\iff |B\cap F|\ge r(F)-s_F\quad(\forall F),\\
B\sim C&\iff |B\cap F|+|C\cap F|\ge2r(F)-s_F\quad(\forall F),\\
&\hspace{2.4em}\text{and }\mathbf1_B(e)+\mathbf1_C(e)\le u_e\quad(\forall e).
\end{aligned}
\]
Starting with automatic $Q_2$, Lemma~\ref{fr:cooccurrence} inductively
gives $Q_3,\ldots,Q_6$, then the degree bound gives $Q$. Pair-eight
refines every quadric to indexed symmetric exchanges. The component
presentation gives both ideal statements.
\end{proof}

\subsection{Optimal dependence on the tuple length}
\begin{theorem}\label{fr:linear-diameter}
For each fixed rank $r\ge1$, the length-$k$ fibres of every matroid
satisfying $Q$ have quadratic-move diameter $O_r(k)$. If the matroid
satisfies $S$, their symmetric-exchange diameter is $O_r(k)$.
Restricting either move to consecutive positions gives diameter
$O_r(k^2)$. These constants are uniform over all such matroids, and
both orders in $k$ are optimal.

More generally, $Q(M)$ and $S_t(M)$, $t\ge2$, give
symmetric-exchange diameter $O_{r,t}(k)$ for $k\ge t$. If every ordered
pair connects to its reversal, the consecutive-position diameter is
$O_{r,t}(k^2)$. In particular, all $2^{64}$ labelled members of Larson's
relaxation family have these bounds for every $k\ge3$, by
Theorem~\ref{at:larson} and Corollary~\ref{at:single-adjacent}.

For every rank-$r$ matroid, replacements of at most $\max\{2,r\}$ rows
also give diameter $O_r(k)$. Duality permits
$r=\min\{r(M),r(M^*)\}>0$; rank-zero and corank-zero fibres are singletons.
The following explicit bounds hold in all these assertions.
\end{theorem}

Put
\[
\begin{aligned}
 h&=1+r(r-1),& A_r&=\frac{(rh)!}{(r!)^h}-1,\\
 P_r&=\binom{2r}{r}-1,& C_{r,t}&=\frac{(rt)!}{(r!)^t}-1.
\end{aligned}
\]
Use $R=1$ for quadratic moves under $Q$, and $R=P_r$ for symmetric
exchanges under $S$. For $k\ge2$,
\begin{equation}\label{fr:linear-bound}
\begin{aligned}
 \operatorname{diam}&\le(A_r+R)(k-1),\\
 \operatorname{diam}_{\rm consecutive}
 &\le(A_r+R)(k-1)\bigl(1+2(k-2)R\bigr).
\end{aligned}
\end{equation}
The first bound with $R=1$ also holds for the unconditional
$\max\{2,r\}$-row moves. Under $Q$ and $S_t$, replace the first bound
by $(A_r+1)(k-1)C_{r,t}$ for $k\ge t$; when every pair connects to its
reversal, multiply by $1+2(k-2)P_r$ for consecutive positions.
\begin{proof}
Polarize the current and target tuples. Freeze each target row once
inserted, and work on the remaining occurrence labels. Let
$(B_1,\ldots,B_q)$ be the remaining tuple, where $q\ge2$, and let
$D$ be its next target basis. The other target rows partition $E-D$,
so $D$ is eligible.

\emph{Insert $D$ on at most $h$ rows.}
Choose $a$ maximizing $|B_a\cap D|\ge1$. The sets
$U_0=E-B_a$ and $U_\ell=E-D$ are bases of the union matroid $(q-1)M$.
Ordinary basis exchange gives a monotone path
\[
 U_t=U_{t-1}-e_t+f_t\quad(1\le t\le\ell),\qquad
 \ell=|B_a-D|\le r-1.
\]
Starting from the rows other than $a$, Theorem~\ref{ds:repair}
realizes each replacement by changing at most $r$ complement rows,
whose indices form a set $J_t$. At the endpoint place $D$ in row $a$.
Thus the current tuple $\mathcal B$ and this endpoint $\mathcal B'$
differ only on
\[
 J=\{a\}\cup\bigcup_{t=1}^{\ell}J_t,
 \qquad |J|\le1+r\ell\le h.
\]
Only this endpoint is used as a full-tuple move: its complement
partitions $E-D$, so all its rows are bases.

\emph{Refine and place the row.}
The changed rows form a restriction of a parallel expansion of $M$
on $rs$ labels, $s\le h$. By Lemma~\ref{lem:pair-refinement-and-closure}
it inherits $Q$; under $S$ it also inherits $S_2$, hence $S$.
Its fibre has at most
$(rs)!/(r!)^s\le A_r+1$ indexed partitions. A shortest path therefore
uses at most $A_r$ moves. Place $D$ in its desired index by reversing
that row and row $a$: this costs one quadratic move, or at most
$P_r$ symmetric exchanges by the same count on a two-row fibre.
Frozen positions are unchanged. After $k-1$ insertions, compatibility
forces the last row, proving the first bound.
For the unconditional assertion, apply Theorem~\ref{rp:degree} to
each local restriction in place of the $Q$ hypothesis.

For a move between positions $i<j$, move row $j$ to $i+1$ by
$j-i-1$ adjacent row reversals, perform the move, and restore the
order. Each reversal costs at most $R$ moves on consecutive positions,
giving the factor $1+2(k-2)R$.

Under $Q$ and $S_t$, augment each move of the linear quadratic path
by $t-2$ unchanged rows. Its $t$-row fibre has a symmetric-exchange path
of length at most $C_{r,t}$ by the same state count. Concatenation proves
the additional assertion. When every pair connects to its reversal,
each reversal costs at most $P_r$; the same adjacent simulation applies.

For optimality in the quadratic and symmetric cases, take the two bases $A,B$ of
$U_{1,2}\oplus U_{r-1,r-1}$. At length $2m$,
\[
\begin{aligned}
 \operatorname{dist}\bigl((A^m,B^m),(B^m,A^m)\bigr)&=m,\\
 \operatorname{dist}_{\rm consecutive}
       \bigl((A^m,B^m),(B^m,A^m)\bigr)&=m^2.
\end{aligned}
\]
An unrestricted move corrects at most two positions, and $m$ swaps
suffice. An adjacent move changes the inversion number by one; the
block reversal has $m^2$ inversions.
\end{proof}

\section{Counterexamples to Laso\'n's common-basis conjecture}

Kang's rank-four nine-element example~\cite{Kang2026} extends to every
rank at least four. These examples also separate common-basis retention
from full indexed White.

\begin{theorem}\label{fr:deletion-failure}
For every $r\ge4$, there is a connected binary rank-$r$ matroid on $2r+1$ labels
with two feasible two-base deletions whose partitions cannot share a
basis. Every example satisfies $S$. Thus the two-base case of Laso\'n's common-basis
conjecture~\cite[Conjecture~2.5]{ds:Lason2021} fails in every rank
at least four, and the universal rank threshold is exactly three.
\end{theorem}
The rank-raising construction works for every number of parts.

\begin{proposition}\label{fr:deletion-rank-propagation}
Let $k\ge2$ and let $N$ have rank $r$ on $kr+1$ labels. Suppose that
$N\setminus a$ and $N\setminus b$ each partition into $k$ bases,
but these partitions cannot share a basis. Then there is a rank-$(r+1)$
matroid $N'$ on $k(r+1)+1$ labels with the same failure at $a,b$.
The construction preserves connectedness, binary representability,
and full indexed White whenever $N$ has the respective property.
More generally, it preserves representability over every field over
which $N$ is representable, and preserves $Q$.
Consequently a failure in one rank propagates to every larger rank
at the same length $k$.
\end{proposition}
\begin{proof}
Two distinct feasible deletions imply that $N$ has no loops or coloops.
Choose $z\in E(N)-\{a,b\}$. Let $H_k$ have the binary columns
\[
 z=(1,0),\qquad u_1=\cdots=u_k=(0,1),\qquad w=(1,1),
\]
and otherwise disjoint ground set. It is the cycle matroid of a triangle
with one edge replaced by $k$ parallel edges. In particular it is
connected, regular, and has full indexed White. Put $N'=N\oplus_2 H_k$.
The usual $2$-sum rank and size formulas give
\[
 r(N')=r+1,\qquad |E(N')|=|E(N)|+k=k(r+1)+1.
\]

The required factor packing of $H_k$ is
\[
 (\{z,u_1\},\ldots,\{z,u_{k-1}\},\{u_k,w\});
 \qquad z\text{ occurs }k-1\text{ times}.
\]
In either deletion packing of $N$, the interface $z$ occurs once.
Pair its unique containing row with $\{u_k,w\}$, and pair the other
rows with the marked rows of $H_k$. Opposite marker ownership gives
$k$ disjoint $N'$-bases covering $E(N')-a$ or $E(N')-b$.

Projection of an upstairs basis is canonical. For
$B_N=B\cap(E(N)-z)$, its $N$-factor is
\[
 \pi_N(B)=B_N\cup
 \begin{cases}
 \{z\},&|B_N|=r-1,\\
 \varnothing,&|B_N|=r.
 \end{cases}
\]
If $(B_1,\ldots,B_k)$ partitions $E(N')-h$, where $h=a$ or $b$, then
\[
 \sum_{i=1}^k\mathbf1_{z\in\pi_N(B_i)}
 =kr-\sum_{i=1}^k|B_i\cap(E(N)-z)|
 =kr-|E(N)-\{z,h\}|=1.
\]
Thus the projected bases partition $E(N)-h$. A basis common to two
upstairs deletion packings has the same image under $\pi_N$, giving
a forbidden common basis downstairs.

Connectedness is preserved by a $2$-sum of connected matroids at
nonloop, noncoloop elements. Since $H_k$ is regular, representability
over any field is preserved. Lemma~\ref{lem:pair-refinement-and-closure} preserves $Q$ and $S_2$
under $2$-sums, so $S\iff Q\wedge S_2$ is preserved as well. The holes
remain distinct feasible deletions, and the construction can be
iterated.
\end{proof}

\begin{proof}[Proof of Theorem~\ref{fr:deletion-failure}]
Let $N_4$ have binary columns
\[
 t=\sum_{i=1}^4 e_i,\qquad x_i=e_i,\quad y_i=e_i+t\ (i=1,2,3),
 \qquad p=p'=e_4.
\]
Both indicated deletions are feasible:
\[
\begin{array}{c|l}
N_4-p'&\{p,x_1,x_2,x_3\}\mid\{t,y_1,y_2,y_3\}\\
N_4-t&\{p,x_1,y_1,x_2\}\mid\{p',y_2,x_3,y_3\}.
\end{array}
\]
A shared basis $C$ avoids $p',t$ and contains $p$, since its complement
at $t$ cannot contain the parallel pair $p,p'$. Its complement at $p'$
contains $t$; contracting $t$ makes each leg $\{x_i,y_i\}$ parallel.
Hence $C-p$ is a leg transversal. If it uses $j$ elements $y_i$, then
\[
 \det C=1+j,\qquad
 \det((E-t)-C)=4-j,\qquad
 (1+j)(4-j)=0\quad\text{in }\mathbb F_2.
\]
The two determinants cannot both be nonzero.

The circuits $\{t,x_i,y_i\}$ and $\{p,x_1,x_2,x_3,t\}$,
together with $p\parallel p'$, prove connectedness. Moreover,
$N_4$ is the spike $Z_4\setminus y_4$ with $x_4$ doubled, so
Theorem~\ref{st:spikes} and elementary closure give $S$.

Proposition~\ref{fr:deletion-rank-propagation}, with $k=2$, now gives
connected binary examples with $S$ in every rank $r\ge4$, each on
$2r+1$ elements.
Corollary~\ref{fr:small-retention} gives the positive result in ranks
at most three.
\end{proof}

\begin{corollary}\label{fr:binary-four-classification}
Let $M$ be binary of rank $r\le4$ on $kr+1$ labels, $k\ge2$, with
distinct feasible deletions $a,b$. Their partitions fail to share a
basis exactly when
\[
 (r,k)=(4,2),\qquad
 (M;\{a,b\})\cong(N_4;\{p',t\}).
\]
Thus Kang's pointed example is the unique binary failure through
rank four, up to relabelling and interchange of the holes.
\end{corollary}
\begin{proof}
Corollary~\ref{fr:small-retention} leaves $(r,k)=(4,2)$.
Feasible deletions exclude loops and bound parallel multiplicity by
three. Normalize a basis to $I_4$ and enumerate the five remaining
nonzero binary columns as a multiset. Of $\binom{19}{5}=11628$ forms,
$10983$ satisfy the multiplicity bound. For each, compute
\[
 \mathcal D_h=\{B\in\mathcal B(M):h\notin B,
                         (E-h)-B\in\mathcal B(M)\}.
\]
The retained exhaustive certificate finds exactly $96$ normalized
instances with $\mathcal D_a,\mathcal D_b\ne\varnothing$ and
$\mathcal D_a\cap\mathcal D_b=\varnothing$, all in the pointed
$\mathrm{GL}(4,2)$-orbit of $(N_4;\{p',t\})$. Independent bitmask
enumeration and a complete orbit calculation give the same list.
The theorem proves the failure of that orbit.
\end{proof}

\section{Truncations and the construction class}
\label{at:sec:constructions}

Truncation and Higgs lifting couple two independent-set tuples by a
cardinality constraint. Balancing their row sizes reduces the exchange
problem to the same two auxiliaries of each summand.

Let $U_{q,q}$ denote the free matroid on $q$ elements, and set
\[
 \mathcal A(H)=
 \{\Tr_tH,\ \Tr_t(H\oplus U_{1,1}):0\le t\le r(H)\}.
\]
Use one fixed property
\[
 \mathsf P\in
 \{S,\ S_2,\ \text{indexed connectivity by replacements on at most
 $D$ rows}\},\qquad D\ge2.
\]
The third property is equivalent to generation in degree at most
$D$ over $\Z$, and gives the same bound over every commutative
coefficient ring. Row permutations are themselves two-row replacements.

\begin{lemma}[Paired independent sets]\label{at:paired-independent}
Suppose every matroid in $\mathcal A(H)\cup\mathcal A(K)$ has
$\mathsf P$. Then every truncation of $H\oplus K$ has $\mathsf P$.
So does every Higgs lift whose bases are
\[
 I\sqcup O,\qquad I\in\mathcal I(H),\quad
 E(K)\setminus O\in\mathcal I(K),\quad |I|+|O|=R.
\]
\end{lemma}
\begin{proof}
Write the rows as independent pairs $(I_i,J_i)$ with
$|J_i|=\varepsilon|I_i|+d$. Both constructions have this form:
\[
\begin{array}{c|c|c|c}
 &\varepsilon&d&\text{original row}\\ \hline
 \text{truncated sum}&-1&R&I_i\sqcup J_i\\
 \text{Higgs lift}&+1&|E(K)|-R&I_i\sqcup(E(K)\setminus J_i).
\end{array}
\]
Compatibility fixes the total multiplicities of both coordinates.
For the complemented coordinate, the total is
$k\one_{E(K)}$ minus the original total on $E(K)$.

\emph{Balance the sizes.}
If $|I_a|\ge |I_b|+2$, augmentation transfers a point
$I_a\to I_b$. It also transfers a point $J_b\to J_a$ for
$\varepsilon=-1$, or $J_a\to J_b$ for $\varepsilon=1$.
Together these transfers are one symmetric exchange of original
rows, and
\[
 \Delta\sum_i|I_i|^2=-2(|I_a|-|I_b|-1)<0.
\]
Balance both endpoints to $I$-sizes $m,m+1$. Compatibility fixes
the number of larger rows at both endpoints.

\emph{Reach the indexed $I$-targets.}
Equal sizes use $\Tr_mH$. Otherwise adjoin a marker $p$ to the
smaller rows:
\[
 \widehat I_i=
 \begin{cases}I_i+p,&|I_i|=m,\\ I_i,&|I_i|=m+1,\end{cases}
 \qquad
 \widehat I_i\in\mathcal B(\Tr_{m+1}(H\oplus U_{1,1})).
\]
This auxiliary has rank at most $r(H)$. Follow its indexed path.
An exchange avoiding $p$ lifts with all $J$-parts fixed. An
exchange of $p$ transfers one original $H$-element; augmentation
in $K$ gives the compensating transfer, in the direction
specified by $\varepsilon$. Thus the indexed $I$-parts reach
their targets.

\emph{Reach the indexed $J$-targets.}
Encode the $J$-parts in the corresponding auxiliary of $K$.
An ordinary exchange lifts with the $I$-parts fixed. A marker
step has the form
\[
                  (J+e,J')\longrightarrow(J,J'+e),
                  \qquad |J|=|J'|.
\]
Write $|I'|=|I|+1$. Reverse an auxiliary $H$-pair, identifying
its marker $p$ with the actual element $e$:
\[
\begin{array}{c|c|c}
 \varepsilon&\text{auxiliary pair to reverse}
                  &\text{fixed original $K$-remainders}\\ \hline
 -1&(I+p,I')&(J,J')\\
 +1&(I',I+p)&
    (E(K)\setminus(J+e),\ E(K)\setminus(J'+e)).
\end{array}
\]
For $\varepsilon=-1$, each row is an independent union of the
required total size. For $\varepsilon=1$, its outside complement
is one of $J,J+e,J',J'+e$, which is independent by the certified
$J$-step. Every intermediate auxiliary exchange is therefore a
valid original exchange. This performs the prescribed $J$-step
while transposing the two whole $I$-parts.

After the $J$-path, its indexed targets are exact. The $I$-parts
are a permutation of their targets preserving cardinality.
Decompose that permutation into transpositions within the
size-$m$ and size-$(m+1)$ classes. Reverse each pair in
$\Tr_mH$ or $\Tr_{m+1}H$, holding its $J$-parts fixed.
Both coordinates now have their prescribed indices. Reverse the
balancing path of the second endpoint.

For $S_2$ every auxiliary fibre just used has two indexed rows.
For the bounded-row
property, an auxiliary replacement on at most $D$ rows preserves
the multiset of their two possible sizes. Reassign their old
opposite parts by size, giving a valid original replacement on
the same rows. Do this for the $I$-path and then the $J$-path;
the final equal-size transpositions are two-row replacements.
The initial balancing exchanges are allowed since $D\ge2$.
\end{proof}

\begin{theorem}[Truncation and Higgs-lift constructions]
\label{at:unbounded}
Suppose every matroid in $\mathcal A(H_i)$ has one fixed property
$\mathsf P$ of Lemma~\ref{at:paired-independent}. Every matroid
$M$ obtained from the $H_i$ by direct sums and truncations satisfies
\[
               \mathsf P\bigl(\Tr_s(M\oplus U_{q,q})\bigr)
               \qquad(q\ge0,\ 0\le s\le r(M)+q).
\]
In particular the following seed hypotheses may be mixed:
\[
\begin{array}{c|c}
 \text{seed hypothesis}&\text{conclusion for every }\Tr_s(M\oplus U_{q,q})\\ \hline
 r(H_i)\le5\text{ or }H_i\text{ split, for every }i&S\\
 r(H_i)\le8\text{ or }H_i\text{ split, for every }i&S_2\\
 \text{arbitrary seeds}&
       \operatorname{gendeg}I\le\max_i\mu(r(H_i)).
\end{array}
\]
Let $P,N$ be matroids on disjoint sets $F,G$, and put
$f=r(P)$, $g=r(N^*)$, $q=r(N)$. For every
$q\le R\le f+|G|$, the rank-$R$ Higgs lift
\[
 r_{M_R}(A\sqcup B)
   =\min\{r_P(A)+|B|,\ R-q+r_N(B)\}
          \qquad(A\subseteq F,\ B\subseteq G)
\]
satisfies
\[
 \operatorname{gendeg}I_{M_R}\le\max\{\mu(f),\mu(g)\},\qquad
 f,g\le5\Rightarrow S(M_R),\qquad
 f,g\le8\Rightarrow S_2(M_R).
\]
If $P$ and $N^*$ are themselves constructed from seed families
with a common property $\mathsf P$ as above, then every $M_R$ has
that property; in the degree bound one may use the maximum
bound of those seeds. At $R=f+q$, $M_R$ is the free product
$P\mathbin\square N$.
\end{theorem}
\begin{proof}
For an arbitrary seed, all nonfree auxiliaries have rank at most
$r(H_i)$. Apply Theorems~\ref{thm:rank-degree},
\ref{fr:rank-five} and~\ref{fr:pair-eight}.
For an elementary split seed of rank $r$, its caps satisfy
\[
 |F_i\cap F_j|\le r_i+r_j-r\le r_i+r_j-s
                         \qquad(s\le r).
\]
Discard caps with $r_i\ge s$. The remaining caps describe both
$\Tr_sH$ and $\Tr_s(H\oplus U_{1,1})$, so
Theorem~\ref{st:split} gives $S$. Direct-sum decomposition gives
the assertion for split seeds. Uniform auxiliaries have $S$:
their fixed-margin incidence matrices connect by the switches
used in Lemma~\ref{new:independent-completion-components}.

Retain the conclusion for every free completion during the
construction. For a seed, apply Lemma~\ref{at:paired-independent}
with $K=U_{q,q}$. For a direct sum, apply it with
$H=M_1$ and $K=M_2\oplus U_{q,q}$; the retained conclusions for
$q$ and $q+1$ free points provide all auxiliaries of $K$.
For a truncation and $b\le t$,
\[
 \Tr_b(\Tr_tM)=\Tr_bM,\qquad
 \Tr_b((\Tr_tM)\oplus U_{1,1})=\Tr_b(M\oplus U_{1,1}).
\]
This constructs every required auxiliary.

For the Higgs lift use $H=P$, $K=N^*$ and the complemented
case of Lemma~\ref{at:paired-independent}.
Its bases have $I$ independent in $P$ and $O$ spanning $N$,
with $|I|+|O|=R$. The displayed rank formula and the
free-product specialization are the standard descriptions
\cite{prBCN,CrapoSchmitt2005}.
\end{proof}

\subsection{An enlarged construction class}

\begin{lemma}[Auxiliaries under a one-basis change]
\label{new:auxiliary-relaxation}
The property that every member of $\mathcal A(H)$ has $S$
is preserved by direct sums, truncations, minors, parallel
extensions and every admissible one-basis change.
\end{lemma}
\begin{proof}
Theorem~\ref{at:unbounded} gives direct sums and truncations.
Deletion and parallel extension commute with the two auxiliary
constructions, and $S$ is preserved by these elementary
operations. For a nonloop $e$ and $b\le r(H)-1$,
\[
 \begin{aligned}
 \Tr_b(H/e)&=(\Tr_{b+1}H)/e,\\
 \Tr_b((H/e)\oplus U_{1,1})&=(\Tr_{b+1}(H\oplus U_{1,1}))/e.
 \end{aligned}
\]
Contraction closure follows; a loop reduces to deletion.

For a circuit-hyperplane change of rank $r$, every auxiliary
below rank $r$ is identical on the two sides. At rank $r$,
each of the two auxiliary pairs differs by exactly one basis.
Theorem~\ref{at:single-basis} proves equivalence of their $S$
properties. For a general one-basis change, first remove common
loops and contract common coloops. Minor closure gives the
auxiliary property for the reduced matroid; apply the
circuit-hyperplane case. Restore the common coloops by a free
direct sum and restore the loops. Theorem~\ref{at:unbounded}
and the unchanged loop coordinates give every auxiliary of
the original matroid on the other side.
\end{proof}

\begin{theorem}[Basis and independent-set exchange under constructions]
\label{new:construction-independent}
Let $\mathscr C$ be the class generated under direct sums,
truncations, minors, parallel extensions and admissible one-basis
additions or removals from the following seeds:
\begin{enumerate}[label=\textup{(\roman*)}]
\item matroids of rank at most five;
\item matroids whose simplifications have elementary split components;
\item strongly base-orderable matroids;
\item tipped or tipless spikes and their duals.
\end{enumerate}
For every $M\in\mathscr C$, the matroids
\[
 N=\Tr_s(M\oplus U_{q,q}),\qquad q\ge0,\quad0\le s\le r(M)+q,
\]
satisfy $S(N)$ and $S^{\mathrm{ind}}(N)$, in every length and
occurrence multiplicity. Their
homogeneous ideals are generated by the corresponding symmetric
exchange, or exchange-and-transfer, quadrics over every
commutative coefficient ring.
\end{theorem}
\begin{proof}
Theorem~\ref{at:unbounded} gives the auxiliary property for
low-rank and elementary split seeds. Direct sums and parallel
extensions give the full class in (ii).
Strong base orderability is preserved by direct sums, truncations
and duality \cite[Section~2.1]{BercziSchwarczSBO}.
It gives symmetric-exchange generation
\cite{LasonMichalek2014}, while successive exchanges along a
strong basis ordering reverse every ordered pair. Thus
\eqref{eq:pair-refinement} gives $S$ for all its auxiliaries.

The free tipped spike in \eqref{st:free-spike}, and its dual,
are strongly base-orderable. Every tipped spike is joined to
the free spike by circuit-hyperplane changes, and dualizing
that chain joins the dual spikes. Apply
Lemma~\ref{new:auxiliary-relaxation} along these chains;
deletion and contraction give tipless spikes and all minors.
The same lemma propagates the auxiliary property through
every listed operation. Theorem~\ref{at:unbounded} now gives
all free completions.

Rank zero has only the empty independent set. Otherwise take
$q=s=r(M)$ and project the completed fibres by
Lemma~\ref{new:independent-completion-components}.
Every further completion is itself obtained by the listed
operations, so it has the same independent-set conclusion.
The component formula proves the quadratic presentations over
an arbitrary commutative coefficient ring.
\end{proof}

\begin{corollary}[Spikes, state spaces and positive dilations]
\label{new:spike-independent}
Every tipped or tipless spike, its dual and every minor has full
indexed exchange-and-transfer connectivity on independent sets.
This also holds throughout the construction class of
Theorem~\ref{new:construction-independent}, after arbitrary
parallel expansions and for every prescribed positive list of
dilations of the independent-set polytope.

Consequently the marginal independence models of these matroids
have prime ideals generated by quadrics over a field, for
arbitrary finite state sizes. Their binomial presentations hold
over every commutative coefficient ring.
\end{corollary}
\begin{proof}
The first assertions follow from
Theorem~\ref{new:construction-independent}.
For a row in $cP_{\rm ind}(M)$, matroid union gives a refinement
into $c$ independent sets. Refine both endpoints, connect their
indexed fine tuples, and regroup the prescribed row blocks.
A fine exchange or transfer projects to a feasible exchange,
transfer or identity of the coarse rows. This proves the
assertion for arbitrary positive row types.

For a state size $d_e\ge2$, replace $e$ by $d_e-1$ parallel
labels. The relevant M\"obius coordinates then have the
parametrization \cite[Theorem~10]{prBPS}
\begin{equation}\label{new:eq:marginal-parametrization}
 q_{I,a}\longmapsto t\prod_{e\in I}\theta_{e,a(e)},
                  \qquad 1\le a(e)\le d_e-1.
\end{equation}
It is the homogeneous independent-set configuration of the
parallel expansion. Its exchange-and-transfer quadrics generate
over every coefficient ring. Over a field its semigroup algebra
is a domain, so the ideal is prime. The other M\"obius coordinates
are free, and the integral invertible M\"obius change of
coordinates preserves the generating degree. Loops are omitted
from the matroid's active vertex set.
\end{proof}

\begin{example}[A connected rank-six construction]
\label{new:construction-scope}
The matroid
\[
                 T=\Tr_6(F_7\oplus F_7\oplus F_7)
\]
has rank six and corank fifteen, is internally $4$-connected,
and has full indexed basis and independent-set exchange.
It is neither regular, binary, split, nor strongly base-orderable;
its rank and size exclude spikes, their duals, and the
rank-or-corank-at-most-five classes. It has no circuit-hyperplane
and no basis that can be tightened.
\end{example}

\begin{figure}[ht]
\centering
\begin{tikzpicture}[font=\small,x=1cm,y=1cm,
 point/.style={circle,fill=Ink,inner sep=1.5pt}]
\foreach \i/\xx in {1/0,2/4,3/8}{
 \begin{scope}[shift={(\xx,0)}]
 \coordinate (a\i) at (0,1.55);
 \coordinate (b\i) at (-1.342,-.775);
 \coordinate (c\i) at (1.342,-.775);
 \coordinate (d\i) at (-.671,.3875);
 \coordinate (e\i) at (.671,.3875);
 \coordinate (f\i) at (0,-.775);
 \coordinate (g\i) at (0,0);
 \draw[Ink,line width=.45pt]
   (a\i)--(b\i)--(c\i)--cycle
   (a\i)--(f\i) (b\i)--(e\i) (c\i)--(d\i);
 \draw[Ink,line width=.45pt] (g\i) circle[radius=.775];
 \foreach \p in {a,b,c,d,e,f,g}
   \node[point] at (\p\i) {};
 \node[text=Ink] at (0,1.95) {$T|E_{\i}\cong F_7$};
 \node[text=Ink] at (0,-1.5) {$r_T(E_{\i})=3$};
 \end{scope}
}
\draw[Teal,line width=1.4pt] (b1)--(c1);
\draw[Amber,line width=1.4pt] (b2)--(c2);
\foreach \p in {b1,c1,f1}
 \node[circle,fill=Teal,inner sep=1.8pt] at (\p) {};
\foreach \p in {b2,c2,f2}
 \node[circle,fill=Amber,inner sep=1.8pt] at (\p) {};
\node[text=Teal] at (0,-1.1) {$L_1$};
\node[text=Amber] at (4,-1.1) {$L_2$};
\node[text=Ink] at (4,-2.15)
 {$r_0(E)=3+3+3=9
       \quad\xrightarrow{\ \Tr_6\ }\quad r_T(E)=6$};
\end{tikzpicture}
\caption{Each Fano restriction survives the global rank cut; the circle
is its seventh line. The highlighted lines are disjoint flacets of
rank two in $T$. Their intersection has size zero, while the split
compatibility bound would require $0\le2+2-6$.}
\label{new:fig:fano-truncation}
\end{figure}
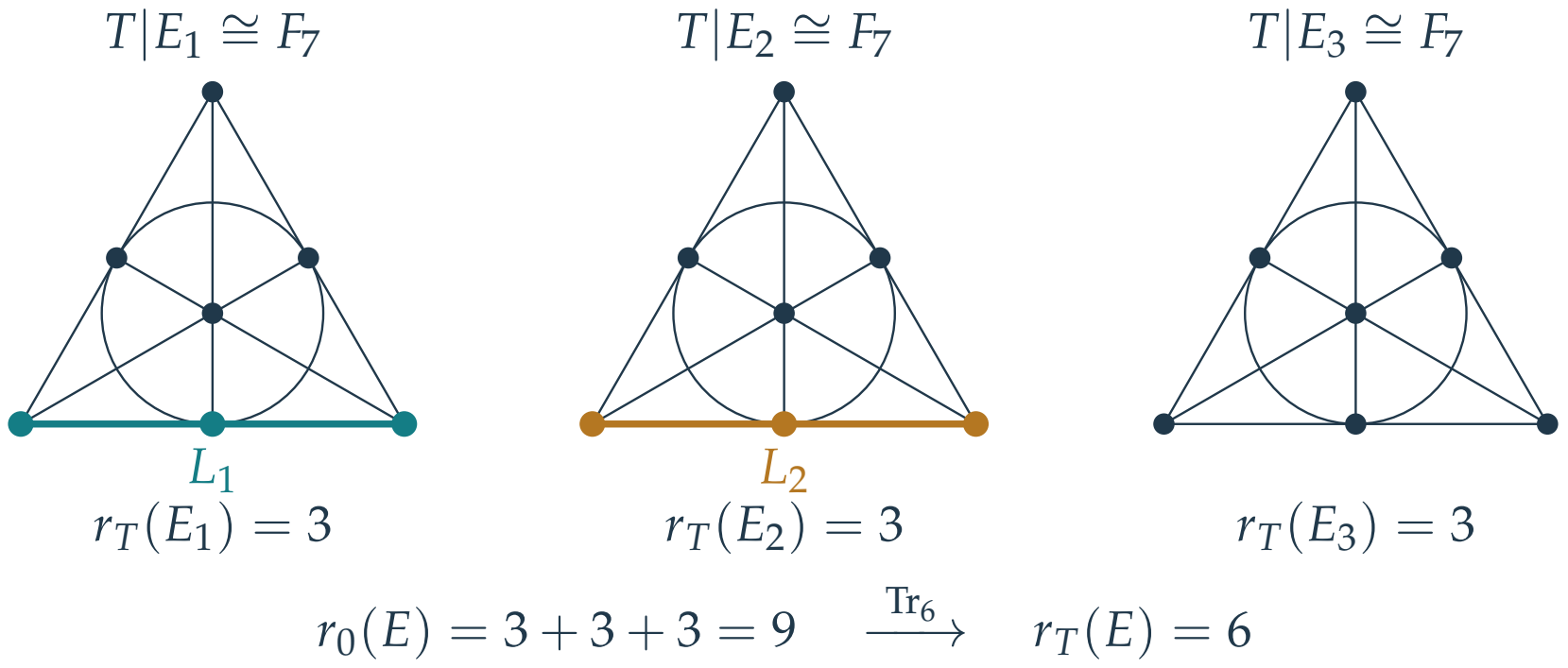

\begin{proof}
The exchange conclusions follow from
Theorem~\ref{new:construction-independent}.
Write the summand ground sets as $E_1,E_2,E_3$. Then
\[
 r_0(X)=\sum_{i=1}^3r_{F_7}(X\cap E_i),\qquad
 r_T(X)=\min\{6,r_0(X)\},\qquad
 r_0(X)+r_0(E-X)\ge9.
\]
Every two-point set has rank two, and every set of at least
four points has rank at least three. If one untruncated side
has rank at least six, the connectivity value
$\lambda_T(X)=r_T(X)+r_T(E-X)-6$ is the rank of the other
side. Otherwise it is at least $9-6=3$. Therefore
\[
 \begin{aligned}
 \min\{|X|,|E-X|\}\ge2&\Longrightarrow\lambda_T(X)\ge2,\\
 \min\{|X|,|E-X|\}\ge4&\Longrightarrow\lambda_T(X)\ge3.
 \end{aligned}
\]
There are no loops or coloops, so $T$ is internally $4$-connected.

Each summand is an $F_7$ restriction. The union of one basis
from each summand restricts to $U_{6,9}$, which has a $U_{2,4}$
minor. Thus $T$ is neither regular nor binary.
A Fano line $L$ is a flacet, since $T|L=U_{2,3}$ and
\[
        T/L=\Tr_4(U_{1,4}\oplus F_7\oplus F_7)
\]
is connected. Indeed this untruncated sum is loopless of rank
seven; the same connectivity calculation at truncation rank
four gives $\lambda(X)>0$ for every proper nonempty $X$.
Two lines in different summands are disjoint flacets of rank
two, contradicting the elementary-split bound
$0\le2+2-6$. Since $T$ is simple and connected, it is not split.
Also $F_7\setminus e\cong M(K_4)$, a forbidden minor for base
orderability \cite[Section~2]{BercziSchwarczSBO};
thus $T$ is not strongly base-orderable.

A rank-five flat is a flat of the untruncated sum. Its
component-rank pattern and cardinality are
\[
\begin{array}{c|ccc}
 \text{pattern, up to permutation}&(3,2,0)&(3,1,1)&(2,2,1)\\ \hline
 \text{cardinality}&10&9&7.
\end{array}
\]
None has cardinality six, so no circuit-hyperplane exists.
Finally every six-element basis contains two points $a,b$
from one summand. Their third line point $c$ lies outside the
basis. Replacing any other basis element by $c$ creates the
circuit $\{a,b,c\}$, violating the neighbour condition
\eqref{at:eq:neighbours}. No basis can be tightened.
\end{proof}

\section{Sharp Gr\"obner degrees for every variable order}\label{sec:insertion}

Fix an ordering of the variables of a homogeneous toric presentation,
and use graded reverse lexicographic order. Write $G(P)$ for the largest
degree in its reduced Gr\"obner basis; the variable order will always be
arbitrary. For a zero ideal put $G(P)=0$. The bounds below hold over every
field. Their monic binomial bases also work over every commutative
coefficient ring, and the attaining examples work over every nonzero ring.
For lattice polytopes $P_a$, the Cayley configuration consists of the
tagged columns $(u,e_a)$ with $u\in P_a\cap\Z^E$.

Theorem~\ref{in:profile} gives the common mechanism: insert a prescribed
target, with prescribed row types, by selecting source positions.
On adjoining a position, the maximum rank deficiency decreases or its
least maximizing flat strictly grows. Counting these changes gives the
sharp bounds and their refinements. This develops the rank-dependent
reverse lexicographic method of Laso\'n
\cite[Theorem~3.2]{ds:Lason2021}.

\begin{theorem}[Sharp degree bounds]\label{thm:sharp-grevlex}
\label{univ:thm:grevlex}\label{in:sharp}
For rank $r\ge2$, every variable order satisfies the following bounds.
Each value is the exact maximum over the indicated objects and orders:
\begin{equation}\label{in:table}
\begin{array}{@{}l@{\qquad}l@{}}
\text{integral polymatroids; already graphic matroids}
  &T_r=\binom{r+1}{2},\\[3pt]
\text{matroids with simplification girth at least }g
  &L(r,g)=T_r-\binom{g-2}{2},\\[3pt]
\begin{aligned}[t]
 &\text{matroids whose simplifications}\\
 &\text{have elementary split components}
 \end{aligned}
  &3r-3,\\[3pt]
\text{matroids with uniform simplification}&2r-1.
\end{array}
\end{equation}
Here $3\le g\le r+1$, with free simplifications allowed. Each constant
$L$ in the table gives
\begin{equation}\label{in:dilations}
 G(cP)\le cL,\qquad
 G\bigl(\operatorname{Cayley}(c_1P,\ldots,c_tP)\bigr)
       \le c_{\max}L+1.
\end{equation}
All coefficients are positive integers. Both bounds are sharp in every
listed class, with $t\ge2$ for tagged sharpness. For each rank, one fixed
graphic matroid has a witnessing variable order for every dilation and
every such tagged list. The witnessing order may depend on the dilation
or list. One fixed simple rationally representable nested matroid gives
the same attainment for each prescribed girth.
\end{theorem}

For matroids, complementation and products sharpen the universal bound to
\begin{equation}\label{in:dual-headline}
 \begin{gathered}
 G(P(M))\le\sum_i\binom{d_i+1}{2}\le\binom{d+1}{2},\\
 d_i=\min\{r(M_i),r(M_i^*)\},\qquad
 d=\min\{r(M),r(M^*)\},
 \end{gathered}
\end{equation}
where $M_i$ range over the nontrivial connected components.
Corollary~\ref{in:componentwise-dual} gives the corresponding split,
uniform, girth, dilation and tagged refinements. In particular, the
universal function $T_d$ is sharp for every $d\ge2$, already among
regular matroids.

\subsection{Selecting the positions}

Let $\rho_a$ be normalized, nondecreasing integral submodular rank
functions on $E$. A row of type $a$ is an integral vector in the base
polytope
\[
 B(\rho_a)=\{b\ge0:b(E)=\rho_a(E),\ b(X)\le\rho_a(X)\ (X\subseteq E)\}.
\]
The tag records its type, so a fibre fixes the number of rows of every
type as well as their total vector. The integral polymatroid sum theorem
\cite[Proposition~1.4]{ds:HerzogHibi2002} gives the exact criterion
\begin{equation}\label{in:mixed-partition}
 v\in\sum_a m_a\bigl(B(\rho_a)\cap\Z^E\bigr)
 \iff
 \begin{cases}
 v\ge0,\quad m_a\in\Z_{\ge0},\\
 v(E)=\sum_a m_a\rho_a(E),\\
 v(X)\le\sum_a m_a\rho_a(X)&(X\subseteq E).
 \end{cases}
\end{equation}
For matroids this is matroid union on labelled parallel copies.

Choose an integral polymatroid rank $\lambda$ satisfying
\[
 \rho_a(\cl_\lambda X)=\rho_a(X)\quad(a,X),
 \qquad
 \cl_\lambda X=\{e:\lambda(X+e)=\lambda(X)\}.
\]
The choice $\lambda=\sum_a\rho_a$ always works. A target block with
$h_a$ rows of each type has total vector $d$ and rank sum
$\tau=\sum_a h_a\rho_a$.

\begin{theorem}[Insertion with prescribed types]\label{thm:insertion-profile}
\label{ins:thm:profile}\label{in:profile}
Suppose a fibre admits the target block. Let $S_0$ be source positions
whose total dominates $d$ coordinatewise and which contain at least
$h_a$ positions of each type. Put
\[
 A_f=\max_{\substack{F\text{ a }\lambda\text{-flat}\\\lambda(F)=f}}
          (\tau(F)-d(F))_+.
\]
An empty maximum is zero.
The target block can be inserted by repartitioning a set $S\supseteq S_0$,
preserving all type counts and every row outside $S$, with
\begin{equation}\label{in:bound}
 |S|\le |S_0|+\sum_{f=1}^{\lambda(E)-1}A_f.
\end{equation}
More precisely, replace the sum by $\sum_{\delta\ge1}h_\delta$, where
$h_\delta$ is the largest number of flats in a strict chain of proper
$\lambda$-flats satisfying $\tau(F)-d(F)\ge\delta$; an empty chain has length zero.
\end{theorem}
\begin{proof}
For selected positions $S$, let $m_a=m_a(S)$ and define
\[
 v_S=\sum_{i\in S}b_i-d,\qquad
 p_S(X)=v_S(X)-\sum_a(m_a-h_a)\rho_a(X).
\]
Since $S\supseteq S_0$, the residual vector and all coefficients
$m_a-h_a$ are nonnegative. Thus
\begin{equation}\label{in:potential}
 \begin{gathered}
 \text{insertion succeeds}\iff p_S(X)\le0\quad(\forall X),\\
 p_S\text{ is supermodular},\quad p_S(\varnothing)=p_S(E)=0,\\
 p_S(X)\le\tau(X)-d(X),\qquad
 p_S(\cl_\lambda X)\ge p_S(X).
 \end{gathered}
\end{equation}
If $\delta=\max p_S>0$, maximizing flats have a least member $F$:
\[
 2\delta=p_S(F_1)+p_S(F_2)
 \le p_S(F_1\cap F_2)+p_S(F_1\cup F_2)\le2\delta.
\]
Its rank lies strictly between $0$ and $\lambda(E)$. The full selection
succeeds, so an unused row $j$ has
$\rho_{a(j)}(F)-b_j(F)>0$. Add it. Then
\[
 p_{S+j}(X)=p_S(X)-\bigl(\rho_{a(j)}(X)-b_j(X)\bigr)\le p_S(X).
\]
If the maximum remains $\delta$, every new maximizing flat was an old
one, contains $F$, and differs from $F$. Hence
\begin{equation}\label{in:descent}
 \delta'<\delta
 \quad\text{or}\quad
 \delta'=\delta,\quad F\subsetneq F',\quad\lambda(F)<\lambda(F').
\end{equation}
At level $\delta$ the visited flats therefore form a strict chain.
At rank $f$, only levels $1\le\delta\le A_f$ occur. Counting either
chains or pairs $(\delta,f)$ proves the bounds. At termination,
\eqref{in:mixed-partition} gives the residual rows of each type.
\end{proof}

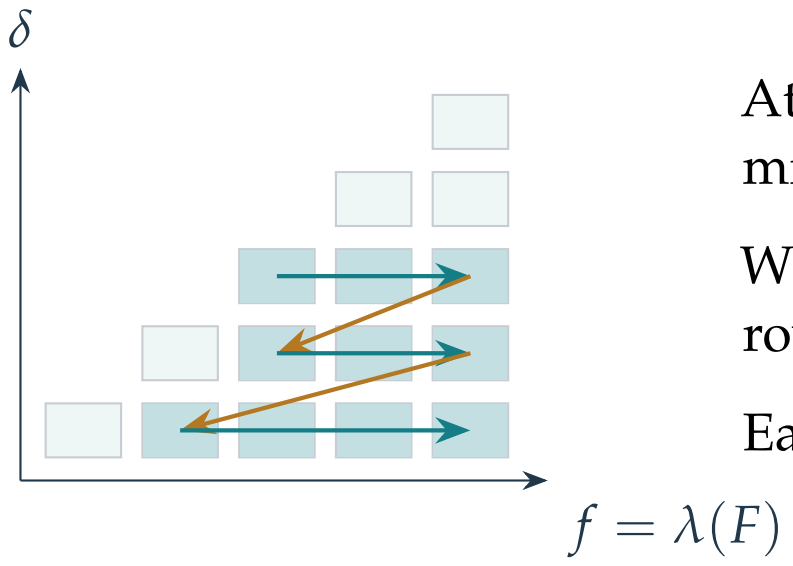
\begin{figure}[t]
\centering
\begin{tikzpicture}[x=.64cm,y=.51cm,font=\small,>=Stealth]
 \foreach \f in {1,...,5}{\foreach \d in {1,...,\f}{
  \draw[Ink!25,fill=Teal!7] (\f-.39,\d-.35) rectangle (\f+.39,\d+.35);}}
 \foreach \f/\d in {3/3,4/3,5/3,3/2,4/2,5/2,2/1,3/1,4/1,5/1}{
  \fill[Teal!25] (\f-.38,\d-.34) rectangle (\f+.38,\d+.34);}
 \draw[->,thick,Teal] (3,3)--(4,3)--(5,3);
 \draw[->,thick,Amber] (5,3)--(3,2);
 \draw[->,thick,Teal] (3,2)--(4,2)--(5,2);
 \draw[->,thick,Amber] (5,2)--(2,1);
 \draw[->,thick,Teal] (2,1)--(3,1)--(4,1)--(5,1);
 \draw[->,Ink] (.35,.35)--(5.8,.35) node[below right] {$f=\lambda(F)$};
 \draw[->,Ink] (.35,.35)--(.35,5.7) node[above] {$\delta$};
 \node[anchor=west,text width=5.8cm,align=left] at (7.6,3.15)
 {At a fixed deficiency, the least maximizing flat grows.\\[6pt]
  When the deficiency drops, a lower row of cells becomes available.\\[6pt]
  Each cell is visited at most once.};
\end{tikzpicture}
\caption{The exact count behind the triangular bound. For rank six,
$1\le\delta\le f\le5$ gives fifteen possible additions. At most six
initial donor positions yield $T_6=21$. Teal arrows increase the flat;
amber arrows decrease the deficiency.}
\label{fig:in:cells}
\end{figure}

\subsection{The universal and girth counts}

Insert one target of type $c\rho$, where $\rho(E)=r$. Choose at most
$cr$ donor positions covering it; for a tagged fibre also reserve one
position of its type. With $\lambda=\rho$, the profile satisfies
$A_f\le cf$. Theorem~\ref{in:profile} gives
\begin{equation}\label{in:triangular}
 |S|\le cr+c\sum_{f=1}^{r-1}f=cT_r,
 \qquad\text{or}\qquad |S|\le cT_r+1\text{ with a tag anchor}.
\end{equation}
For an undilated target covered by $h$ donors, this is
$h+\binom r2$. If the initial positive maximum is $\Delta$, with
least maximizing flat of rank $f_0$, the sharper addition count is
\[
 \sum_{\delta=1}^{\Delta-1}(r-\delta)+(r-f_0)
       =r\Delta-\binom\Delta2-f_0.
\]
For a matroid target $D$, choose $B_0$ with largest overlap and put
$a=|D-B_0|$. Start with $B_0$ and at most $a$ further donors. Since
\[
 p_{S_0}(X)\le|B_0\cap X|-|D\cap X|\le a,
 \qquad f_0\ge\Delta,
\]
we retain the overlap refinement
\begin{equation}\label{in:overlap}
 |S|\le\min\left\{T_r,\ 1+ra-\binom a2\right\}.
\end{equation}

Now suppose the simplification of $M$ has girth at least $g$. Let $q$
be the current residual dilation coefficient. For each nonloop parallel
class $C$, its potential is
\[
 p(C)=v(C)-q\le c.
\]
These potentials never increase. A positive class belongs to every
maximizing flat: otherwise adjoining it raises rank by one and gives
$p(F\cup C)=p(F)+p(C)>p(F)$. A flat of rank below $g-1$ consists of
independent parallel classes. Its potential is their sum, so a least
maximizer of such rank consists exactly of the positive classes.
At its first visit, their total positive potential is at most $c(g-2)$;
every later visit below rank $g-1$ reduces that total by at least one.
All other visits have $f\ge\max\{g-1,\lceil\delta/c\rceil\}$. Hence
\begin{equation}\label{in:girth-count}
 \begin{aligned}
 \#\text{additions}
 &\le c(g-2)+\sum_{\delta=1}^{c(r-1)}
        \bigl(r-\max\{g-1,\lceil\delta/c\rceil\}\bigr)\\
 &=c\left(g-2+\sum_{i=g-1}^{r-1}i\right).
 \end{aligned}
\end{equation}
The donors give $cL(r,g)$, with one extra position for a tag anchor.
The case $g=r+1$ gives $c(2r-1)$ for uniform simplifications.

To pass from insertion to every variable order, take a toric binomial
$U-V$ with leading term $U$ and cancel its gcd. Its smallest occurring
variable $z_d$ belongs to $V$. Inserting $d$ into the factors of $U$ gives
\begin{equation}\label{in:initial-divisor}
 U_0-V_0\in I,\qquad U_0\mid U,\qquad z_d\mid V_0,\qquad
 \deg U_0\le L_{\rm ins}.
\end{equation}
All variables of $U_0$ exceed $z_d$, so $U_0$ is the leading term.
Every minimal initial generator therefore has degree at most
$L_{\rm ins}$. The associated binomial subtracts its unique standard
monomial in the same fibre; its coefficients are $1,-1$. This also
proves the coefficient-ring assertion.

\subsection{Split flats and the linear bounds}

Use the elementary split presentation \eqref{st:split-presentation}.
In a parallel expansion, write $C_e$ for the class of a point $e$ of
the simple parent, and write $\widehat F$ for the union of classes over
$F$. Matroid union and the presentation give
\begin{equation}\label{in:split-quotas}
 v\in qP(M)\cap\Z^E
 \iff
 \begin{cases}
 v\ge0,\quad v(E)=qr,\\
 v(C_e)\le q&\text{for every point }e,\\
 v(\widehat F)\le qf_F&\text{for every split flat }F.
 \end{cases}
\end{equation}
Any decomposition into $q$ ordinary bases can be grouped into a
prescribed list of dilation lengths summing to $q$.

\begin{proposition}[Largest split-flat rank]\label{ins:thm:split-dilations}
\label{thm:split-sharp-dilations}\label{in:split}
For a connected elementary split simple parent whose nonempty split
presentation has largest flat rank $f$, its parallel expansions admit
the bounds \eqref{in:dilations} with
\begin{equation}\label{in:largest-flat}
                            L=2r+f-2.
\end{equation}
This class bound is sharp for every $2\le f\le r-1$. With an empty
presentation one may use $L=2r-1$. For direct sums, add the component
constants; a nontrivial rank-one component contributes $1$.
\end{proposition}
\begin{proof}
After the $cr$ donors and possible anchor, let $C$ be their total
dilation coefficient, $q=C-c$, and $v$ the residual vector. The
potentials
\[
 p_e=v(C_e)-q\le c,\qquad p_F=v(\widehat F)-qf_F\le cf_F
\]
only decrease as rows are added. If $q=0$, then $v=0$ and we are done.
Otherwise put $P=\{e:p_e>0\}$ and $s=\sum_{e\in P}p_e$.
Since $v(E)=qr$, we have $|P|\le r-1$.

If $s\le c(r-2)$, clear all point potentials in at most $s$ additions.
Then two flat quotas cannot both fail, because
\[
 v(\widehat F)+v(\widehat G)
 \le qr+q|F\cap G|\le q(f_F+f_G).
\]
The remaining flat potential costs at most $cf$ additions. Thus the
addition count is at most $c(r+f-2)$.

If $s>c(r-2)$, write
\begin{equation}\label{in:split-hard}
 |P|=r-1,\qquad s=c(r-1)-t,\qquad0\le t<c,\qquad p_e\ge c-t.
\end{equation}
The point set $P$ is independent: otherwise
\[
 C(r-1)-\sum_{i\in S}b_i(\widehat P)\ge C,\qquad
 C(r-1)-\sum_{i\in S}b_i(\widehat P)=t-d(\widehat P)<c\le C.
\]
For a violated flat $F$, independence gives $|P\cap F|\le f_F$.
Strict inequality would imply
\[
 v(\widehat{P\cup F})
 =q(r-1+f_F-|P\cap F|)
       +\sum_{e\in P-F}p_e+p_F>qr.
\]
Therefore $|P\cap F|=f_F$. There is at most one such flat, since two
would give $|F\cap G|\ge f_F+f_G-(r-1)>f_F+f_G-r$.

If a flat is violated, clear it first. For its initial value
$\delta=p_F$, at most $\delta$ rows suffice. Their accumulated point
deficits $\sigma_e$ satisfy
\[
 \sum_{e\in P\cap F}\sigma_e\ge\delta,\qquad
 \sum_{e\in P\cap F}\min\{p_e,\sigma_e\}
                       \ge\min\{\delta,c-t\}.
\]
Indeed each row's deficit on these $f_F$ points is at least its deficit
on $F$. Clearing the remaining point potentials therefore costs, in total,
\begin{equation}\label{in:split-count}
 c(r-1)-t+\delta-\min\{\delta,c-t\}\le c(r+f-2).
\end{equation}
If no flat is violated, $s\le c(r-1)$ additions suffice. Every other
flat potential stays nonpositive throughout. The empty presentation
needs only these point additions and gives $c(2r-1)$.

For direct sums take the union of component supports, using one common
anchor in the tagged case. Append unchanged rows so that all component
residuals have the same type counts, and pair them within each type.
This proves additivity and the rank-one contribution. Since $f\le r-1$,
summing gives $3r-3$ for the class in Theorem~\ref{in:sharp}.
\end{proof}

\begin{corollary}[Products and componentwise duality]\label{in:products}
\label{in:componentwise-dual}
Let $P_i$ have one of the insertion constants $L_i$ above. Then
\begin{equation}\label{in:product-bound}
 G\left(\prod_i c_iP_i\right)\le\sum_i c_iL_i.
\end{equation}
These class bounds are sharp whenever the right side is at least two.
Point factors may be omitted. They give the exact worst-order degree
$\sum_i c_i$ for Segre--Veronese configurations of positive-dimensional
standard simplices.
More generally, for positive integers $c_{a,i}$,
\begin{equation}\label{in:tagged-products}
 G\left(\operatorname{Cayley}
       \left(\prod_i c_{1,i}P_i,\ldots,\prod_i c_{t,i}P_i\right)\right)
       \le1+\max_a\sum_i c_{a,i}L_i.
\end{equation}
This is sharp for every such coefficient matrix with at least two tags,
on fixed attaining factors.

For each nontrivial connected component $M_i$ of a matroid, choose
independently between $M_i$ and $M_i^*$ and use any applicable constant
in \eqref{in:table} or \eqref{in:largest-flat}. Let $L_i$ be the least
constant so obtained, with $L_i=1$ when $d_i=1$. Then
\begin{equation}\label{in:componentwise-bound}
 G(cP(M))\le c\sum_iL_i,\qquad
 G\bigl(\operatorname{Cayley}(c_1P(M),\ldots,c_tP(M))\bigr)
       \le c_{\max}\sum_iL_i+1.
\end{equation}
Thus one may always take $L_i=T_{d_i}$. If $M_i$ is split, one may
instead take $L_i=3d_i-3$ for $d_i\ge2$; if $M_i$ is uniform, one may
take $L_i=2d_i-1$. For girth, minimize the two independently evaluated
values $L(r(M_i),g(\operatorname{si}M_i))$ and
$L(r(M_i^*),g(\operatorname{si}M_i^*))$, truncating infinite girth at
rank plus one.
In particular, split matroids with $d\ge2$ have bound $3d-3$, and
uniform matroids with $d\ge1$ have bound $2d-1$. Both functions are
sharp for every $d\ge2$.
\end{corollary}
\begin{proof}
For target $(d_i)_i$, let $S_i$ be an insertion support in factor $i$
and put $S=\bigcup_iS_i$. Its $i$th residual has $|S_i|-1$ rows; append
$|S-S_i|$ unchanged rows to obtain $|S|-1$ in every factor. Pair these
residual rows to insert the full target. This gives
\eqref{in:product-bound} by \eqref{in:initial-divisor}. With prescribed
types, use a common type-$a$ anchor. The $i$th support has at most
$c_{a,i}L_i+1$ positions and contains that anchor, so their union has
at most $1+\sum_i c_{a,i}L_i$ positions. Pair within each type to prove
\eqref{in:tagged-products}.

Complementation is a bijection of lattice-point configurations,
\[
 cP(M_i)\cap\Z^{E_i}\longrightarrow cP(M_i^*)\cap\Z^{E_i},
 \qquad u\longmapsto c\one_{E_i}-u.
\]
It preserves homogeneous fibres and corresponding variable orders.
For unequal tagged coefficients it still preserves fibres, because the
number of rows of each type is fixed. Apply it separately in each
component, then use the product construction. Split matroids are dual
closed \cite[Theorem~8 and Theorem~11]{ds:BercziSplit}, as are uniform
matroids. The girth hypothesis is evaluated on the chosen orientation.
Loop and coloop components are point factors. Finally
$\sum_i d_i\le d$ and $\sum_iT_{d_i}\le T_{\sum_i d_i}$ give
\eqref{in:dual-headline}. Sharpness follows from the constructions below.
\end{proof}

The expansion clause in \eqref{in:table} uses the rank of the expanded
matroid. A dual split or uniform refinement applies when its dual has
the corresponding simplification; the two simplifications are separate
hypotheses.

\subsection{Attaining every bound}

\begin{lemma}[Minimal initial generators]\label{in:minimal}
Let $U$ be a source monomial and $z_d$ a target variable. Suppose its
fibre contains a multiple of $z_d$, no proper divisor has this property,
and every source-variable exponent in a source-divisor fibre is bounded
by that exponent in the divisor. Order the target smallest, the source
variables next, and all other variables larger. Then $U$ is a minimal
initial generator.
\end{lemma}
\begin{proof}
The target makes $U$ leading. A proper divisor $W$ has no target in its
fibre. Every different monomial in that fibre loses a source variable,
increases no source exponent, and uses larger variables. At the smallest
variable where it differs from $W$, its exponent is smaller. Thus $W$
is the least monomial of its fibre and is standard.
\end{proof}

\begin{proposition}[Fixed attaining matroids]\label{ins:prop:graphic-sharp}
Every bound in Theorem~\ref{in:sharp} and Proposition~\ref{in:split}
is attained for every stated dilation and tagged list on a fixed
underlying matroid. The universal matroid can be graphic with
simplification $M(K_{r+1})$. Each girth and largest-split-flat example
can be simple, connected, transversal and representable over $\Q$.
\end{proposition}
\begin{proof}
\emph{1. A nested example for every girth.}
Fix $3\le g\le r+1$. Let
\[
 H=\{a_1,\ldots,a_{r-1}\},\quad D=\{d_1,\ldots,d_r\},\quad
 J=\{g-1,\ldots,r-1\}.
\]
Introduce distinct labels $h,c_j,v_j,b_{i\ell},w_{i\ell}$. Define the
matroid by $|I|\le r$ and the nested quotas
\begin{equation}\label{in:nested}
 |I\cap F_i|\le i\quad(i\in J),\qquad
 F_i=\{a_1,\ldots,a_i,c_1,\ldots,c_{g-2}\}
       \cup\{b_{j\ell}:j\in J,\ j<i\}.
\end{equation}
It is a nested matroid in the standard sense
\cite[Lemma~2.2]{in:BoninDeMier2008}. Put $F_{g-2}=\varnothing$.
Assign each point in $F_i-F_{i-1}$ the matching positions $1,\ldots,i$, and each exterior
point all $r$ positions. Hall's inequalities are exactly
\eqref{in:nested}; hence this is a transversal matroid. Generic columns
in the corresponding coordinate subspaces represent it, and a rational
specialization preserves the finitely many required nonzero minors.

Every set of size below $g$ is independent, while the first constrained
flat has rank $g-1$ and $2g-3\ge g$ points. Thus the matroid is simple
of girth $g$. At $g=r+1$ there are no proper quotas and it is uniform.
The exterior restriction $D+h$ is $U_{r,r+1}$, and every other point
forms a circuit with $r$ exterior points, proving connectedness.

The following $L=L(r,g)$ bases are the source rows:
\begin{equation}\label{in:sources}
\begin{array}{@{}lll@{}}
 B_j=H+d_j&1\le j\le r&\text{forced by }d_j,\\
 A_j=H-a_j+c_j+v_j&1\le j\le g-2&\text{forced by }\{a_j\},\\
 G_{i\ell}=H-a_i+b_{i\ell}+w_{i\ell}
       &i\in J,\ 1\le\ell\le i&\text{forced by }F_i.
\end{array}
\end{equation}
They satisfy
\begin{equation}\label{in:deficits}
 i-|B_j\cap F_i|=i-|A_j\cap F_i|=0,\qquad
 i-|G_{j\ell}\cap F_i|=\mathbf1_{i=j}.
\end{equation}
To insert $D$, its coordinates require every $B_j$. The residual
singleton bound at $a_j$ requires $A_j$, and its rank-$i$ inequality
on $F_i$ requires all $i$ rows $G_{i\ell}$. Every source row is forced.

Write $u$ for the full source total. After deleting $D$, each
$a_1,\ldots,a_{g-2}$ has $L-1$ copies. The other points in the first
constrained block have $L-1$ occurrences in total, and each subsequent
layer has $L-1$ occurrences. Give each residual row every low common
point and one point from each remaining layer. Its size is $r$ and it
satisfies every quota. At the uniform endpoint, each point of $H$ has
$L-1$ copies, and pairing $H$ with one exterior occurrence gives the
same decomposition. We have therefore constructed bases $Q_j,R_j,C$ with
\begin{equation}\label{in:attaining-identity}
 \sum_{j=1}^{L}\one_{Q_j}=\one_D+\sum_{j=1}^{L-1}\one_{R_j},\qquad
 C=H+h.
\end{equation}
Every $Q_j$ has a private coordinate, respectively $d_j,v_j,w_{i\ell}$,
which is absent from $C$. The basis $C$ is tight on every forcing set
and avoids $D$. Lemma~\ref{in:minimal} gives degree $L$. Taking $g=3$
gives $T_r$; taking $g=r$ gives $3r-3$ for $r\ge3$, with a single
nontrivial split hyperplane. Rank two uses the uniform example.

\emph{2. A graphic attaining example.}
Use vertices $0,\ldots,r$ and edges
\[
 H=\{a_i=(i-1,i):1\le i<r\},\qquad
 D=\{d_j=(r,j-1):1\le j\le r\},\qquad h\parallel(r,0).
\]
For $1\le i<r-1$ and $0\le\ell<i$, put
$b_{i\ell}=(\ell,i+1)$ and take private $w_{i\ell}\parallel(r,0)$.
For $i=r-1$, take private copies
$b_{i\ell}\parallel(r,\ell)$ and $w_{i\ell}\parallel(r,r-1)$.
The $T_r$ source trees are
\[
 H+d_j,\qquad (H-a_i)+b_{i\ell}+w_{i\ell}.
\]
The new edges reconnect the path components and attach vertex $r$.
On the rank-$i$ flat of edges inside $\{0,\ldots,i\}$, they satisfy
\eqref{in:deficits}. Donor coordinates and these flat deficits force
every row. The coordinates $d_j,w_{i\ell}$ are private.

Partition edges by their larger endpoint. After removing $D$, level
$i<r$ has $(T_r-i)+(i-1)=T_r-1$ occurrences, and the last level has
$\sum_{i=1}^{r-2}i+2(r-1)=T_r-1$. Choosing one edge from each level
produces a spanning tree, since each vertex is joined to a smaller one.
This gives \eqref{in:attaining-identity}, with $C=H+h$. The path and
$b$-edges provide all pairs among $0,\ldots,r-1$, and $D$ gives the
last star; the simplification is $M(K_{r+1})$.

\emph{3. One identity for all dilations and tags.}
In either construction, for source coefficient $a$ use $\gamma$ copies
of each lattice point
\[
 Q_j^{(a)}=(a-1)\one_C+\one_{Q_j}\in aP(M).
\]
All $\gamma L$ source positions are forced when the target total is
$\gamma\one_D$: their private donor coordinates and forcing deficits
are unchanged by the tight anchor $C$. Moreover,
\begin{equation}\label{in:lifted-residual}
 \gamma\sum_jQ_j^{(a)}-\gamma\one_D
   =\gamma\sum_{j=1}^{L-1}\one_{R_j}
       +\gamma L(a-1)\one_C.
\end{equation}
For one dilation set $a=\gamma=c$. The right side has
$c(cL-1)$ ordinary bases, which group into $cL-1$ rows of $cP$.
For two tags of coefficients $c,a$, set $\gamma=c$, give all sources
type $a$, and add the type-$c$ anchor $c\one_C$. Its tag forces that
anchor; every other source is still forced. Adding it to the residual
in \eqref{in:lifted-residual} gives $acL$ ordinary bases, which group
into $cL$ type-$a$ rows. Take $c=c_{\max}$ and any other tag.
Private coordinates bound every source exponent; the tag bounds the
anchor exponent. Lemma~\ref{in:minimal} now gives $cL$ and $cL+1$.

\emph{4. A prescribed largest split-flat rank.}
For $2\le f\le r-1$, take
\[
 T=\{t_0,\ldots,t_{f-1}\},\quad
 Y=\{y_1,\ldots,y_{r-1-f}\},\quad H=T\cup Y,
\]
and impose the single rank-$f$ quota on
$F=T\cup\{x_1,\ldots,x_{f-1}\}$. All other labels below are distinct
and exterior. The $L=2r+f-2$ source bases are
\[
 \begin{array}{ll}
 H+d_i &(1\le i\le r),\\
 H-t_0+u_\ell+v_\ell &(1\le\ell\le f),\\
 H-t_j+x_j+w_j &(1\le j<f),\\
 H-y_a+p_a+q_a &(1\le a\le r-1-f).
 \end{array}
\]
They are forced by $D$, the quota on $F$, and the singletons $t_j,y_a$,
respectively. A residual partition after deleting $D$ is
\[
 H+u_\ell, H+v_\ell;\qquad H-t_0+x_j+w_j;\qquad H+p_a, H+q_a.
\]
These are $L-1$ bases with the required total. The same tight anchor
$H+h$, private exterior coordinates and \eqref{in:lifted-residual}
prove all asserted sharpness. The one-quota matching presentation
also proves transversality and rational representability.

For rank one, take $C=e_h,D=e_d$ in a segment. The same construction
gives degree $c$ for $c\ge2$, and the tagged relation
\[
 z_{ce_h,1}z_{(a-1)e_h+e_d,2}^{\,c}
       -z_{ce_d,1}z_{ae_h,2}^{\,c}
\]
has minimal initial degree $c+1$. The undilated rank-one ideal is zero.
\end{proof}

\begin{figure}[t]
\centering
\begin{tikzpicture}[x=.95cm,y=.70cm,font=\small,>=Stealth]
 \foreach \y/\lab in {3.3/{B_j},2.2/{A_j},1.1/{G_{i\ell}}}{
  \node[anchor=east] at (.1,\y) {$\lab$};}
 \node at (1.2,4.15) {donor coordinate};
 \node at (4.3,4.15) {singleton deficit};
 \node at (7.6,4.15) {flat deficit};
 \draw[Ink!25] (.5,.5) rectangle (8.7,3.85);
 \draw[Ink!20] (2.8,.5)--(2.8,3.85) (5.9,.5)--(5.9,3.85);
 \foreach \y in {1.65,2.75}{\draw[Ink!20] (.5,\y)--(8.7,\y);}
 \node at (1.2,3.3) {$d_j$};
 \node at (4.3,3.3) {$0$};\node at (7.6,3.3) {$0$};
 \node at (1.2,2.2) {$0$};\node at (4.3,2.2) {$1$};
 \node at (7.6,2.2) {$0$};
 \node at (1.2,1.1) {$0$};\node at (4.3,1.1) {$0$};
 \node at (7.6,1.1) {$\mathbf1_{F=F_i}$};
 \draw[Teal,line width=1.3pt] (.68,2.92) rectangle (2.6,3.68);
 \draw[Blue,line width=1.3pt] (3,1.82) rectangle (5.7,2.58);
 \draw[Amber,line width=1.3pt] (6.1,.72) rectangle (8.5,1.48);
 \node[anchor=west,align=left,text width=4.1cm] at (9.3,2.2)
 {Every source makes one irreplaceable contribution.\\[6pt]
  The anchor $C$ contributes none, so dilation preserves the obstruction.};
\end{tikzpicture}
\caption{The sharp nested examples separate the requirements for
inserting $D$. Donors provide its coordinates; the other rows provide
one unit of the indicated rank deficit. The required totals force
all rows, and private coordinates make every proper divisor standard.}
\label{fig:in:forcing}
\end{figure}

\begin{proof}[Sharpness for products]
For factor $i$, take its sharp source of size $K_i=c_iL_i$, target
$c_i\one_{D_i}$ and inactive anchor $c_i\one_{C_i}$. Form
$K=\sum_iK_i$ global rows, each active in one factor and equal to the
inactive anchors in all others. Inactive anchors avoid every donor
coordinate and contribute zero forcing deficit. Thus all $K_i$ active
rows are required in each factor.
After removing its target, factor $i$ has $K_i-1$ residual rows and
$K-K_i$ inactive anchors. Pair these $K-1$ rows across factors.
Private coordinates again bound the source exponents, so
Lemma~\ref{in:minimal} gives minimal initial degree $K$.
A rank-one undilated factor uses one active point and a distinct
inactive point. The same proof works unless it is the sole factor,
whose toric ideal is zero.

For \eqref{in:tagged-products}, choose a target type $a$ maximizing the
sum and another source type $b$. In factor $i$ use $c_{a,i}$ copies of
each $Q_j^{(c_{b,i})}$ and inactive anchor $c_{b,i}\one_{C_i}$.
Thus $K_i=c_{a,i}L_i$ and $K=\sum_iK_i$. Add one type-$a$ global
anchor $(c_{a,i}\one_{C_i})_i$. Its type forces it, while the factor
deficits force every active row. After removing the target, factor $i$
has, by \eqref{in:lifted-residual}, exactly
\[
 (c_{b,i}K_i-c_{a,i})+(K-K_i)c_{b,i}+c_{a,i}=Kc_{b,i}
\]
ordinary bases. Group them into $K$ rows of source type $b$ and pair
across factors. Private coordinates and the anchor's type count prove
minimal initial degree $K+1$.

The individual examples have corank at
least rank, so their value of $d$ is the prescribed rank; this also
proves the sharp $T_d$, $3d-3$ and $2d-1$ assertions.
\end{proof}

\begin{proposition}[Simple complete graphs]\label{in:complete-graphic}
For $r\ge3$, the cycle matroid of $K_{r+1}$ has a grevlex initial ideal
with a minimal generator of degree $\binom r2$. Its $c$th dilation has
such a generator of degree $c\binom r2$, and a tagged list with at least
two types has one of degree $c_{\max}\binom r2+1$.
Thus simple graphic matroids attain the leading constant $1/2$ in the
universal quadratic bound.
\end{proposition}
\begin{proof}
Identify parallel edges in the graphic construction and omit its donor
trees. The remaining $K=\binom r2$ trees are the $G_{i\ell}$, and
\eqref{in:deficits} still forces all of them to insert the star $D$.
After removing $D$, every larger-endpoint level has $K-1$ occurrences,
so the residual again partitions into trees.
Every source except $G_{r-1,0}$ has a private $b$-edge. Order the target
first, those private sources next, the exceptional source next, and
all others last. In a proper-divisor fibre no private-source exponent
can increase. If those exponents are fixed, homogeneity forces the
exceptional exponent to decrease whenever the monomial changes.
Thus every proper divisor is standard. For dilations use
$C=H+(r,0)$ and \eqref{in:lifted-residual}; this anchor avoids all
private $b$-edges and is tight on every forcing flat. In the tagged
case put its variable before the exceptional source and use its tag
to bound its exponent.
\end{proof}

\begin{corollary}[Whole target blocks]\label{in:block}
Let $L$ be any applicable nontrivial constant above. An eligible block
of $\ell$ rows in $cP$ inserts within $\ell cL$ source positions.
For $h_a$ prescribed rows of type $c_aP$, put
$h=\sum_a h_a$ and $\gamma=\sum_a c_ah_a$. The block inserts within
$\gamma L+h$ positions, preserving every type count. These support
bounds are sharp; for the tagged bound it suffices that an available
type is absent from the target block.
\end{corollary}
\begin{proof}
Use $\ell cr$ donors in one type, or $\gamma r$ donors and $h$ type
anchors in the tagged case. The preceding potential counts apply with
$c=\ell c$ or $c=\gamma$. For sharpness use $\gamma$ copies of every
$Q_j^{(a)}$ in \eqref{in:lifted-residual}. In one type take $a=c$ and
$\gamma=\ell c$; the residual consists of $c(\gamma L-\ell)$ ordinary
bases. In the tagged case give sources an absent type $a$ and add
$h_a$ anchors $c_a\one_C$ of each target type. Their total is
$\gamma\one_C$, and the residual consists of $a\gamma L$ ordinary
bases. Grouping gives the required rows; all donors and anchors are forced.
\end{proof}

\subsection{Arbitrary mixed polymatroids}

The same proof bounds mixed configurations without requiring their
rank functions to be proportional. If $\rho_a\le\lambda$, write
$q=\rho_a(E)$, $R=\lambda(E)$, and let a type-$a$ anchor overlap its
target $d$ in $\omega=\sum_e\min\{b_e,d_e\}$ coordinates, counted
with multiplicity. An anchor and $q-\omega$ donors give
\begin{equation}\label{in:common-rank}
 |S|\le1+q-\omega+\sum_{f=1}^{R-1}\min\{q,f\}
       =1-\omega+qR-\binom q2.
\end{equation}

\begin{theorem}[Mixed rank bound]\label{in:mixed-ranks}
\label{ins:thm:mixed-ranks}
For arbitrary integral polymatroid types of positive ranks $r_a$, put
$R=\sum_a r_a$ and $q=\max_a r_a$. Every grevlex variable order on
their Cayley configuration has reduced degree at most
\[
                              qR-\binom q2.
\]
When every type has rank one and $R\ge2$, the bound $R$ is sharp.
\end{theorem}
\begin{proof}
Take $\lambda=\sum_a\rho_a$ and a target of type $a$, of rank $u$.
If a source row of that type overlaps it, \eqref{in:common-rank}
gives $uR-\binom u2$. Otherwise let $H$ be the union of the supports
of its $m_a$ type-$a$ source rows. Then $d(H)=0$. Some other active
type has positive rank on $H$: if none did, any factorization containing
the target would give the contradiction $m_au\le(m_a-1)u$.
Choose an anchor containing a point of positive rank for that other type.

The anchor and donors use at most $u+1$ positions, and $R\ge u+1$.
The initial deficiency is at most $u$. If it is below $u$, the
count $\sum_{\delta=1}^u(R-\delta)$ saves at least $R-u\ge1$.
If it equals $u$, its least maximizing flat has rank at least $u+1$:
rank $u$ would force $\rho_a(F)=u$, all other type ranks on $F$ to
vanish, and the anchor to be supported in $F$, contrary to its choice.
This again saves one addition. Hence
\[
 |S|\le u+1+\sum_{\delta=1}^u(R-\delta)-1
       =uR-\binom u2\le qR-\binom q2.
\]
If the initial deficiency is zero, $u+1$ already fits this bound.
Equation~\eqref{in:initial-divisor} gives the degree assertion.

For sharpness at rank one, take $R\ge3$ types with nonloops
$\{i,i+1\}$ cyclically modulo $R$. The fibre using every type once
and every element once consists of the two perfect matchings of a
$2R$-cycle. Their relatively prime binomial is indispensable of degree
$R$. Two identical two-point types give the case $R=2$.
\end{proof}

\begin{corollary}[Descent through monomial lifts]\label{in:descent-lift}
Suppose a variable-to-variable map of homogeneous configurations sends
relations to relations and lifts every target binomial in the same
degree. If every eligible source variable inserts within $L$ positions,
every grevlex variable order on the target has reduced degree at most $L$.
\end{corollary}
\begin{proof}
Take a target relation $U-V$ with $U$ leading, cancel its gcd, and lift
it. Choose a lifted factor above the smallest variable of $V$. Insert it
in at most $L$ factors of the lifted $U$ and project. This gives
\eqref{in:initial-divisor} in the target, so its minimal initial
terms have degree at most $L$.
\end{proof}

\begin{remark}\label{at:order-quantifiers}
Rank does not bound Gr\"obner degree over all monomial orders.
In \(U_{2,2m}\), let \(U,V\) be the alternating edge products of a
\(2m\)-cycle. Order off-cycle variables first in lex, and a variable
of \(U\) first among the cycle variables. Then \(U\) leads \(U-V\).
A proper divisor of \(U\) has a unique factorization on the cycle's
remaining paths, while every off-cycle alternative is larger.
Thus \(U\) is a minimal initial generator of degree \(m\), in rank two.
The relation is also primitive: a conformal subrelation on the cycle
has equal multiplicities on successive edges and uses the whole cycle.
Hence Graver degrees are unbounded in rank two as well.

Dimension does not bound every grevlex variable order.
For the lattice segment with variables \(z_i\leftrightarrow(i,R-i)\),
\(0\le i\le R\), put \(z_R\) smallest and \(z_1\) next smallest.
For \(k<R\), a factorization of \(z_1^k\) cannot use \(z_R\), and every
other factorization uses fewer \(z_1\)'s. Hence \(z_1^k\) is standard,
whereas
\[
 z_1^R-z_0^{R-1}z_R
\]
has minimal leading monomial \(z_1^R\). Its degree is \(R\) in
dimension one.
\end{remark}

\section{Polymatroid fibres and residual matroids}
\label{at:sec:polymatroids}

Let $P$ be the base polytope of an integral polymatroid of rank $R$,
and let $\B=P\cap\Z^E$. An indexed fibre of total $m$ consists of
rows $u^{(1)},\ldots,u^{(k)}\in\B$ with sum $m$.
A symmetric exchange is a feasible move
\[
 (u,v)\mapsto(u-\ee_i+\ee_j,v+\ee_i-\ee_j),
 \qquad u_i>v_i,\quad u_j<v_j.
\]
A feasible unit exchange has the same form without the two strict
inequalities. Define $S_k(P)$ by connectivity under symmetric
exchanges, and let $S(P)$ mean $S_k(P)$ for every $k$.
The ideal $I_P$ is the kernel of $z_u\mapsto tx^u$ on the polynomial
ring with variables indexed by $P\cap\Z^E$.
Herzog--Hibi's balancing lemma and residual-box construction
\cite[Lemma~5.4 and proof of Theorem~5.3(a)]{ds:HerzogHibi2002}
make the effective matroid of an individual fibre visible.

\begin{lemma}\label{at:balance}
Put
\[
 f_i=\lfloor m_i/k\rfloor,\qquad
 O=\{i:m_i>kf_i\},\qquad
 \B(N_m)=\{D\subseteq O:f+\one_D\in\B\}.
\]
Then $N_m$ is a matroid of rank $R-|f|$. Every tuple in the fibre
reaches a tuple in $f+\{0,1\}^{O}$ by symmetric exchanges.
\end{lemma}
\begin{proof}
Use the integer potential $\Phi=\sum_{a,i}(u_i^{(a)})^2$.
If $u_i-v_i\ge2$, the exchange axiom gives $j$ with $v_j>u_j$,
and
\[
 \Delta\Phi
 =-2\bigl((u_i-v_i)+(v_j-u_j)-2\bigr)\le-2.
\]
At termination the entries in each coordinate differ by at most one,
so their fixed sum forces the values $f_i,f_i+1$. The exchange axiom
between two such rows remains inside this box. Subtracting $f$ gives
the basis-exchange axiom for $N_m$.
\end{proof}

\begin{theorem}\label{at:residual-criterion}
Fix an indexed polymatroid fibre of length $k$ and total $m$.
If every connected component of $N_m$ has $S_k$, the fibre is
connected. Each component may belong to any of the classes in
Theorem~\ref{main:white}, with different classes allowed for different
components. In particular, rank or corank at most five in every
component suffices. For $k=2$, rank at most eight in each component
suffices. There is no restriction on the number of components.
\end{theorem}
\begin{proof}
Balance both endpoints. Their translated rows are compatible tuples
of bases of the same $N_m$. Connect these tuples component by
component, add $f$, and reverse the second balancing path:
\[
 (u^{(a)})_a\longrightarrow
 (f+\one_{D_a})_a\longrightarrow
 (f+\one_{D'_a})_a\longrightarrow(v^{(a)})_a.
\]
The middle moves are symmetric exchanges in $P$. The two numerical
criteria follow from Theorems~\ref{fr:rank-five} and
\ref{fr:pair-eight}.
\end{proof}

Write $\mu(s)=2$ for $s\le5$ and $\mu(s)=s$ for $s\ge6$.

\begin{corollary}\label{at:dimension}
For every integral generalized permutahedron $P$ of dimension $D$,
over every commutative coefficient ring,
\[
 \operatorname{gendeg}I_P\le\mu\!\left(\left\lfloor\frac{D+1}{2}\right\rfloor\right),
 \qquad
 D\le10\Rightarrow S(P),\qquad D\le16\Rightarrow S_2(P).
\]
The pair threshold is sharp: failure occurs in dimension $17$.
Arbitrary products and positive integral dilations of factors of
dimension at most $10$ have $S$; the corresponding bound for $S_2$
is $16$.
\end{corollary}
\begin{proof}
Translate $P$ to an integral polymatroid base polytope
\cite[Theorem 3.17]{CastilloLiu2022}. If a residual component has
$n_j$ elements and rank $r_j$, then
\[
 n_j-1=\dim P(N_j)\le D,
 \qquad
 \min\{r_j,n_j-r_j\}\le\left\lfloor\frac{D+1}{2}\right\rfloor.
\]
Apply Theorem~\ref{thm:rank-degree} and Theorem~\ref{at:residual-criterion}
after balancing. For a pair, the residual rows are complementary,
so $n_j=2r_j$ and $D\le16$ forces $r_j\le8$.
Larson's rank-nine example on eighteen elements has a disconnected
ordered-pair fibre \cite{Larson}. It is connected as a matroid:
otherwise each nontrivial component would have rank at most eight,
and the pair theorem would connect its product fibre. Its base
polytope therefore has dimension seventeen.
Dilation preserves dimension, and an indexed product fibre is the
Cartesian product of its factor fibres.
\end{proof}

\begin{lemma}\label{at:two-step}
Every feasible unit exchange between two bases of the same integral
polymatroid is a path of at most two symmetric exchanges.
Consequently
\[
 S_{c_1+\cdots+c_k}(P)
 \quad\Longrightarrow\quad
 \text{connectivity for the prescribed types }(c_1P,\ldots,c_kP)
\]
under feasible unit exchanges. In particular
$S_{ck}(P)\Rightarrow S_k(cP)$, and $S(P)$ gives feasible-unit
connectivity for every finite tagged list of positive dilations.
\end{lemma}
\begin{proof}
The first assertion is the two-exchange argument of
\cite[Lemma~1.5]{Nicklasson2022}. For a feasible move $i\to j$ put
$\delta=u-v$. If neither direction
of the edge is already symmetric, reverse rows and labels to arrange
$\delta_i\ge2$, $\delta_j\ge0$. The exchange axiom gives $h$ with
$\delta_h<0$ and the path
\[
 (u,v)\xrightarrow{i\to h}
 (u-\ee_i+\ee_h,v+\ee_i-\ee_h)
 \xleftarrow{j\to h}
 (u-\ee_i+\ee_j,v+\ee_i-\ee_j).
\]
Both arrows are symmetric. For the second assertion, integer
decomposition refines row $a$ into $c_a$ rows of $P$. A fine exchange
projects to a feasible unit exchange or an identity after regrouping
the same prescribed blocks. Equal coarse types permit the first
assertion to be applied.
\end{proof}

\begin{corollary}\label{at:class-dilations}
Let $P_1,\ldots,P_s$ be basis polytopes of matroids covered by
Theorem~\ref{main:white}, and let $c_1,\ldots,c_s$ be positive integers.
Then $c_1P_1\times\cdots\times c_sP_s$ has full indexed White.
The ranks, dimensions, dilation factors and number of factors are
unrestricted. Consequently the corresponding positive Veronese rings
and their Segre products have presentations by symmetric exchanges.
\end{corollary}
\begin{proof}
For every $k$, Theorem~\ref{main:white} gives $S_{c_jk}(P_j)$.
Lemma~\ref{at:two-step} gives $S_k(c_jP_j)$, and the indexed fibre of
the product is the Cartesian product of these factor fibres. Integer
decomposition identifies the dilation ring with the Veronese ring.
\end{proof}

\section{Independent sets, completion and marginal independence}
\label{fg:sec:independent}

The balanced completion of
Lemma~\ref{new:independent-completion-components} preserves rank
and lifts every homogeneous independent-set relation in its own
degree. It therefore compares basis and independent-set generation
rank by rank. We retain the homogeneous ideal $I_M^{\rm ind}$,
including its empty-set variable.

\begin{theorem}[Homogeneous independent sets]\label{fg:independent}
Fix $r\ge1$ and $D\ge2$. Over every commutative coefficient ring,
\begin{equation}\label{fg:bps}
 \begin{aligned}
 &[\,\operatorname{gendeg}I_M\le D
                              \quad(\forall M:r(M)=r)\,]\\
 &\qquad\Longleftrightarrow
 [\,\operatorname{gendeg}I_M^{\rm ind}\le D
                              \quad(\forall M:r(M)=r)\,].
 \end{aligned}
\end{equation}
The corresponding universal full indexed assertions are equivalent.
Consequently the quadratic-generation conjecture of
Boege--Petrovi\'c--Sturmfels \cite[Section~4]{prBPS} is equivalent
to quadratic White. For every rank-$r$ matroid,
\begin{equation}\label{fg:independent-bounds}
 \operatorname{gendeg}I_M^{\rm ind}\le\mu(r),\qquad
 \operatorname{gbdeg}_{\rm grevlex}I_M^{\rm ind}\le T_r.
\end{equation}
Every variable order is allowed. At simplification girth at least
$g$, the second bound improves to $L(r,g)$. For $r\ge2$, these
Gr\"obner bounds are exact class maxima. Rank-one independent-set
ideals are zero.
For components of positive ranks $r_i$, the sharper bounds are
$\max_i\mu(r_i)$ and $\sum_iT_{r_i}$, respectively.
The split and uniform-simplification constants in
\eqref{in:table} also apply under their respective hypotheses,
and are sharp for $r\ge2$.
\end{theorem}
\begin{proof}
For the free completion, set
\[
 N=\Tr_r(M\oplus U_{r,r}),\qquad
 \pi(z_B)=y_{B\cap E}.
\]
Lemma~\ref{new:independent-completion-components} lifts compatible
tuples to one balanced source fibre and gives
\[
 \pi(I_N)=I_M^{\rm ind},\qquad
 \text{symmetric exchange}\ \xmapsto{\pi}\
       \text{exchange, transfer, or identity}.
\]
The lifts preserve degree, proving both forward implications.
For the reverse implications, the basis fibres are the closed fibres
of maximal total cardinality:
\[
 \sum_{i=1}^k|I_i|=kr,\quad |I_i|\le r
           \quad\Longrightarrow\quad |I_i|=r\quad(\forall i).
\]

Theorem~\ref{thm:rank-degree} gives the first bound. A prescribed
target independent set can be completed in a compatible lifted
tuple, so Corollary~\ref{in:descent-lift} transfers every source
insertion bound. Truncation creates no circuit smaller than $r+1$,
which preserves the simplification-girth hypothesis. The sharp
examples in Theorem~\ref{in:sharp} occur in the closed fibres of
total cardinality $kr$; extending their variable orders proves
sharpness here.
Independent-set polytopes of direct sums are products, so the
componentwise bounds follow by factor moves and by uniting insertion
supports, as in Corollary~\ref{in:products}.
For the split bound, perform the free completion separately in each
elementary split component; the presentation by split inequalities
is unchanged. For uniform simplification the whole free completion
has uniform simplification. Thus the corresponding source insertion
constants descend as well.
\end{proof}

\begin{figure}[t]
\centering
\begin{tikzpicture}[font=\small,>=Stealth,x=1cm,y=1cm]
\node[anchor=south,text=Ink] at (2.4,1.65) {independent sets};
\node[anchor=south,text=Ink] at (8.1,1.65) {rank-two basis completions};
\node[align=center] (a) at (2.4,1)
 {$\bigl(\{a,b\},\varnothing,\{c\}\bigr)$};
\node[align=center] (b) at (2.4,-.05)
 {$\bigl(\{a\},\{b\},\{c\}\bigr)$};
\node[align=center] (A) at (8.1,1)
 {$\bigl(\{a,b\},\{\textcolor{Teal}{d_1},
             \textcolor{Amber}{d_2}\},\{c,\textcolor{Teal}{d_1}\}\bigr)$};
\node[align=center] (B) at (8.1,-.05)
 {$\bigl(\{a,\textcolor{Teal}{d_1}\},
          \{b,\textcolor{Amber}{d_2}\},\{c,\textcolor{Teal}{d_1}\}\bigr)$};
\draw[->,Blue,thick] (a)--(A);
\draw[->,Blue,thick] (b)--(B);
\draw[<->,Teal,thick] (a)--node[left] {$b$ transferred} (b);
\draw[<->,Teal,thick] (A)--node[right] {$b\leftrightarrow d_1$} (B);
\node[text=Ink] at (5.3,-.9)
 {$u=\ee_a+\ee_b+\ee_c
   \quad\longmapsto\quad
   u+2\textcolor{Teal}{\ee_{d_1}}+\textcolor{Amber}{\ee_{d_2}}$};
\end{tikzpicture}
\caption{Cutting the same periodic dummy word at different positions
gives the same dummy multiplicities. A transfer becomes a symmetric
exchange with a dummy. Here the completion of $U_{2,3}$ is $U_{2,5}$.}
\label{fg:fig:completion}
\end{figure}
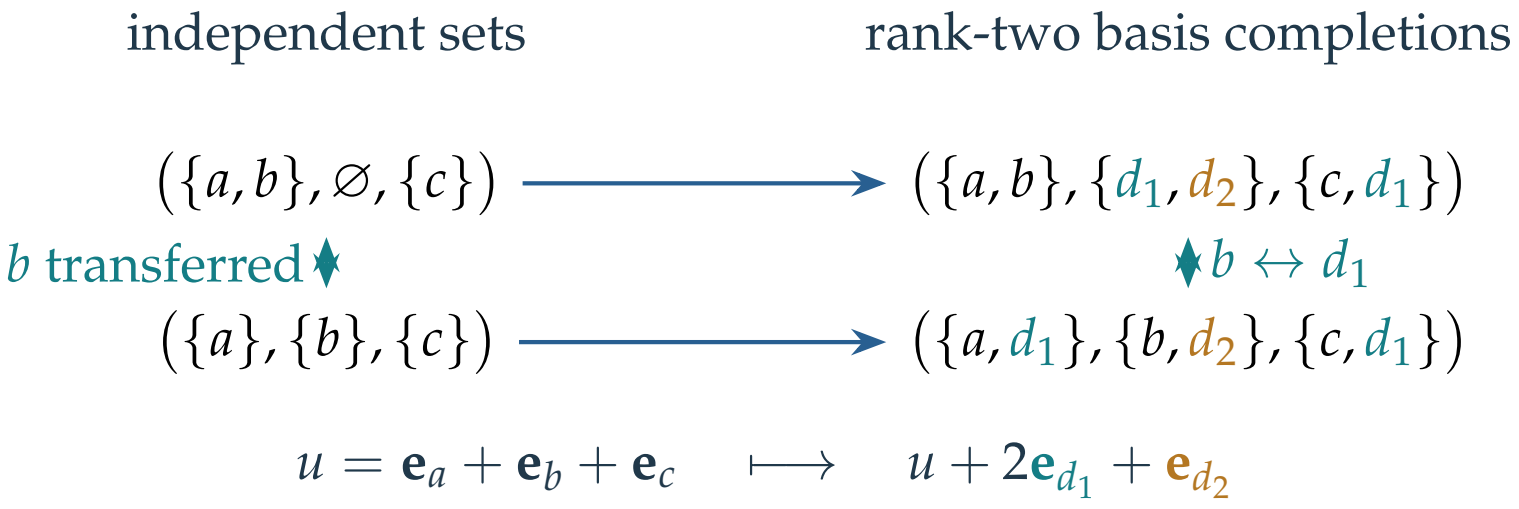

The next criterion allows the completing elements to lie in a prescribed
restriction. Let $N$ have rank $r$ on $E\sqcup T$, and put
\[
 \mathcal H_T(N)=
 \{I\subseteq E:I\in\mathcal I(N),\ r_N(I\cup T)=r\}.
\]
These exterior basis traces form the full Higgs lift delta-matroid
of $(N/T,N\setminus T)$ \cite{prBCN}. The restriction $N|T$ is
\emph{round} when one of $S,T-S$ spans $T$ for every $S\subseteq T$.

\Needspace{20\baselineskip}
\begin{theorem}[Common completion]\label{fg:round}
For two length-$k$ trace tuples $\mathcal A,\mathcal B$ with equal
total cardinalities, put
\[
 d=kr-\sum_i|A_i|,\qquad
 f_{\mathcal A}(S)=\sum_i(r_N(A_i\cup S)-|A_i|),
\]
and define $f_{\mathcal B}$ similarly. They have basis completions
with identical total multiplicities on $T$ exactly when
\begin{equation}\label{fg:eq:completion}
 f_{\mathcal A}(S)+f_{\mathcal B}(T-S)\ge d
                          \qquad(S\subseteq T).
\end{equation}
If $N|T$ is round, this always holds. Then $Q_k(N)$ and $S_k(N)$
descend to the trace family, the latter by exchanges and transfers.
Every trace binomial lifts in its own degree. Over every commutative ring,
\[
 \pi(I_N)=I_{\mathcal H_T(N)},\qquad
 A[\mathcal H_T(N)]
   \cong A[N]/(\bar z_B-\bar z_C:B-T=C-T).
\]
Every uniform source insertion bound descends to every grevlex
variable order on the traces.
\end{theorem}
\begin{proof}
The completion matroids $(N/A_i)|T$ have rank sum $d$.
Their total basis vectors, by matroid union, are
\[
 \{x\in\Z_{\ge0}^T:x(S)\le f_{\mathcal A}(S),\ x(T)=d\}.
\]
Integral polymatroid intersection \cite{prEdmondsPolymatroids} gives
\[
 \max_{x\in P(f_{\mathcal A})\cap P(f_{\mathcal B})}x(T)
 =\min_{S\subseteq T}
       \bigl(f_{\mathcal A}(S)+f_{\mathcal B}(T-S)\bigr).
\]
The maximum is $d$ exactly under \eqref{fg:eq:completion}.
If $S$ spans $T$, then $f_{\mathcal A}(S)=d$; otherwise roundness
gives $f_{\mathcal B}(T-S)=d$. Complete compatible traces to this
common total and project a source path. The same operation lifts
every binomial. The kernel of the variable-identification map $\pi$
is generated by $z_B-z_C$ with the same trace, proving the ring
presentation. Apply Corollary~\ref{in:descent-lift} for insertion.
\end{proof}

\begin{corollary}\label{fg:models}
Suppose each connected component of $M$ is graphic, has rank at most
five, is a parallel expansion of an elementary split matroid,
or belongs to the construction class $\mathscr C$ of
Theorem~\ref{new:construction-independent}.
Then its independent sets have full indexed exchange-and-transfer
connectivity. This includes every paving matroid, every tipped or
tipless spike, and their stated construction-class extensions.
Over a field, their marginal independence models on the nonloop
ground set, with arbitrary
finite state spaces have prime ideals generated by quadrics.
The quadratic presentations hold over every commutative coefficient ring.

More generally, the same indexed connectivity holds for forests
whose every component, including isolated vertices, meets a fixed
terminal set meeting every component of the ambient graph.
\end{corollary}
\begin{proof}
The construction-class cases follow from
Theorem~\ref{new:construction-independent}.
For a graph, add a clique on the terminal vertices, using new edge
labels $T$. The graphic restriction on $T$ is round: the complement
of a disconnected edge set contains the complete multipartite
graph between its components, hence is connected. A forest extends
to a basis using $T$ exactly when each component meets a terminal.
Apply Theorems~\ref{st:regular} and \ref{fg:round}. Taking every
vertex as a terminal gives all forests.
Independence-set fibres of a direct sum are products, which allows
different listed hypotheses in different components.

For the marginal models, apply the parametrization
\eqref{new:eq:marginal-parametrization}: replace each $e$ by
$d_e-1$ parallel labels. The listed classes are closed under this
operation, so the argument of Corollary~\ref{new:spike-independent}
gives the asserted prime ideals and coefficient-ring presentations.
\end{proof}

\begin{corollary}\label{fg:independent-dilations}
Let $P=P_{\rm ind}(M)$ be the independent-set polytope of
a rank-$r$ matroid. For $r\ge2$, every grevlex variable order satisfies
\[
 \operatorname{gbdeg}I_{cP}\le cT_r,\qquad
 \operatorname{gbdeg}I_{\operatorname{Cayley}
             (c_1P,\ldots,c_sP)}
                   \le c_{\max}T_r+1.
\]
The constants $T_r$ may be replaced by $L(r,g)$ at simplification
girth at least $g$, or by the split and uniform-simplification
constants under their respective hypotheses. These bounds are sharp in each class, with
$s\ge2$ for tagged sharpness. Also
\[
 \operatorname{gendeg}I_{cP}
       \le\max\{2,\lceil\mu(r)/c\rceil\}.
\]
For every matroid in Corollary~\ref{fg:models}, arbitrary prescribed
positive dilations of $P$ have connected indexed fibres
under feasible exchanges and transfers.
\end{corollary}
\begin{proof}
Refine a row of $cP$ into $c$ independent sets by matroid
union. Apply the same cyclic dummy allocation to all fine rows
and regroup the prescribed blocks. This lifts every coarse
binomial in its own degree to the corresponding dilation or tagged
dilation of $P(N)$. Theorem~\ref{in:sharp} and
Corollary~\ref{in:descent-lift} give the Gr\"obner bounds.
For tag multiplicities $\nu_a$, a fibre of total cardinality
$r\sum_a\nu_ac_a$ consists entirely of basis-polytope rows.
The sharp basis fibres are therefore closed, proving sharpness.
Integer decomposition and
Lemma~\ref{at:idp-dilation} give generation. The final connectivity
assertion follows by the refinement-and-regrouping argument in
Corollary~\ref{new:spike-independent}, using
Corollary~\ref{fg:models} for the fine tuples.
\end{proof}

\section{Degree bounds for normalized factors and their algebras}
\label{at:sec:algebra-applications}

The coordinate factors $P_j$ of a generalized permutahedron $P$
are indexed by the components $C_j$ of its edge-direction graph.
With $b(X)=\max_{x\in P}x(X)$, submodularity gives
\[
 b(C_j)+b(E-C_j)=b(E)
 \ \Longrightarrow\
 b(X)=\sum_j b(X\cap C_j)
 \ \Longrightarrow\
 P=\prod_jP_j,\qquad \dim P_j=|C_j|-1.
\]
Discard point factors. On $P_j$ let $x(C_j)=s_j$, and define
\begin{equation}\label{at:eq:normalized-factors}
 \begin{aligned}
 \eta_j&=\min\left\{s_j-\sum_{i\in C_j}\min_{x\in P_j}x_i,\
                    \sum_{i\in C_j}\max_{x\in P_j}x_i-s_j\right\},\\
 t_j(c)&=\min\{c\eta_j,\lfloor(\dim P_j+1)/2\rfloor\},
 \qquad t_j=t_j(1).
 \end{aligned}
\end{equation}
Translation by the coordinate minima, or reflection in the coordinate
maxima, identifies $P_j$ with a polymatroid base polytope of rank
$\eta_j$. Both operations preserve every indexed fibre and monomial order.

\begin{theorem}\label{at:factor-bounds}
For $Q=\prod_jc_jP_j$, with positive integral $c_j$, the following
bounds hold over every commutative coefficient ring:
\begin{equation}\label{at:eq:factor-bounds}
\begin{array}{@{}l@{\qquad}l@{}}
 \operatorname{gendeg}I_Q&
     \displaystyle\max\{2,\max_j\lceil\mu(t_j)/c_j\rceil\}\\[5pt]
 \text{Gr\"obner degree for a suitable order}&
     \displaystyle\max\{2,\max_j\min(T_{t_j(c_j)},c_jT_{\eta_j})\}\\[5pt]
 \text{Gr\"obner degree for every grevlex order}&
     \displaystyle\sum_jc_jT_{\eta_j}.
\end{array}
\end{equation}
Any applicable sharper insertion constants may replace $T_{\eta_j}$
in the last two bounds. For matroid factors, these include the
componentwise dual, split and girth constants of
Corollary~\ref{in:componentwise-dual}.

If every $t_j\le5$, then $S(Q)$, and all prescribed row types
$\prod_jc_{a,j}P_j$ have connected fibres under feasible unit exchanges.
If every $t_j(c_j)\le8$, then $S_2(Q)$.
\end{theorem}
\begin{proof}
In a residual matroid of a normalized factor, both the rank and
the smaller of rank and corank are bounded by
\[
 r(N_m)\le\eta_j,\qquad
 \min\{r(N_m),r(N_m^*)\}\le
            \lfloor|C_j|/2\rfloor.
\]
Balancing and Theorem~\ref{thm:rank-degree} therefore give
$\operatorname{gendeg}I_{P_j}\le\mu(t_j)$.
Apply Lemma~\ref{at:idp-dilation}.

For the first Gr\"obner bound, order monomials first by the additive
weight $w(z_u)=\sum_i u_i^2$, breaking ties by grevlex.
An unbalanced leading monomial has a leading quadratic divisor
by Lemma~\ref{at:balance}. Every balanced relation lies in a
single residual box. On that box,
\[
 w(z_{f+\one_D})=\sum_i f_i^2+\sum_{i\in D}(2f_i+1),
\]
so weight is linear and the relation has equal weights on both
sides. Theorem~\ref{in:sharp}, applied to the residual matroid
or its dual, gives a leading divisor of degree at most
$T_{t_j(c_j)}$. The alternative bound $c_jT_{\eta_j}$ follows
directly from insertion in the normalized dilation. When $\eta_j=1$,
the factor is a lattice simplex; a target of mass $c_j$ uses at
most $c_j$ donor rows.

For two factors, lift their Gr\"obner bases and add
\[
 z_{i,j'}z_{i',j}-z_{i,j}z_{i',j'}\qquad(i<i',\ j<j').
\]
Compare factor projections first, then the weight $mn-ij$.
Each displayed sorting step decreases weight by
$(i'-i)(j'-j)>0$. Its normal forms are the sorted pairings of
factor standard monomials. Hence the product degree is the maximum
of the factor degrees and two. Generation uses the same argument
without a term order. The every-order bound and its sharper
replacements follow from Corollary~\ref{in:products}, with factor
insertion constants $c_jT_{\eta_j}$ or their applicable refinements.

The residual criterion gives $S(P_j)$ when $t_j\le5$.
Lemma~\ref{at:two-step} then gives all prescribed positive dilations,
and their fibres are products. For a pair in $c_jP_j$, the residual
bases are complementary, with rank at most $t_j(c_j)$.
Apply Theorem~\ref{fr:pair-eight}.
\end{proof}

\Needspace{6\baselineskip}
\begin{corollary}[Grassmannian torus orbit closures]\label{at:torus}
Let $K$ be a field, let $V\in\operatorname{Gr}(r,E)(K)$ have
Pl\"ucker coordinates $(p_B)$, and put
$\mathcal B=\{B:p_B\ne0\}$. Let $M$ be the represented matroid
with bases $\mathcal B$, and let $X$ be the closure of the orbit of
$V$ under the algebraic coordinate torus $(\mathbb G_m)^E$.
In its linear span $\mathbb P^{|\mathcal B|-1}$, its homogeneous
prime ideal is
\begin{equation}\label{at:torus-ideal}
 \begin{aligned}
 \mathcal I_X
 &=\ker\!\left(K[z_B:B\in\mathcal B]\longrightarrow
                 K[t,x_e:e\in E],\quad z_B\longmapsto p_Btx^B\right)
 \\&=\sigma_p(I_M),\qquad \sigma_p(z_B)=p_B^{-1}z_B.
 \end{aligned}
\end{equation}
In the full Pl\"ucker space, add the linear equations $z_A=0$
for $A\notin\mathcal B$.

For every monomial order $\prec$, let $G_\prec(I_M)$ be the
monic reduced Gr\"obner basis. With
$p^\alpha=\prod_{B\in\mathcal B}p_B^{\alpha_B}$, one has
\begin{equation}\label{at:torus-reduced}
 \begin{aligned}
 G_\prec(\mathcal I_X)
   &=\{z^\alpha-p^{\alpha-\beta}z^\beta:
                     z^\alpha-z^\beta\in G_\prec(I_M)\},\\
 \operatorname{in}_\prec\mathcal I_X
   &=\operatorname{in}_\prec I_M.
 \end{aligned}
\end{equation}
In particular, put $d=\min\{r(M),r(M^*)\}$ and
$d_i=\min\{r(M_i),r(M_i^*)\}$ for the nontrivial connected components.
Then every ordering of the variables satisfies
\begin{equation}\label{at:torus-degrees}
 \begin{gathered}
 \operatorname{gendeg}\mathcal I_X\le\mu(d),\qquad
 \operatorname{gbdeg}_{\rm grevlex}\mathcal I_X
       \le\sum_iT_{d_i}\le T_d.
 \end{gathered}
\end{equation}
The girth, split, uniform and componentwise refinements of
Corollary~\ref{in:componentwise-dual} apply with their stated hypotheses.
For $d\ge2$, the bounds $T_d$, $3d-3$ for split matroids and
$2d-1$ for uniform matroids are sharp already over $\Q$.
For every rank $r\ge2$, the rank bound $T_r$ is attained by an
orbit closure with graphic matroid and a variable order.
Sharpness here is a maximum over orbit closures and variable orders.

If $M$ belongs to a class in Theorem~\ref{main:white}, then
$\mathcal I_X$ is generated by the weighted symmetric-exchange
quadrics
\begin{equation}\label{at:torus-exchanges}
 p_Cp_Dz_Az_B-p_Ap_Bz_Cz_D,
 \qquad (C,D)=(A-e+f,B-f+e).
\end{equation}
The graded Betti numbers, regularity and Koszul property of the
coordinate ring agree with those of $K[z_B]/I_M$.
\end{corollary}
\begin{proof}
The Pl\"ucker action is $(x_e)_e\cdot(p_B)_B=(p_Bx^B)_B$;
this is the matroid torus-orbit construction of \cite{GGMS}.
Distinct Laurent characters are linearly independent over $K$.
Thus the orbit spans exactly the coordinate subspace indexed by
$\mathcal B$, and its affine cone has the kernel in
\eqref{at:torus-ideal}. The calculation is in the coordinate ring
of the algebraic torus, so it also applies over finite fields.
Writing $\phi_p(z_B)=p_Btx^B$ gives
\[
 \phi_p\circ\sigma_p=\phi_1,
 \qquad
 p^\alpha\sigma_p(z^\alpha-z^\beta)
       =z^\alpha-p^{\alpha-\beta}z^\beta.
\]
Nonzero diagonal scaling preserves monomial supports and divisibility.
It therefore preserves the leading monomials and the reducedness
conditions, which proves \eqref{at:torus-reduced}.
Apply Theorem~\ref{thm:rank-degree}, Theorem~\ref{in:sharp} and
Corollary~\ref{in:componentwise-dual} to obtain the bounds;
Theorem~\ref{main:white} gives \eqref{at:torus-exchanges}.
The attaining graphic, split and uniform
matroids in Proposition~\ref{ins:prop:graphic-sharp} are representable
over $\Q$. Finally, $\sigma_p$ is a graded polynomial-ring
automorphism, so it transports minimal graded resolutions and the
coordinate-ring isomorphism.
\end{proof}

\subsection{Regularity, syzygies and Koszul dilations}
Translate $Q$ to nonnegative coordinates. Over a field $K$, put
\[
 R_Q=K[x^ut:u\in Q\cap\Z^E],\qquad
 H_{R_Q}(z)=\frac{h_Q^*(z)}{(1-z)^{D+1}},\qquad D=\dim Q.
\]

\begin{theorem}\label{at:koszul}
The ring $R_Q$ is normal and Cohen--Macaulay. For
$e=\deg h_Q^*\le D$,
\[
 \operatorname{reg}R_Q=e,\qquad
 \operatorname{reg}I_Q=e+1\quad(I_Q\ne0).
\]
If some initial ideal of $I_Q$ is generated in degrees at most
$L\ge2$, then
\begin{align*}
 \beta_{i,j}(I_Q)&=0
       &&\bigl(j>\min\{(i+1)L,e+1+i\}\bigr),\\
 \beta_{i,j}(R_Q)&=0
       &&\bigl(j>\min\{iL,e+i\},\quad i\ge1\bigr).
\end{align*}
For the coordinate factors $Q_j$, let $L_j\ge2$ be available
initial-ideal degree bounds and $e_j=\deg h_{Q_j}^*$. Then
\begin{equation}\label{at:eq:koszul-threshold}
 R_{cQ}\text{ is Koszul if }\quad
 c\ge\max_j\min\left\{L_j-1,
                    \left\lceil\frac{e_j+1}{2}\right\rceil\right\}.
\end{equation}
Point factors have threshold one. In particular,
$c\ge\lceil(D+1)/2\rceil$ suffices.
Over an infinite field, $c\ge\max_j\lceil(e_j+1)/2\rceil$
gives a quadratic Gr\"obner basis after a linear choice of
degree-one generators.

Every positive dilation of a matroid with uniform simplification
has a quadratic sorting Gr\"obner basis in its lattice-point variables.
If $R_{NQ}$ is Koszul, every Cayley algebra of the positive dilations
$Na_1Q,\ldots,Na_sQ$ is Koszul in its standard tag grading.
\end{theorem}
\begin{proof}
Integer decomposition and Hochster's theorem \cite{prHochster}
give normality and Cohen--Macaulayness. The Hilbert numerator then
gives $\operatorname{reg}R_Q=e$, and the ideal exact sequence gives
$\operatorname{reg}I_Q=e+1$. The Taylor shifts of an initial ideal
generated through degree $L$ are at most $(i+1)L$; Gr\"obner
degeneration and the regularity bound give the displayed Betti
vanishing ranges.

The rate bounds of Backelin and Eisenbud--Reeves--Totaro
\cite[Theorem~1 and Proposition~3]{ERT}, and their quadratic
initial-ideal theorem \cite[Theorem~2]{ERT}, give
\[
 \begin{gathered}
 \operatorname{rate}R\le L-1,\qquad
 \operatorname{rate}R^{(c)}
     \le\max\{1,\operatorname{rate}R/c\},\\
 2c\ge\operatorname{reg}I
 \ \Longrightarrow\
 \text{a quadratic initial ideal after a linear change}
 \quad(K\text{ infinite}).
 \end{gathered}
\]
Apply these bounds factorwise and use
$R_{cQ}=\#_jR_{Q_j}^{(c)}$. Segre preservation \cite{BW} gives
\eqref{at:eq:koszul-threshold}; factor Gr\"obner bases together
with the Segre sorting quadrics give the generator assertion.
Field extension and descent give Koszulness over finite fields.

For uniform simplification, place parallel classes consecutively.
Alternating the sorted occurrences of two rows preserves the
total and each class cap $c$, so sorting stays in $cP(M)$ and
gives a quadratic Gr\"obner basis
\cite[Lemma~5.2]{ds:HerzogHibi2002}.
Finally, integer decomposition identifies the tagged ring with
the weighted Segre product
\[
 R_{NQ}\mathbin{\circ_g}K[t_1,\ldots,t_s]
   =\bigoplus_{\beta\in\N^s}
       (R_{NQ})_{\sum_i a_i\beta_i}\otimes Kt^\beta,
       \qquad \deg_g(t_i)=a_i .
\]
The weighted Segre theorem \cite[Corollary~3]{BW} applies.
\end{proof}

\Needspace{8\baselineskip}
\begin{theorem}\label{at:fano-order}
For $F_7$ and $F_7^*$, over every field,
\[
 \min_{\prec}\ \max\{\deg g:g\text{ belongs to the reduced
          basis-variable Gr\"obner basis for }\prec\}=3.
\]
Every positive dilation $cP$, $c\ge2$, therefore has a Koszul ring.
\end{theorem}
\begin{proof}
For the binary columns $(1,2,4,3,5,6,7)$, take grevlex with the
following variables listed largest first:
\[
\begin{array}{rrrrrrr}
127&345&247&245&123&267&134\\
467&146&246&145&137&234&356\\
367&235&125&157&357&237&147\\
346&126&156&457&136&256&567.
\end{array}
\]
The exact verifier in \path{certificates/fano_order/} enumerates
all degree-two and degree-three monomials, chooses the least
monomial in each fibre, and retains the nonstandard monomials
whose proper divisors are standard. It gives
\[
 |G_2|=140,\qquad |G_3|=51,\qquad
 \operatorname{NF}_G S(g,h)=0
             \quad\left(\binom{191}{2}=18145\text{ pairs}\right).
\]
It verifies reducedness and all $266$ quadratic fibres. The
rank-three theorem \cite{ds:Kashiwabara2010} therefore identifies
$(G)=I_{F_7}$. All reductions are monic over $\Z$.
The no-quadratic-order theorem
\cite{BackmanEtAl2026,DeLoeraEtAl2026} gives the matching lower
bound. Complementation gives the dual, and
Theorem~\ref{at:koszul} with $L=3$ gives the dilation conclusion.
\end{proof}

\section{Quadratic generation and its first possible failure}
\label{at:sec:quadrics}
Throughout this section, $\pi_0^Q$ denotes components under arbitrary
quadratic moves. Grouping rows and marking one element give exact
component correspondences. They reduce the universal problem to
specified occurrence fibres; the cubic criterion determines when
one-basis changes preserve their complete defect.

Polarize occurrences into labelled parallel copies and restrict to
those used. Parallel-label transpositions connect every projection
fibre, so this preserves quadratic components. We may therefore use
an occurrence ground
\[
 |E|=kr,\qquad E=B_1\sqcup\cdots\sqcup B_k.
\]
For the union matroid \(aM\), an \(ar\)-set is a basis exactly when it
partitions into \(a\) \(M\)-bases.

\begin{theorem}[Grouping]\label{at:grouping}
Let \(a_1+\cdots+a_b=k\), with \(b\ge2\) and every \(a_i\ge1\).
If \(Q_{a_i+a_j}(M)\) holds for all \(i\ne j\), then
grouping induces a canonical component bijection
\[
 \pi_0^Q\mathcal F_k(M,\mathbf1_E)
 \simeq
 \pi_0\{E=S_1\sqcup\cdots\sqcup S_b:
                S_i\in\B(a_iM)\},
\]
where grouped edges replace two whole rows while retaining their
assigned types.
\end{theorem}
\begin{proof}
Grouping is surjective. A fine move within one block fixes its grouping;
a fine move across two blocks projects to a grouped edge. Conversely,
\[
 (S_i,S_j)\longrightarrow(S'_i,S'_j)
 \quad\rightsquigarrow\quad
 (B_1,\ldots,B_{a_i+a_j})
 \xleftrightarrow{Q_{a_i+a_j}}
 (B'_1,\ldots,B'_{a_i+a_j}).
\]
Thus every grouped edge lifts. For two refinements of one grouped
state, change one block at a time, using any second block as a companion
and restoring its refinement at the endpoint. All refinements of one
grouped state therefore lie in a single ambient fine component. Since
each grouped edge also lifts to a fine path, the components correspond.
\end{proof}

\begin{theorem}[First failed degree]\label{at:first-degree}\label{rp:finite-witness}
If quadratic generation fails for some matroid, its globally least
failed degree satisfies
\[
 p\in\{4\}\cup\{\text{odd primes}\}.
\]
If \(p\ge5\), then every matroid satisfies \(Q_{p+1}\), and
\[
 \mathfrak m(I_M/K_M)_p=0 .
\]
Each degree-$p$ multigraded defect is the free augmentation kernel
on its quadratic components, and this description commutes with
arbitrary change of coefficients.
Consequently universal quadratic White is equivalent to \(Q_4\) and
\(Q_p\) for every odd prime \(p\), in all matroids. It is also equivalent
to connectivity of every mixed occurrence fibre of types
\((M,M,qM)\), \(q\ge1\).
Every quadratic counterexample $M$ has a rank-$d$ counterexample
on at most $d^2$ labels that is a restriction of a parallel expansion
of $M$ or $M^*$, where $d=\min\{r(M),r(M^*)\}\ge6$.
\end{theorem}
\begin{proof}
For composite \(p=ab\ge6\), choose \(a\ge2,b\ge3\):
\[
 b,2a<p
 \Rightarrow Q_b(aM),Q_{2a}(M)
 \xRightarrow{\text{grouping}}Q_p(M),
\]
a contradiction. For \(p\ge5\), write \(p+1=2b\), \(b<p\):
\[
 Q_b(2M),Q_4(M)\Rightarrow Q_{p+1}(M)
 \Rightarrow z_B(I_M)_p\subseteq K_M .
\]
The component presentation gives the integral assertion.
For the mixed equivalence use groups \((1,1,q)\):
their pair sums are \(2,q+1,q+1\).
The reverse implication is induction on \(k=q+2\), starting at \(q=1\).

For the witness, choose $N\in\{M,M^*\}$ of rank $d$.
Theorem~\ref{rp:degree} gives
\[
 f\in (I_N\setminus K_N)_k,\qquad 3\le k\le d.
\]
Polarize its two monomials on their common occurrence set:
$|E'|=kd\le d^2$. A quadratic path there would project to one
for $f$, while Theorem~\ref{fr:rank-five} forces $d\ge6$.
\end{proof}

\subsection{The cubic condition for preserving the quadratic defect}

The one-basis theorem identifies the complete symmetric-exchange
defect on both sides. Passing to the quadratic quotient amounts to
asking whether the new variable preserves the submodule generated
in degree two. Its first multiplication decides the question.

Suppose $\B(M)=\B(M^-)\sqcup\{b\}$. Over a nonzero commutative ring
$A$, put
\[
 R^-=A[z_C:C\in\B(M^-)],\qquad R=R^-[z_b],\qquad
 D=I_{M^-}/J_{M^-}\cong I_M/J_M.
\]
The last identification is the natural multigraded $R^-$-module
isomorphism of Theorem~\ref{at:single-basis}. Let $\tau$ be the
degree-one, $R^-$-linear operator on $D$ induced by multiplication by
$z_b$, and set $E=R^-D_2$.

\begin{theorem}[A cubic criterion for the complete quadratic defect]
\label{new:quadratic-defect-transfer}
The following conditions are equivalent:
\begin{enumerate}[label=\textup{(\roman*)}]
\item $K_M\cap R^-=K_{M^-}$;
\item $(K_M\cap R^-)_3=(K_{M^-})_3$;
\item $\tau D_2\subseteq R^-_1D_2$;
\item inclusion induces a multigraded $R^-$-module isomorphism
\[
             I_{M^-}/K_{M^-}\ \xrightarrow{\ \cong\ }\ I_M/K_M.
\]
\end{enumerate}
They hold if $Q_3(M^-)$ holds, and hence if $S_3$ holds for either
matroid. Under these conditions inclusion identifies the quadratic
components of every nonempty old indexed fibre, and every wholly new
fibre is connected. Thus every $Q_k$, the first failed degree, and
the complete multigraded quadratic defect are preserved.

The conditions are independent of the choice of nonzero coefficient
ring. When they hold, the displayed module identities hold over every
commutative coefficient ring and commute with arbitrary coefficient
change.
\end{theorem}
\begin{proof}
Inside the identified module $D$, the two submodules generated by
quadrics are
\begin{equation}\label{new:eq:quadratic-submodules}
 K_{M^-}/J_{M^-}=E,\qquad
 K_M/J_M=RD_2=\sum_{j\ge0}\tau^jE=:E^{\mathrm{new}}.
\end{equation}
Consequently the natural map $D/E\to D/E^{\mathrm{new}}$ is
surjective and has kernel $E^{\mathrm{new}}/E$. Since $E$ is generated
by $D_2$ and $\tau$ is $R^-$-linear,
\[
 \begin{aligned}
 D/E\xrightarrow{\sim}D/E^{\mathrm{new}}
 &\iff E^{\mathrm{new}}=E
 \iff \tau E\subseteq E\\
 &\iff \tau D_2\subseteq E_3=R^-_1D_2.
 \end{aligned}
\]
This proves (iii)$\Longleftrightarrow$(iv). The identity
$J_M\cap R^-=J_{M^-}$ identifies (i) with the same equality
$E^{\mathrm{new}}=E$. In degree three,
\[
                  E^{\mathrm{new}}_3=E_3+\tau D_2.
\]
Every class in $\tau D_2$ has an old representative by the one-basis
theorem. Thus (ii) is exactly (iii), completing the equivalences.
If $Q_3(M^-)$ holds, then
\[
 (I_{M^-})_3=(K_{M^-})_3
       \quad\Longrightarrow\quad D_3=R^-_1D_2,
\]
which contains $\tau D_2$. The implication from $S_3$ uses its
one-basis invariance.

Inclusion is already surjective on old symmetric-exchange components,
so it is surjective on old quadratic components. Condition (i) makes
it injective: for old monomials $u,v$,
\[
 u\sim_{Q,M}v
 \iff u-v\in K_M\cap R^-
 \iff u-v\in K_{M^-}
 \iff u\sim_{Q,M^-}v.
\]
Arbitrary quadratic moves include row transpositions, so the same
assertion holds for indexed tuples. Wholly new fibres are already
symmetrically connected by Theorem~\ref{at:single-basis}.

Finally, $R/K_M$ in each multidegree is the free module on its
quadratic components. A merger of distinct components kills a
difference of two distinct basis vectors, which is nonzero over
every nonzero $A$. Hence (i) over one such ring gives the integral
component bijection. Integral component presentations then give all
coefficient changes, including the zero ring.
\end{proof}

\begin{corollary}[One-basis closure with a cubic hypothesis]
\label{new:quadratic-and-cubic-closure}
The conjunction $Q(M)$ and $S_3(M)$ is invariant under every
admissible sequence of one-basis modifications. Along any such
sequence on which $S_3$ holds, all quadratic component sets and
complete quadratic-defect modules are transported by inclusions
and their inverses over the common old ring at each step.
\end{corollary}
\begin{proof}
Theorem~\ref{at:single-basis} preserves $S_3$. Apply
Theorem~\ref{new:quadratic-defect-transfer} at each modification,
taking the matroid with fewer bases as $M^-$.
\end{proof}

Independently of the cubic criterion, the generator assertion in
Theorem~\ref{at:single-basis} gives
\begin{equation}\label{new:eq:forward-degree}
 \operatorname{gendeg}I_M\le
 \max\{2,\operatorname{gendeg}I_{M^-}\},\qquad
 Q(M^-)\Longrightarrow Q(M).
\end{equation}
Under the cubic condition, Theorem~\ref{new:quadratic-defect-transfer}
also gives the complete-defect isomorphism and the reverse implication
$Q(M)\Rightarrow Q(M^-)$.

\subsection{Marked modules and quadratic generation}
\label{at:sec:marked-modules}

Let \(P=M\setminus e,\ N=M/e\), where \(e\) is neither a loop nor a
coloop. Over any coefficient ring set
\[
 A_P=A[x^C:C\in\B(P)],\qquad
 L_{P,N}=\sum_{B\in\B(N)}A_Px^B .
\]
Coefficient generators have degree one and marked generators degree zero.
Let $S_P$ be the semigroup generated by $\one_C$, $C\in\B(P)$.
In total degree $u$, form the graph on
$\{(B,c):B\in\B(N),\ c\in S_P,\ \one_B+c=u\}$, with edges
\[
 (B,c)\sim(B',c')
 \iff
 c=\one_C+d,\quad c'=\one_{C'}+d
 \quad\text{for some }C,C'\in\B(P),\ d\in S_P.
\]
Thus each edge is a degree-one module relation multiplied by the
remaining semigroup monomial.

\begin{theorem}[A module presentation of quadratic White]\label{at:module-equivalence}
For every fixed rank $r\ge1$ and every commutative ring $A$,
quadratic generation of $I_M(A)$ for all rank-$r$ matroids is equivalent
to a degree-one presentation of every $L_{P,N}$ coming from a rank-$r$
matroid, over the actual semigroup ring $A_P$.
For every nonzero $A$, these conditions are also equivalent to
$Q(M)$ for all rank-$r$ matroids.
In each multidegree, the relations modulo those of degree one form
the augmentation kernel on the components of this graph.
\end{theorem}
\begin{proof}
The free module on eligible pairs maps every vertex to the same
monomial. Thus
\[
 \ker(\text{presentation})=
 \langle e_v-e_w\rangle,\qquad
 \langle\text{degree-one relations}\rangle=
 \langle e_v-e_w:vw\text{ an edge}\rangle.
\]
A spanning forest gives the reduced component module over \(\mathbb Z\),
then over \(A\). Over a nonzero ring its vanishing is equivalent to
connectivity; over the zero ring both algebraic conditions are automatic.
If $Q$ holds for all rank-$r$ matroids, give $e$ multiplicity one and project
each quadratic path to its unique marked row; this gives every module
edge. Conversely polarize over $\mathbb Z$ and induct on the number of
used occurrence labels. The marked element is not a coloop, so
$P=M\setminus e$ and every complementary source retain rank $r$.
A module path
selects a marked-row sequence. At each edge, induction connects the
unmarked complement and exposes the actual coefficient factor; then
perform the marked quadratic. Induction also aligns the last complement.
Polarization gives arbitrary multiplicities.
\end{proof}

\subsection{A strict marked source}

A full-ground source is \emph{strict} when
\begin{equation}
 |E|=kr,\qquad |X|\le kr_M(X)-1
 \quad(\varnothing\ne X\subsetneq E)
 \label{at:eq:strict}
\end{equation}
Put \(F=E-e\). The marked graph has vertices
\[
 \mathcal V_e=\{B\in\B(N):F-B
                    \text{ partitions into }k-1\text{ \(P\)-bases}\}
\]
and edges with witnesses
\begin{equation}\label{at:eq:marked-edge}
 \mathbf1_B+\mathbf1_C=\mathbf1_{B'}+\mathbf1_{C'},\qquad
 \mathbf1_F=\mathbf1_B+\mathbf1_C+d,
\end{equation}
where \(C,C'\in\B(P)\) and \(d\) is the sum of \(k-2\) actual
\(P\)-bases.

\begin{theorem}[Reduction to a marked basis]\label{at:strict-target}
If all complementary \((k-1)\)-row fibres above \(\mathcal V_e\)
are quadratically connected, then
\[
 \pi_0^Q\mathcal F_k(M,\mathbf1_E)\simeq\pi_0\mathcal G_e .
\]
This identifies integral defects and gives the same component set at
every permitted mark. Universal quadratic generation is equivalent to
connectivity for one mark in every strict source with
\[
 r\ge6,\qquad 3\le k\le r,\qquad
 k\in\{4\}\cup\{\text{odd primes}\}.
\]
Its strict inequalities are exactly
\[
 r_N(X)+(k-1)r_P(X)\ge|X|+1
       \quad(\varnothing\ne X\subsetneq F),
 \qquad r_N(F)+(k-1)r_P(F)=|F|.
\]
Every deletion \(P\) in this source is connected, and every cocircuit
has at least \(k+1\) occurrences.
\end{theorem}
\begin{proof}
Whole-row transpositions place $B+e$ in a fixed indexed position.
The remaining fibre is connected by hypothesis. Expose the witness \(d\) in \eqref{at:eq:marked-edge}; then
\((B+e,C)\to(B'+e,C')\) lifts its edge. Every original edge projects
to a marked edge or an identity, proving the component bijection.

For a nonempty proper tight set \(|X|=kr_M(X)\), every row saturates \(X\).
Restriction and contraction give
\[
 \pi_0^Q\mathcal F_k(M,\one_E)\simeq
 \pi_0^Q\mathcal F_k(M|X,\one_X)\times\pi_0^Q\mathcal F_k(M/X,\one_{E-X}).
\]
Such \(X\) is a flat: an element of \(\operatorname{cl}(X)\setminus X\)
would violate the packing inequality. Choose a globally least failed
degree and then a least-rank occurrence representative.
Theorems~\ref{at:first-degree}, \ref{rp:degree} and
\ref{fr:rank-five} give the numerical range. Tight-set factorization
forces strictness. Lower-degree complementary fibres connect; hence
one connected marked graph would contradict failure.

Finally put \(\delta_X=r_P(X)-r_N(X)\in\{0,1\}\).
For $\varnothing\ne X\subsetneq F$, the strict tests for \(X\) and \(X+e\) are
\[
 |X|\le kr_P(X)-1,\qquad
 |X|\le kr_N(X)+k-2.
\]
Their stronger member is \( |X|\le r_N(X)+(k-1)r_P(X)-1\),
in either case. Summing over \(q\ge2\) components of \(P\) would give
\(kr-1\le kr-q\), so \(P\) is connected.
For a cocircuit \(C^*\), apply strictness to its complementary hyperplane:
\[
 |E-C^*|\le k(r-1)-1\Rightarrow |C^*|\ge k+1.
\]
\end{proof}

\subsection{Removing circuit-hyperplanes from a first obstruction}

\begin{corollary}[A first obstruction without circuit-hyperplanes]
\label{new:no-circuit-hyperplanes-first-failure}
Suppose the globally least failed degree of quadratic generation is
$p\ge4$. Every circuit-hyperplane relaxation preserves the complete
quadratic defect. A degree-$p$ counterexample can therefore be chosen
with no circuit-hyperplanes, while retaining its rank, corank,
ground set and degree-$p$ component set.
\end{corollary}
\begin{proof}
Global minimality gives $Q_3$ for every matroid, so
Theorem~\ref{new:quadratic-defect-transfer} applies to every
circuit-hyperplane relaxation. Relaxation changes the rank function
only on the relaxed circuit-hyperplane itself. It removes that
circuit-hyperplane, leaves every other one in place, and creates none.
Relax all of them; each step preserves the displayed data and defect.
\end{proof}

\begin{corollary}[The cubic and circuit-hyperplane-free reduction]
\label{new:strict-target-without-circuit-hyperplanes}
Universal quadratic White is equivalent to the conjunction of:
\begin{enumerate}[label=\textup{(\roman*)}]
\item $Q_3$ for every matroid;
\item connectivity of one marked graph $\mathcal G_e$ in every strict
source of Theorem~\ref{at:strict-target} with no circuit-hyperplanes
and
\[
 r\ge6,\qquad 4\le k\le r,\qquad
 k\in\{4\}\cup\{p\ge5:p\text{ is an odd prime}\}.
\]
\end{enumerate}
The edges of $\mathcal G_e$ retain the actual deletion-semigroup
witness condition \eqref{at:eq:marked-edge}: $d$ must be a sum of
$k-2$ bases of $M\setminus e$.
\end{corollary}
\begin{proof}
Universal quadratic generation gives both statements by
Theorem~\ref{at:strict-target}. Conversely, choose a globally least
failed degree and then a least-rank strict occurrence representative
as in that theorem. Condition (i) makes its degree at least four.
Relax its circuit-hyperplanes. The preceding corollary preserves the
failed degree and component set; the strict inequalities persist
because subset ranks never decrease. Condition (ii) gives a
connected marked graph in the resulting matroid. Every complementary
fibre has smaller degree and is quadratically connected by global
minimality. The marked component bijection now makes the full fibre
connected, a contradiction.
\end{proof}

Universal $Q_3$ remains a separate unresolved condition in this
reduction.

\section{Normal configurations with exact quartic relations}
\label{sec:quartic}

Hereafter \(I_C\) denotes the toric ideal of a displayed configuration
and \(K_C=\langle(I_C)_2\rangle\) its full quadratic ideal.
The following normal configurations determine algebraic phenomena
beyond matroid basis configurations.

\begin{theorem}[An exact quartic defect]\label{at:normal-nonradical}
For \(a\in\{0,1\}^6\), put
\[
 (c_a)_{ijuv}=\mathbf1_{(a_i,a_j)=(u,v)}
 \quad(1\le i\le3<j\le6;\ u,v\in\{0,1\}).
\]
Number states by \(\sum_i a_i2^{i-1}\), and take, in order,
\[
 0,1,2,3,10,19,34,35,38,39,42,43,44,45,50,51,54,55,58,59.
\]
This rank-\(12\) configuration has twenty distinct zero-one columns,
each of weight nine, and is normal in its generated lattice.
Writing its variables \(p_0,\ldots,p_{19}\), put
\[
 f=p_8p_{13}p_{17}p_{18}-p_9p_{12}p_{16}p_{19},\qquad
 w=p_0p_3,\qquad g=wf.
\]
Over every nonzero commutative ring $A$, put
\[
 P=A[p_0,\ldots,p_{19}],\qquad
 \mathfrak p=(p_i:i\in\{2,3,6,7,10,11,14,15\}).
\]
Then
\[
 g\notin K_C,\qquad g^2\in K_C,\qquad
 (K_C:g)=\mathfrak p,\qquad \operatorname{gendeg}I_C=4,
\]
and
\[
 P\cdot[g]\cong(P/\mathfrak p)(-6),\qquad
 f^n\notin K_C\ (n\ge1),\qquad
 \min\{j\ge0:w^jf\in K_C\}=2.
\]
All cubic relations follow from quadrics. Over every field,
\[
 H_{I_C/K_C}(t)=\frac{6t^4+8t^5+3t^6}{(1-t)^{12}},
 \qquad \dim(I_C/K_C)=12.
\]
In this case $\mathfrak p$ is minimal over $K_C$, and
$(P/K_C)_{\mathfrak p}$ is nonreduced.
\end{theorem}
\begin{proof}
All \(210\) unordered column pairs give the complete quadratic list
\[
\begin{aligned}
K_C=(\,&p_0p_3-p_1p_2,\ p_2p_{10}-p_4p_6,\ p_2p_{18}-p_4p_{14},\\
&p_3p_{15}-p_5p_7,\ p_3p_{19}-p_5p_{11},\
 p_6p_9-p_7p_8,\ p_6p_{18}-p_{10}p_{14},\\
&p_7p_{19}-p_{11}p_{15},\
 p_{10}p_{13}-p_{11}p_{12},\
 p_{14}p_{17}-p_{15}p_{16}\,).
\end{aligned}
\]
The two terms of $g$ have the complete quadratic components in
Figure~\ref{fig:quartic-components}. They are disjoint. The following path, with tuples denoting monomials,
proves \(w^2f\in K_C\):
\[
\begin{aligned}
(0,0,3,3,8,13,17,18)&\to(0,1,2,3,8,13,17,18)
 \to(0,1,3,4,8,13,14,17)\\
&\to(0,1,3,4,8,13,15,16)
 \to(0,1,4,5,7,8,13,16)\\
&\to(0,1,4,5,6,9,13,16)
 \to(0,1,2,5,9,10,13,16)\\
&\to(0,0,3,5,9,10,13,16)
 \to(0,0,3,5,9,11,12,16)\\
&\to(0,0,3,3,9,12,16,19).
\end{aligned}
\]

\begin{figure}[b]
\centering
\begin{tikzpicture}[font=\small, every node/.style={inner sep=1pt}]
\node[text=Teal] at (0,.55) {$wp_8p_{13}p_{17}p_{18}$};
\node[text=Amber] at (6.4,.55) {$wp_9p_{12}p_{16}p_{19}$};
\foreach \label [count=\i from 0] in
 {{(0,3,8,13,17,18)},{(1,2,8,13,17,18)},
  {(1,4,8,13,14,17)},{(1,4,8,13,15,16)}}
 {\node[text=Teal] (L\i) at (0,-.75*\i) {$\label$};}
\foreach \label [count=\i from 0] in
 {{(1,2,9,12,16,19)},{(0,3,9,12,16,19)},
  {(0,5,9,11,12,16)},{(0,5,9,10,13,16)}}
 {\node[text=Amber] (R\i) at (6.4,-.75*\i) {$\label$};}
\foreach \a/\b in {0/1,1/2,2/3}
 {\draw[Teal,thick] (L\a)--(L\b);\draw[Amber,thick] (R\a)--(R\b);}
\end{tikzpicture}
\caption{The complete degree-six components of the two terms of $g$.
A tuple denotes the product of its indexed variables. Multiplication
by $w$ joins the two components by the displayed degree-eight path.}
\label{fig:quartic-components}
\end{figure}
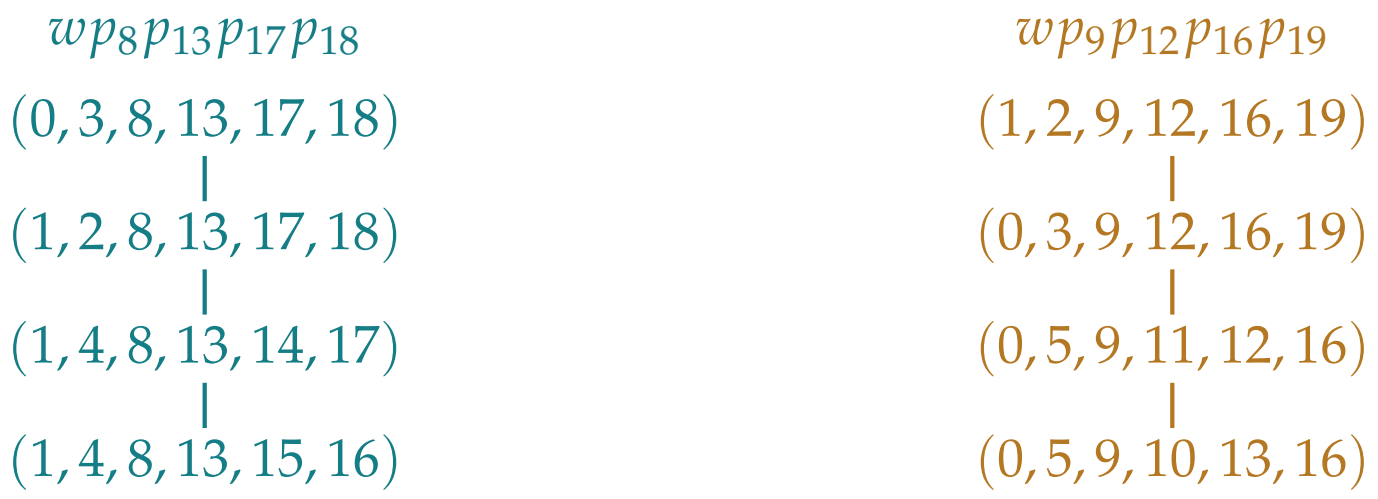

Therefore $g^2=f(w^2f)\in K_C$. Its two distinct components give
$[g]=e_C-e_D\ne0$ over every nonzero coefficient ring.

The exact certificate gives rank $12$, Hilbert basis equal to the
twenty columns, the displayed colon over $\mathbb Q$, and the Hilbert
series. Its complete Graver basis has $153$ moves up to sign; ideal
comparison verifies generation by moves of degree at most four.
The certificate retains the matrices, full ideals and reproducible
producers. This generation test is a component-connectivity assertion,
so it holds integrally and after every coefficient change. The
component presentation also makes the Hilbert series independent of
the field. Its degree-four coefficient gives a free defect of rank six,
so generating degree four is necessary over every nonzero ring.

For the colon, multiplication by $g=g_+-g_-$ on coefficient
multidegree $\alpha$ has the following map and integer Smith normal form:
\[
 D_\alpha:e_h\longmapsto e_{[hg_+]}-e_{[hg_-]},\qquad
 \operatorname{SNF}(D_\alpha)=\operatorname{diag}(1,\ldots,1,0,\ldots,0).
\]
It is an oriented incidence matrix on quadratic components. Thus its
kernel and cokernel commute with arbitrary coefficient change. The
rational coordinate colon gives
$\ker D_{\alpha,\mathbb Z}=(\mathfrak p_{\mathbb Z})_\alpha$, whence $(K_C:g)=\mathfrak p$ over $A$.

The colon gives the cyclic module. Each quadric belongs to
$\mathfrak p$, while $f$ has a unit leading coefficient modulo
$\mathfrak p$. Hence every power of $f$ remains nonzero there, giving
$f^n\notin K_C$ for every $n\ge1$.
The path and $g\notin K_C$ give the exact exponent two. Over a field,
\[
 0\to I_C/K_C\to P/K_C\to P/I_C\to0,\qquad
 \dim(P/K_C)=12=\dim(P/\mathfrak p)
\]
make \(\mathfrak p\) minimal. The nonzero square-zero class \([g]\)
survives its localization because its annihilator is \(\mathfrak p\).
\end{proof}

\Needspace{8\baselineskip}
\begin{corollary}\label{at:quartic-products}
For every \(m\ge1\) there is a normal constant-weight zero-one
configuration whose toric ideal has generating degree exactly four,
whose cubic relations all follow from quadrics, and whose full
quadratic quotient contains a nilpotent ideal of exact index \(m+1\),
over every nonzero commutative coefficient ring.
\end{corollary}
\begin{proof}
Take \(m\) disjoint copies of the preceding configuration. Ground
mass in each block gives
\[
 I_m=\sum_iI_i,\quad K_m=\sum_iK_i,\quad
 P_m/K_m=\bigotimes_{A,i}(P_i/K_i).
\]
Its semigroup is a product of normal monoids. The incidence argument
above splits each inclusion $P_i\cdot[g_i]\subseteq P_i/K_i$ as an
$A$-module. Tensoring these inclusions therefore remains injective. For
$\mathfrak n_m=([g_1],\ldots,[g_m])$,
\[
 \mathfrak n_m^{m+1}=0,\qquad
 \mathfrak n_m^m=P_m\cdot[g_1\cdots g_m]
 \cong(P_m/\textstyle\sum_i\mathfrak p_i)(-6m)\ne0.
\]
The displayed ideal sums preserve exact generating degree four and
vanishing of the cubic defect.
\end{proof}

The source is the indicated twenty-state restriction of the binary
\(K_{3,3}\) marginal model. Its witness follows the construction of
Kahle--Rauh--Sullivant \cite[Example 4.9]{KRS}; normality is certified
for this displayed restriction. Distinct columns differ in at least
three selected coordinates, so its supports do not form matroid bases.

\section*{Acknowledgments}
ChatGPT was used for mathematical exploration, proof development, literature searches, computational experiments, and drafting code and exposition. The author reviewed and revised the resulting work and takes responsibility for the final manuscript.

\begingroup
\linespread{1}\selectfont

\endgroup
\bigskip
\noindent Eren Ercan\\
\href{mailto:eren321@gmail.com}{\texttt{eren321@gmail.com}}
\end{document}